\documentclass[11pt]{amsart}
\usepackage[T1]{fontenc}
\usepackage{lmodern,amssymb,mathtools,enumitem}
\usepackage[expansion=false]{microtype}
\usepackage[a4paper,top=29mm,bottom=30mm,left=30mm,right=30mm,headheight=14pt,headsep=15pt]{geometry}
\usepackage[hidelinks,bookmarksnumbered]{hyperref}
\usepackage{bookmark}
\usepackage{graphicx}
\usepackage{tikz}
\usetikzlibrary{arrows.meta,decorations.markings}
\setlist[enumerate]{label=\textup{(\roman*)},leftmargin=2.2em,itemsep=2pt}
\newtheorem{mainthm}{Theorem}

\newtheorem{theorem}{Theorem}[section]
\newtheorem{lemma}[theorem]{Lemma}
\newtheorem{corollary}[theorem]{Corollary}
\newtheorem{proposition}[theorem]{Proposition}
\theoremstyle{definition}
\newtheorem*{definition*}{Definition}
\newtheorem{definition}[theorem]{Definition}
\theoremstyle{remark}
\newtheorem{remark}[theorem]{Remark}
\newtheorem*{remark*}{Remark}
\numberwithin{equation}{section}
\allowdisplaybreaks[2]
\newcommand{\Lip}{\operatorname{Lip}}
\newcommand{\SO}{\mathrm{SO}}
\newcommand{\one}{\mathbf{1}}

\makeatletter
\renewcommand{\part}{\@startsection{part}{0}{\z@}%
  {\linespacing}{.9\linespacing}{\normalfont\large\bfseries\centering}}
\renewcommand{\l@part}{\@tocline{-1}{4pt}{0pt}{}{\bfseries}}
\makeatother
\hypersetup{bookmarksdepth=2}
\hypersetup{
 pdftitle={Exponential mixing of frame flows in negative curvature},
 pdfauthor={Weisheng Wu},
 pdfkeywords={frame flow, negative curvature, contact Anosov flow, exponential mixing, Gibbs measures, holonomy}
}
\title[Exponential mixing of frame flows]{Exponential mixing of frame flows in negative curvature}
\author[W. Wu]{Weisheng Wu}
\address{School of Mathematical Sciences, Xiamen University, Xiamen 361005, P.R. China}
\email{wuweisheng@xmu.edu.cn}

\date{}

\begin{document}

\begin{abstract}
We prove that the frame flow on a closed connected oriented smooth
Riemannian manifold of negative sectional curvature is exponentially
mixing for Liouville--Haar measure if and only if it is ergodic.
Equivalently, it suffices that one frame have a dense forward orbit.
In this case we obtain exponential mixing of all orders for the
Haar lift of every H\"older equilibrium state of the geodesic flow.
Under the same ergodicity hypothesis, we prove a weighted prime
orbit theorem with an exponential error. In the weighted average
over closed geodesics, a frame and the return rotation expressed
in that frame are asymptotically independent.
The argument for time alone gives exponential mixing of all orders
and a weighted prime orbit theorem for every transitive smooth
contact Anosov flow. The mixing estimates are uniform in the
number of observations and in their division into consecutive
blocks. All estimates are uniform over potentials with bounded
H\"older seminorm of fixed exponent. The proof uses cancellation
on stable and unstable rectangles of many different shapes and
requires no transverse differentiability of the strong distributions.
\end{abstract}

\maketitle

{\fontsize{10}{11.2}\selectfont\tableofcontents}
\clearpage
\section{Introduction}

How much can we learn about a moving frame by watching its first
vector? On a closed negatively curved manifold this vector follows
the geodesic flow. For Liouville measure, the correlation between
two H\"older observations of the vector decays exponentially with
the time between them \cite{Liverani}. Suppose we can also observe
an orthonormal basis of the perpendicular space, transported
parallel to itself along the geodesic. Does the same estimate hold?

There is a reason to expect a different answer. Parallel transport
preserves the relative position of any two bases over the same
vector. In particular, hyperbolicity gives no contraction in these
additional directions. There can even be a first integral: if the
manifold has a parallel complex structure $J$ and real dimension at
least four, then
\[
 (v,e_2,\ldots,e_n)\longmapsto \langle Jv,e_2\rangle
\]
is nonconstant and invariant. Our first result is that
\emph{as soon as the frame flow is ergodic, it mixes exponentially}.
There is no further hypothesis on the curvature or on the
regularity of the stable and unstable foliations.

We give two other applications of the proof. One concerns the
rotation of a normal frame when the geodesic closes up. The other
concerns the first vector alone. In this case the argument applies
to every transitive smooth contact Anosov flow and gives uniform
estimates for correlations of arbitrarily many observables.

\subsection{The frame flow and its invariant measures}
Let $M$ be a closed connected oriented $C^\infty$
Riemannian manifold of dimension $n\ge2$ with strictly negative
sectional curvature. Write $Y=SM$ for its unit tangent bundle,
$\varphi_t$ for the geodesic flow, and $P=F^+M$ for the bundle of
positively oriented orthonormal frames. The \emph{frame flow}
$\Phi_t$ takes a frame with first vector $v$ to its parallel
translate along the geodesic with initial velocity $v$. Projection
to the first vector gives a principal bundle $\pi:P\to Y$ with
structure group $G=\SO(n-1)$ and
\[
 \pi\circ\Phi_t=\varphi_t\circ\pi,\qquad
 \Phi_t(pg)=\Phi_t(p)g .
\]
Each $\varphi_t$-invariant probability $m$ has a canonical
$\Phi_t$-invariant lift $m^H$: its conditional probability on
each fiber is normalized Haar measure. For the Liouville
probability $m_L$ this gives Liouville--Haar measure $m_L^H$.

Given a real H\"older potential $V:Y\to\mathbb R$, let $m_V$
be the unique equilibrium state, that is, the invariant
probability attaining
\[
  P_{\rm flow}(V)=\sup_m\left(h_m(\varphi_1)+\int_Y V\,dm\right),
\]
where the supremum is over flow-invariant probabilities
\cite{BowenRuelle}. Put $\mu_V=m_V^H$. Two choices of $V$ are of
particular interest. The zero potential gives the measure of
maximal entropy on $Y$, and the geometric potential, defined in
Section~\ref{sec:coding}, gives $m_L$. In general the conditional
measures of $m_V$ on unstable plaques can be singular.

Fix Riemannian distances on $Y$ and $P$, and a bi-invariant
Riemannian distance on $G$. The latter induces a distance on
each fiber, independent of the choice of origin and uniformly
comparable to the restriction of $d_P$. It is for these fiber
distances that the flow acts by isometries. Write $dg$ for
normalized Haar measure on $G$. For $0<\alpha\le1$ write
\[
 [f]_\alpha=\sup_{x\ne y}\frac{|f(x)-f(y)|}{d(x,y)^\alpha},
 \qquad \|f\|_{C^\alpha}=\|f\|_\infty+[f]_\alpha .
\]
In a H\"older estimate the endpoint $\alpha=1$ means Lipschitz;
in derivative estimates we use the usual differentiable $C^j$
norms. The choice of the sum above matters when the number
of factors varies. For $0<\beta\le1$ and $A>0$, write
$\mathcal V_{\beta,A}=\{V:Y\to\mathbb R:[V]_\beta\le A\}$.
Adding a constant to $V$ does not change $m_V$.

\begin{mainthm}\label{thm:main}
Suppose that $m^H$ is ergodic for some invariant probability $m$
of full support on $Y$. In dimensions two and three this assumption
may be omitted. Fix $0<\alpha,\beta\le1$ and $A>0$. There are
$C,c>0$ such that the following holds for every
$V\in\mathcal V_{\beta,A}$.

Let $t_1\le\cdots\le t_r$ be real numbers, $r\ge2$, and let
$f_1,\ldots,f_r\in C^\alpha(P;\mathbb C)$. Write
$F_i=f_i\circ\Phi_{t_i}$ and $\mathbb E f=\int f\,d\mu_V$.
For every $1\le p<r$,
\begin{equation}\label{eq:block-main}
 \left|\mathbb E\prod_{i=1}^r F_i
  -\left(\mathbb E\prod_{i=1}^p F_i\right)
   \left(\mathbb E\prod_{i=p+1}^r F_i\right)\right|
 \le C e^{-c(t_{p+1}-t_p)}
              \prod_{i=1}^r\|f_i\|_{C^\alpha}.
\end{equation}

More generally, partition $\{1,\ldots,r\}$ into consecutive
nonempty blocks $I_1,\ldots,I_s$, $s\ge2$. Denote the smallest
gap between successive blocks by
$\Delta_{\mathcal I}=\min_{j<s}(t_{\min I_{j+1}}-t_{\max I_j})$.
Then
\begin{equation}\label{eq:cluster-main}
 \left|\mathbb E\prod_{i=1}^r F_i
       -\prod_{j=1}^s\left(\mathbb E\prod_{i\in I_j}F_i\right)\right|
 \le C e^{-c\Delta_{\mathcal I}}\prod_{i=1}^r\|f_i\|_{C^\alpha}.
\end{equation}
Taking singleton blocks gives, with
$\Delta=\min_{1\le i<r}(t_{i+1}-t_i)$,
\begin{equation}\label{eq:multi-main}
 \left|\mathbb E\prod_{i=1}^r F_i-\prod_{i=1}^r\mathbb E f_i\right|
 \le C e^{-c\Delta}\prod_{i=1}^r\|f_i\|_{C^\alpha}.
\end{equation}
The constants depend only on the metric, $\alpha,\beta$ and $A$.
They are independent of the times, the number of observations and the partition.
\end{mainthm}

In \eqref{eq:block-main} there is no restriction on the times
within either block. For example, given four observations at
times $0,s,s+t,s+t+u$, the error in treating the first pair and
the last pair as independent is exponentially small in $t$,
uniformly in $s,u\ge0$. Applying an ordinary two-point estimate
to the two products would introduce the H\"older norms of translates
over times $s$ and $u$, which can grow exponentially. We will
instead use different directions of regularity for the two products.

Uniformity over \emph{all} H\"older potentials of a given
exponent would be false. Fix a closed orbit $\mathcal O$
of period $L$ in $Y$ and put $V_u=-u\,d(\cdot,\mathcal O)$.
Comparison with the periodic probability gives
\[
 u\int_Y d(x,\mathcal O)\,dm_{V_u}(x)\le h_{\rm top}(\varphi_1).
\]
Thus $m_{V_u}$ converges as $u\to\infty$ to the unique invariant
probability on $\mathcal O$. For a smooth real function nonconstant
on $\mathcal O$, the centered correlation at each fixed time
$jL$ tends to its positive variance on $\mathcal O$. A common
bound $Ce^{-cjL}$ would give a contradiction as $j\to\infty$.

\subsection{A criterion in terms of a single orbit}

The following formulation separates the qualitative hypothesis
from the choice of an equilibrium state. We say that a flow is
transitive if it has a dense positive semi-orbit.

\begin{corollary}\label{cor:liouville}
The following conditions are equivalent.
\begin{enumerate}
\item The frame flow is transitive.
\item Liouville--Haar measure is ergodic.
\item The Haar lift of some invariant probability of full support
on $Y$ is ergodic.
\item For some H\"older $V$ on $Y$, the potential $V\circ\pi$ has
a unique equilibrium state on $P$.
\item For every H\"older $V$ on $Y$, the unique equilibrium state
of $V\circ\pi$ is $\mu_V$, and \eqref{eq:block-main}--\eqref{eq:multi-main} hold as in Theorem~\ref{thm:main}.
\end{enumerate}
In particular the frame flow is exponentially mixing for
Liouville--Haar measure if and only if it is ergodic for that measure.
\end{corollary}

For the implication from transitivity to ergodicity we use a Hopf
argument. For uniqueness we use two facts: an isometric extension
contributes no relative entropy, and the Haar lift, when ergodic,
is the only invariant lift of its projection. We give the details in
Section~\ref{sec:orbit-criterion}.

\subsection{Lengths, positions and return rotations}

When a geodesic closes up, its velocity returns to itself but a
normal frame may have rotated. One can ask how often this rotation
lies near a given conjugacy class. There is a finer question.
If we look only at frames in a small part of the frame bundle,
what rotations do we see in the coordinates of these frames?

We count primitive periodic orbits $\gamma$ of the geodesic flow.
Thus geodesics are oriented, and a change of starting point does
not produce a new orbit. Write $\ell_\gamma$ for the period. For
$v\in\gamma$ and $p\in P_v=\pi^{-1}(v)$ define $k_\gamma(p)\in G$ by
\[
 \Phi_{\ell_\gamma}p=p\,k_\gamma(p).
\]
Then $k_\gamma(pg)=g^{-1}k_\gamma(p)g$ and
$k_\gamma(\Phi_t p)=k_\gamma(p)$. Write $dH_v$ for Haar
probability on $P_v$. Given $F:P\times G\to\mathbb C$, put
\begin{equation}\label{eq:marked-average}
 \mathcal A_\gamma(F)=
 \frac{1}{\ell_\gamma}\int_\gamma\int_{P_v}
 F(p,k_\gamma(p))\,dH_v(p)\,dt,\qquad
 \overline F_V=\int_{P\times G} F\,d\mu_V\,dg .
\end{equation}
Here integration along $\gamma$ uses flow time:
$\int_\gamma V=\int_0^{\ell_\gamma} V(\varphi_t v)\,dt$ for
any $v\in\gamma$. The first average in \eqref{eq:marked-average}
samples a point on the orbit and a frame over that point. Once
these have been chosen, the rotation is determined. In the second
average the frame and the rotation are independent.

\begin{mainthm}\label{thm:orbits}
Under the hypotheses of Theorem~\ref{thm:main}, fix
$0<\alpha,\beta\le1$ and $A>0$. There are $C,c>0$ such that
for every $V\in\mathcal V_{\beta,A}$, $F\in C^\alpha(P\times G;\mathbb C)$,
$T\ge1$ and interval $I\subset[0,1]$, writing $W=V-P_{\rm flow}(V)$,
\begin{equation}\label{eq:orbit-main}
 \left|\sum_{\ell_\gamma\in T+I}
   \ell_\gamma e^{\int_\gamma W}\mathcal A_\gamma(F)
       -|I|\overline F_V\right|
 \le C e^{-cT}\|F\|_{C^\alpha}.
\end{equation}
In particular, for $h=h_{\rm top}(\varphi_1)$,
\begin{equation}\label{eq:orbit-prime}
 \sum_{\ell_\gamma\le T}\mathcal A_\gamma(F)
 =\operatorname{li}(e^{hT})\,\overline F_0
       +O\big(e^{(h-c)T}\|F\|_{C^\alpha}\big)
 \qquad(T\to\infty).
\end{equation}
If $F$ is independent of the rotation variable, both estimates
hold without any ergodicity assumption on the frame flow.
\end{mainthm}

We use $\operatorname{li}(x)=\int_2^x du/\log u$ for $x>1$.
If $F(p,g)=f(g)$ for a class function $f$, then
$\mathcal A_\gamma(F)=f(k_\gamma(p))$ for any frame above $\gamma$.
Theorem~\ref{thm:orbits} also allows a test such as
$F(p,g)=\psi(p)g_{ij}$. One cannot in general average $g_{ij}$
over conjugates while leaving $\psi(p)$ fixed, since changing the
frame changes both factors.

The error in \eqref{eq:orbit-main} is absolute. For example, if
$0<\delta<c$, take $I=[0,e^{-\delta T}]$ and divide by the
weighted mass of the window, using \eqref{eq:orbit-main} also
for $F=1$. The resulting probability converges to
$\mu_V\otimes dg$ with error $O(e^{-(c-\delta)T})$ against tests
of bounded $C^\alpha$ norm.

\subsection{Geodesic flows and contact Anosov flows}

If the observations depend only on the first vector, we can
discard the rotations from the outset. The only geometric input
needed beyond hyperbolicity is a local estimate for the temporal
displacement around a stable--unstable rectangle.

\begin{mainthm}\label{thm:contact}
Let $\varphi_t$ be a transitive $C^\infty$ Anosov flow on a closed
manifold $Y$ of dimension $2d+1\ge3$ preserving a smooth contact
form. Fix a Riemannian metric on $Y$, $0<\alpha,\beta\le1$ and
$A>0$. There are $C,c>0$ such that the following holds for every
real potential $V$ with $[V]_\beta\le A$. Write $m_V$ for its
equilibrium state and $m_V(f)=\int_Y f\,dm_V$.

Let $f_1,\ldots,f_r\in C^\alpha(Y;\mathbb C)$, $r\ge2$, and
$t_1\le\cdots\le t_r$. Put $F_i=f_i\circ\varphi_{t_i}$. For
$1\le p<r$ we have
\begin{equation}\label{eq:block-contact}
 \left| m_V\left(\prod_{i=1}^r F_i\right)
   -m_V\left(\prod_{i=1}^p F_i\right)
    m_V\left(\prod_{i=p+1}^r F_i\right)\right|
 \le C e^{-c(t_{p+1}-t_p)}\prod_{i=1}^r\|f_i\|_{C^\alpha}.
\end{equation}
Moreover, with $\Delta=\min_{1\le i<r}(t_{i+1}-t_i)$,
\[
 \left|m_V\left(\prod_{i=1}^r F_i\right)-\prod_{i=1}^r m_V(f_i)\right|
 \le C e^{-c\Delta}\prod_{i=1}^r\|f_i\|_{C^\alpha}.
\]
The general block estimate \eqref{eq:cluster-main} holds with
$\mathbb E=m_V$. The constants are independent of the potential
in this family, the number of factors, the partition and the times.
\end{mainthm}

In particular, Theorem~\ref{thm:contact} applies to the geodesic
flow on \emph{every} closed connected smooth manifold of strictly
negative sectional curvature. The manifold need not be orientable.
The measures include Liouville measure, the Bowen--Margulis measure
and every H\"older equilibrium state. Neither this statement nor
its proof assumes ergodicity of the frame flow.

The periodic orbit argument also has a scalar form. Here it is
the position along the closed orbit that we retain.

\begin{corollary}\label{cor:contact-orbits}
In the setting of Theorem~\ref{thm:contact}, let $\gamma$ run
over primitive periodic orbits of $\varphi_t$, let $\ell_\gamma$
be the period and let $W=V-P_{\rm flow}(V)$. For $T\ge1$,
an interval $I\subset[0,1]$ and $f\in C^\alpha(Y;\mathbb C)$,
\begin{equation}\label{eq:contact-orbits}
 \left|\sum_{\ell_\gamma\in T+I}
   e^{\int_\gamma W}\int_\gamma f - |I|m_V(f)\right|
     \le Ce^{-cT}\|f\|_{C^\alpha}.
\end{equation}
The constants are uniform for $V\in\mathcal V_{\beta,A}$.
In particular, for $h=h_{\rm top}(\varphi_1)$,
\[
 \sum_{\ell_\gamma\le T}
      \frac{1}{\ell_\gamma}\int_\gamma f
 =\operatorname{li}(e^{hT})m_0(f)
    +O\big(e^{(h-c)T}\|f\|_{C^\alpha}\big).
\]
\end{corollary}

\subsection{Relation to previous work}

\subsubsection{Geodesic flows}
Two questions have guided much of the work on rates of mixing for
geodesic flows. Can one obtain an exponential rate without a
pinching condition on the curvature? What changes when Liouville
measure is replaced by an equilibrium state whose conditional
measures on unstable leaves may be singular?

For surfaces of variable negative curvature, Chernov \cite{Chernov}
obtained a stretched exponential estimate. Dolgopyat \cite{Dol98}
proved exponential decay for H\"older equilibrium states on
negatively curved surfaces. His method exploits cancellation
between different inverse branches of a return map. In higher
dimensions the regularity of the strong foliations used in that
argument can fail. Liverani \cite{Liverani} proved exponential
mixing for the contact volume of $C^4$ contact Anosov flows, and
thus for Liouville measure in all dimensions, without pinching.
Tsujii \cite{Tsujii10,Tsujii12} developed a spectral approach to
contact flows using spaces that distinguish stable and unstable
directions. Faure and Tsujii \cite{FT} described the band
structure of the Ruelle spectrum for smooth contact Anosov flows.
For flows on three-dimensional \emph{phase spaces},
Tsujii and Zhang \cite{TZ} proved exponential mixing for every
H\"older equilibrium state of a smooth topologically mixing Anosov
flow, without assuming that the flow is contact.

For general Gibbs measures in higher dimensions, Stoyanov
\cite{Stoy11,Stoy13} obtained spectral estimates under conditions
on distortion and holonomy. These results give exponential
mixing in every dimension for geodesic flows in strictly
quarter-pinched negative curvature; see the discussion after
\cite[Corollary~1.11]{GS}. A different way to control distortion
is to work on Pesin sets and estimate the time spent outside them.
Stoyanov \cite{Stoy23} proved exponential mixing under a regularity
condition of this kind on the Gibbs measure. Gou\"ezel and
Stoyanov \cite{GS} gave criteria for the required tail estimates
in terms of large deviations for the derivative cocycle.

In his preprint \cite[Theorem~1.1]{Stoyanov}, Luchezar Stoyanov
states exponential decay of two-point correlations for every
H\"older equilibrium state of a $C^5$ contact Anosov flow, without
an additional hypothesis on the measure. Thus the two-point
conclusion of Theorem~\ref{thm:contact} for a fixed potential is
already covered by the statement of that preprint, at lower
regularity. We give a different proof in the smooth case. The
estimates keep track of two further uniformities: one can vary
the potential in $\mathcal V_{\beta,A}$ and one can take two
blocks of observations of arbitrary size and duration. The same
argument will handle phases involving both time and rotation.

\subsubsection{Frame flows}
The qualitative theory of frame flows is closely tied to the
geometry of invariant reductions of the frame bundle. Brin
\cite{Brin} studied the components of compact group extensions
of hyperbolic systems. Brin and Gromov \cite{BrinGromov} proved
ergodicity for negatively curved manifolds of odd dimension other
than seven. In these dimensions Theorems~\ref{thm:main} and~\ref{thm:orbits} apply without
any further hypothesis. Spatzier and Visscher \cite{SV} proved
uniqueness of equilibrium states for potentials constant on fibers
in this setting. For other dimensions, criteria for ergodicity
under pinching assumptions were obtained by Brin and Karcher
\cite{BrinKarcher} and Ceki\'c, Lefeuvre, Moroianu and Semmelmann
\cite{CLMS}. The strict quarter-pinching theorem stated by Zhang
and Zhang \cite{ZZ} would in particular give the hypothesis of
Theorem~\ref{thm:main} in every dimension if
$-b^2\le \sec_M\le-a^2<0$ and $b<2a$. None of the estimates
below uses a relation between the two curvature bounds.

For an observable of mean zero on every fiber, even a sharp
estimate on the base gives no direct information. Dolgopyat
\cite{Dolgopyat} studied the connection between accessibility
and rates of mixing for compact extensions of hyperbolic maps.
For flows, Pollicott and Zhang \cite{PollicottZhang} give
criteria for rapid mixing and estimates for periodic holonomies.
Ceki\'c and Lefeuvre \cite{CekicLefeuvre} develop a semiclassical
calculus for principal bundles and obtain, in particular, rapid
mixing for ergodic semisimple extensions in the contact setting.
Rapid mixing bounds correlations of smooth functions by
$C_N t^{-N}$ for every $N$. Without control of the constants
and differentiability orders as $N$ increases, this does not
give an exponential rate.

There are settings in which exponential bounds for extensions
are available. Sarkar and Winter \cite{SarkarWinter} obtain
exponential mixing and effective equidistribution of holonomies
for Zariski dense convex cocompact real hyperbolic manifolds.
Siddiqi \cite{Siddiqi} proves exponential decay of correlations
of all orders for locally accessible isometric extensions under
$C^1$ hypotheses on the strong distributions of the base.
In variable curvature those distributions need only be H\"older
in the transverse direction. Our argument uses smoothness
\emph{along} the plaques. In particular, when we compare the
plaques through different points, we will not take derivatives
of the map assigning a plaque to its base point.

\subsubsection{Periodic orbits}
The closed orbit problem goes back to the prime geodesic theorem
of Margulis \cite{Margulis}. Parry and Pollicott \cite{Cheb}
studied the distribution of holonomies for compact group
extensions, including frame flows in variable negative curvature;
see also \cite{PP} for the relation with dynamical zeta functions.
Margulis, Mohammadi and Oh \cite{MMO} treated closed geodesics
and holonomies on rank one locally symmetric spaces. For results
on periods in exponentially shrinking intervals see Petkov and
Stoyanov \cite{PS}. Giulietti, Liverani and Pollicott
\cite{GLP} developed a spectral theory of dynamical zeta functions
for smooth Anosov flows. Their erratum \cite{GLPe} establishes
the spectral gap used for the exponential error in the prime
orbit theorem under an additional homogeneity hypothesis, which
holds in particular for sufficiently small perturbations of a
constant negative curvature metric. In Theorem~\ref{thm:orbits}
the insertion of a matrix in the periodic trace lets us record
the position of a frame and its return rotation together. For
Corollary~\ref{cor:contact-orbits} the trace is scalar. Both
arguments use estimates on return operators; a correlation
estimate on its own does not count closed orbits.

\subsection{The two sources of cancellation}
To explain the proof, consider first a single return to a Markov
section. A preimage $y$ of $x$ has a conditional probability $p(y)$,
a return time $r(y)$ and a rotation $H(y)$. After a change of
coordinates these depend only on the future. Fourier analysis in
time and on the group leads to operators
\[
 \mathcal L_{b,\rho}f(x)
   =\sum_{Ty=x}p(y)e^{-ib r(y)}\rho(H(y))f(y)
\]
on vector-valued functions. Here $b\in\mathbb R$ and $\rho$ is
an irreducible unitary representation of $G$. To obtain an
exponential rate it is essential to control these operators
simultaneously. For instance, a contraction by $1/2$ after
$\log Q$ returns, where $Q$ measures the size of the two
frequencies, gives a rate tending to zero. A contraction by
$Q^{-\eta}$ after the same number of returns suffices.
Indeed, if the contraction takes $J\le C\log Q$ returns, the
complete blocks in a word of length $j$ contribute at most
\[
 Q^{-\eta\lfloor j/J\rfloor}
 \le Q^{-\eta(j/J-1)}
 = Q^\eta\exp\left(-\frac{\eta j\log Q}{J}\right)
 \le Q^\eta e^{-\eta j/C}.
\]
Thus we can afford a fixed power of the frequency in the
prefactor. Smooth approximation will absorb this loss.

The elementary geometric object in the proof is a small rectangle
on the section. Two of its sides lie in stable plaques projected
along the flow, and the other two in projected unstable plaques.
Following a frame around the rectangle gives a rotation and a
time displacement. One can also describe the rectangle by taking
two possible pasts and two possible futures and joining them in
the four possible ways. The comparison of the four orbits
eliminates terms depending on just the past or just the future.
In this way a local calculation on the section controls the
relative phases of long return words.

Here is a model for the argument with time alone. Write $K(x,y)$
for the time associated to a past $x$ and a future $y$. In an
oscillatory integral with kernel $e^{i\lambda K}$ the terms
$A(x)+B(y)$ in the phase can be absorbed into the two test
functions. The quantity that matters is the mixed difference
\[
 \Delta K=K(x,y)-K(x',y)-K(x,y')+K(x',y').
\]
If $K(x,y)=xy$, this is $(x-x')(y-y')$. On a dyadic rectangle
of side lengths $2^{-i}$ and $2^{-j}$ the largest possible
$|\Delta K|$ is $2^{-i-j}$. At frequency $\lambda=2^N$, every
pair of depths $i+j=N+2$ therefore gives the same scaled
oscillation $1/4$. At each of these shapes one can find two
subintervals on either side for which the four phases cannot
align: the mixed difference multiplied by $\lambda$ stays away
from $2\pi\mathbb Z$. For normalized Lebesgue measure the
local operator thus has norm strictly less than one. Indeed,
rescaling both intervals to $[0,1]$ and discarding separate phases
gives the same kernel $e^{ixy/4}$ at every step. Its
Hilbert--Schmidt norm is one, but it cannot have rank one since
its two-by-two minors do not all vanish. As one side gets shorter
and the other gets longer, we have order $\log\lambda$
opportunities for the same definite loss.

For a contact flow, Lemma~\ref{lem:time-area} gives an analogue of
the area estimate when both sides have comparable length. But
as the two symbolic depths vary, neither side of a rectangle
need shrink at a single rate, and a Gibbs measure need not give
comparable mass to balls of comparable radii. Much of the proof
is devoted to recovering the useful feature of the example:
many opportunities for a definite loss along almost every pair
of histories, with an exponentially small exceptional set.

\subsubsection{From curvature to a quantitative estimate}
For $n\ge4$, fix a finite-dimensional orthogonal representation
of the structure group and a vector outside its fixed subspace.
Under the ergodicity hypothesis, we show in
Section~\ref{sec:local-nonflat} that every sufficiently small
full product contains a rectangle whose holonomy moves this vector
by at least a power of the radius. The bound is uniform on compact
sets of such vectors. If this fails, transporting the vector in
the two orders gives nearly the same section on a small ball.
We smooth the section and follow its derivatives in
both directions along orbit segments that start in this ball.
Ergodicity allows us to recover information at every frame from
these segments. We would obtain a smooth flat quotient of the
invariant connection. A curvature identity rules out such a
quotient even if its monodromy is nontrivial.

This estimate concerns a supremum. To get cancellation we must
know that a displacement comparable to the supremum occurs on
sets of appreciable conditional probability. Sections
\ref{sec:dec17-profile} and~\ref{sec:shapes} address this issue.
We regard the two plaques, together with their lifts, as graphs
on smooth disks. Restriction to smaller rectangles acts on the
graphs by a smooth change of variables with a loss of derivatives.
We keep track of this loss. Compactness, together with the
geometric lower bound, gives control of the relative oscillation
at a large proportion of the scales.

\subsubsection{The rotation estimate}
For $n\ge4$ the group $\SO(n-1)$ is semisimple. We use this
when the representation is nontrivial and the time frequency is
at most a fixed power of the representation frequency, up to a
constant. Fix the two ends
of a long word and vary the intervening symbols. We prove that
the law of the resulting rotation gives little mass to small
neighborhoods of cosets of proper closed connected subgroups. Otherwise
conditioning on such a neighborhood would cost too little entropy.
At a suitable scale one could change the two ends of a rectangle
almost independently while preserving a relation between two
vectors. Comparing all four corners contradicts the displacement
estimate. The product theorem of He and de Saxc\'e \cite{HdS}
and the method of Benoist and de Saxc\'e \cite{BdS} then give a
power saving for the Fourier transform of this one probability
law. Convolution powers occur only in this Fourier estimate;
successive rotations along a trajectory need not be independent.
For another application of additive combinatorics to mixing, in
the locally symmetric setting, see Khalil \cite{Khalil}.

\subsubsection{When a real phase is the large frequency}
For $n=3$ both the rotation character and the time factor
are scalars of modulus one. Estimating them separately would
overlook the possibility that one undoes the oscillation of
the other. We work instead with a linear combination of
angle and time. The same argument, using time alone, treats
large temporal frequencies in every dimension. We seek many
rectangles on which the scaled phase difference is bounded
away from zero but smaller than $2\pi$. A lower bound alone
would allow cancellation modulo $2\pi$ to fail entirely.

Two descriptions of the same function give the required scales.
Near the middle of an orbit segment we obtain a sum of a fixed
number of products of functions of the two rays. At the ends
we obtain smooth functions in one variable at a time, but the
number of these functions can be large. In Section~\ref{sec:empirical-jets}
we use both descriptions. If the first family has dimension
at most $R$, derivatives through order $R-1$ suffice to detect
a common direction at most positions on a typical ray. This
order is independent of the degree of the polynomials used at
the ends.

Here the entropy argument reappears. Suppose the jet estimate
fails at a positive fraction of the positions on an event of
probability $e^{-o(N)}$. Condition on the event and sample a
position uniformly among \emph{all} $N$ positions. The cost of
conditioning per position tends to zero. Consequently, in the
limit, even after we are told the two function spaces at the
sampled position, the next symbols have their usual conditional
law given the past. This lets us use a geometric fact proved
in Section~\ref{sec:gibbs-null}: smooth hypersurfaces have zero
conditional mass, even in limiting charts. We can then test a
whole space of functions at the sampled point. A counting
argument gives enough scales of controlled oscillation.

The Fourier estimate in Section~\ref{sec:adaptive-fup} is related to the
use of successive partitions by Dyatlov and Jin \cite{DJ}.
Here the partition on one side depends on the part of the other
ray that has already been read.

To see how the local estimates combine, let $k$ count the steps
on a path at which the local matrix has norm at most $1-\kappa$.
The favorable steps may depend on both histories. We mark each
of them by a factor $z$, so that a path has weight $z^k$. On a
circle $|z|=r_0>1$ sufficiently close to one, the marked local matrices
are still contractions. After accounting for errors between steps,
Cauchy's estimate gives a small bound for the contribution of paths
with large $k$. Those with small $k$ have exponentially small
probability, so their contribution is small in Hilbert--Schmidt
norm. This is the reason for counting good steps along paths
rather than prescribing a common set of good depths.

\subsubsection{From returns to observations}
We obtain a strip of uniform width for the resolvent, with a
single pole corresponding to constants. In passing to physical
time we keep different norms on the two tests. Move the first
block of observations back from its last time and the second
block forward from its first time. Each norm then measures
variation in a direction in which these translations are
uniformly controlled. Only a bounded number of factors need be
differentiated. Keeping the exact supremum norm on the others
accounts for the uniformity in the order of mixing.

\subsection{Organization and notation}

Part~\ref{part:foundations} develops the geometry and the coding
used throughout the paper. Parts~\ref{part:rotations}
and~\ref{part:phases} give two complementary estimates for the
same transfer operator. The first uses the rotation of the frame;
the second uses the return time, together with the angle in
dimension three. In Part~\ref{part:applications} we use the
resulting bounds on the powers of the transfer operator
(Propositions~\ref{prop:powers} and~\ref{prop:scalar-powers})
first for correlations and then for periodic orbits.

For the geodesic flow alone, or more generally for
Theorem~\ref{thm:contact}, one can start with
Section~\ref{sec:time-area}, take the structure group to be
trivial in Sections~\ref{sec:coding}--\ref{sec:shapes}, and
pass directly to Part~\ref{part:phases}. From
Part~\ref{part:rotations} one needs only the factorization
\eqref{eq:centralbridge} in Lemma~\ref{lem:bridge-splitting}
and the Lasota--Yorke inequality \eqref{eq:comb-LY}.
Section~\ref{sec:contactcase} gives the details.

In the frame setting we use $Y=B=SM$ and $P=\mathcal P=F^+M$.
We write $\phi_t$ or
$\varphi_t$ for the geodesic flow and $\mu$ or $m_L$ for its
Liouville probability. We use bi-invariant Riemannian metrics
on compact groups. The structure circle carries the usual angle
metric, so the character of index $\ell$ has Casimir eigenvalue
$\ell^2$. We distinguish the contraction parameter $\vartheta$
for functions of graphs from the parameter $\theta$ in the
symbolic metric. Unless otherwise indicated, constants are
independent of the two frequencies and of the potential in
$\mathcal V_{\beta,A}$.

\clearpage
\part{Geometric and symbolic foundations}\label{part:foundations}

There are two ways to go from one corner of a stable--unstable
rectangle to the opposite corner. We can follow the stable side
first or the unstable side first. On the transversal the two paths
have the same endpoints. When we lift the paths to the strong
leaves of the flow, however, they may end at different points
of the same orbit. Even after we correct for this difference in
time, the frames obtained by the two routes may differ by a
rotation.

Both arguments for cancellation begin with two questions. How
large a discrepancy can we find in a small product of plaques?
And how much freedom do we have to vary the corners while
retaining a fixed fraction of that discrepancy?
Section~\ref{sec:local-nonflat} gives a lower bound for the
maximum in terms of the size of the product.
The coding of Section~\ref{sec:coding} gives the second a
concrete meaning: how many more symbols must we specify to
retain, say, half the maximum? In
Sections~\ref{sec:dec17-profile} and~\ref{sec:shapes} we study
how the graphs of the lifted plaques change as we specify these
symbols. We use smoothness along the plaques without
differentiating the foliations transversely.

\section{A quantitative obstruction to local flatness}
\label{sec:local-nonflat}

Proposition~\ref{prop:local-lower} gives a power lower bound
for the largest displacement of a prescribed vector by holonomy
around rectangles in a small product of plaques. The exponent
is uniform on each compact family of vectors disjoint from the
fixed space. The difficulty is that both the pivot and the vector
can vary as the product shrinks. We will show that failure of
the vector bound would force a positive-dimensional quotient of
the dynamical connection to be smooth and flat, and use the
curvature of $M$ to rule this out. In the circle case the
obstruction will instead come from the Euler number on a sphere
fiber of $SM\to M$.

\subsection{Time and contact area}\label{sec:time-area}

A stable--unstable rectangle closes on a transversal. If we
follow its sides along strong leaves instead, we return to the
orbit of the starting point, but generally at a different time.
The contact form measures this time difference.

Let $\varphi_t$, $X$ and $\alpha$ be the flow in
Theorem~\ref{thm:contact}, its generator and an invariant contact
form, respectively. Invariance and contraction in forward and
backward time give $\alpha(E^s)=\alpha(E^u)=0$. Thus
$\ker\alpha=E^s\oplus E^u$, and $\alpha(X)$ is nowhere zero.
It is invariant, hence constant by transitivity. Normalize
$\alpha$ so that $\alpha(X)=1$. Cartan's formula then gives
$\iota_Xd\alpha=0$.

Fix a small smooth transversal $\Sigma$ in a flow box. For
$\sigma\in\{s,u\}$ let $W^\sigma_{\rm loc}(y)$ be the local
strong plaque through $y$ and let $W^\sigma_\Sigma(y)$ be its
projection to $\Sigma$ along the flow. Equivalently, the latter
is the local intersection of the corresponding weak leaf with
$\Sigma$. For $a\in W^u_\Sigma(x)$ and $c\in W^s_\Sigma(x)$
sufficiently close to $x\in\Sigma$, write
\[
 \{[a,c]\}=W^s_\Sigma(a)\cap W^u_\Sigma(c).
\]

\begin{definition}
For nearby points $y,z$ on the same projected $\sigma$-plaque,
let $\Delta^\sigma(y,z)$ be the unique small time such that
\[
 \varphi_{\Delta^\sigma(y,z)}y\in W^\sigma_{\rm loc}(z).
\]
Writing $b=[a,c]$, we define the \emph{temporal function} at $x$ by
\[
 t_x(a,c)=\Delta^u(x,a)+\Delta^s(a,b)
          +\Delta^u(b,c)+\Delta^s(c,x).
\]
This is the \emph{temporal displacement} around the oriented
rectangle $x\to a\to b\to c\to x$.
\end{definition}

\begin{figure}[htbp]
 \centering
\begingroup
\small
\setlength{\fboxsep}{7pt}
\setlength{\fboxrule}{0pt}
\definecolor{ink}{gray}{0.06}
\definecolor{unstable}{gray}{0.12}
\definecolor{stable}{gray}{0.39}
\definecolor{timecol}{gray}{0}
\definecolor{faint}{gray}{0.50}
\definecolor{plane}{gray}{0.94}
\resizebox{.96\linewidth}{!}{\fbox{%
\begin{tikzpicture}[
  text=ink, line join=round,line cap=round,
  dot/.style={circle,inner sep=0pt,fill=ink,minimum size=4.4pt},
  guide/.style={draw=faint,line width=.65pt,dash pattern=on 2.2pt off 2.5pt},
  along/.style={line width=1.55pt,postaction={decorate},
    decoration={markings,mark=at position .55 with
    {\arrow{Stealth[length=7.5pt,width=6.1pt]}}}},
  u/.style={along,draw=unstable},s/.style={along,draw=stable},
  heading/.style={font=\sffamily\bfseries\large},
  point/.style={font=\large,inner sep=2pt},
  mathline/.style={font=\large}
]
\node[heading] at (3.6,6.11) {Rectangle on the transversal $\Sigma$};
\coordinate (X) at (1.02,1.48);
\coordinate (A) at (6.18,1.48);
\coordinate (B) at (6.18,4.86);
\coordinate (C) at (1.02,4.86);
\fill[plane] (X)--(A)--(B)--(C)--cycle;
\draw[u] (X)--(A);
\draw[s] (A)--(B);
\draw[u] (B)--(C);
\draw[s] (C)--(X);
\foreach \p in {X,A,B,C} \node[dot] at (\p) {};
\node[point,below left=1pt] at (X) {$x$};
\node[point,below right=1pt] at (A) {$a$};
\node[point,above right=1pt] at (B) {$[a,c]$};
\node[point,above left=1pt] at (C) {$c$};
\node[font=\LARGE] at (3.6,3.17) {$R$};
\node[font=\sffamily,text=unstable] at (3.6,1.09) {Unstable};
\node[font=\sffamily,rotate=90,text=stable] at (.61,3.17) {Stable};
\node[mathline] at (3.6,.17)
  {$\displaystyle t_x(a,c)=\oint_{\partial R}\alpha=\int_R d\alpha$};
\node[heading] at (11.6,6.11) {Lift along strong leaves};
\coordinate (xx) at (10.48,2.35);
\coordinate (aa) at (14.86,3.36);
\coordinate (bb) at (12.72,5.23);
\coordinate (cc) at (8.34,4.22);
\coordinate (bl) at (12.72,3.73);
\coordinate (cl) at (8.34,2.72);
\coordinate (end) at (10.48,.85);
\fill[plane] (xx)--(aa)--(bb)--(cc)--cycle;
\draw[guide] (aa)--(bb)--(cc)--(xx);
\draw[guide] (bb)--(bl) (cc)--(cl);
\foreach \p in {bb,cc} \draw[faint,fill=white,line width=.75pt] (\p) circle(1.8pt);
\node[point,right=3pt,yshift=5pt,text=faint] at (bb) {$[a,c]$};
\node[point,above left=0pt,text=faint] at (cc) {$c$};
\draw[u] (xx)--(aa);
\draw[s] (aa)--(bl);
\draw[u] (bl)--(cl);
\draw[s] (cl)--(end);
\draw[timecol,line width=1.9pt,-{Stealth[length=8pt,width=7pt]},shorten >=2.3pt]
 (end)--(xx) node[midway,right=4pt,text=timecol,font=\large] {$t_x(a,c)$};
\foreach \p in {xx,aa,bl,cl,end} \node[dot] at (\p) {};
\node[point,above right=2pt] at (xx) {$x$};
\node[point,right=2pt] at (aa) {$a$};
\node[point,above left=2pt] at (bl) {$\widetilde{[a,c]}$};
\node[point,left=2pt] at (cl) {$\tilde c$};
\node[point,left=5pt,yshift=-2pt] at (end) {$x'$};
\node[mathline] at (11.6,.17) {$\varphi_{\,\textcolor{timecol}{t_x(a,c)}}(x')=x$};
\end{tikzpicture}%
}}%
\endgroup
 \caption{The projected rectangle and its lift along strong leaves.
 The arrow from $x'$ to $x$ fixes the sign of $t_x(a,c)$.}
 \label{fig:temporal-displacement}
\end{figure}
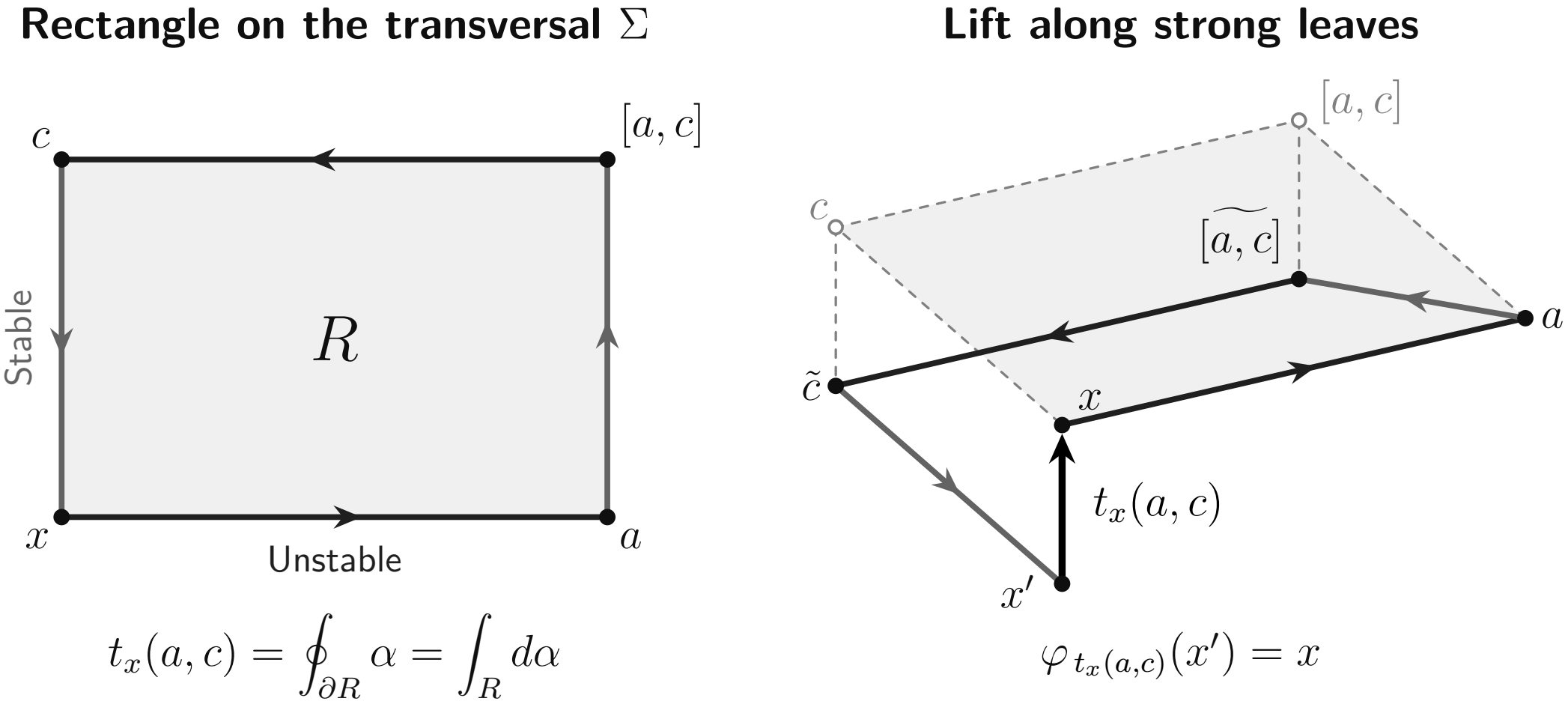

The strong lift of a side from $y$ to $z$ starting at $y$
ends at $\varphi_{-\Delta^\sigma(y,z)}z$. Since the flow
preserves the strong foliations, the four successive lifts
starting at $x$ end at $x'=\varphi_{-t_x(a,c)}x$.
Thus $t_x(a,c)$ is the signed time needed to return from $x'$
to $x$; see Figure~\ref{fig:temporal-displacement}.

Let $\Gamma$ be the loop in $\Sigma$ obtained by joining
successive vertices by piecewise smooth paths in the indicated
plaques. A side $\gamma$ from $y$ to $z$ can be written as
$\gamma(s)=\varphi_{h(s)}w(s)$, $0\le s\le1$, where
$w(s)\in W^\sigma_{\rm loc}(y)$ and $h(0)=0$. Then
$h(1)=\Delta^\sigma(y,z)$ and
$\alpha(\dot\gamma(s))=h'(s)$. Thus the integral along each
side depends only on its endpoints. Summing and applying
Stokes' theorem gives
\[
 t_x(a,c)=\oint_\Gamma\alpha=\int_R d\alpha,
\]
where $R$ is any oriented piecewise smooth two-chain in the
flow box with boundary $\Gamma$. For instance, we may cone
$\Gamma$ to $x$ in local coordinates.

\begin{definition}
Let $d^\sigma_\Sigma$ denote intrinsic distance on the projected
$\sigma$-plaques and put
\[
 B^\sigma_r(x)=
 \{y\in W^\sigma_\Sigma(x):d^\sigma_\Sigma(x,y)\le r\}.
\]
The \emph{full product of radius $r$} at $x$ is
\[
 \mathcal R_r(x)=
 \{[a,c]:a\in B^u_r(x),\ c\in B^s_r(x)\}.
\]
We require both plaque balls to be entire and every indicated
local intersection to be defined on the extended transversal.
\end{definition}

\begin{figure}[htbp]
 \centering
\begingroup
\small
\setlength{\fboxsep}{8pt}
\setlength{\fboxrule}{0pt}
\definecolor{ink}{gray}{0.06}
\definecolor{unstable}{gray}{0.12}
\definecolor{stable}{gray}{0.39}
\definecolor{cut}{gray}{0}
\definecolor{region}{gray}{0.94}
\newcommand{\pt}[2]{({2.58*(#1)-.36*(#2)^2+.12*(#1)*(#2)},
                     {2.58*(#2)+.36*(#1)^2+.12*(#1)*(#2)})}
\newcommand{\hor}[3]{plot[domain=#2:#3,samples=40,variable=\t] ({2.58*(\t)-.36*(#1)^2+.12*(\t)*(#1)},
                     {2.58*(#1)+.36*(\t)^2+.12*(\t)*(#1)})}
\newcommand{\ver}[3]{plot[domain=#2:#3,samples=40,variable=\t] ({2.58*(#1)-.36*(\t)^2+.12*(#1)*(\t)},
                     {2.58*(\t)+.36*(#1)^2+.12*(#1)*(\t)})}
\newcommand{\aval}{.605}
\newcommand{\cval}{.61}
\newcommand{\markpoints}{%
  \node[dot] at \pt{0}{0} {};
  \node[dot] at \pt{\aval}{0} {};
  \node[dot] at \pt{0}{\cval} {};
  \node[dot,draw=white,line width=.85pt,minimum size=6.4pt] at \pt{\aval}{\cval} {};
  \node[lab,below left=2pt] at \pt{0}{0} {$x$};
  \node[lab,below=2pt] at \pt{\aval}{0} {$a$};
  \node[lab,left=3pt] at \pt{0}{\cval} {$c$};
  \node[lab,above right=1pt] at \pt{\aval}{\cval} {$[a,c]$};}
\resizebox{.87\linewidth}{!}{\fbox{%
\begin{tikzpicture}[
  text=ink,line cap=round,line join=round,
  dot/.style={circle,fill=ink,minimum size=4.5pt,inner sep=0pt},
  lab/.style={font=\large,inner sep=1.5pt},
  heading/.style={font=\sffamily\bfseries\large},
  ru/.style={draw=unstable,line width=1.85pt},
  rs/.style={draw=stable,line width=1.85pt},
  endcap/.style={circle,inner sep=0pt,minimum size=5.1pt},
  side/.style={line width=1.15pt}
]
\node[heading] at (0,3.89) {Plaque balls through $x$};
\node[heading] at (7.93,3.89) {Full product of radius $r$};
\begin{scope}[rotate=-6]
  \draw[side,stable,dashed] \ver{\aval}{0}{\cval};
  \draw[side,unstable,dashed] \hor{\cval}{0}{\aval};
  \draw[ru] \hor{0}{-1}{1};
  \draw[rs] \ver{0}{-1}{1};
  \foreach \s in {-1,1}{
    \node[endcap,fill=unstable] at \pt{\s}{0} {};
    \node[endcap,fill=stable] at \pt{0}{\s} {};}
  \begin{scope}[yshift=8pt]
    \draw[unstable,thin,{Stealth[length=4pt]}-{Stealth[length=4pt]}]
        \hor{0}{-.98}{-.025};
    \node[lab,above=1pt,text=unstable] at \pt{-.53}{0} {$r$};
  \end{scope}
  \begin{scope}[xshift=8pt]
    \draw[stable,thin,{Stealth[length=4pt]}-{Stealth[length=4pt]}]
        \ver{0}{-.98}{-.025};
    \node[lab,right=1pt,text=stable] at \pt{0}{-.52} {$r$};
  \end{scope}
  \node[lab,above=3pt,text=stable] at \pt{0}{1} {$B^s_r(x)$};
  \node[lab,right=3pt,text=unstable] at \pt{1}{0} {$B^u_r(x)$};
  \markpoints
\end{scope}
\begin{scope}[xshift=7.93cm,rotate=-6]
  \fill[region]
    plot[domain=-1:1,samples=40,variable=\t] ({2.58*(\t)-.36*(-1)^2+.12*(\t)*(-1)},
                     {2.58*(-1)+.36*(\t)^2+.12*(\t)*(-1)})
    -- plot[domain=-1:1,samples=40,variable=\t] ({2.58*(1)-.36*(\t)^2+.12*(1)*(\t)},
                     {2.58*(\t)+.36*(1)^2+.12*(1)*(\t)})
    -- plot[domain=1:-1,samples=40,variable=\t] ({2.58*(\t)-.36*(1)^2+.12*(\t)*(1)},
                     {2.58*(1)+.36*(\t)^2+.12*(\t)*(1)})
    -- plot[domain=1:-1,samples=40,variable=\t] ({2.58*(-1)-.36*(\t)^2+.12*(-1)*(\t)},
                     {2.58*(\t)+.36*(-1)^2+.12*(-1)*(\t)}) -- cycle;
  \foreach \j in {-.8,-.6,-.4,-.2,.2,.4,.6,.8}{
    \draw[unstable!25,line width=.4pt] \hor{\j}{-1}{1};
    \draw[stable!34,line width=.4pt] \ver{\j}{-1}{1};}
  \foreach \s in {-1,1}{
    \draw[unstable!80,line width=.9pt] \hor{\s}{-1}{1};
    \draw[stable!80,line width=.9pt] \ver{\s}{-1}{1};}
  \draw[ru] \hor{0}{-1}{1};
  \draw[rs] \ver{0}{-1}{1};
  \draw[side,stable] \ver{\aval}{0}{\cval};
  \draw[side,unstable] \hor{\cval}{0}{\aval};
  \draw[cut,dash pattern=on 4pt off 2.6pt,line width=1.1pt]
         \ver{.34}{-1.11}{1.115};
  \node[font=\sffamily,text=cut,below=1pt] at \pt{.34}{-1.11} {Markov boundary};
  \markpoints
\end{scope}
\end{tikzpicture}%
}}%
\endgroup
 \caption{The two plaque balls through $x$ and their full
 product. The shaded region includes the points on both sides
 of the dashed Markov boundary.}
 \label{fig:full-product}
\end{figure}
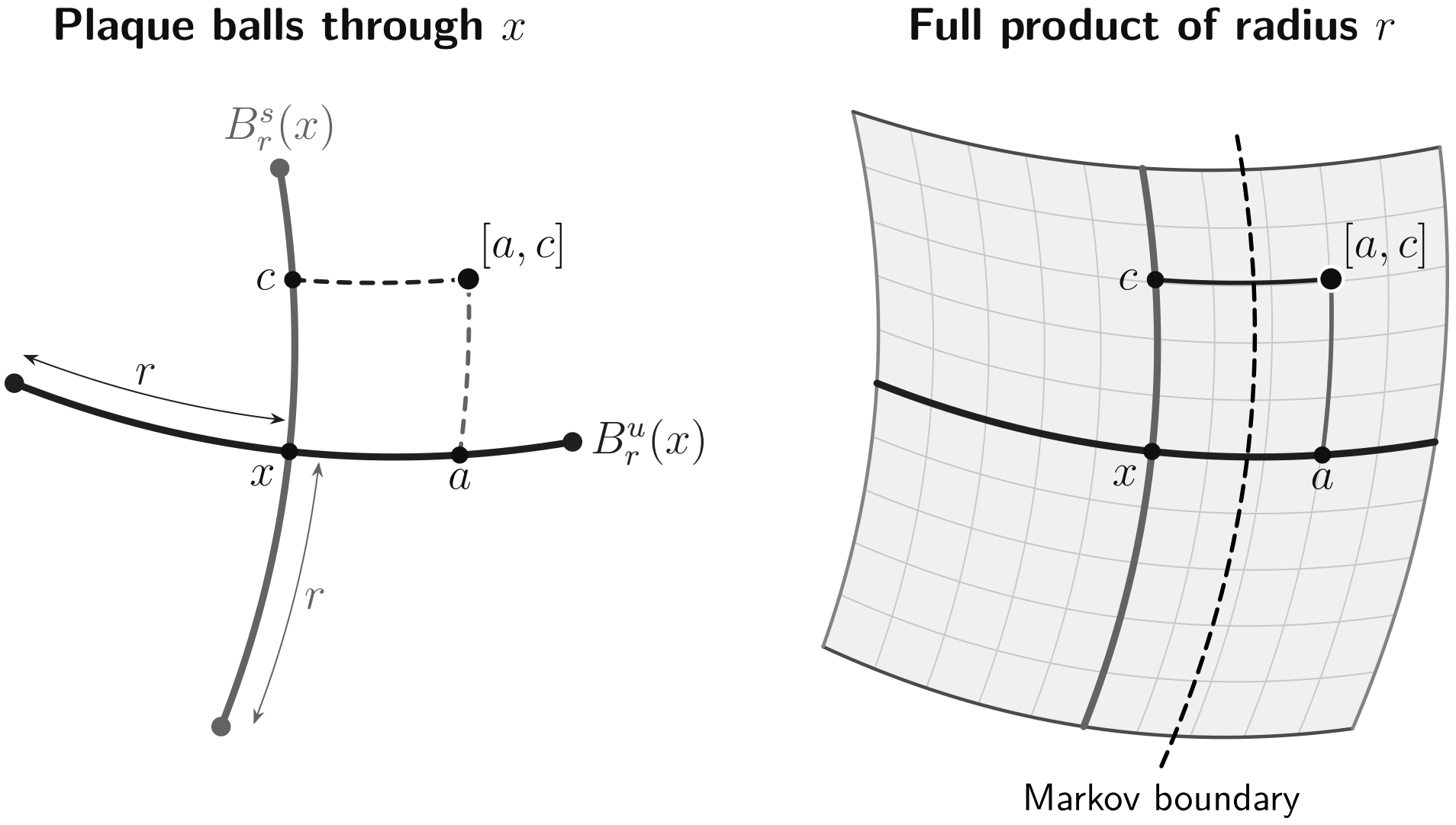

In particular, if $x$ lies near the boundary of a Markov
rectangle, we retain the parts of both balls that extend
beyond the boundary (Figure~\ref{fig:full-product}).

The following equal-scale estimate is the geometric input for
Theorem~\ref{thm:contact}; compare \cite[Lemma~B.7]{Liverani}.
We work on smooth extensions of the transversals with uniform
chart radii, uniform $C^2$ bounds on the charts and their inverses,
and a uniform positive angle with $X$.

\begin{lemma}\label{lem:time-area}
There are uniform constants $c_*,C_*,r_*>0$ such that,
whenever the full product of radius $0<r\le r_*$ at $x$ is
defined,
\begin{equation}\label{eq:time-area}
 c_*r^2\le
 \sup_{\substack{a\in B^u_r(x)\\ c\in B^s_r(x)}}|t_x(a,c)|
 \le C_*r^2.
\end{equation}
\end{lemma}

\begin{proof}
Let $U=T_xW^u_\Sigma(x)$ and $S=T_xW^s_\Sigma(x)$.
The form $d\alpha_x$ is symplectic on $T_x\Sigma$ since its
kernel on $T_xY$ is $\mathbb RX_x$. Invariance and contraction
show that $d\alpha$ vanishes on pairs of stable vectors and
on pairs of unstable vectors. Projection along $X$ preserves
these pairings. Thus $U$ and $S$ are complementary Lagrangian
subspaces, and $d\alpha_x$ pairs them nondegenerately.

Choose coordinates centered at $x$ with axes $U$ and $S$,
and write $u=\operatorname{pr}_U a$, $v=\operatorname{pr}_S c$
for the corresponding coordinate projections. We claim that
for some $0<\gamma\le1$,
\begin{equation}\label{eq:contact-leading}
 t_x(a,c)=d\alpha_x(u,v)+O(r^{2+\gamma})
\end{equation}
uniformly on the full product.

By uniform transversality and H\"older continuity of the Anosov
splitting, the projected plaques in a fixed small chart are
graphs over their respective axes with slopes at most $1/2$.
Write $b=[a,c]=(p,q)$. Since $a,c=O(r)$, the stable graph
through $a$ and the unstable graph through $c$ give
\[
 |p|\le Cr+\tfrac12|q|,\qquad
 |q|\le Cr+\tfrac12|p|.
\]
Thus $b=O(r)$. Choose each side of $\Gamma$ to be the graph
over the straight segment joining the projections of its
endpoints. These sides have length $O(r)$ and lie in a ball
of radius $O(r)$. In this ball the slopes are $O(r^\gamma)$,
since the corresponding tangent spaces at $x$ are the axes.
It follows that
\[
 a=u+O(r^{1+\gamma}),\qquad c=v+O(r^{1+\gamma}),\qquad
 b=u+v+O(r^{1+\gamma}).
\]

Let $\Gamma_0$ be the boundary of the parallelogram with
successive vertices $0,u,u+v,v$. Parametrize corresponding
sides of $\Gamma$ and $\Gamma_0$ on $[0,1]$ so that their
projections onto the relevant axis have constant velocity.
The vertex and slope estimates give, on each side,
\[
 \|\Gamma-\Gamma_0\|_\infty=O(r^{1+\gamma}),\qquad
 \|\dot\Gamma\|_\infty+\|\dot\Gamma_0\|_\infty=O(r).
\]
For the straight homotopy
$H(s,t)=(1-s)\Gamma_0(t)+s\Gamma(t)$, these bounds give
$|\partial_s H|=O(r^{1+\gamma})$ and
$|\partial_t H|=O(r)$. Hence Stokes' theorem yields
\[
 \left|\oint_\Gamma\alpha-\oint_{\Gamma_0}\alpha\right|
 \le \int |d\alpha_H(\partial_s H,\partial_t H)|\,ds\,dt
 =O(r^{2+\gamma}).
\]
Applying Stokes' theorem to the parallelogram itself gives
\[
 \oint_{\Gamma_0}\alpha
 =\int_0^1\!\!\int_0^1 d\alpha_{su+tv}(u,v)\,ds\,dt
 =d\alpha_x(u,v)+O(r^3).
\]
This proves \eqref{eq:contact-leading} without differentiating
the plaques in the transverse direction.

Since $|u|,|v|=O(r)$, the upper bound follows. For the lower
bound, compactness and uniform transversality give unit vectors
$u_0\in U$, $v_0\in S$ with $|d\alpha_x(u_0,v_0)|\ge\kappa$
for some uniform $\kappa>0$. Take $a,c$ on the two graphs
through $x$ with projections $\epsilon r u_0,\epsilon r v_0$.
The uniform graph bounds allow us to fix $\epsilon>0$ so small
that both intrinsic distances from $x$ are at most $r$.
By \eqref{eq:contact-leading}, after decreasing $r_*$,
\[
 |t_x(a,c)|\ge \kappa\epsilon^2r^2-Cr^{2+\gamma}
 \ge \tfrac12\kappa\epsilon^2r^2.
\]
\end{proof}

The error in \eqref{eq:contact-leading} is measured in terms of
the longer side. For a long thin rectangle it need not be small
compared with the product of the two side lengths. This is why
we study how the shape of a rectangle changes under successive
returns.

\subsection{The dynamical connection}

We return to the frame flow. Write
\[
 q:Y=SM\longrightarrow M,\qquad
 \pi:P=F^+M\longrightarrow Y,\qquad K=G=\SO(n-1),
\]
and put $P_y=\pi^{-1}(y)$ and $d=\dim Y=2n-1$. Let $X$ and
$\widetilde X$ generate the geodesic flow $\varphi_t$ and the
frame flow $\Phi_t$, respectively. Write $\alpha$ for the
canonical contact form on $Y$ and $\mu$ for Liouville probability.
We use $\mu$ for integration by parts and local regularity;
the orbit averages in Proposition~\ref{prop:local-lower} may
involve a different probability.

The frame flow tells us how to transport a normal frame along
a geodesic. To follow the rectangles of Section~\ref{sec:time-area},
we also need to transport frames along stable and unstable
plaques. The idea is to match frames over asymptotic geodesics
by requiring the frames themselves to be asymptotic.

\begin{definition}
For $z\in W^s_{\rm loc}(y)$, the \emph{stable holonomy}
$H^s_{y,z}:P_y\to P_z$ takes $p\in P_y$ to the unique frame
$H^s_{y,z}p$ satisfying
\[
 \lim_{t\to+\infty}d_P\big(\Phi_t p,\Phi_t(H^s_{y,z}p)\big)=0.
\]
For $z\in W^u_{\rm loc}(y)$, the \emph{unstable holonomy}
$H^u_{y,z}:P_y\to P_z$ is defined in the same way by requiring
\[
 \lim_{t\to+\infty}d_P\big(\Phi_{-t}p,\Phi_{-t}(H^u_{y,z}p)\big)=0.
\]
\end{definition}

\subsubsection{Construction}
We treat the stable case; time reversal gives the unstable one.
Uniqueness follows because $\Phi_t$ acts isometrically between
fibers for the fiber metric induced by a bi-invariant metric
on $K$. This metric is uniformly comparable to $d_P$ on each
fiber.

Fix a smooth reference connection $\omega_0$ on $P$. For nearby
$y,z\in Y$, let $I(y,z):P_y\to P_z$ be its parallel transport
along the short geodesic in $Y$ from $y$ to $z$. Flow the two
fibers forward, identify them by $I$, and flow back:
\[
 H_t(y,z)=\Phi_{-t}\circ I(\varphi_t y,\varphi_t z)
                     \circ\Phi_t\big|_{P_y}.
\]
We take the stable plaques small enough that this is defined
for all $t\ge0$.

For $0\le s\le1$, the same formula defines $H_s$ on a fixed
neighborhood of the diagonal in $Y\times Y$. Write
\[
 H_s(y,z)p=I(y,z)p\,h_s(p,z).
\]
The map $h_s$ is smooth in all variables, with $h_s(p,\pi p)=e$,
the identity of $K$. Equivariance under the right action gives
\[
 H_{t+s}(y,z)p=H_t(y,z)p\,h_s(\Phi_t p,\varphi_t z).
\]
Thus the fiber distance between the two approximations is at most
\[
 C d_Y(\varphi_t y,\varphi_t z)
 \le C'e^{-\lambda t}d^s(y,z),
\]
where $d^s$ is intrinsic stable distance and $\lambda>0$.
Summing the tail gives a limit with the same exponential error
bound, up to a constant. Applying $\Phi_t$ and using
\[
 \Phi_t(H_t(y,z)p)=I(\varphi_t y,\varphi_t z)\Phi_t p
\]
shows that the limit is forward asymptotic to $p$, since $I$
is smooth and $I(y,y)$ is the identity. The limit is therefore
$H^s_{y,z}p$, independently of $\omega_0$.

For $\sigma\in\{s,u\}$, uniqueness gives
\[
 H^\sigma_{z,w}\circ H^\sigma_{y,z}=H^\sigma_{y,w},
 \qquad
 \Phi_t\circ H^\sigma_{y,z}
 =H^\sigma_{\varphi_t y,\varphi_t z}\circ\Phi_t
\]
whenever the indicated local maps are defined. Both holonomies
commute with the right action of $K$.

\subsubsection{Smoothness along plaques}
We show that $z\mapsto H^\sigma_{y,z}p$ is smooth on each
strong plaque, with uniform bounds of every order on smaller
disks. Apply the strong stable manifold theorem to a time
map and its inverse at each finite order
\cite{HPS}, \cite[Theorem~4.3(d)]{CP}. The base plaques have the
required bounds and vary continuously in every finite plaque
norm. We need no transverse differentiability.

In stable plaque charts, choose a fixed time $T>0$ so that
$\varphi_T$ maps each disk into the next with derivative of
norm at most $\theta<1$. All higher derivatives of this step
are uniformly bounded. For every $m\ge1$, the derivatives
of order $m$ of the $j$-fold composition are $O_m(\theta^j)$.
Indeed, the case $m=1$ follows by contraction. For $m\ge2$ let
$B_j$ be the supremum of the norms of the order-$m$ derivatives
of the $j$-fold compositions over all initial disks. Assuming the
claim through order $m-1$, the chain rule gives
\[
 B_{j+1}\le\theta B_j+C_m\theta^{2j},
\]
since all terms except the first contain at least two
lower derivatives of the composition. Summing gives the claim.
A final time in $[0,T]$ gives exponential decay for arbitrary
positive times.

Fix $p\in P_y$. The increment formula above gives, in increasing
order of $j$ from left to right,
\[
 H_N(y,z)p=I(y,z)p\prod_{j=0}^{N-1}h_1(\Phi_jp,\varphi_jz).
\]
The difference of the $j$th factor from the identity is
exponentially small in every $C^m$ norm in $z$. For order zero
this follows from $h_1(\Phi_jp,\varphi_jy)=e$; for positive
orders it follows from the derivative estimates just proved.
The product therefore converges in every such norm: in a
submultiplicative $C^m$ matrix norm the difference of a tail
product $\prod_j(I+A_j)$ from $I$ is bounded by
$\exp(\sum_j\|A_j\|_{C^m})-1$.
The convergence is uniform in $p$, so the lifts also vary
continuously in every finite plaque norm. No derivative with
respect to the choice of plaque enters the argument.

\subsubsection{The lifted splitting}
For $y=\pi p$ put
\[
 \widetilde W^\sigma_{\rm loc}(p)
 =\{H^\sigma_{y,z}p:z\in W^\sigma_{\rm loc}(y)\},
 \qquad
 \widetilde E^\sigma_p=T_p\widetilde W^\sigma_{\rm loc}(p).
\]
The composition law allows us to recenter each lifted plaque
at any of its points. Flow equivariance makes the plaque germs,
and hence their tangent spaces, invariant. The projection
$D\pi:\widetilde E^\sigma_p\to E^\sigma_y$ is an isomorphism
with uniformly bounded inverse by the first derivative bound
above. Since $D\pi$ intertwines the two derivatives,
$\widetilde E^s$ contracts exponentially in forward time and
$\widetilde E^u$ in backward time.

Writing $\mathcal V=\ker D\pi$, we obtain the invariant splitting
\[
 TP=\widetilde E^s\oplus
    (\mathbb R\widetilde X\oplus\mathcal V)
    \oplus\widetilde E^u.
\]
On the middle summand $D\Phi_t$ is uniformly bounded in both
directions: it preserves $\widetilde X$ and each fundamental
vertical vector field of the right $K$-action.

\begin{definition}
The \emph{dynamical connection} $\omega$ on $P\to Y$ is the
principal connection with horizontal spaces
\[
 \mathcal H_p=\widetilde E^s_p\oplus\mathbb R\widetilde X_p
                         \oplus\widetilde E^u_p.
\]
Thus $\omega_p$ vanishes on $\mathcal H_p$ and sends
$\left.\frac{d}{ds}\right|_{s=0}p\exp(sA)$ to $A$ for
$A\in\mathfrak k=\operatorname{Lie}(K)$.
\end{definition}

Indeed, $\mathcal H$ is a continuous complement to $\mathcal V$
and is equivariant under the right action. Since $D\Phi_t$
preserves $\mathcal H$ and the fundamental vertical fields,
$\Phi_t^*\omega=\omega$.

\subsubsection{The affine identity and transverse regularity}
Put $C=\omega-\omega_0$. Since the difference vanishes on
vertical vectors, we regard $C_p$ as a linear map
$T_{\pi p}Y\to\mathfrak k$. We use the same convention for
differences of other connection forms. Invariance gives
\begin{equation}\label{eq:flat-affine}
 C_p=C_{\Phi_{-t}p}D\varphi_{-t}+R_t(p),\qquad
 R_t=\Phi_{-t}^*\omega_0-\omega_0 .
\end{equation}
The correction $R_t$ is smooth for each fixed $t$. Pullback
gives, for all real $t,u$,
\[
 R_{t+u}(p)=R_t(p)+R_u(\Phi_{-t}p)D\varphi_{-t}.
\]
No change of frame is needed: the frames at the two endpoints
are related by the frame flow itself.

We use \eqref{eq:flat-affine} to show that $\omega$ is H\"older.
Let $\Pi^\sigma$ be the projection onto $E^\sigma$ along the
other two summands of the Anosov splitting, and put
$\epsilon_s=1$, $\epsilon_u=-1$. Taking $t=-\epsilon_\sigma m$
in \eqref{eq:flat-affine}, we obtain
\[
 C_p\Pi^\sigma_y
 =R_{-\epsilon_\sigma m}(p)\Pi^\sigma_y
 +C_{\Phi_{\epsilon_\sigma m}p}
       D\varphi_{\epsilon_\sigma m}\Pi^\sigma_y,
 \qquad y=\pi p.
\]
The last term is $O(e^{-\lambda m})$ uniformly for integers
$m\ge0$, by boundedness of $C$ and hyperbolicity, decreasing
$\lambda$ if necessary to cover both signs of time. The first
term has $C^\beta$ norm at most $C_1e^{Bm}$ for some $B>0$,
where $\beta>0$ is a H\"older exponent of the projections.
Indeed, the first two derivatives of $\Phi_{\pm m}$ grow at
most exponentially by the chain rule, which gives the required
$C^1$ bound for $R_{\mp m}$ in smooth local charts.

Thus at two points a small distance $\delta$ apart, the
difference of the local coefficients of $C\Pi^\sigma$ is
bounded by
\[
 C_2\big(e^{-\lambda m}+e^{Bm}\delta^\beta\big).
\]
Taking $m=\lfloor\beta\log(1/\delta)/(B+\lambda)\rfloor$
gives the exponent $\beta\lambda/(B+\lambda)$. Since
$C_p(X_y)=-(\omega_0)_p(\widetilde X_p)$ is smooth and the flow
projection is $X\otimes\alpha$, this proves the assertion on
the whole tangent space. In particular, the horizontal lifts
$\widetilde E^s$ and $\widetilde E^u$ are H\"older.

\subsubsection{Transport around a rectangle}
Saturating a lifted strong plaque by short pieces of frame-flow
orbits gives a smooth horizontal disk projecting diffeomorphically
onto a local weak plaque. This follows from the corresponding
flow box on the base and the invariance of $\widetilde E^\sigma$.
The resulting horizontal section has uniform smooth bounds on
smaller disks. Along a smooth path in the weak plaque, any
lift can be written as the section times a curve $g(s)\in K$.
Its connection form is $g(s)^{-1}\dot g(s)$, so the lift is
horizontal precisely when $g$ is constant. Thus transport
within a local weak plaque depends only on the endpoints.
This smoothness concerns the lifted disks, not the values of
$\omega$ on transverse vectors.

In particular, for $y,z$ on a common projected $\sigma$-plaque
of a transversal, put $\Delta=\Delta^\sigma(y,z)$ as in
Section~\ref{sec:time-area}. Since
$\varphi_\Delta y\in W^\sigma_{\rm loc}(z)$, the transport
from $y$ to $z$ is
\[
 T^\sigma_{y,z}p
 =H^\sigma_{\varphi_\Delta y,z}(\Phi_\Delta p).
\]
Thus we first make the time adjustment and then apply strong
holonomy. For $b=[a,c]$ and $p\in P_x$, the four transports
around the rectangle determine a rotation $L_x(a,c)\in K$
in the frame $p$ by
\[
 \big(T^s_{c,x}\circ T^u_{b,c}\circ
      T^s_{a,b}\circ T^u_{x,a}\big)p=p\,L_x(a,c).
\]
In the frame $pg$ the rotation is $g^{-1}L_x(a,c)g$.
The same rectangle therefore gives both a time displacement
$t_x(a,c)$ and a rotation $L_x(a,c)$. The former is measured
by the contact form; the latter is the holonomy of the
dynamical connection.

\subsection{Flatness is impossible}

In the preceding subsection we saw that transport within a
local weak stable or weak unstable plaque depends only on the
endpoints. If the dynamical connection were smooth and flat,
the same would hold locally for paths alternating between
the two families of plaques. In particular, every sufficiently
small rectangle would have trivial holonomy. We rule out
smoothness and flatness together, even on a positive-dimensional
quotient of the structure group. This is the obstruction needed
in Proposition~\ref{prop:local-lower}.

\begin{definition}
Let $D$ be a smooth metric connection on a Euclidean vector
bundle $E\to N$. Its \emph{curvature} is the two-form
$F_D\in\Omega^2(N,\mathfrak{so}(E))$ defined by
\[
 F_D(\xi,\eta)s
 =D_\xi D_\eta s-D_\eta D_\xi s-D_{[\xi,\eta]}s
\]
for vector fields $\xi,\eta$ and sections $s$ of $E$.
For a smooth principal connection with connection form $\theta$,
the curvature form on the total space is
\[
 \Omega_\theta=d\theta+\tfrac12[\theta\wedge\theta],
 \qquad
 \tfrac12[\theta\wedge\theta](\xi,\eta)
 =[\theta(\xi),\theta(\eta)].
\]
In either case the connection is \emph{flat} if its curvature
vanishes identically.
\end{definition}

Equivalently, parallel transport around every contractible loop
is the identity. A flat connection may still have nontrivial
holonomy around noncontractible loops. We will not assume that
the dynamical connection $\omega$ is differentiable.

The first lemma is a rigidity statement. We compare a flat
connection on $Y=SM$ with a connection pulled back from $M$.
Agreement along the flow forces agreement in every direction.
Recall that $q:Y\to M$ is the footpoint projection. We use the
curvature convention for which the normal Jacobi equation is
$J''+\mathcal R_vJ=0$, where $\mathcal R_v w=R(w,v)v$ is
negative definite on $v^\perp$.

\begin{lemma}\label{lem:cs-flat}
Suppose $n\ge3$. Let $D$ be a smooth metric connection on a
Euclidean bundle $E\to M$ and $D_0$ a smooth flat metric
connection on a Euclidean bundle $E_0\to Y$. If a smooth
isometric bundle isomorphism $U:E_0\to q^*E$ intertwines the
parallel transports of $D_0$ and $q^*D$ along the geodesic flow,
then
\[
 D_0=U^{-1}(q^*D)U.
\]
In particular, $D$ is flat.
\end{lemma}

\begin{proof}
Put $\widehat D=U^{-1}(q^*D)U$ and write
\[
 B=\widehat D-D_0,\qquad
 F=F_{\widehat D}=d_{D_0}B+B\wedge B=U^{-1}(q^*F_D)U.
\]
Here $d_{D_0}$ is the covariant exterior derivative and we use
$F_{D_0}=0$. The hypothesis on the transports gives $B(X)=0$.
Since $F$ is conjugate to a pullback, $F(V,\cdot)=0$ for
every $V\in\ker Dq$.

At $y=(x,v)$ let $H_w,V_w\in T_yY$ be the Levi-Civita
horizontal and vertical lifts of $w\in v^\perp$. Set
\[
 A(w)=B(H_w),\qquad L(w)=B(V_w),\qquad G(w)=F(X,H_w).
\]
It remains to show that $A=L=0$. We first show that $L$ and
$G$ are orthogonal in $L^2(\mu)$. The Jacobi equation will
then express their inner product as a positive energy.

\smallskip
\noindent\emph{A vanishing integral.}
Consider the global three-form
\[
 \tau=\operatorname{tr}\big(B\wedge F-\tfrac13 B\wedge B\wedge B\big).
\]
The Chern--Simons identity~\cite{CS} gives
$d\tau=\operatorname{tr}(F\wedge F)$. Indeed, in a local
$D_0$-parallel frame, $F=dB+B\wedge B$ and
$\tau=\operatorname{tr}(B\wedge dB+\tfrac23 B\wedge B\wedge B)$.
The identity follows by differentiation and graded cyclicity
of the trace, which also gives $\operatorname{tr}(B^{\wedge4})=0$.

Apply Stokes' theorem on $Y$ to
$\tau\wedge\alpha\wedge(d\alpha)^{n-3}$. We obtain
\begin{equation}\label{eq:flat-CS}
 \int_Y \tau\wedge(d\alpha)^{n-2}
 =\int_Y \operatorname{tr}(F\wedge F)\wedge\alpha
                     \wedge(d\alpha)^{n-3}=0.
\end{equation}
To see the last equality, note that $\ker Dq$ has dimension
$n-1$. Both $F$ and $\alpha$ vanish on inserting a vertical vector,
and $d\alpha$ vanishes on pairs of vertical vectors. Thus the
$n-3$ factors of $d\alpha$ on the right cannot account for
all $n-1$ vertical directions.

Choose an orthonormal basis $e_1,\ldots,e_{n-1}$ of $v^\perp$
and write $H_i=H_{e_i}$, $V_i=V_{e_i}$. In the ordered frame
$(X,V_1,H_1,\ldots,V_{n-1},H_{n-1})$ the only nonzero pairings
of $d\alpha$, up to skew symmetry, are $d\alpha(V_i,H_i)=1$.
Since $B(X)=0$ and $F(V_i,\cdot)=0$,
\[
 \tau(X,V_i,H_i)=-\operatorname{tr}\big(L(e_i)G(e_i)\big).
\]
Using the inner product $\langle S,T\rangle=-\operatorname{tr}(ST)$
on skew endomorphisms and the induced inner product on maps
from $v^\perp$, we conclude that
\[
 \tau\wedge(d\alpha)^{n-2}
 =\frac{\langle L,G\rangle}{n-1}\,
       \alpha\wedge(d\alpha)^{n-1}.
\]
Indeed, each choice of the pair $V_i,H_i$ left for $\tau$
contributes $(n-2)!$ terms, whereas the contact volume form
takes the value $(n-1)!$ on this frame. Since $\mu$ is the
normalized contact volume, \eqref{eq:flat-CS} gives
\begin{equation}\label{eq:flat-zero}
 \int_Y\langle L,G\rangle\,d\mu=0.
\end{equation}

\smallskip
\noindent\emph{The Jacobi equation and negative curvature.}
Let $y(s)$ be a smooth curve in $Y$ through $y$ with
$y'(0)=H_w+V_{w'}$, where $w,w'\in v^\perp$ are arbitrary.
For the variation $f(s,t)=\varphi_t(y(s))$ we have
\[
 \partial_t f=X\circ f,\qquad
 \partial_s f(0,t)=H_{J(t)}+V_{J'(t)},
\]
where $J$ is the normal Jacobi field with initial data $(w,w')$.
Pull the curvature identity $F=d_{D_0}B+B\wedge B$ back by $f$.
Since $(f^*B)(\partial_t)=0$ throughout the parameter domain
and $[\partial_t,\partial_s]=0$, evaluation on
$(\partial_t,\partial_s)$ at $s=0$ gives
\[
 \nabla_X(AJ+LJ')=F(X,H_J+V_{J'})=GJ.
\]
Here $\nabla_X$ uses $D_0$ on endomorphisms of $E_0$ and normal
parallel transport on the argument of $A$ and $L$. Expanding
and substituting $J''=-\mathcal R_vJ$ at $t=0$ gives
\[
 (\nabla_X A-L\mathcal R_v-G)w+(A+\nabla_X L)w'=0.
\]
The independence of $w$ and $w'$ yields
\[
 A=-\nabla_X L,\qquad
 G=\nabla_X A-L\mathcal R_v=-\nabla_X^2L-L\mathcal R_v.
\]

Substitute this expression for $G$ into \eqref{eq:flat-zero}.
Since $\nabla_X$ is metric and $\mu$ is invariant, integrating
$X\langle\nabla_X L,L\rangle$ gives
\[
 0=\int_Y\big(|\nabla_X L|^2-\langle L\mathcal R_v,L\rangle\big)
       \,d\mu .
\]
By compactness and strict negative curvature, there is a
uniform $\kappa>0$ such that in an orthonormal eigenbasis
$\mathcal R_v e_i=-\kappa_i e_i$ with $\kappa_i\ge\kappa$.
Consequently,
\[
 -\langle L\mathcal R_v,L\rangle
 =\sum_{i=1}^{n-1}\kappa_i|L(e_i)|^2\ge\kappa|L|^2.
\]
It follows that $L=0$ everywhere, by continuity and full
support of $\mu$. Hence $A=0$ and $B=0$. Now
$q^*F_D=0$, and $F_D=0$ since $q$ is a submersion.
\end{proof}

We now apply the lemma to the normal frame bundle. We need
to exclude flatness even when only part of the rotation is
observed. Time reversal allows us to treat all dimensions
at once, including $n=5$, where $\mathfrak{so}(4)$ has two
simple summands.

\begin{lemma}\label{lem:flat-quotient}
Suppose $n\ge3$ and $H$ is a closed normal subgroup of $K$
with $\dim(K/H)>0$. The connection induced by $\omega$ on
$P/H\to Y$ cannot be both smooth and flat.
\end{lemma}
\begin{proof}
Suppose the induced connection $\bar\omega$ is smooth and flat.
We first recover $\omega$ from $\bar\omega$ using time reversal.
Put $m=n-1$ and let $\mathcal G$ be the group of signed
permutation matrices in $\mathrm O(m)$. For $Q\in\mathcal G$,
the map
\[
 \iota_Q(v,\mathbf e)=((\det Q)v,\mathbf e Q)
\]
preserves the orientation of the frame and conjugates $\Phi_t$
to $\Phi_{(\det Q)t}$. It therefore preserves the horizontal
distribution, interchanging the lifted stable and unstable
bundles when $\det Q=-1$. Since
$\iota_Q(pg)=\iota_Q(p)(Q^{-1}gQ)$, we obtain
$\iota_Q^*\omega=\operatorname{Ad}_{Q^{-1}}\omega$.

Let $r:P\to P/H$ and $\lambda:\mathfrak k\to\mathfrak k/\mathfrak h$
be the quotient maps, where $\mathfrak h=\operatorname{Lie}(H)$.
Define the Lie algebra homomorphism
\[
 \Lambda(A)=\big(\lambda(Q^{-1}AQ)\big)_{Q\in\mathcal G}.
\]
Its kernel is invariant under conjugation by $\mathcal G$ and
lies in the proper subspace $\mathfrak h\subsetneq\mathfrak{so}(m)$.
Let $D_k$ reverse the $k$th coordinate and set
$T_k(B)=B-D_kBD_k$. If $A$ in the kernel had $A_{ij}\ne0$,
the kernel would also contain
$T_iT_j(A)=4A_{ij}(E_{ij}-E_{ji})$. Conjugating by permutations
would then give all elementary skew matrices, a contradiction.
Thus $\Lambda$ is injective.

Since $r^*\bar\omega=\lambda\omega$, we have
\[
 \Lambda\omega=\big((r\circ\iota_Q)^*\bar\omega\big)_{Q\in\mathcal G}.
\]
The right-hand side is smooth, so applying a linear left inverse
of $\Lambda$ shows that $\omega$ is smooth. Taking curvature gives
\[
 \Lambda\Omega_\omega
 =\big((r\circ\iota_Q)^*\Omega_{\bar\omega}\big)_{Q\in\mathcal G}
 =0,
\]
so $\omega$ is flat as well.

Adding the trivial line connection to the induced connection
on the normal bundle $\mathcal N$ gives a smooth flat metric
connection on $\mathbb R\oplus\mathcal N$.
Along the geodesic flow, the isometry
$U_{(x,v)}(a,w)=av+w$ onto $T_xM$ intertwines its
transport with Levi-Civita transport, since both the velocity
and the normal frame are parallel. Lemma~\ref{lem:cs-flat}
would then force the Levi-Civita connection to be flat,
contrary to negative curvature.
\end{proof}

\subsection{The uniform small-rectangle estimate}

Individual rectangles may have trivial holonomy. For a prescribed
test vector outside the fixed subspace, we show that at every
pivot and every sufficiently small scale, some rectangle moves
the vector by at least a power of the radius.

Write $\sup_r$ for the supremum over the full product at $x$,
with $a$ and $c$ in the projected unstable and stable balls of
radius $r$, respectively. Recall that $L_x(a,c)$
is the rotation around $x\to a\to[a,c]\to c\to x$. When $n=3$,
let $\theta_x(a,c)$ be its real angle near zero.

\begin{proposition}\label{prop:local-lower}
Suppose $n\ge4$ and assume the ergodicity hypothesis of
Theorem~\ref{thm:main}. Fix an orthogonal representation
$\rho_V:K\to O(V)$ on a finite-dimensional space and a compact
set $\mathcal D\subset V\setminus V^K$. There are $c_0,A,r_0>0$
such that, for $0<r<r_0$,
\begin{equation}\label{eq:flat-rect}
 \sup_r|\rho_V(L_x(a,c))v-v|\ge c_0r^A
 \qquad(v\in\mathcal D)
\end{equation}
uniformly in the pivot and the initial frame.

Without assuming frame ergodicity, the same bound holds for
$|l\theta_x+s t_x|$ when $n=3$, uniformly for $l^2+s^2=1$,
and for $|t_x|$ alone in every dimension $n\ge2$, with $A=2$
in the latter case.
\end{proposition}

For transversals of uniformly bounded geometry as in
Section~\ref{sec:time-area}, the estimates are uniform. In
particular, for $r=e^{-bN}$ the bound is $c_0e^{-DN}$ with
$D=bA$, independently of the Markov family or its recoding.
Replacing $r$ by a fixed multiple changes only the constant
and the threshold.

The obstacle to using curvature directly is that $\omega$ need
not be differentiable. We use small holonomy twice. First it
gives an almost parallel section, from which we recover
smoothness of the part of the connection seen by the test
vector. Only then do we use the same section to show that the
corresponding curvature vanishes.

If no uniform power bound holds, we can choose a sequence
$r=r_j\downarrow0$ for which the corresponding supremum is at
most $r_j^j$, allowing the pivots, frames and test data to vary.
We write $f_j=O(r^\infty)$ to mean that $f_j$ decays faster
than every fixed power of $r$. More precisely, for every $M>0$
there is a constant $C_M$ such that
\[
 |f_j|\le C_M r_j^M
 \qquad\text{for all sufficiently large }j.
\]
In particular, $r_j^j=O(r^\infty)$, since $r_j^j\le r_j^M$
once $j\ge M$ and $r_j<1$.

The advantage of this notation is that multiplying such an
error by any fixed power of $r^{-1}$ leaves it of the same
order. In particular, setting $T=|\log r|$, we have
\[
 e^{CT}O(r^\infty)=r^{-C}O(r^\infty)=O(r^\infty)
 \qquad\text{for every fixed }C>0.
\]
Indeed, to obtain a bound of order $r^M$ after multiplication,
we simply use the initial bound of order $r^{M+C}$. Thus we
can propagate an approximation for times of order $|\log r|$
and retain an $O(r^\infty)$ error even if the error grows
exponentially in time. The next two lemmas explain how to
construct such an approximation and control its derivatives.

\begin{lemma}\label{lem:rect-smooth}
Let $u_j$ be uniformly bounded continuous functions on balls
of radius comparable to $r$ in $Y$, in a fixed smooth atlas.
On the part of each local strong stable, strong unstable or
flow plaque in the ball, suppose $u_j$ agrees up to $O(r^j)$
with a function whose plaque $C^m$ norms are uniformly bounded
for each fixed $m$. On smaller concentric balls there are smooth
functions $\widetilde u_j$ with
\[
 \|\widetilde u_j-u_j\|_\infty=O(r^\infty),\qquad
 \|\widetilde u_j\|_{C^m}=O_m(r^{-m}).
\]
\end{lemma}

\begin{proof}
We first recall why Liouville volume in fixed foliation boxes
has uniformly smooth conditional densities along strong plaques.
For another proof, see the rank-one case of
\cite[Proposition~1.8, (1.10)]{GBGW}.
For unstable plaques, absolute continuity~\cite{Anosov} gives
positive densities $p$ relative to plaque volume. With
$J^u=|\det(D\varphi_1|_{E^u})|$, the density ratio is
\[
 \frac{p(y)}{p(z)}
 =\prod_{i\ge1}\frac{J^u(\varphi_{-i}z)}
                        {J^u(\varphi_{-i}y)}
\]
for almost every conditional pair on almost every plaque.

Disintegrate normalized volume in one box of a fixed finite
cover. Sample a plaque by the transverse law, then sample
$y,z$ independently on it with its conditional law.
Fix $n$ and a target box. Retain the source plaques whose
closures map into this box under $\varphi_{-n}$. Their images
on each target plaque are disjoint relatively open pieces,
hence at most countably many. First disintegrate on target
plaques, then restrict and normalize on each piece. By invariance
and uniqueness of disintegration, these probabilities agree
with the transported source conditionals. Thus, if $p'$ is the
target density and $J_n^u=|\det(D\varphi_n|_{E^u})|$, the
transported density $p(\varphi_n w)J_n^u(w)$ is proportional
to $p'(w)$ on each such piece. Dividing at
$y'=\varphi_{-n}y$ and $z'=\varphi_{-n}z$ gives
\[
 \frac{p(y)}{p(z)}
 =\left(\prod_{i=1}^n\frac{J^u(\varphi_{-i}z)}
                         {J^u(\varphi_{-i}y)}\right)
   \frac{p'(y')}{p'(z')}.
\]

The identity holds on a common conull set of pairs for all
target boxes and all positive integers $n$. For large $n$,
contraction and a Lebesgue number for the cover ensure that
some target box contains the closure of the image plaque.
On the common conull set the last ratio is therefore the
same in every such box.

The last factor tends to one in probability. Choose
finitely many disjoint compact sets in box interiors covering all but
arbitrarily small volume, on each of which the respective
density is positive and continuous, by Lusin's theorem.
By invariance both image marginals are dominated by $C\mu$.
If both images lie in this union, contraction puts them in the
same compact set for large $n$, with the closure of the
image plaque in its box. Uniform continuity and positivity there give the
claimed convergence in probability.

The finite products converge uniformly with all plaque
derivatives: $\log J^u$ is uniformly smooth along unstable
plaques, and contraction gives exponential decay of its
differences and of all positive-order derivatives after
composition with $\varphi_{-i}$. Uniqueness of the limit in
probability now gives the ratio formula.
Normalizing on plaques of fixed size gives uniform derivative
bounds and a positive lower bound. Reverse time for stable plaques.

Localize $u_j$ by a cutoff $\chi$ supported well inside the
ball, equal to one on a smaller ball, with
$\|\chi\|_{C^m}=O_m(r^{-m})$. By transversality at the center
and continuity, each $\xi\ne0$ restricts to one of
$E^s,E^u,\mathbb RX$ with norm at least $c|\xi|$ throughout
the support. Disintegrate along this foliation in a fixed box,
absorbing the smooth change of volume into the cutoff.
Replace $u_j$ on each plaque by its smooth approximation and
integrate by parts there. This gives, for every fixed $m$,
\[
 |\widehat{\chi u_j}(\xi)|
 \le C_m r^d\big((1+r|\xi|)^{-m}+r^j\big).
\]
The normalized phase has uniformly bounded plaque derivatives
and gradient bounded away from zero. Each integration costs
$O_m((r|\xi|)^{-1})$, and the plaque volumes of the support
integrate to $O(r^d)$ by the density lower bound. For
$r|\xi|\le1$ use the volume bound alone. Only the conditional
integral is estimated, so the approximations need not vary
measurably across plaques.

Convolve $\chi u_j$ with a real Schwartz kernel of integral one
at scale $\sigma=r^{\sqrt j}$, with rescaled Fourier support in
$|\xi|\le\sigma^{-1}$. For derivatives of order $i$, Fourier
inversion with $m>d+i$ gives
\[
 \|D^i\widetilde u_j\|_\infty
 \le C_i(r^{-i}+r^{d+j}\sigma^{-d-i})=O_i(r^{-i}).
\]
For the error, join nearby points by a strong stable leg and
a weak unstable leg, splitting the latter into an unstable leg
and a flow segment. The graph bounds give total length
$O(|w|)$ for endpoints separated by $w$. The paths stay in the
ball if one endpoint is in the support and $|w|\ll r$.
Thus the oscillation of $\chi u_j$, extended by zero, under a
translation $w$ is $O(|w|/r+r^j)$. Integrating against the
absolute kernel gives $O(\sigma/r+r^j)=O(r^\infty)$ where
$\chi=1$.
\end{proof}

On a fixed small ball with zero replacement error, the Fourier
estimate gives rapid decay. Thus uniform smoothness along the
three families implies smoothness on $Y$; compare~\cite{Journe}.

We next explain how a smooth approximation on a shrinking
plaque gives uniform derivative bounds on a plaque of fixed
size. Choose $a_0,\Lambda>0$ so that for $t\ge0$,
\[
 \|D\varphi_{-t}|_{E^u}\|+\|D\varphi_t|_{E^s}\|
 \le C e^{-a_0t},\qquad \|D\varphi_{\pm t}\|\le Ce^{\Lambda t}.
\]

\begin{lemma}\label{lem:rect-propagate}
Let $W_j(p)$ be uniformly bounded linear maps on $T_{\pi p}Y$
with values in a fixed Euclidean space, satisfying
\begin{equation}\label{eq:flat-jet-rule}
 W_j(p)=W_j(\Phi_{-t}p)D\varphi_{-t}+S_{j,t}(p),
\end{equation}
where $S_{j,t}$ is uniformly smooth for bounded $t$.
Suppose on the lifted unstable plaque of radius $cr$ at $p_j$
there is an approximation $J_0$ with
\[
 \|J_0-W_j\|_\infty=O(r^\infty),\qquad
 \|J_0\|_{C^m}=O_m(r^{-m-3})
\]
for every fixed $m$. For each integer $k>\Lambda/a_0$ and all
sufficiently large fixed $L$, throughout $LT\le t\le(L+1)T$
the field $W_j$ admits an $O(r^\infty)$ approximation with
uniformly bounded $C^k$ norm on a fixed-radius lifted unstable
plaque at $\Phi_t p_j$. The same holds for stable plaques in
backward time.
\end{lemma}

\begin{proof}
On the image plaque put
\[
 J_t(p)=J_0(\Phi_{-t}p)D\varphi_{-t}+S_{j,t}(p).
\]
The rule composes by~\eqref{eq:flat-jet-rule}. Subtracting that
identity cancels the correction, so the initial error grows by
at most $Ce^{\Lambda t}$ and remains $O(r^\infty)$ for
$0\le t\le BT$ with any fixed $B$. We differentiate in plaque
coordinates but retain all components of the ambient covector.

Fix $L_0>1/a_0$ and take a lifted unstable disk $\mathcal U$
of small fixed radius $\delta$ at $\Phi_{L_0T}p_j$. For
$0\le s\le L_0T$, the pullback $\Phi_{-s}\mathcal U$ lies
within plaque distance $C\delta e^{-a_0s}$ of its center.
Choose $\delta$ so that each pullback lies in a uniform chart.
At time zero its radius is $O(e^{-a_0L_0T})=o(r)$, so the
initial approximation is defined there. Propagate it forward
on these successive domains. By the chain rule, each step of
length at most one sends a $C^k$ norm $Z$ to at most
$C_k(1+Z)$. Starting from $O(e^{(k+3)T})$, this gives
$\|J_{L_0T}\|_{C^k(\mathcal U)}\le Ce^{ET}$ for some $E$.

In uniform charts on fixed disks take a step $h$ large enough
that the backward plaque map $f$ maps each disk into the
preceding one. The rule reads $J'=(J\circ f)A+S$, where $A$
represents $D\varphi_{-h}$ on the full tangent space. Thus
$\|Df\|\le Ce^{-a_0h}$ and $\|A\|\le Ce^{\Lambda h}$.
The only term involving $D^kJ$ is
\[
 (D^kJ\circ f)[Df,\ldots,Df]A.
\]
Its coefficient is bounded by $C_k e^{(\Lambda-ka_0)h}<1/4$
for $h$ large. The other terms cost at most
$C_{k,h}(1+\|J\|_{C^{k-1}})$. The error estimate and boundedness
of $W_j$ give a uniform $C^0$ bound on $J$. With $h$ now fixed,
choose $\varepsilon$ so that $C_{k,h}\varepsilon\le1/4$.
The interpolation inequality
$\|J\|_{C^{k-1}}\le\varepsilon\|J\|_{C^k}
+C_\varepsilon\|J\|_\infty$ on the fixed disk gives
\[
 \|J'\|_{C^k}\le\tfrac12\|J\|_{C^k}+C_{k,h}.
\]
After $q$ steps the bound is $C2^{-q}e^{ET}+2C_{k,h}$.
Choose $L>L_0+h(E+1)/\log 2$ and allow a final step in $[0,h]$
on a smaller fixed disk. This proves the assertion; reversing
time gives the stable case.
\end{proof}

\begin{proof}[Proof of Proposition~\ref{prop:local-lower}]
The time estimate is Lemma~\ref{lem:time-area}. In dimension
three, $|\theta_x|\le Cr$ since the sides have length $O(r)$
and the local connection form is bounded. If $|l|\le r^2$, then
\[
 \sup_r|l\theta_x+s t_x|\ge |s|c_*r^2-Cr^3\ge c_*r^2/2
\]
for small $r$. Now suppose the vector or angle--time estimate
fails. Take the sequence above with pivots $x_j$ and suprema
at most $r^j$. Thus $|l_j|>r^2$ in the scalar case for large
$j$. Pass to a subsequence with $v_j\to v_*\in\mathcal D$ or
$(l_j,s_j)\to(l_*,s_*)$ on the unit circle.

\smallskip
\noindent\emph{Step 1. Almost parallel sections.}
In $P\times_K V$ use the convention $[pg,w]=[p,\rho_V(g)w]$.
Transport $v_j$ from $x_j$ to $[a,c]$ by the two paths through
$a$ and $c$, respectively. The resulting continuous sections
$\eta,\eta'$ differ by at most $r^j$: transporting both back
via $c$ gives precisely the displacement in~\eqref{eq:flat-rect}.
The first section is parallel on each stable slice since $a$
is constant there; the second is parallel on each unstable slice.
Extend both by the flow. They remain within $r^j$ and are
parallel on weak stable and weak unstable plaques, respectively.
Hence $\eta$ differs by at most $2r^j$ from the parallel
continuation of any one of its values on either local plaque.

This construction is valid on a ball of radius $cr$ about $x_j$.
Indeed, for $y$ near $x_j$ on the transversal, intersect its
projected plaques with the opposite plaques through $x_j$.
By the graph bounds both intersections lie within intrinsic
distance $O(d(x_j,y))$ of $x_j$. Saturating the product by flow
segments of length comparable to $r$ therefore gives a ball
of comparable radius. We shrink it by fixed factors as needed,
always using plaques in the same local box.

In the scalar case put $\beta_j=l_j\omega_{\rm loc}-s_j\alpha$
in a smooth local frame. Since
$-\oint\beta_j=l_j\theta_x+s_jt_x$, define $\eta,\eta'$ by
integrating $-\beta_j$ along the same two paths and their flow
extensions. On each weak plaque $\omega_{\rm loc}$ is minus
the differential of the angle of a horizontal lift and $\alpha$
is the differential of the flow coordinate. Thus the preceding
argument applies with parallel continuation given by integration
of $-\beta_j$.

In either case these continuations have uniform plaque bounds
of every order. Lemma~\ref{lem:rect-smooth} in smooth local
coordinates gives $\widetilde\eta$ with
\[
 \|\widetilde\eta-\eta\|_\infty=O(r^\infty),\qquad
 \|\widetilde\eta\|_{C^m}=O_m(r^{-m}),\qquad
 \|\nabla^\omega\widetilde\eta\|_\infty=O(r^\infty),
\]
where the last expression uses $d\widetilde\eta+\beta_j$ in
the scalar case. To prove this estimate, compare with parallel
continuation along flow lines and uniformly $C^2$ strong plaque
curves with prescribed unit initial tangent. The difference
is $O(r^\infty)$ and its second derivative is $O(r^{-2})$.
Difference quotients of length $r^q$ give a first derivative
of size $O(r^\infty)+O(r^{q-2})$ for every fixed $q>2$.
The connection term changes by $O(r^\infty)$, and these
directions span $TY$ uniformly.

\smallskip
\noindent\emph{Step 2. Recovering the connection coefficients.}
Recall $C=\omega-\omega_0$. In the vector case set
$W_j(p)=d\rho_V(C_p)v_j$ on all of $P$, using the same $v_j$
in every frame. For any $y$ in the inner ball take the lift
$p_j$ given by the first path, so that $\eta(y)=[p_j,v_j]$.
Along either lifted strong plaque of radius $cr$ through $p_j$,
the coordinates $\widetilde\eta_p$ equal $v_j+O(r^\infty)$.
Consequently
\[
 J_0(p):=-(\nabla^{\omega_0}\widetilde\eta)_p
 =d\rho_V(C_p)\widetilde\eta_p-(\nabla^\omega\widetilde\eta)_p
 =W_j(p)+O(r^\infty).
\]
In the scalar case $C$ descends to $Y$. Take $W_j=C$ and
\[
 J_0=\frac{-d\widetilde\eta+s_j\alpha}{l_j}
       -(\omega_0)_{\rm loc}
     =C-\frac{d\widetilde\eta+\beta_j}{l_j}.
\]
Smoothness of the lifted plaques gives $C^m$ bounds
$O_m(r^{-m-1})$ in the vector case. In the scalar case the
additional loss is at most $|l_j|^{-1}\le r^{-2}$.
Thus Lemma~\ref{lem:rect-propagate} applies, with affine rule
given by~\eqref{eq:flat-affine} and correction
$d\rho_V(R_t)v_j$ or $R_t$, respectively.

\smallskip
\noindent\emph{Step 3. Reaching every frame.}
Fix $k$ and $L$ as in Lemma~\ref{lem:rect-propagate} with
$a_0L>1$. In the vector case we can choose $y=y_j$ in the inner
ball so that the centers $\Phi_{LT+u}p_j$, $0\le u\le T$,
become dense in $P$, even though the lift $p_j$ is prescribed.

Indeed, by ergodicity choose a frame $p_*$ whose orbit averages
in both directions converge to the full-support Haar lift.
Every tail in either direction is dense. A fixed bounded
segment of the projected orbit is therefore dense to within
the local product radius. Choose $w$ on this segment close to
$\varphi_{LT}x_j$ and put
\[
 z=W^u_{\rm loc}(\varphi_{LT}x_j)\cap W^{cs}_{\rm loc}(w),
 \qquad y=\varphi_{-LT}z,
\]
where $W^{cs}$ denotes the weak stable plaque. Then
$d(y,x_j)=O(e^{-a_0LT})=o(r)$. We have
$z\in W^s_{\rm loc}(\varphi_{\tau_j}\pi p_*)$ for bounded
$\tau_j$. Since stable holonomy is a bijection of fibers,
there is $g_j\in K$ such that
\[
 d_P(\Phi_{LT+u}p_j,(\Phi_{\tau_j+u}p_*)g_j)
 \le C e^{-a_0u}\qquad(u\ge0).
\]
Given $\varepsilon>0$, choose a finite $\varepsilon$-dense
segment far enough along the positive orbit that the tracking
error there is below $\varepsilon$. For large $j$ its translate
by $g_j$ lies in the comparison window and is equally dense in
a $K$-invariant metric. Reversing time gives the stable assertion,
possibly with different starting points. In the scalar case
we need only density on $Y$ and use a generic geodesic for
Liouville measure, by Hopf's theorem.

\smallskip
\noindent\emph{Step 4. Smoothness of the quotient.}
The fields $W_j$ converge uniformly to $W_*=d\rho_V(C)v_*$
or $W_*=C$. Choose centers tending to an arbitrary frame
(or base point in the scalar case, where the estimates are
independent of the lift). In plaque charts converging in $C^k$,
the approximations of Lemma~\ref{lem:rect-propagate} converge
uniformly to $W_*$ by continuity of $W_*$ and the error bound.
They are precompact in $C^{k-1}$ on smaller disks.
Thus $W_*$ has uniform $C^{k-1}$ bounds along both strong
foliations. The windows may depend on $k$, but the limit $W_*$
does not. Taking $k$ arbitrarily large gives smoothness along
both families. Along the flow, evaluate the limiting form of
\eqref{eq:flat-jet-rule} at $\Phi_t p$: the initial value is
fixed and the correction is smooth in $(t,p)$.

In the vector case let $V_*=\operatorname{span}(\rho_V(K)v_*)$
and $L_*=\ker(K\to O(V_*))$. Since $K$ is connected and
$v_*\notin V^K$, the quotient $K/L_*$ has positive dimension.
By equivariance,
\[
 \rho_V(g)W_*(pg)=d\rho_V(C_p)\rho_V(g)v_* .
\]
Choosing a basis of $V_*$ from this orbit recovers $C_p$ modulo
$\operatorname{Lie}(L_*)$, since the quotient acts faithfully
on $V_*$. Right translations preserve the lifted plaques, and
the change from a horizontal lift to a smooth local frame is
uniformly smooth along each plaque. Thus the recovered coefficients
in that frame are uniformly smooth along the three base foliations.
In the scalar case we already have this for $C$. Apply the
fixed-ball argument after Lemma~\ref{lem:rect-smooth} and add
back the smooth reference connection. We obtain a smooth
connection on $P/L_*$, or on $P$ in the scalar case.

\smallskip
\noindent\emph{Step 5. Vanishing of curvature.}
We can now differentiate the almost parallel equation.
In the vector case project $\widetilde\eta$ orthogonally onto
the subbundle with fiber $V_*$, obtaining $\zeta_j$. The
projection is $K$-equivariant, so for the smooth induced
connection $\nabla$ the form $B_j=\nabla\zeta_j$ satisfies
\[
 \|B_j\|_\infty=O(r^\infty),\qquad \|B_j\|_{C^2}=O(r^{-3}).
\]
The same holds for $B_j=d\widetilde\eta+\beta_j$ in the scalar
case. On a smaller ball the difference quotient argument now
bounds every first coordinate derivative by
$O(r^\infty)+O(r^{q-3})$ for every fixed $q>3$.
Taking the covariant exterior derivative gives, respectively,
\[
 d_\nabla B_j=d\rho_*(\Omega)\zeta_j=O(r^\infty),
 \qquad dB_j=l_j F_\omega-s_jd\alpha=O(r^\infty),
\]
where $\rho_*$ is the quotient representation on $V_*$,
$\Omega$ the quotient curvature pulled back to $P$, and
$F_\omega=d\omega_{\rm loc}$ the circle curvature.

Use one of the positive windows constructed above. In the
vector case, $\zeta_j(y_j)$ has coordinates in the initial
frame $p_j$ given by
$w_j=\operatorname{pr}_{V_*}v_j+O(r^\infty)\to v_*$.
Invariance of curvature gives, for $LT\le t\le(L+1)T$,
\[
 |d\rho_*(\Omega_{\Phi_t p_j})w_j|
 \le Ce^{2\Lambda t}|d\rho_*(\Omega_{p_j})w_j|=O(r^\infty),
\]
since each tangent argument costs at most $Ce^{\Lambda t}$.
The same estimate holds for the invariant scalar two-form.
Passing to the limit at the dense centers gives
\[
 d\rho_*(\Omega_p)v_*=0\quad(p\in P),
 \qquad\text{or}\qquad l_*F_\omega=s_*d\alpha\quad\text{on }Y.
\]
In the first case, evaluating at $pg$ shows that the curvature
annihilates $\rho_V(g)v_*$ for every $g$. These vectors span
$V_*$. Faithfulness gives $\Omega=0$, contradicting
Lemma~\ref{lem:flat-quotient}.

In the second case restrict to $S_xM\simeq S^2$. Here $d\alpha$
vanishes, whereas the circle bundle is the oriented frame bundle
of $TS^2$, so $|\int_{S_xM}F_\omega|=2\pi|\chi(S^2)|=4\pi$.
Thus $l_*=0$, and the contact condition gives $s_*=0$,
contrary to $l_*^2+s_*^2=1$.
\end{proof}

\subsection{Uniform escape from proper subgroups}

Proposition~\ref{prop:local-lower} tells us how far a rectangle
can move a prescribed vector. We now use it to show that the
rotations arising from a small product cannot all lie close to
a coset of a proper closed connected subgroup. The key is to
use a single representation for all subgroups.

Let $n\ge4$ and $K=\SO(n-1)$. Equip $\mathfrak k$ with the
negative Killing form and $V=\operatorname{End}(\mathfrak k)$
with the induced Hilbert--Schmidt inner product. Consider the
orthogonal representation
\[
 \rho_0(g)P
 =\operatorname{Ad}_g\circ P\circ\operatorname{Ad}_{g^{-1}}.
\]
Let $\mathcal D$ be the unit sphere in $(V^K)^\perp$.

\begin{lemma}
\label{lem:flat-detectors}
Every proper closed connected subgroup $J<K$ fixes a vector
$v_J\in\mathcal D$. For any such choice,
\begin{equation}\label{eq:subgroup-test}
 \|\rho_0(g)v_J-\rho_0(z)v_J\|
 \le C\operatorname{dist}(g,zJ)
 \qquad(g,z\in K),
\end{equation}
where $C$ is independent of $J$.
\end{lemma}

\begin{proof}
For a subspace $E\subset\mathfrak k$, let $P_E$ denote the
orthogonal projection onto $E$. Since
$\rho_0(g)P_E=P_{\operatorname{Ad}_g E}$, it suffices to find
a $J$-invariant subspace $E$ that is not $K$-invariant.
Indeed, if $\Pi$ is the orthogonal projection onto $(V^K)^\perp$,
then $\Pi$ commutes with $\rho_0$ and
\[
 v_J=\frac{\Pi P_E}{\|\Pi P_E\|}
\]
is well defined and fixed by $J$.

Write $\mathfrak j=\operatorname{Lie}(J)$. If $\mathfrak j$
is not an ideal, take $E=\mathfrak j$: it is preserved by
$\operatorname{Ad}(J)$, whereas invariance under
$\operatorname{Ad}(K)$ would make it an ideal.

If $\mathfrak j$ is an ideal, its orthogonal complement is
also an ideal by invariance of the inner product. It is nonzero
since $J$ is proper and $K$ is connected. Moreover,
\[
 [\mathfrak j,\mathfrak j^\perp]
 \subset \mathfrak j\cap\mathfrak j^\perp=\{0\}.
\]
Thus $J$ acts trivially on $\mathfrak j^\perp$ by connectedness.
Take any line $E\subset\mathfrak j^\perp$. It cannot be
$K$-invariant, since the semisimple Lie algebra $\mathfrak k$
has no one-dimensional ideals. This also covers $J=\{e\}$.

Finally, for every $h\in J$,
\[
 \|\rho_0(g)v_J-\rho_0(z)v_J\|
 =\|\rho_0(g)v_J-\rho_0(zh)v_J\|
 \le C\operatorname{dist}(g,zh),
\]
by smoothness of $\rho_0$, compactness of $K$ and $\|v_J\|=1$.
Taking the infimum over $h$ proves~\eqref{eq:subgroup-test}.
\end{proof}

The set $\mathcal D$ is compact, $K$-invariant and disjoint
from $V^K$. Thus Proposition~\ref{prop:local-lower} applies
with the same constants to every $v_J$ and all its translates.

\begin{corollary}
\label{cor:rect-cosets}
Under the ergodicity hypothesis of Theorem~\ref{thm:main},
there are $c_1,A,r_0>0$ such that on every full product of
radius $0<r<r_0$,
\[
 \sup_r\operatorname{dist}\big(L_x(a,c),zJ\big)\ge c_1r^A
\]
for every proper closed connected subgroup $J<K$ and every
$z\in K$, uniformly in the pivot and the initial frame.
\end{corollary}

\begin{proof}
Let $\varepsilon$ denote the supremum on the left.
By~\eqref{eq:subgroup-test}, all the vectors
$\rho_0(L_x(a,c))v_J$ lie within $C\varepsilon$ of
$\rho_0(z)v_J$. One of these vectors is $v_J$ itself, since
$L_x(x,x)=e$. Hence Proposition~\ref{prop:local-lower} gives
\[
 c_0r^A
 \le \sup_r\|\rho_0(L_x(a,c))v_J-v_J\|
 \le 2C\varepsilon .
\]
This proves the assertion with $c_1=c_0/(2C)$.
\end{proof}

\section{The return model and its conditional probabilities}\label{sec:coding}

We shall sum over orbit segments with the same terminal future.
Each term involves three quantities: the conditional probability
of the segment, its length, and the rotation of a normal frame.
We put these data on a single one-sided shift and prove
distortion bounds independent of the length of the segment.

For the frame flow we write $\mathcal P=F^+M$ over $Y=SM$.
In a local section $s$ a frame has the form $s(x)g$. Since
parallel transport commutes with the right action, a return
acts on $g$ by multiplication on the \emph{left}. For
Theorem~\ref{thm:contact} we use the given base flow
$\varphi_t$ on $Y$ and take $G=\{1\}$, $\mathcal P=Y$,
$\Phi_t=\varphi_t$ and $\mu_V=m_V$.

\subsection{Coding the equilibrium state and its Haar lift}

The geodesic flow is Anosov and transitive by negative curvature
and ergodicity of Liouville measure \cite{Anosov}. In
Theorem~\ref{thm:contact} both properties hold by hypothesis.

Choose a finite Markov family with each rectangle compactly
contained in a smooth transverse disk, itself contained in a
trivializing neighborhood and a local product box. We keep the
disk labels even when the disks overlap. By Bowen's coding theorem
\cite{Bowen,BowenRuelle}, we have a transitive one-step two-sided
shift of finite type $(\widehat\Sigma,T)$, a H\"older map
$\iota:\widehat\Sigma\to Y$ with $\iota(x)$ in the disk labeled
by $x_0$, and a positive H\"older roof $r^{\rm old}$ such that
\[
 \varphi_{r^{\rm old}(x)}\iota(x)=\iota(Tx).
\]
The suspension map $\Pi[x,s]=\varphi_s\iota(x)$ is a continuous
finite-to-one semiconjugacy onto $Y$. The identity above holds
for every code, including names of boundary points. We use the
time assigned to the code. At a boundary point we need no
identification of this time with the first return of the point
to the union of the rectangles.

We record two properties of this coding that will be used below.
First, some point of $Y$ has a unique suspension name. Indeed,
by \cite[proof of Theorem~3.3, p.~188]{BowenRuelle}, the coding
is injective outside the flow translates of two proper closed
sets in the suspension, one forward invariant and the other
backward invariant, both saturated by fibers of $\Pi$.
By irreducibility, there is a sequence containing every
admissible word arbitrarily far in both directions. Both orbit
tails of the corresponding suspension point are dense, so its
orbit misses these sets. Fiber saturation gives the assertion.

Second, splicing the past and future at a common symbol gives
the local product in the section, even on closed cylinders.
To see this, recode by overlapping windows $[-b,b]$ for a fixed
large $b$. Two codes $x,y$ with the same new future agree at
all original indices $i\ge-b$. Thus, for some $\kappa<1$,
\[
 d_Y(\iota(T^jx),\iota(T^jy))
 +|r^{\rm old}(T^jx)-r^{\rm old}(T^jy)|
 \le C\kappa^{b+j},\qquad j\ge0.
\]
Writing $R_j=\sum_{i=0}^{j-1}r^{\rm old}\circ T^i$, we obtain
\[
 \Delta=\lim_{j\to\infty}(R_j(x)-R_j(y))
       =O(\kappa^b).
\]
The tail of this series and boundedness of the roof give
\[
 d_Y(\varphi_{t+\Delta}\iota(x),\varphi_t\iota(y))
 \le C\kappa^{b+j},
 \qquad R_j(y)\le t\le R_{j+1}(y).
\]
For large $b$, the local stable manifold characterization
\cite{HPS} puts the two section points on a common projected
stable plaque. Reversing time gives the corresponding assertion
for a common past through zero. The splicing rule now follows
from uniqueness of local product. Throughout, we use the hitting
time specified by the itinerary, avoiding any continuity
assumption on first returns at rectangle boundaries.

If the shift has period $d>1$, induce on one cyclic class and
code by successive words of length $d$. The resulting shift is
mixing and the roof is the sum of the $d$ successive roofs.
Since every symbolic orbit visits the chosen class exactly once
in each $d$ consecutive steps, the induced suspension is
conjugate to the original one over $Y$, using half-open roof
intervals for representatives. We retain the same notation.
In particular, no mixing assumption on the flow is needed.

Fix a real H\"older potential $V$ on $Y$ and set
\[
 \widehat\varphi(x)
 =\int_0^{r^{\rm old}(x)}
       \big(V(\varphi_s\iota(x))-P_{\rm flow}(V)\big)\,ds.
\]
We claim that $\widehat\varphi$ has pressure zero and that its
Gibbs probability $\widehat\nu$ suspends to $m_V$ under $\Pi$.

Indeed, every flow-invariant probability on $Y$ admits an
invariant lift, by lifting finitely supported approximations,
passing to a weak limit and averaging under the suspension flow.
Since $\Pi$ has finite fibers, it preserves measure-theoretic
entropy by the relative variational principle
\cite[Theorem~2.1]{LW}. Thus, for every $T$-invariant probability
$\eta$, its normalized suspension $\eta^r$ and
$m=\Pi_*\eta^r$, Abramov's formula \cite{Abramov} gives
\[
 h_\eta(T)+\int\widehat\varphi\,d\eta
 =\left(\int r^{\rm old}\,d\eta\right)
 \left(h_m(\varphi_1)+\int V\,dm-P_{\rm flow}(V)\right).
\]
The right-hand side is nonpositive and vanishes for a lift of
$m_V$, since every invariant suspension probability arises in
this way. The claim follows from uniqueness of the equilibrium
states \cite{BowenBook,BowenRuelle}. In particular, $m_V$ has
full support because $\widehat\nu$ does and $\Pi$ is onto.

For the geodesic flow, Liouville measure corresponds to the
geometric potential
\[
 V_L(x)=-\left.\frac{d}{dt}\right|_{t=0}
       \log\big|\det(D\varphi_t|_{E^u(x)})\big|,
\]
with determinants computed using a smooth Riemannian metric
\cite{BowenRuelle}. This potential is H\"older since the
infinitesimal volume expansion depends smoothly on the point
and the plane, and $E^u$ is H\"older.

Finally, choose smooth local sections $s_i$ of $\mathcal P$
over neighborhoods of the rectangles and define
$H^{\rm old}:\widehat\Sigma\to G$ by
\[
 \Phi_{r^{\rm old}(x)}s_{x_0}(\iota(x))
 =s_{(Tx)_0}(\iota(Tx))H^{\rm old}(x).
\]
This cocycle is H\"older by smoothness and boundedness of the
return times. The suspension of the skew return
\[
 (x,g)\longmapsto(Tx,H^{\rm old}(x)g)
\]
maps to $\mathcal P$ by
\[
 [x,g,s]\longmapsto\Phi_s\big(s_{x_0}(\iota(x))g\big).
\]
Since this map carries Haar probability on each symbolic fiber
to Haar probability on the corresponding physical fiber, the
normalized suspension of $d\widehat\nu\,dg$ projects to $\mu_V$.
No ergodicity of the skew return is required.

\subsection{Making the time and rotation depend only on the future}

We make a simultaneous change of coordinates so that both the
roof and the rotation depend only on the future
$x^+=(x_0,x_1,\ldots)\in\Sigma$. We give the argument to fix
the order of the noncommuting factors.

Equip $\mathbb R\times G$ with a product bi-invariant metric
and write
\[
 K=(r^{\rm old},H^{\rm old}),\qquad
 K_j(x)=K(T^{j-1}x)\cdots K(x).
\]
For $x^+=y^+$ define
\[
 D(x,y)=\lim_{j\to\infty}K_j(y)^{-1}K_j(x).
\]
By bi-invariance and H\"older continuity, successive
approximants differ by at most
\[
 d(K(T^jx),K(T^jy))\le C\theta_0^j
\]
for some $0<\theta_0<1$. Hence the limit exists with a uniform
geometric tail bound. The finite-product identities give
\[
 D(x,z)=D(y,z)D(x,y),\qquad
 D(Tx,Ty)=K(y)D(x,y)K(x)^{-1}
\]
whenever the indicated codes have a common future.

For each zeroth symbol fix an admissible past, and let $x^*$
be the completion of $x^+$ with this past. Set
\[
 d(x)=D(x,x^*)=(u(x),a(x)).
\]
This map is H\"older. Indeed, if $x,y$ agree on $|i|<n$,
truncating both limits at $j=\lfloor n/2\rfloor$ bounds their
distance by
\[
 C\left(\theta_0^j+
       \sum_{k=0}^{j-1}\theta_0^{n-k}\right)
 \le C'\theta_0^{n/2}.
\]
Here the first term controls the tails and the second follows
from bi-invariance.

If $x^+=y^+$, then $x^*=y^*$ and hence
$D(x,y)=d(y)^{-1}d(x)$. The second identity for $D$ therefore
shows that
\[
 K'(x)=d(Tx)K(x)d(x)^{-1}
\]
depends only on the future. Its components are
\[
 r'=r^{\rm old}+u\circ T-u,\qquad
 H(x)=a(Tx)H^{\rm old}(x)a(x)^{-1}.
\]
Both are H\"older on $\Sigma$, as is seen by evaluating them
on the fixed completions $x^*$.

It remains to make the roof positive. Choose $N$ so large that
$N\inf r^{\rm old}>2\|u\|_\infty$ and put
\[
 r=\frac1N\sum_{j=0}^{N-1}r'\circ T^j,\qquad
 v=\frac1N\sum_{j=0}^{N-2}(N-1-j)r'\circ T^j.
\]
Then
\[
 r=r'+v\circ T-v
 \ge\inf r^{\rm old}-\frac{2\|u\|_\infty}{N}>0.
\]
Since $v$ depends only on the future, replacing $u$ by $u+v$
preserves the preceding construction and gives
\[
 r=r^{\rm old}+u\circ T-u.
\]
We continue to write $d=(u,a)$ for the resulting gauge.

The corresponding conjugacy of suspensions is
\[
 [x,g,s]_{\rm old}\longmapsto
 [x,a(x)g,s-u(x)]_{\rm new}.
\]
The cohomology identities ensure that this map respects the
roof identifications. It preserves the normalized suspension
measures by translation invariance in height, left invariance
of Haar measure and equality of the mean roofs.

In the new coordinates, the pullback of a physical observable
$F$ is
\begin{equation}\label{eq:coding-pullback}
 (x,g,s)\longmapsto
 F\big(\Phi_{s+u(x)}(s_{x_0}(\iota(x))a(x)^{-1}g)\big).
\end{equation}
On bounded height intervals the argument of $F$ is uniformly
H\"older in $x$. Moreover, since the frame flow commutes with
the right action, flow derivatives and derivatives generated
by $g\mapsto g\exp(tZ)$, $Z\in\operatorname{Lie}(G)$, act
directly on $F$. Thus any fixed finite collection of these
derivatives satisfies the same symbolic H\"older estimate,
with a bound controlled by a finite smooth norm of $F$.
No differentiation of the symbolic gauge is needed.

\subsection{Past probabilities and bounded distortion}

We now describe the conditional distribution of the past given
the future. The key observation is that the dependence of these
probabilities on the future is controlled uniformly in the length
of the past.

Apply the additive construction of the preceding subsection to
$\widehat\varphi$, omitting the positivity adjustment, and denote
the resulting future potential by $\varphi$. Since $\varphi$ has
pressure zero, the Ruelle--Perron--Frobenius theorem
\cite{BowenBook} gives a positive H\"older function $h$ satisfying
\[
 \mathcal L_\varphi h(x)
 :=\sum_{Ty=x}e^{\varphi(y)}h(y)=h(x).
\]
Define
\[
 p(y)=\frac{e^{\varphi(y)}h(y)}{h(Ty)},
 \qquad
 Pf(x)=\sum_{Ty=x}p(y)f(y).
\]
Then $P\one=\one$ and $P^*\nu=\nu$, where $\nu$ is the future
marginal of $\widehat\nu$ and $\widehat\nu$ is its natural
extension. Thus $p(y)$ is the conditional probability of choosing
the predecessor $y$ given the future $Ty$. By compactness,
$\inf p>0$.

Choose $\theta<1$ sufficiently close to one that $r,H,\log p$
and the coding and gauge maps are Lipschitz for the symbolic
metrics
\[
 d_\theta(x,y)=\theta^{n(x,y)},
\]
where $n(x,y)$ is the common-prefix length on $\Sigma$ and
$\min\{|j|:x_j\ne y_j\}$ on $\widehat\Sigma$, with
$d_\theta(x,x)=0$. Write $[\cdot]_\theta$ for the corresponding
Lipschitz seminorm and
$\|\cdot\|_{\rm Lip}=\|\cdot\|_\infty+[\cdot]_\theta$.

\subsubsection{Bounded distortion}
For $j\ge0$ write
\[
 r_j=\sum_{i=0}^{j-1}r\circ T^i,\qquad
 p_j=\prod_{i=0}^{j-1}p\circ T^i,\qquad
 H_j(y)=H(T^{j-1}y)\cdots H(y),
\]
with $r_0=0$ and $p_0=H_0=1$. For an admissible word $w$ of
length $m$, let
\[
 D_w=\{x:wx\in\Sigma\},\qquad
 p_w(x)=
 \begin{cases}
 p_m(wx),&x\in D_w,\\
 0,&x\notin D_w.
 \end{cases}
\]
Thus $p_w(x)$ is the conditional probability of the past word
$w$ given the future $x$.

For $x,x'\in D_w$ and $0\le i<m$, we have
\[
 d_\theta(T^i(wx),T^i(wx'))
 =\theta^{m-i}d_\theta(x,x').
\]
Summing this geometric bound and using bi-invariance of the
metric on $G$ gives
\begin{equation}\label{eq:distortion}
 \begin{aligned}
 &|\log p_w(x)-\log p_w(x')|
   +|r_m(wx)-r_m(wx')|\\
 &\qquad
   +d_G(H_m(wx),H_m(wx'))
 \le C d_\theta(x,x').
 \end{aligned}
\end{equation}
The essential point is that $C$ is independent of $m$ and $w$.

In particular,
\[
 c\le\frac{p_w(x)}{\|p_w\|_\infty}\le1
 \quad(x\in D_w),\qquad
 \left\|\frac{p_w}{\|p_w\|_\infty}\right\|_{\rm Lip}\le C.
\]
The Lipschitz bound holds also across the boundary of $D_w$,
since $D_w$ is a union of one-symbol cylinders. As every such
cylinder has positive measure,
\[
 \int p_w\,d\nu\asymp\|p_w\|_\infty.
\]
Similarly, for every fixed finite-dimensional unitary
representation $\sigma$, the functions
\[
 x\longmapsto
 \frac{p_w(x)}{\|p_w\|_\infty}\sigma(H_m(wx)),
\]
extended by zero outside $D_w$, have Lipschitz norms bounded
independently of $m$ and $w$, with a bound that may depend on
$\sigma$.

\subsubsection{Conditioning on the future}
We next show that averaging over the past preserves Lipschitz
regularity. This allows us to pass from two-sided observables
to the one-sided transfer operators without losing regularity.

\begin{lemma}\label{lem:past}
Let $U:\widehat\Sigma\to\mathcal H$ be Lipschitz, where
$\mathcal H$ is a finite-dimensional Hilbert space. Its
conditional expectation $U^+$ given the future has a Lipschitz
version satisfying
\[
 \|U^+\|_{\rm Lip}\le C\|U\|_{\rm Lip}.
\]
The constant is independent of $\mathcal H$.
\end{lemma}

\begin{proof}
For each future $x$, assign probability $p_w(x)$ to the past
cylinder specified by $w$ at positions $-m,\ldots,-1$.
These assignments are consistent since $P\one=\one$, and hence
define a probability $\kappa_x$ on pasts. They give the
conditional probabilities of $\widehat\nu$: for every bounded
future test $A$, stationarity and the identity
$P^m(f(A\circ T^m))=A P^mf$ give
\[
 \int_{\widehat\Sigma}
 \one_{\{y_{-m}\ldots y_{-1}=w\}}A(y^+)\,d\widehat\nu(y)
 =\int_\Sigma p_w(x)A(x)\,d\nu(x).
\]

Suppose $x_0=x'_0$, so that the admissible pasts coincide.
By \eqref{eq:distortion},
\[
 \kappa_x(E)\le
 e^{Cd_\theta(x,x')}\kappa_{x'}(E)
\]
for every past cylinder $E$, and hence for every Borel set
by finite additivity and the monotone class theorem.
Interchanging $x$ and $x'$ yields
\[
 \|\kappa_x-\kappa_{x'}\|_{\rm TV}
 :=\sup_E|\kappa_x(E)-\kappa_{x'}(E)|
 \le C'd_\theta(x,x').
\]

Now write
\[
 U^+(x)=\int U(\xi,x)\,d\kappa_x(\xi),
\]
where $\xi$ denotes the past. Comparing the integrands and
then the measures gives
\[
 \begin{aligned}
 \|U^+(x)-U^+(x')\|
 &\le [U]_\theta d_\theta(x,x')
   +2\|U\|_\infty\|\kappa_x-\kappa_{x'}\|_{\rm TV}\\
 &\le C\|U\|_{\rm Lip}d_\theta(x,x').
 \end{aligned}
\]
If $x_0\ne x'_0$, the same conclusion follows from
$d_\theta(x,x')=1$. Since $\|U^+\|_\infty\le\|U\|_\infty$,
the proof is complete.
\end{proof}

The analogous conditional probabilities of the future given
the past through the current symbol are obtained by reversing
time. Indeed, coordinate reversal conjugates $T^{-1}$ to the
reversed shift, and entropy is unchanged by inversion. The
reversed measure is therefore the equilibrium state of the
reversed potential. Applying the same normalization gives
continuous conditional probabilities in both directions,
with cylinder probabilities given by finite products of the
corresponding normalized weights.

\subsubsection{Two modifications of the original coding}
A centered higher block presentation records a fixed window
at each return, with overlap enforced. This is a conjugacy
of two-sided shifts and preserves the Gibbs estimates, since
the additional symbols at the ends of a cylinder contribute
only a bounded amount to the potential sum. It may, however,
change the future filtration.

Grouping $m$ consecutive returns into one step gives a mixing
shift on nonoverlapping $m$-blocks. Its potential is the sum
of $\widehat\varphi$ over the $m$ returns, and $\widehat\nu$
remains its Gibbs probability with pressure zero, since a
cylinder of $j$ blocks is a cylinder of $jm$ original symbols.
Although grouping may introduce multiple suspension names,
the normalized suspension still projects to $\mu_V$. Indeed,
the mean roof is multiplied by $m$, while splitting the
grouped roof into its $m$ parts and using invariance of
$d\widehat\nu\,dg$ multiplies the integral of every physical
test by the same factor.

Both operations preserve the splicing rule at the central
hit in the original smooth sections. We perform the one-sided
normalization on the resulting fixed alphabet, using its own
gauge and conditional probabilities.

\subsection{Uniformity in the potential}\label{sec:uniform-weights}

The coding, roof and rotations are independent of $V$. We show
that the preceding probability estimates are uniform over
$V\in\mathcal V_{\beta,A}$ and that the conditional laws vary
weakly continuously with the potential. The main point is the
compactness of the family of normalized weights in a common
Lipschitz norm.

\subsubsection{Compactness of the potentials}
Adding a constant to $V$ changes neither its equilibrium state
nor the normalized potential
\[
 W=V-P_{\rm flow}(V).
\]
We may therefore assume $V(y_*)=0$ at a fixed $y_*\in Y$.
Then
\[
 \|V\|_\infty\le A\operatorname{diam}(Y)^\beta.
\]
The resulting family is compact in $C^{\beta'}$ for every
$0<\beta'<\beta$, by Arzel\`a--Ascoli and interpolation.
Since pressure is Lipschitz in the supremum norm, the same
holds for the normalized potentials. Moreover,
\[
 \|W\|_\infty
 \le h_{\rm top}(\varphi_1)+A\operatorname{diam}(Y)^\beta,
\]
by the variational principle and
$P_{\rm flow}(0)=h_{\rm top}(\varphi_1)$. The latter identity
follows by averaging time-one invariant probabilities over
one unit of flow time, which preserves entropy by affinity
and conjugacy.

\subsubsection{Compactness of the normalized weights}
Fix any of the finite presentations used below. Integration
up to the geometric roof gives two-sided potentials
$\widehat\varphi$ with uniformly exponentially decreasing
variations and continuous dependence on $V$ in the supremum
norm. The same holds for the future potentials $\varphi$,
by the uniform geometric tail bound in the additive cohomology
construction.

To pass from uniform convergence to convergence in a Lipschitz
norm, let $\operatorname{var}_j f$ denote the oscillation of
$f$ over pairs agreeing to depth $j$. If
$\operatorname{var}_j f\le C\theta_0^j$ throughout the family,
then for $\theta_0<\theta_1<1$,
\[
 \frac{\operatorname{var}_j(f-g)}{\theta_1^j}
 \le
 \min\left\{
 \frac{2\|f-g\|_\infty}{\theta_1^j},
 2C\left(\frac{\theta_0}{\theta_1}\right)^j
 \right\}.
\]
The second term controls large $j$, and the first controls
the remaining finitely many depths. Thus the future potentials
form a compact family in the Lipschitz norm for $d_{\theta_1}$.

We recall why $1$ is a simple isolated eigenvalue on this
same Lipschitz space. Fix $\varphi$ for the moment. For futures
$x,x'$ with the same first symbol, pair the terms of
$\mathcal L_\varphi^j h=h$ with the same inverse word. The
ratio of their exponential weights is at most
$\exp(Cd_{\theta_1}(x,x'))$ by summing the variations of
$\varphi$. The ratio of the corresponding values of $h$ tends
uniformly to one as $j\to\infty$, by positivity and uniform
continuity. Comparing the sums in both directions gives
$[\log h]_{\theta_1}<\infty$.

Thus multiplication by $h$ conjugates the normalized
operator $P$ to $\mathcal L_\varphi$ on this space. Pairing
inverse words again and using $P\one=\one$, we get
\[
 \|P^j f\|_\infty\le\|f\|_\infty,\qquad
 [P^j f]_{\theta_1}\le C\|f\|_\infty+\theta_1^j[f]_{\theta_1}.
\]
Let $E_j f$ take on each $j$-cylinder the value of $f$ at
a fixed representative. Then $[E_j f]_{\theta_1}\le[f]_{\theta_1}$
and $\|f-E_jf\|_\infty\le\theta_1^j[f]_{\theta_1}$.
It follows that $P^j$ differs from the finite-rank operator
$P^j E_j$ by $O(\theta_1^j)$ in operator norm. In particular,
the essential spectral radius is at most $\theta_1$.

If $Pf=\zeta f$ with $|\zeta|=1$ and $f\ne0$, a maximum of
$|f|$ propagates to all preimages, which are dense. Equality
in the triangle inequality now gives $f(y)=\zeta f(Ty)$ for
every $y$. Since the shift is mixing, the periods have greatest
common divisor one, so $\zeta=1$ and $f$ is constant.
Power boundedness excludes nontrivial Jordan blocks.

The same spectral gap argument works on $\Lip_\theta$
for every $\theta_1<\theta<1$. Indeed, $d_{\theta_1}\le d_\theta$,
so $\log p$ is Lipschitz for $d_\theta$. Pairing inverse words
as above and using $[f-E_jf]_\theta\le 2[f]_\theta$ gives
\[
 \|P^j(I-E_j)f\|_{\Lip_\theta}
 \le (C+3)\theta^j[f]_\theta .
\]
Thus the essential spectral radius is at most $\theta$, and the
argument for eigenvalues on the unit circle is unchanged.

We can now vary $\varphi$. The Ruelle operators depend
continuously on $\varphi$ in operator norm. Locally the
spectral projection at $1$ is
\[
 \mathcal P_\varphi=\frac{1}{2\pi i}\int_\Gamma
       (zI-\mathcal L_\varphi)^{-1}\,dz ,
\]
where the same small circle $\Gamma$ isolates $1$ for all
nearby potentials of pressure zero. The projection of $\one$ is a positive
multiple of $h$, since the dual eigenmeasure is positive.
Normalizing at a fixed future gives continuous dependence
of $h$ in the Lipschitz norm.

It follows that
\[
 p(y)=\frac{e^{\varphi(y)}h(y)}{h(Ty)}
\]
ranges over a compact family of strictly positive Lipschitz
functions. The same argument applies to the reversed shift.
We choose the common symbolic parameter $\theta$ so that
$\theta_1<\theta<1$ and all coding data are Lipschitz already
for $d_{\theta_1}$.

\subsubsection{Uniform Gibbs estimates}
Compactness gives constants $c,C>0$ such that
\[
 \inf p\ge c,\qquad [\log p]_\theta\le C
\]
in both time directions. In particular, all the distortion
bounds of the preceding subsection are uniform in $V$.

Since the transition matrix is primitive, some fixed power
of $P$ applied to any one-symbol indicator is uniformly
bounded below. Integrating against $\nu$ gives a common
positive lower bound for the measure of every symbol.
Consequently, \eqref{eq:distortion} gives
\[
 \nu[w]=\int p_w\,d\nu\asymp p_w(x),
 \qquad x\in D_w.
\]
For every $y\in\widehat\Sigma$ and $w=y_0\ldots y_{n-1}$,
we therefore have
\[
 \widehat\nu[w]=\nu[w]\asymp p_n(y^+)
 \asymp
 \exp\left(\sum_{i=0}^{n-1}\widehat\varphi(T^iy)\right).
\]
The last comparison follows because
$\log p(y^+)-\widehat\varphi(y)$ is a coboundary with a
uniformly bounded transfer function, by the additive
cohomology construction and compactness of the normalized
eigenfunctions.

In particular, if $uv$ is admissible, choosing $x\in D_{uv}$
gives the uniform quasi-Bernoulli estimate
\[
 \nu[uv]\asymp p_{uv}(x)
 =p_u(vx)p_v(x)\asymp\nu[u]\nu[v].
\]
All comparison constants are independent of the potential
and the word lengths.

\subsubsection{Continuity of conditional probabilities}
For a complete future $x$, suppose we also prescribe the word
$w$ immediately preceding it. For every admissible $uwx$, the
conditional probability that $u$ precedes $w$ is
\[
 \frac{p_{uw}(x)}{p_w(x)}=p_u(wx).
\]
Thus the remaining past has law $\kappa_{wx}$.

If we know only a nonempty prefix $a$ of $x$ and the word
$w$, we must average this law over completions of $a$, taking
account of $w$. Indeed, for $wa$ admissible,
\[
 \frac{\nu[uwa]}{\nu[wa]}
 =\frac{\int_{[a]}p_{uw}(x)\,d\nu(x)}
        {\int_{[a]}p_w(x)\,d\nu(x)}
 =\int_{[a]}p_u(wx)\,
     \frac{p_w(x)\,d\nu(x)}{\int_{[a]}p_w\,d\nu}.
\]
Let $u$ have length $j$. If $uwx$ is admissible,
then $p_u(wx)\ge c^j$. If $uwa$ is admissible, the same bound
holds for every completion of $a$ and hence for the average.
Indeed, even when $w$ is empty, the observation specifies the
symbol immediately following $u$.

Now let $V_k\to V$ uniformly in the normalized family and
use a superscript $(k)$ for the objects associated to $V_k$.
For each fixed word $u$, the finite product formula gives
\[
 \sup_{x\in\Sigma}|p_u^{(k)}(x)-p_u(x)|
 \le |u|\,\|p^{(k)}-p\|_\infty\longrightarrow0 .
\]
Here $x$ is a \emph{complete} future. The functions $p_u$
are continuous, with value zero at inadmissible joins.
Since cylinder functions are uniformly dense in the continuous
functions on the space of pasts, $\kappa^{(k)}_{x_k}$ converges
weakly to $\kappa_x$ whenever $x_k\to x$.

For finite observations the averaging measure also varies.
Write $v$ for the entire observed block, including $w$ if
prescribed, and put
\[
 q_u(v)=\frac{\nu[uv]}{\nu[v]}
       =\frac{1}{\nu[v]}\int_{[v]}p_u\,d\nu .
\]
For fixed $u$, convergence of $q_u^{(k)}(v)$ to $q_u(v)$
is uniform over all nonempty admissible $v$. Indeed,
$\nu^{(k)}\Rightarrow\nu$: since $P^{(k)}f\to Pf$ uniformly
for each continuous $f$, every weak limit is stationary
for $P$, whose stationary probability is unique. For $|v|<L$
there are only finitely many ratios, and each converges
because cylinders are clopen and the denominators are positive.
For $|v|\ge L\ge1$ choose $x_v\in[v]$. By
\eqref{eq:distortion}, $|q_u(v)-p_u(x_v)|\le C\theta^L$,
and the same bound holds for every $k$. Hence
\[
 \sup_{|v|\ge L}|q_u^{(k)}(v)-q_u(v)|
 \le 2C\theta^L+\|p_u^{(k)}-p_u\|_\infty .
\]
Letting $k\to\infty$ and then $L\to\infty$ proves the claim.

All these statements hold also in reverse time.
Section~\ref{sec:empirical-jets} uses only convergence on
each fixed cylinder, uniform in the complete conditioning
ray. The comparison by bounded densities in
Lemma~\ref{lem:past} concerns different rays for a single
potential; we need no such comparison across potentials.

Finally, all geometric choices, including the number of
returns per block and the centered refinement, are independent
of $V$; see Sections~\ref{sec:shapes} and~\ref{sec:combine}.
The uniform estimates above are applied on the resulting
fixed alphabet. No uniformity over successive refinements
is needed.

\section{A graded estimate for functions of lifted plaques}
\label{sec:dec17-profile}
Fixing more symbols on either side of an orbit segment restricts the
possible pairs of plaques at its center.  A function on those pairs
may become very small under restriction.  We need to control its
oscillation relative to its \emph{new} size.  Our starting point is
Proposition~\ref{prop:profile-ly}: in a suitable norm $N$, one step
of restriction costs at most
\[
                  \vartheta N(f)+C\sup|f|,
\]
where $\vartheta$ can be made arbitrarily small without lengthening
the step.  The supremum here is taken only over pairs of plaques
that occur in the coding.

We differentiate functions on a space of \emph{graphs},
so that the transverse regularity of the actual family of plaques
does not enter.  As composition of graphs costs derivatives, we
test higher variations on smoother directions.  We then pass to a
quotient to remove the dependence on the extension of a function
off the actual family.

\subsection{Sections, normalized lifts, and graph disks}

Individual plaques are smooth, but their dependence on the base
point need not be differentiable. We therefore vary the graph
itself in a larger space of graphs containing the plaques of
the flow. We call these latter plaques \emph{physical plaques}.
The key observation is that expansion along an unstable plaque
becomes contraction when we express its image in the new
unstable coordinate.

\subsubsection{Local transitions}

Consider a smooth Anosov flow on a compact manifold and a smooth
equivariant lift to a principal bundle with compact structure
group $K$. Write $G=K$ or $K\times\mathbb R$ according as we
omit or retain elapsed time, and give $\mathfrak g$ an
$\operatorname{Ad}$-invariant Euclidean norm. For time alone
take $K=\{1\}$. In smooth transverse sections and local
trivializations a transition has the form
\begin{equation}\label{eq:dec17-transition}
 (z,g)\longmapsto(Fz,c(z)g),\qquad Fz=\varphi_{\tau(z)}z,
\end{equation}
where the real component of $c$, when present, is the signed
hitting time $\tau$.

Project the strong plaques and their lifts along the flow to
the sections. They have uniform bounds in every finite $C^j$ norm
on smaller disks and vary continuously in these norms. Indeed,
the stable manifold theorem \cite{HPS} gives this for the base,
and the holonomy construction in Section~\ref{sec:local-nonflat}
uses only contraction along plaques and a smooth isometric
extension. Projection uses the smooth flow-box time.
For the sign convention, if $z'=\varphi_\Delta w$ with $w$ on
the strong plaque of $z$, then
\[
 Fz'=\varphi_{\Delta+\tau(z')-\tau(z)}(\varphi_{\tau(z)}w).
\]
Thus the time adjustment transforms by the same rule as the
difference of the real coordinates in \eqref{eq:dec17-transition}.

Use the coding of Section~\ref{sec:coding}, with the original
two-sided hitting times and rotations. Take $m$ returns per
step. In coordinates $(u,s)$ adapted to the projected unstable
and stable spaces at corresponding points, the derivative of
the hit is block diagonal, being induced by the flow modulo
its flow direction. Choose $m$ so large that the stable block
and the inverse unstable block have norms below $1/100$.
We use orthonormal bases on each axis for a fixed smooth metric
and the maximum norm on their product. For reverse hits interchange
the axes. This choice of $m$ is independent of all derivative orders.

We explain why, after a centered refinement, a single smooth
hit realizes every code on a given edge. Write $T$ for the
shift before grouping and put
\[
 R_m(x)=\sum_{k=0}^{m-1}r^{\rm old}(T^kx).
\]
Keep the labels of the source and target disks in the data
\[
 \mathcal J_m(x)=
 \big(x_0,(T^m x)_0,\iota(x),R_m(x),\iota(T^m x)\big).
\]
This map is continuous on the compact two-sided shift. It is
important here to keep the time as well as the two endpoints.

Fix one such hit $(z_0,t_0,w_0)$ between disks $D_a,D_b$.
Use a flow box about $w_0$ with inverse coordinates
$(\pi_b,\theta_b)$, so that
$(\pi_b,\theta_b)(\varphi_s w)=(w,s)$ for $w$ in a neighborhood
of $w_0$ in $D_b$ and $|s|<\eta$. For $z$ near $z_0$ in $D_a$
put
\[
 F(z)=\pi_b(\varphi_{t_0}z),\qquad
 \tau(z)=t_0-\theta_b(\varphi_{t_0}z).
\]
If $w=\varphi_t z$ lies in that neighborhood and
$|t-t_0|<\eta$, then $\varphi_{t_0}z=\varphi_{t_0-t}w$.
Uniqueness of the flow-box coordinates gives
$F(z)=w$ and $\tau(z)=t$. The derivative of $F$ at $z_0$ is
invertible by transversality of both disks. Shrinking the
neighborhoods, we obtain a diffeomorphism $F:U\to V$ and use
its inverse for the reverse hit. The lifted multiplier $c$
in \eqref{eq:dec17-transition} is smooth on $U$ by the same
formula for $\tau$ and smoothness of the lifted flow.

Cover the image of $\mathcal J_m$ by finitely many smaller
neighborhoods of this kind, keeping the two disk labels fixed
in each. Take the endpoint neighborhoods compactly inside
$U$ and $V$ and the time interval inside
$(t_0-\eta,t_0+\eta)$. Pull this cover back to the shift.
Cylinders specifying blocks $-R,\ldots,R$ of $m$ returns
have diameters tending uniformly to zero as $R$ increases.
By the Lebesgue number lemma, each such cylinder, for $R$
large enough, is contained in one member of the pulled-back
cover. For each edge $e$ of the resulting presentation fix
one such member containing its cylinder $[e]$. Thus
\[
 F_e(\iota(x))=\iota(T^m x),\qquad
 \tau_e(\iota(x))=R_m(x) \qquad (x\in[e]).
\]
This argument applies to every component of the cylinder
image at once. The edge determines the choice, with no extra
symbol. Off the coded set the continued hit need not be a
first return.

The smaller neighborhoods leave a common margin $\rho>0$ in
the branch domains and the extended charts at both ends of a
hit. On slightly larger compact neighborhoods all derivatives
of each fixed order are uniformly bounded in both directions.
Center each symbol chart at a point of its image and adapt the
axes there. By uniform transversality we may take a common
first derivative bound $M$ that includes the coordinate
comparisons. Choose $\varepsilon_0$ and then $\delta$ so that
\[
 (1+M)\varepsilon_0\le 1/100,\qquad
 (1+M)(1+\varepsilon_0)\delta<\rho/2 .
\]
Now increase $R$ until each symbol image has diameter at most
$\varepsilon_0\delta$ in its chart, retaining the branch of the
parent edge. Every point of the source $\delta$-box is within
$(1+\varepsilon_0)\delta$ of a fixed coded source point on the
edge. Its image therefore lies in the extended target chart,
though it need not lie in the target $\delta$-box.

Writing $F=(P,Q)$, we obtain on $|u|,|s|\le\delta$
\[
 \max\{\|P_u^{-1}\|,\|Q_s\|,\|P_s\|,\|Q_u\|,
          \|P_u-P_u(0,0)\|\}\le 1/50,\qquad
 |F(0,0)|\le\delta/100.
\]
Here $P_u^{-1}$ denotes the inverse of the partial derivative.
For the first bound, compare the derivative with that at a
coded pair in axes adapted at that pair. The splitting is
uniformly continuous, and the hit has a uniform second
derivative bound in the extended charts. Comparing the two
centers with the same coded pair gives
$|F(0,0)|\le(1+M)\varepsilon_0\delta$. We do not rescale
coordinates. Thus we may decrease $\delta$ and refine again
without changing the branch bounds or the number of returns
per step.

\subsubsection{The normalized graph transform}

On the unstable ball $B=\{|u|\le\delta\}$ write a lifted graph
$h=(a,b)$ as
\[
 u\longmapsto (u,a(u),\exp b(u)),\qquad b(0)=0.
\]
Here $a$ takes values in the stable space and $b$ in
$\mathfrak g$, with the exponential interpreted as the identity
on the real factor. A lift is determined only up to constant
right translation. Setting its group coordinate at the center
equal to the identity removes this neutral freedom.

Put
\[
 \phi_h(u)=P(u,a(u)),\qquad v_h=\phi_h^{-1}|_B,\qquad
 k_h(u)=c(u,a(u))\exp b(u).
\]
Transport the graph, express it in the new coordinate
$w=\phi_h(u)$, and normalize again at $w=0$. This gives
\begin{equation}\label{eq:dec17-graph}
 Ah(w)=\big(Q(v_h(w),a(v_h(w))),
       \log(k_h(v_h(w))k_h(v_h(0))^{-1})\big).
\end{equation}
The constant right translation cancels. Only the relative
group element must be close to the identity.

For example, if $F(u,s)=(\Lambda u,\Lambda^{-1}s)$ with
$\Lambda>1$ and $c\equiv1_G$, then
\[
 Ah(w)=\big(\Lambda^{-1}a(w/\Lambda),b(w/\Lambda)\big).
\]
Even in the neutral coordinate, the derivative of order $j$
gains a factor $\Lambda^{-j}$. The next lemma retains this
gain in the highest derivatives of the nonlinear transform.

For $L\ge3$ let $\mathcal D$ be the closed convex set of
$C^L$ graphs satisfying
\begin{equation}\label{eq:dec17-disk}
 \begin{gathered}
 |a(0)|\le\delta/4,\quad \|Da\|_\infty\le1/10,\quad
 b(0)=0,\quad \|Db\|_\infty\le R_{1,b},\\
 \|D^ja\|_\infty\le R_{j,a},\quad
 \|D^jb\|_\infty\le R_{j,b}\qquad(2\le j\le L),\\
 \Lip(D^La)\le R_{L+1,a},\qquad
 \Lip(D^Lb)\le R_{L+1,b}.
 \end{gathered}
\end{equation}
These disks, one per symbol and direction, are compact in $C^L$
by Arzel\`a--Ascoli. We write $D$ for spatial differentiation
and $\partial$ for variation of the graph.

\begin{lemma}\label{lem:dec17-graphcalc}
The disks can be chosen to contain the normalized physical plaques
through their symbols, with each $A$ continuous from the source
disk to the target disk in $C^L$. There are $0<\sigma,\kappa<1$
independent of $L$ such that $\|Dv_h\|_\infty\le\sigma$ and,
in equivalent $C^k$ norms on variations $\xi=(\xi_a,\xi_b)$
with $\xi_b(0)=0$,
\begin{equation}\label{eq:dec17-DA}
 |\partial A(h)\xi|_k\le\kappa|\xi|_k,\qquad 1\le k\le L-1.
\end{equation}
For $p\ge1$, $k\ge0$ and $k+p\le L$,
\begin{equation}\label{eq:dec17-loss}
 \|\partial^p A(h)[\xi_1,\ldots,\xi_p]\|_{C^k}
 \le C_{k,p}\prod_{\nu=1}^p\|\xi_\nu\|_{C^{k+p-1}}.
\end{equation}
The derivatives are taken along segments of the disk and extend
as multilinear maps to the indicated test spaces.

For $1\le k\le L-2$, let $J_k\xi$ be the Taylor polynomial of
degree $k-1$ at zero. Then
\begin{align}
 |\partial A(h)(I-J_k)\xi|_k
 &\le(C_0\sigma^k+C_k\delta)|\xi|_k,
 \label{eq:dec17-tail}\\
 \|\partial A(h)J_k\xi\|_{C^{k+1}}
 &\le C_k|\xi|_k.
 \label{eq:dec17-head}
\end{align}
Here $C_0$ is independent of $L,k,\delta$. Once the orders and
weights are fixed, the other constants remain bounded as
$\delta$ decreases.
\end{lemma}

\begin{proof}
\emph{Step 1. Inverting the unstable coordinate.}
Put $E=P_u(0,0)$. Since $D\phi_h=P_u+P_sDa$ along the graph,
\[
 \|I-E^{-1}D\phi_h\|_\infty\le1/4,\qquad
 |\phi_h(0)|\le\delta/100+\delta/200<\delta/4.
\]
For $w\in B$, the map $u\mapsto u+E^{-1}(w-\phi_h(u))$
is therefore a contraction of $B$ into the concentric half ball.
Its fixed point $v(w)=v_h(w)$ satisfies
$\|Dv\|_\infty\le(4/3)\|E^{-1}\|\le\sigma:=1/8$.
Uniform contraction gives continuous dependence on $h$ in $C^0$;
successive differentiation of $\phi_h\circ v=I$ gives it in
$C^L$.

\smallskip
\noindent\emph{Step 2. Invariance of the disks.}
Since $|v|\le\delta/2$ and $|a(v)|\le3\delta/10$, the bounds
on $Q$ give
\[
 \|(Ah)_a\|_\infty\le\delta/100+(1/2+3/10)\delta/50<\delta/4,
 \qquad \|D(Ah)_a\|_\infty\le(1+1/10)\sigma/50.
\]
Near the identity the differential bounds for $\exp$ and $\log$
have product at most $2$. Whenever the arguments lie in these
neighborhoods, bi-invariance and the chain rule give
\[
 \|D(Ah)_b\|_\infty\le C+2\sigma\|Db\|_\infty.
\]
Choose $R_{1,b}$ to dominate the physical slopes and satisfy
$C+2\sigma R_{1,b}\le R_{1,b}$. The chart condition then holds
for small $\delta$: $\|b\|_\infty\le\delta R_{1,b}$ and
$\operatorname{diam} k_h(B)\le C(1+R_{1,b})\delta$.
This also gives continuity of \eqref{eq:dec17-graph} in $C^L$.

For spatial derivatives freeze $t=k_h(v(0))$ and write
\[
 H(u,s,e)=\log(c(u,s)\exp(e)t^{-1}),\qquad
 M_h=
 \begin{pmatrix}
 Q_s-D(Ah)_a P_s & 0\\
 H_s-D(Ah)_b P_s & H_e
 \end{pmatrix},
\]
with partial derivatives evaluated at $(v,a(v),b(v))$.
For $2\le j\le L$ the chain rule gives
\[
 D^j(Ah)=M_h[D^jh(v)](Dv)^{\otimes j}+\mathcal R_j,
\]
where $\mathcal R_j$ uses only derivatives of $h$ through order
$j-1$. Indeed, the term of $D^jv$ containing $D^ja$ is
\[
 -(D\phi_h(v))^{-1}P_s D^ja(v)(Dv)^{\otimes j},
\]
which gives the two corrections in the first column of $M_h$.

The upper right block vanishes because the base transition is
independent of the lift. The slope bound gives a norm at most
$1/8$ for the upper left block, and bi-invariance gives
$\|H_e\|\le2$. The lower left block uses only first derivatives.
Thus at order $j$ we may choose $R_{j,a}$ first and $R_{j,b}$
second: their respective coefficients are at most $\sigma^j/8$
and $2\sigma^j$, both less than one. Taking differences at order
$L$ gives the same argument with $\sigma^{L+1}$, since only
$D^Lh\circ v$ requires a new Lipschitz bound.

At each stage include the uniform bounds for physical plaques.
Their base graphs extend across $B$ with slope at most $1/10$ by
continuity of the splitting, and passage through a coded point
gives $|a(0)|\le(1+1/10)\varepsilon_0\delta$.

\smallskip
\noindent\emph{Step 3. Variations of the graph.}
Substitute $h+\sum_{\nu=1}^p t_\nu\xi_\nu$ with $C^L$ tests.
The inversion and chart bounds persist for small parameters.
The inverse takes values in the interior of $B$, so the ordinary
implicit function theorem in $(t_1,\ldots,t_p,w)$ applies up to
the target boundary. In particular,
\[
 \partial v_h[\xi]=-(D\phi_h(v))^{-1}P_s\,\xi_a(v).
\]
After $p$ parameter derivatives of $\phi_h(v)=w$, the term
containing $\partial^p v$ has coefficient $D\phi_h(v)$.
All other terms use lower variations of $v$, at most $p$ spatial
derivatives of $h$, and at most $p-1$ of any test, since one
derivative inserts that test. The same count applies to
\eqref{eq:dec17-graph}, including evaluation at zero.
Taking $k$ spatial derivatives now gives \eqref{eq:dec17-loss}
by induction.

For fixed tests these formulas are continuous in the background
graph in $C^{k+p}$. Thus, along $h_s=h_0+s(h_1-h_0)$, for a list
$\xi$ of $p-1$ tests,
\[
 \partial^{p-1}A(h_t)[\xi]-\partial^{p-1}A(h_0)[\xi]
 =\int_0^t\partial^p A(h_s)[h_1-h_0,\xi]\,ds
 \quad\text{in } C^k.
\]
Here $\partial^0 A=A$. Smooth approximation and
\eqref{eq:dec17-loss} extend the identity to $C^{k+p-1}$ tests.
This avoids assuming differentiability of composition on a
single $C^k$ space.

\smallskip
\noindent\emph{Step 4. Contraction.}
With $t=k_h(v(0))$ held fixed, the first variation is
$M_h(w)\xi(v(w))$ by the formula for $\partial v_h$.
To restore the normalization, put
\[
 q_{\tilde h}=\log\big((k_{\tilde h}\circ v_{\tilde h})t^{-1}\big),
 \qquad \Psi(x,y)=\log(\exp x\exp(-y)).
\]
For $\tilde h$ near $h$ we have
$(A\tilde h)_b(w)=\Psi(q_{\tilde h}(w),q_{\tilde h}(0))$.
Since $q_h(0)=0$ and $D_1\Psi(x,0)=I$, we obtain
\begin{equation}\label{eq:dec17-tri}
 \partial A(h)\xi(w)=M_h(w)\xi(v(w))+N_h(w)\xi(v(0)),
\end{equation}
where $N_h(w)y=(0,D_2\Psi(q_h(w),0)[M_h(0)y]_b)$.
Both matrices are uniformly bounded in $C^{L-1}$. In particular,
spatial differentiation of the second term never differentiates
$\xi$.

By triangularity, choose $\lambda>0$ small enough that
$\|M_h\|_*\le3$ for $|(d,e)|_*=\max\{|d|,\lambda|e|\}$.
Put $T_j(\xi)=\|D^j\xi\|_{\infty,*}$. By the first row of
\eqref{eq:dec17-tri}, $\|(\partial A(h)\xi)_a\|_\infty
\le\|\xi_a\|_\infty/8$. For $1\le j\le L-1$,
\[
 T_j(\partial A(h)\xi)
 \le 3\sigma^jT_j(\xi)+C_j\sum_{i=0}^{j-1}T_i(\xi).
\]
Choose $w_1,\ldots,w_{L-1}>0$ successively so that
$w_jC_j(1+\sum_{i=1}^{j-1}w_i^{-1})\le1/4$ and set
\[
 |\xi|_k=\max\left\{\|\xi_a\|_\infty,
                \max_{1\le j\le k}w_jT_j(\xi)\right\}.
\]
Since $\xi_b(0)=0$, we have
$\lambda\|\xi_b\|_\infty\le\delta T_1(\xi)$.
Taking $\delta\le w_1$ gives $T_0(\xi)\le|\xi|_k$, so these
norms are equivalent to the $C^k$ norms. As
$3\sigma+1/4<3/4$, this proves \eqref{eq:dec17-DA}
with $\kappa=3/4$.

\smallskip
\noindent\emph{Step 5. Taylor decomposition.}
For $\zeta=(I-J_k)\xi$, Taylor's formula gives
$T_i(\zeta)\le C_k\delta|\xi|_k$ for $i<k$, whereas
$D^k\zeta=D^k\xi$. Only the top derivative contributes without
a factor $\delta$; there the same weight $w_k$ occurs on both
sides. This gives \eqref{eq:dec17-tail} with $C_0=3$.
Since $\|J_k\xi\|_{C^{k+1}}\le C_k|\xi|_k$,
\eqref{eq:dec17-head} follows from \eqref{eq:dec17-loss}
with $p=1$ and output order $k+1$.
\end{proof}

The polynomial part is therefore controlled in a stronger norm.
On the remainder the contraction factor can be made arbitrarily
small by choosing $k$ large and then $\delta$ small, with $m$
fixed. The same estimates hold for a pair of disks with the
maximum norm, since each component of $\mathcal A=(A_1,A_2)$
depends on just one graph. Below $\mathcal D$ may denote either
a single disk or such a product.

\subsection{Graded jets and compactness}

The $p$th variation in \eqref{eq:dec17-loss} costs $p-1$
derivatives of each argument. We increase the regularity of the
tests by two derivatives per order, one to offset this loss
and one to obtain compactness.

Fix integers $r\ge2$ and $k_0\ge1$, and put $L=k_0+2r+1$.
For the spaces of graph variations write
\[
 X_j=C^{k_0+2j}\quad(0\le j\le r),\qquad
 Y_j=C^{k_0+2j+1}\quad(0\le j<r),
\]
using the weighted norms of Lemma~\ref{lem:dec17-graphcalc}.
The inclusions
$X_{j+1}\hookrightarrow Y_j\hookrightarrow X_j$
are compact by Arzel\`a--Ascoli and have norm at most one,
since the weights agree at the shared orders. For instance,
$\partial^2 A(h)$ sends two $X_2$ arguments into $Y_1$,
which embeds compactly in $X_1$.

Since $\mathcal D$ need not have interior in the test spaces,
we specify derivatives by integration along segments.

\begin{definition}
Let $V$ be a finite-dimensional Euclidean space. A \emph{graded
jet} $\mathbf F=(F_0,\ldots,F_{r-1})$ consists of a function
$F_0:\mathcal D\to V$ and bounded symmetric $j$-linear maps
$F_j(z):X_j^j\to V$ for $1\le j<r$, where $z\in\mathcal D$.
For fixed arguments, each component is continuous in $z$ for the
$C^L$ topology. For $0\le j\le r-2$, $x,y\in\mathcal D$
and $\xi=(\xi_1,\ldots,\xi_j)\in X_{j+1}^j$, we require
\begin{equation}\label{eq:dec17-ftc}
 F_j(y)[\xi]-F_j(x)[\xi]
 =\int_0^1 F_{j+1}(x+t(y-x))[y-x,\xi]\,dt.
\end{equation}
At order zero the tuple of arguments is empty.
\end{definition}

With $\|\cdot\|_X$ denoting the multilinear operator norm on
$X$ (the norm in $V$ at order zero), set
\begin{align*}
 S(\mathbf F)&=\max\left\{
 \max_{0\le j<r}\sup_z\|F_j(z)\|_{X_j},
 \sup_{x\ne y}
 \frac{\|F_{r-1}(y)-F_{r-1}(x)\|_{X_r}}{\|y-x\|_{X_r}}\right\},\\
 W(\mathbf F)&=\max_{0\le j<r}\sup_z\|F_j(z)\|_{Y_j}.
\end{align*}
We require the strong norm $S$ to be finite. Its last seminorm
measures both displacements and arguments in $X_r$. The weak
norm $W$ tests on smaller balls and omits this seminorm, so
$W\le S$. Smooth variations are dense in $X_j$ (restore
$\xi_b(0)=0$ after smoothing), so $W$ separates jets.
At order zero, \eqref{eq:dec17-ftc} gives
\begin{equation}\label{eq:dec17-lip}
 |F_0(y)-F_0(x)|\le S(\mathbf F)\|y-x\|_{X_1}.
\end{equation}

\begin{lemma}\label{lem:dec17-compact}
The space of jets is complete in $S$. Every $S$-bounded sequence
$(\mathbf F^n)$ has a subsequence converging in $W$ to a jet
$\mathbf F$ with $S(\mathbf F)\le\liminf_n S(\mathbf F^n)$.
\end{lemma}

\begin{proof}
Suppose an $S$-bounded sequence converges uniformly in $z$
for every fixed tuple of $X_j$ arguments at each order.
The limit $\mathbf F$ inherits continuity on fixed arguments
and satisfies \eqref{eq:dec17-ftc}. Passing to the limit before
taking suprema in both terms of $S$ gives
$S(\mathbf F)\le\liminf_n S(\mathbf F^n)$.
Every $S$-Cauchy sequence has such a limit. Applying the same
bound to differences proves completeness:
\[
 S(\mathbf F^n-\mathbf F)\le\liminf_{m\to\infty}
 S(\mathbf F^n-\mathbf F^m)\longrightarrow0.
\]

For compactness, pass first to a subsequence realizing the lower
limit and write $M=\sup_n S(\mathbf F^n)$. Let $K_j$ be the
compact closure in $X_j$ of the unit ball of $Y_j$. We apply
Arzel\`a--Ascoli to the functions
\[
 (z,\xi)\longmapsto F_j^n(z)[\xi]
 \quad\text{on }\mathcal D\times K_j^j.
\]
For smooth arguments, \eqref{eq:dec17-ftc} and, at order $r-1$,
the last seminorm in $S$ give
\[
 |(F_j^n(y)-F_j^n(x))[\xi]|
 \le M\|y-x\|_{X_{j+1}}
       \prod_{i=1}^j\|\xi_i\|_{X_{j+1}}.
\]
On bounded sets of $X_j$ the multilinear bounds give a common
Lipschitz bound in the arguments. Approximating by smooth tuples
therefore gives equicontinuity in $z$ for each fixed $X_j$ tuple,
and hence joint equicontinuity on the compact product.

Uniform boundedness and finite dimensionality of $V$ now give
a common subsequence converging uniformly on these products.
By scaling and density, the uniform multilinear bounds extend
convergence to each fixed $X_j$ tuple, uniformly in $z$.
The first paragraph gives the limiting jet and the bound on $S$.
Convergence on the products gives convergence in $W$.
\end{proof}

\subsection{Pullback of jets}

We now show that a single graph transform contracts the strong
norm by a factor $\kappa^r$ up to an error controlled by the weak
norm. The number of returns per step remains fixed as $r$ increases.

Let $\mathcal A:\mathcal D\to\mathcal D'$ be a graph transform
and $\mathbf F$ a jet on $\mathcal D'$. For test directions
$\xi=(\xi_1,\ldots,\xi_j)$ and
$\varnothing\ne B\subseteq\{1,\ldots,j\}$ put
\[
 U_B(z)=\partial^{|B|}\mathcal A(z)[\xi_i:i\in B].
\]
We define the pullback by the Fa\`a di Bruno formula:
\begin{equation}\label{eq:dec17-fdb}
 (\mathcal A^*\mathbf F)_j(z)[\xi]
 =\sum_{\pi}F_{|\pi|}(\mathcal A z)
               \big[(U_B(z))_{B\in\pi}\big],
 \qquad 0\le j<r,
\end{equation}
where $\pi$ runs over the partitions of $\{1,\ldots,j\}$.
The empty partition gives
$(\mathcal A^*\mathbf F)_0=F_0\circ\mathcal A$.

\begin{lemma}[Lasota--Yorke inequality on graded jets]\label{lem:dec17-strong}
For each $r\ge2$, one can choose $k_0$ sufficiently large, then
$\delta$ sufficiently small and the final symbolic refinement
sufficiently fine, so that $\mathcal A^*\mathbf F$ is a jet and
\begin{equation}\label{eq:dec17-LY}
 S(\mathcal A^*\mathbf F)
 \le \kappa^r S(\mathbf F)+C W(\mathbf F)
\end{equation}
uniformly over the transitions.
\end{lemma}

\begin{proof}
\emph{Step 1. Regularity of the blocks.}
Write $d_j=k_0+2j$. If $\pi$ has $\ell$ blocks, each block
has size $p=|B|\le j-\ell+1$. For unit tests in $X_q$, where
$q=j$ or $j+1$, Lemma~\ref{lem:dec17-graphcalc} gives
\[
 \|U_B(z)\|_{C^{d_q-p+1}}\le C,\qquad
 \|\partial U_B(z)[h]\|_{C^{d_q-p}}\le C\|h\|_{X_q}.
\]
Here the segment derivative inserts $h$ as an additional
argument. Both bounds use only $d_q+1\le L$ derivatives of
the background graph.

Since $p-1\le j-\ell$, we have
\[
 d_j-p+1\ge d_\ell+(j-\ell).
\]
Thus on $X_j$ tests each block lies in $X_\ell$, and even in
$Y_\ell$ if $\ell<j$. On $X_{j+1}$ tests the corresponding
spaces are $X_{\ell+1}$ and, if $\ell<j$, $Y_{\ell+1}$.
In either case the segment derivative on $X_{j+1}$ tests lies
in $Y_\ell$, since $d_{j+1}-p\ge d_\ell+1$.

\smallskip
\noindent\emph{Step 2. The jet identities.}
The formula \eqref{eq:dec17-fdb} gives bounded symmetric forms,
continuous on fixed tests by continuity of the blocks and the
uniform multilinear bounds. To verify \eqref{eq:dec17-ftc},
take $j\le r-2$, tests in $X_{j+1}$ and $z(t)=x+t(y-x)$.
Set $a(t)=\mathcal A z(t)$. By Lemma~\ref{lem:dec17-graphcalc},
$\dot a(t)=\partial\mathcal A(z(t))[y-x]$ in $X_{\ell+1}$,
and each $U_B(z(t))$ is differentiable in $X_\ell$.

First hold the blocks fixed at time $t$ and apply
\eqref{eq:dec17-ftc} to $F_\ell$ along the chord from $a(t)$
to $a(t+s)$ in $\mathcal D'$. The chord shrinks to $a(t)$ in
$C^L$ and its displacement divided by $s$ tends to $\dot a(t)$
in $X_{\ell+1}$. Continuity on fixed tests and the uniform bounds
therefore give the term with $F_{\ell+1}$ and the extra argument
$\dot a(t)$. Next vary the blocks one at a time at $a(t+s)$;
their difference quotients converge in $X_\ell$, where
$F_\ell$ is uniformly bounded and continuous on fixed tests.

The first operation adds a singleton to the partition; the
second inserts the new index into an existing block. This
produces every partition at order $j+1$ exactly once.
Integration in $t$ proves \eqref{eq:dec17-ftc} for the pullback.

\smallskip
\noindent\emph{Step 3. The supremum bounds.}
Order zero is controlled by $W(\mathbf F)$. For $1\le j<r$
take unit $X_j$ tests. The extra derivative found above bounds
all terms with $\ell<j$ by $C W(\mathbf F)$. For the partition
into singletons, direct contraction gives only $\kappa^j$,
whereas we need $\kappa^r$. We use the Taylor decomposition
to retain only a small remainder in the strong norm.

Put $k=d_j\le L-3$ and write
\[
 u_i=\partial\mathcal A(z)\xi_i,\qquad
 v_i=\partial\mathcal A(z)J_k\xi_i.
\]
The estimates \eqref{eq:dec17-DA}, \eqref{eq:dec17-tail} and
\eqref{eq:dec17-head} apply to these test directions and give
\[
 \|u_i\|_{X_j}\le\kappa,\qquad
 \|u_i-v_i\|_{X_j}\le C_0\sigma^k+C_k\delta,\qquad
 \|v_i\|_{Y_j}\le C.
\]
Fix $0<\varepsilon\le\min\{1-\kappa,\kappa^r/r\}$.
Choose $k_0$ so that $C_0\sigma^{k_0}\le\varepsilon/2$,
fix the radii and weights, then decrease $\delta$ so that
$C_{d_j}\delta\le\varepsilon/2$ for all $1\le j<r$.
Thus $\|v_i\|_{X_j}\le\kappa+\varepsilon\le1$.
Replacing the $u_i$ by the $v_i$ one at a time gives
\[
 |F_j(\mathcal A z)[u_1,\ldots,u_j]|
 \le j\varepsilon S(\mathbf F)+C W(\mathbf F),
\]
since each replacement costs at most $\varepsilon S(\mathbf F)$
and the final term is tested on $Y_j$. Our choice of
$\varepsilon$ gives $j\varepsilon\le\kappa^r$.

\smallskip
\noindent\emph{Step 4. The highest Lipschitz seminorm.}
Let $j=r-1$, fix unit $X_r$ tests and put
$\Delta=\|y-x\|_{X_r}>0$. Integrating \eqref{eq:dec17-DA} and
the block derivative bound along $[x,y]$ for these fixed tests
gives
\[
 \|\mathcal A y-\mathcal A x\|_{X_r}\le\kappa\Delta,\qquad
 \|U_B(y)-U_B(x)\|_{Y_\ell}\le C\Delta.
\]
All blocks are bounded in $X_{\ell+1}\subset Y_\ell$.
Thus changing the blocks one at a time with the outer form
fixed costs at most $C W(\mathbf F)\Delta$.

It remains to vary the outer form with the blocks fixed.
If $\ell<j$, both the blocks and the normalized displacement
$(\mathcal A y-\mathcal A x)/\Delta$ are bounded in $Y_{\ell+1}$.
Applying \eqref{eq:dec17-ftc} on the segment joining
$\mathcal A x$ to $\mathcal A y$ thus costs at most
$C W(\mathbf F)\Delta$.

For the unique partition into singletons, each of the $r-1$
arguments has $X_r$ norm at most $\kappa$. The displacement
supplies the remaining factor:
\[
 \|F_{r-1}(\mathcal A y)-F_{r-1}(\mathcal A x)\|_{X_r}
 \,\kappa^{r-1}
 \le \kappa^r S(\mathbf F)\Delta.
\]
Dividing by $\Delta$ and taking the maximum of the component
bounds proves \eqref{eq:dec17-LY}.
\end{proof}

\subsection{Physical families and traces}

The weak norm in \eqref{eq:dec17-LY} depends on how a function
is extended away from the physical plaques. We now choose the
extension so that, after a small loss in the contraction factor,
only the supremum on the physical family remains in the error term.

\subsubsection{The endpoint families}

For each symbol $i$ of the final presentation, let $\Gamma_i^-$
be the family of normalized lifted unstable graphs determined
by left-infinite rays ending at $i$. Complete a ray by any
admissible future and take the graph through the coded point.
Two completions give points on the same local projected unstable
plaque, even at Markov boundaries, by the splicing rule of
Section~\ref{sec:coding}. The slope bound puts them at intrinsic
distance $O(\varepsilon_0\delta)$ on that plaque. Taking the
charts small enough that the sheet extends over $2B$, we obtain
the same graph on $B$. The lifts differ by a constant right
translation, removed by normalization.

Fixing one continuation at $i$ gives a continuous map from the
compact ray space onto $\Gamma_i^-$ in the $C^L$ topology.
Time reversal gives the analogous compact family $\Gamma_i^+$
of stable graphs for right-infinite rays starting at $i$.

Each edge $i\to j$ induces maps
\[
 A^-_{ij}:\Gamma_i^-\longrightarrow\Gamma_j^-,
 \qquad A^+_{ji}:\Gamma_j^+\longrightarrow\Gamma_i^+.
\]
For $A^-_{ij}$ use the hit fixed above for the edge $i\to j$,
and for $A^+_{ji}$ use its inverse, with the corresponding
inverse lift. Complete the past through this edge.
The base of the transformed graph \eqref{eq:dec17-graph}
contains the new coded point by injectivity of $\phi_h$.
To identify the whole graph, join the unstable coordinate of
this point to any $w\in B$ by a segment. Its lift under
$w\mapsto(v_h(w),a(v_h(w)))$ lies on the source plaque.
By flow invariance, the continued hit carries the path into
one projected unstable plaque in the target box. The lifted
path stays locally in the flow saturation of a strong unstable
lift. Thus its right multiplier relative to the target lift is
locally constant along the path, hence constant; for the real
coordinate this follows from the time adjustment in
\eqref{eq:dec17-transition}. All paths start at the same point,
so normalization identifies the lifts on all of $B$.
The stable assertion follows by reversal.

The edge maps need not be onto. The \emph{domain} at each depth,
however, is the full family determined by the endpoint symbols.
Indeed, for a word $v$ beginning at $i$ and ending at $k$, any
admissible past and future at its ends can be joined to $v$.
By Section~\ref{sec:uniform-weights}, for every legal $uvw$,
\[
 \frac{\widehat\nu[uvw]}{\widehat\nu[v]}
 \asymp\widehat\nu[u]\widehat\nu[w],
\]
uniformly in the word lengths. Thus the conditional law of the
exterior graphs has full support on
$\Gamma_{i,k}:=\Gamma_i^-\times\Gamma_k^+$.
The same one-sided assertion for every admissible conditioning
ray follows from $p_u(x)\asymp\widehat\nu[u]$ and its reverse.
Thus suprema over the full graph families equal suprema over
admissible rays. Neither independence of the rays nor injectivity
of the graph maps is needed.

\subsubsection{The trace norm}

For a compact subset $\Gamma$ of a graph disk or a product of
disks, a \emph{trace} is a function $f=F_0|_\Gamma$ for some
jet $\mathbf F$. Set
\[
 N_\Gamma(f)=\inf_{F_0|_\Gamma=f}S(\mathbf F).
\]
Since $\|f\|_\infty\le W(\mathbf F)\le S(\mathbf F)$, restriction
has closed kernel and $N_\Gamma$ is a quotient norm. The infimum
is attained: by Lemma~\ref{lem:dec17-compact} a minimizing
sequence has a subsequence converging in $W$ to a jet with
the same trace, and lower semicontinuity gives minimality. By
\eqref{eq:dec17-lip},
\[
 \|f\|_\infty\le N_\Gamma(f),\qquad
 |f(x)-f(y)|\le N_\Gamma(f)\|x-y\|_{X_1}.
\]

\begin{lemma}\label{lem:dec17-quot}
For each $\eta>0$ there is a constant $C_{\Gamma,\eta}$ such
that every trace $f$ on $\Gamma$ admits an extension $\mathbf F$
satisfying
\[
 S(\mathbf F)\le2N_\Gamma(f),\qquad
 W(\mathbf F)\le\eta N_\Gamma(f)+C_{\Gamma,\eta}\|f\|_\infty.
\]
\end{lemma}

\begin{proof}
Otherwise, by homogeneity, there are traces $f_n$ with
$N_\Gamma(f_n)=1$ such that every extension of strong norm
at most two satisfies $W(\mathbf F)>\eta+n\|f_n\|_\infty$.
Minimizing extensions $\mathbf F^n$ have $W(\mathbf F^n)\le1$,
so $\|f_n\|_\infty\to0$. By Lemma~\ref{lem:dec17-compact},
a subsequence converges in $W$ to a jet $\mathbf F^*$ with
$S(\mathbf F^*)\le1$.

Convergence in $W$ gives uniform convergence of the zeroth
components, so $F_0^*|_\Gamma=0$ even though $\mathbf F^*$ may
be nonzero elsewhere. Thus $\mathbf F^n-\mathbf F^*$ still
extends $f_n$, while
\[
 S(\mathbf F^n-\mathbf F^*)\le 1+1=2,\qquad
 W(\mathbf F^n-\mathbf F^*)\longrightarrow0,
\]
contrary to the choice of $f_n$.
\end{proof}

\subsubsection{Restriction to a longer word}

Write $N_{i,k}=N_{\Gamma_{i,k}}$. Let
$\mathcal A:\Gamma\to\Gamma'$ denote either a single edge map
or a product
\[
 (A^-_{ij},A^+_{k\ell}):\Gamma_{i,k}\longrightarrow\Gamma_{j,\ell},
 \qquad i\to j,\quad \ell\to k.
\]
Pulling back by this product fixes one more edge at each end
of the word.

\begin{proposition}[Lasota--Yorke inequality on physical plaques]\label{prop:profile-ly}
Fix $m$ as above and a finite-dimensional Euclidean space $V$.
For any $0<\vartheta<1$ one can choose the orders and the final
refinement so that
\begin{equation}\label{eq:dec17-restrict}
 N_\Gamma(U\circ f\circ\mathcal A)
 \le\vartheta N_{\Gamma'}(f)+C\|f\|_{\infty,\Gamma'}
\end{equation}
uniformly for the maps above, traces $f:\Gamma'\to V$ and
constant orthogonal maps $U:V\to V$.
If $z,z'\in\Gamma'$ are represented by rays agreeing for $a$
edges from each varying endpoint, then
\[
 |f(z)-f(z')|\le C\kappa^a N_{\Gamma'}(f),
\]
where $\kappa$ is independent of $\vartheta$.
\end{proposition}

\begin{proof}
Choose $r$ with $2\kappa^r<\vartheta$, then fix $k_0$, the disks
and the refinement as in Lemma~\ref{lem:dec17-strong}. Denote
the weak coefficient in \eqref{eq:dec17-LY} by $C_1$ and choose
$\eta>0$ so that $2\kappa^r+C_1\eta\le\vartheta$.

Take the extension $\mathbf F$ of $f$ given by
Lemma~\ref{lem:dec17-quot} on $\Gamma'$. Its pullback extends
$f\circ\mathcal A$. Since $U$ acts isometrically on jets,
\[
 \begin{aligned}
 N_\Gamma(U\circ f\circ\mathcal A)
 &\le S(\mathcal A^*\mathbf F)
 \le\kappa^r S(\mathbf F)+C_1W(\mathbf F)\\
 &\le(2\kappa^r+C_1\eta)N_{\Gamma'}(f)
      +C_1C_{\Gamma',\eta}\|f\|_{\infty,\Gamma'}.
 \end{aligned}
\]
Only finitely many endpoint families occur in the fixed
presentation, so taking the maximum of the last coefficients
proves \eqref{eq:dec17-restrict}.

Agreement for $a$ edges means that the graphs in each varying
coordinate are images of two graphs in a common bounded disk
under the same $a$ transforms. Integrating \eqref{eq:dec17-DA}
along segments and iterating gives
$\|z-z'\|_{X_1}\le C\kappa^a$ in the maximum product norm.
The trace Lipschitz bound proves the assertion.
\end{proof}

The starting order $k_0$ may exceed any prescribed finite order.
For finitely many applications we take the smallest requested
$\vartheta$ and the largest required lower bound on $k_0$ before
fixing a common refinement.

\smallskip
\noindent\emph{Iteration and relative oscillation.}
Starting from $f_0$, let $f_t$ be obtained by successive
pullbacks as in \eqref{eq:dec17-restrict}. Write $S_t$ for
its trace norm and $d_t=\sup|f_t|$ on the full endpoint family.
Iteration gives
\begin{equation}\label{eq:dec17-iterate}
 d_t\le S_t,\qquad
 S_t\le\vartheta S_{t-1}+C d_{t-1}
 \le\vartheta^t S_0+C\sum_{b=1}^t\vartheta^{b-1}d_{t-b}.
\end{equation}
Whenever $d_t>0$ and $S_t\le B_*d_t$, agreement for $a$ edges
in each varying coordinate gives
\[
 \left|\frac{f_t(z)}{d_t}-\frac{f_t(z')}{d_t}\right|
 \le C B_*\kappa^a.
\]
The task in Section~\ref{sec:shapes} is to compare the weighted
sum in \eqref{eq:dec17-iterate} with the current amplitude.

\begin{remark}\label{rem:dec17-intersection}
The traces used below arise by intersecting graphs in a common
product box and evaluating their lifts, possibly with one graph
fixed. For base graphs $(u,a(u))$ and $(\widetilde a(s),s)$ the
intersection solves $u=\widetilde a(a(u))$. By
\eqref{eq:dec17-disk} both arguments are interior and the
contraction factor is at most $10^{-2}$. At each differentiation
the highest variation of $u$ has coefficient
$I-D\widetilde a(a(u))Da(u)$, whose inverse has norm at most
$(1-10^{-2})^{-1}$.

At variation order $j\ge1$, the remaining terms involve only
lower variations of $u$, at most $j$ derivatives of the graphs
and $j-1$ of each test, since one variation inserts that test.
Induction and the chain rule therefore bound evaluation of a
spatial derivative of order $d$ at the intersection using $d+j$
derivatives of the graphs and $d+j-1$ of the tests. Taking
$k_0\ge d$ gives bounded graded jets: integrate the order-$r$
bound on segments for the last Lipschitz seminorm. The bounds
are uniform in the fixed reference graphs and persist under
smooth operations with bounded $C^r$ norms on the ambient range.
A local logarithm must be used inside a relatively compact
identity chart or extended from a smaller chart by a smooth
cutoff.

Orthogonal projection does not increase the trace norm.
For \eqref{eq:dec17-iterate} the projected functions must still
satisfy the pullback identity, for instance by transporting the
projection with the orthogonal changes of frame.
\end{remark}

\section{The shape of the holonomy on small rectangles}\label{sec:shapes}

For a given rectangle and test vector, the \emph{defect} is the
change in the vector after one circuit.  By its \emph{shape} on
a family of rectangles we mean the defect as a function of the two
free sides, divided by its supremum when this is nonzero.
Proposition~\ref{prop:profile-ly} controls the current oscillation
in terms of a weighted sum of earlier suprema. We will show that,
for a large proportion of depths, the sum is bounded by a constant
times the current supremum, simultaneously for all the test vectors
used later.

A step is the fixed block of $m$ returns in Section~\ref{sec:dec17-profile},
even after passage to a higher-block presentation.  We first treat
the compact group $G$ in the lift, omitting the time coordinate.
Fix a finite-dimensional real orthogonal $G$-module $V$ independently
of the frequency.  We establish the group identities before applying
the representation, which we suppress in matrix formulas.  For the
additive version, including time alone, see
Remark~\ref{rem:shapes-additive}.

\subsection{The two endpoint profiles and the pivot}

Suppose a rectangle maximizes the defect. How many more symbols
must we fix to retain at least half the maximum? Since the
maximum itself tends to zero, we need an estimate for the
\emph{relative} oscillation. The main point is to obtain it at
the same depths for all test vectors.

\subsubsection{The comparison of the two lifts}
Fix a two-sided code $x$. At depth $i$ keep the word
$x_{-i}\ldots x_i$ and vary its two continuations
\[
 P\in\mathcal P_i:=\Gamma^-_{x_{-i}},\qquad
 Q\in\mathcal Q_i:=\Gamma^+_{x_i}.
\]
Here $P$ is the unstable profile determined by the past and $Q$
is the stable profile determined by the future. We also use $P,Q$
for the rays themselves. Distinct rays may give the same profile.
By splicing, every pair of continuations is admissible.

Write
\[
 A_i=A^-_{x_{-i},x_{-i+1}},\qquad C_i=A^+_{x_i,x_{i-1}},
 \qquad A_{[i]}=A_1\circ\cdots\circ A_i,\quad
 C_{[i]}=C_1\circ\cdots\circ C_i,
\]
with empty compositions equal to the identity. In the central
section the base graphs of $A_{[i]}P$ and $C_{[i]}Q$ intersect
at the coded point $z=z_i(P,Q)$. Indeed, the splicing rule puts
this point on both graphs, and the slope bounds give uniqueness,
also for codes on Markov boundaries.

Let $U(p;z)$ and $S(q;z)$ denote the frames on the normalized
unstable and stable lifts at $z$. Their comparison is the right
multiplier carrying the first frame to the second:
\begin{equation}\label{eq:shapes-central}
 R_i(P,Q)=U(A_{[i]}P;z)^{-1}S(C_{[i]}Q;z).
\end{equation}
Both evaluations depend on both rays through $z$. The central
normalization gives
\begin{equation}\label{eq:shapes-composition}
 R_i=R_{i-1}\circ(A_i,C_i).
\end{equation}
A change of frames on the two lifts, or \emph{change of gauge},
gives a comparison
\[
 D(P,Q)=h(P)^{-1}R_i(P,Q)k(Q),
\]
since two holonomy lifts of the same plaque differ by a constant
right translation. The multipliers may depend on the individual
rays, even when distinct rays give the same profile.

\subsubsection{The pivot and the defect}
Choose a reference pair $(a,b)$, called the \emph{pivot}.
Starting in the stable frame at $(a,b)$, traverse the rectangle
\[
 (a,b)\longrightarrow(a,Q)\longrightarrow(P,Q)
       \longrightarrow(P,b)\longrightarrow(a,b).
\]
Coordinates are constant along each lift. Passing from stable
to unstable coordinates multiplies them by $D$, and the reverse
change by $D^{-1}$. Thus the holonomy is
\begin{equation}\label{eq:shapes-root}
 B_{a,b}(P,Q)=D(P,b)^{-1}D(P,Q)D(a,Q)^{-1}D(a,b).
\end{equation}
Changing from $R_i$ to $D$ conjugates this product by $k(b)$:
$B\mapsto k(b)^{-1}Bk(b)$. For fixed pivot rays it therefore
depends only on the two varying profiles.

First use $D=R_i$ and take as pivot the actual continuations
$(a_i,b_i)$ of $x$. Write
\[
 D_i=B_{a_i,b_i},\qquad F_i^\eta=(D_i-I)\eta,\qquad
 d_i(\eta)=\sup_{P,Q}|F_i^\eta(P,Q)|,\qquad \eta\in V.
\]
Since $A_i a_i=a_{i-1}$ and $C_i b_i=b_{i-1}$, the central
pivot and its frame are independent of $i$. Hence
\eqref{eq:shapes-composition} gives
\begin{equation}\label{eq:shapes-pull}
 F_i^\eta=F_{i-1}^\eta\circ(A_i,C_i),\qquad
 d_i(\eta)\le d_{i-1}(\eta)\le 2|\eta|.
\end{equation}
Later we need a \emph{public pivot}, chosen using only the word
$x_{-i}\ldots x_i$. Such pivots need not be consistent across
depths. We therefore select the depths first and change the
pivot afterwards.

\begin{proposition}\label{prop:shapes}
Fix $D_*>0$ and $0<\epsilon<1$. With $m$ fixed, one can choose
the orders of the profile norms and then the recoding so that
the following holds. For every $c_*>0$, all sufficiently large
$N$ and every code $x$, there is a set
$\mathcal I\subset\{1,\ldots,N\}$ of size at least $(1-\epsilon)N$
such that, for every $i\in\mathcal I$ and every $\eta\in V$,
\begin{equation}\label{eq:shapes-modulus}
 |F_i^\eta(P,Q)-F_i^\eta(\widehat P,\widehat Q)|
 \le Ce^{-\beta s}\max\{d_i(\eta),c_*e^{-D_*N}|\eta|\}
\end{equation}
whenever the rays agree for $s$ edges outward at each varying
endpoint. The constants $C,\beta>0$ are uniform; the threshold
for $N$ may depend on $c_*$. The maximum equals $d_i(\eta)$ if
\begin{equation}\label{eq:shapes-lower}
 d_N(\eta)\ge c_*e^{-D_*N}|\eta|.
\end{equation}

At every depth the amplitudes at any two pivots are within a
factor of four after transport of the vector as below. At the
selected depths \eqref{eq:shapes-modulus} holds for any choice
of pivot and gauge, with a uniform change of $C$. To omit the floor,
test \eqref{eq:shapes-lower} on the original vector at the
actual terminal pivot.
\end{proposition}

\begin{proof}
\emph{Step 1. The Lasota--Yorke estimate.}
Put $n=\dim V$. Choose $E>0$ with $nD_*/E<\epsilon/2$ and
apply Proposition~\ref{prop:profile-ly} with
$\vartheta e^E<1/2$. Write $e^{-\beta}$ for the base of its
symbolic modulus. By \eqref{eq:shapes-pull} the trace norms
$S_i(\eta)=N_{x_{-i},x_i}(F_i^\eta)$ satisfy
\begin{equation}\label{eq:shapes-LY}
 S_i(\eta)\le\vartheta S_{i-1}(\eta)+C_0d_{i-1}(\eta),
 \qquad S_0(\eta)\le C_0|\eta|.
\end{equation}
The initial bound holds uniformly in the pivot: by
Remark~\ref{rem:dec17-intersection} the four evaluations in
\eqref{eq:shapes-root} have bounded jets, and multiplication,
inversion and the fixed representation are smooth.

For any pivot $(a,b)$ at depth $i$, its central holonomy is
the pullback of the depth-zero holonomy with pivot
$(A_{[i]}a,C_{[i]}b)$. Agreement for $s$ edges at the endpoints
gives agreement for $i+s$ edges at the center. Applying the
symbolic modulus at depth zero to all unit vectors gives
\[
 \|B_{a,b}(P,Q)-B_{a,b}(\widehat P,\widehat Q)\|
 \le Ce^{-\beta(i+s)}.
\]
This holds in every gauge by constant orthogonal conjugation.
Taking $s=0$ and $(\widehat P,\widehat Q)=(a,b)$ gives
\begin{equation}\label{eq:shapes-absolute}
 \sup_{P,Q}\|B_{a,b}(P,Q)-I\|\le Ce^{-\beta i}.
\end{equation}
The amplitude $d_i(\eta)$ for a unit vector can be much smaller.
To control the normalized defect we must compare $S_i(\eta)$
with the current amplitude.

\smallskip
\noindent\emph{Step 2. One set of depths for all directions.}
For one vector we could track the logarithmic decrease of its
amplitude. To treat all vectors at once, we track the volume
of a single norm ball. Put $\delta_N=c_*e^{-D_*N}\le1$ and set
\[
 p_0(\eta)=2|\eta|,\qquad
 p_i(\eta)=\max\{d_i(\eta),\delta_N|\eta|\}\quad(1\le i\le N),
 \qquad K_i=\{\eta:p_i(\eta)\le1\}.
\]
Each $d_i$ is a supremum of seminorms, so the positive floor
makes $p_i$ a norm. The choice of $p_0$ controls $S_0$ even on
the kernel of $d_0$. By \eqref{eq:shapes-pull},
$K_0\subseteq\cdots\subseteq K_N$. As $K_0$ has radius $1/2$
and $K_N$ lies in the ball of radius $\delta_N^{-1}$, the
numbers $u_i=\log\operatorname{vol}K_i$ are nondecreasing with
\[
 u_N-u_0\le n\log(2/\delta_N)=n(D_*N+\log(2/c_*)).
\]

Call $i\ge1$ good if $u_i-u_j\le E(i-j)$ for every $0\le j<i$.
Equivalently, $Ei-u_i$ attains the running maximum
$M_i=\max_{0\le j\le i}(Ej-u_j)$. Since $u_i\ge u_{i-1}$,
$M_i$ increases by at most $E$ at a good depth and is constant
otherwise. Hence the set $\mathcal I$ of good depths satisfies
\[
 EN-(u_N-u_0)\le M_N-M_0\le E|\mathcal I|,
\]
so $|\mathcal I|\ge(1-\epsilon)N$ for large $N$.

The key point is that expansion in \emph{any} direction forces
volume growth. For $j<i$ we have
\begin{equation}\label{eq:shapes-volume}
 p_j(\eta)\le 2^n\frac{\operatorname{vol}K_i}
                         {\operatorname{vol}K_j}\,p_i(\eta).
\end{equation}
Indeed, for $y\in K_i$ with $R=p_j(y)>0$, the translates
\[
 \left(-\tfrac12+\tfrac{\ell}{R}\right)y+\tfrac12 K_j,
 \qquad 0\le\ell\le\lfloor R\rfloor,\quad \ell\in\mathbb Z,
\]
lie in $K_i$ by symmetry and convexity. Their centers are at
least one unit apart in the $p_j$-norm, so their interiors are
disjoint. Comparing volumes and using homogeneity proves
\eqref{eq:shapes-volume}.

Thus at every good $i$ we have
$p_j(\eta)\le 2^n e^{E(i-j)}p_i(\eta)$ for all $j<i$ and all
$\eta$. Iterating \eqref{eq:shapes-LY} gives
\[
 \begin{aligned}
 S_i(\eta)
 &\le C_0\vartheta^i|\eta|
       +C_0\sum_{j=0}^{i-1}\vartheta^{i-1-j}d_j(\eta)\\
 &\le C\left((\vartheta e^E)^i+
       e^E\sum_{a=0}^{i-1}(\vartheta e^E)^a\right)p_i(\eta)
 \le C' p_i(\eta).
 \end{aligned}
\]
Proposition~\ref{prop:profile-ly} now gives
\eqref{eq:shapes-modulus}. Under \eqref{eq:shapes-lower},
$d_i(\eta)\ge d_N(\eta)$ removes the floor.

\smallskip
\noindent\emph{Step 3. Changing the pivot.}
Fix any depth and write $(a,b)=(a_i,b_i)$, $D=R_i$ and
$B=B_{a,b}$. Any pivot can serve as the actual one by completing
the word with its rays. To move to $(a',b')$, choose the gauges
\[
 h(P)=D(P,b),\qquad k(Q)=D(a,Q)^{-1}D(a,b).
\]
The comparison becomes $B(P,Q)$, which is the identity on
$P=a$ and $Q=b$. Put $k'=k(b')$. Transport along the unstable
plaque $a$ and then the stable plaque $b'$ takes $\eta$ to
$\eta'=k'\eta$ in the central stable frames. Denoting the
holonomy at the new pivot in the original gauges by $B_{a',b'}$,
we obtain from \eqref{eq:shapes-root}
\begin{align}
 J(P,Q)&:=(k')^{-1}B_{a',b'}(P,Q)k'
 \notag\\
 &=B(P,b')^{-1}B(P,Q)B(a',Q)^{-1}B(a',b'),
 \label{eq:shapes-new}\\
 B(P,Q)&=J(a,b)J(P,b)^{-1}J(P,Q)J(a,Q)^{-1}.
 \label{eq:shapes-reverse}
\end{align}
Indeed, writing the product in \eqref{eq:shapes-new} as
$J=L^{-1}XY^{-1}Z$, we have $J(a,b)=Z$, $J(P,b)=L^{-1}Z$
and $J(a,Q)=Y^{-1}Z$. Substitution gives
\eqref{eq:shapes-reverse} in the indicated order.

For orthogonal maps, $|(T^{-1}-I)\eta|=|(T-I)\eta|$ and
\[
 |(T_1\cdots T_l-I)\eta|\le\sum_{j=1}^l |(T_j-I)\eta|.
\]
Indeed, telescope the successive partial products applied to
the same vector. Since $(B_{a',b'}-I)\eta'=k'(J-I)\eta$,
applying this bound in both directions gives
\begin{equation}\label{eq:shapes-pivot}
 \tfrac14 d_i(\eta)\le d'_i(\eta')\le4d_i(\eta),
\end{equation}
where $d'_i$ is the amplitude at the new pivot.

Now let $i$ be good for the original code. We have
\[
 (J-I)\eta=L^{-1}\big((X-L)\eta+XY^{-1}(Z-Y)\eta\big).
\]
Both $(X-L)\eta$ and $(Z-Y)\eta$ are differences of old
defects. Each has norm at most $2d_i(\eta)$ and oscillation at most
$Ce^{-\beta s}p_i(\eta)$ by \eqref{eq:shapes-modulus}.
The orthogonal multipliers vary by at most $Ce^{-\beta s}$ in
operator norm by the estimate preceding \eqref{eq:shapes-absolute}.
Thus $|Uf-\widehat U\widehat f|\le |f-\widehat f|
+\|U-\widehat U\|\,|\widehat f|$ gives the same oscillation
bound for $(J-I)\eta$. By \eqref{eq:shapes-pivot},
$p_i(\eta)\le4\max\{d'_i(\eta'),\delta_N|\eta'|\}$, and under
\eqref{eq:shapes-lower} we have $p_i(\eta)\le4d'_i(\eta')$.

Finally, in public gauges $h_i(P)^{-1}R_i(P,Q)k_i(Q)$ the
transported vector is $k_i(b')^{-1}k'\eta$. The extra isometry
is constant as the test rays vary.
\end{proof}

To answer the question at the start of the subsection, choose
$s_0$ with $Ce^{-\beta s_0}\le1/2$. At any good depth and for
any $\eta$ satisfying \eqref{eq:shapes-lower}, take a maximizing
pair, which exists by compactness and continuity. Fixing the
first $s_0$ edges of each of its rays gives a product of
cylinders on which $|F_i^\eta|\ge d_i(\eta)/2$.

\subsection{Plaque balls and a lower bound after recoding}

To remove the floor in Proposition~\ref{prop:shapes}, we need
a lower bound on a symbolic cylinder.
Proposition~\ref{prop:local-lower} gives one on a full product
of plaque balls, but the prescribed pivot may lie on the
boundary of the cylinder. We find a full product at another
pivot in the same cylinder and then use
\eqref{eq:shapes-pivot} to return to the prescribed one.

\begin{lemma}\label{lem:plaque-balls}
Fix the block length $m$. There is a constant $L_0>1$,
independent of the final refinement, with the following property.
For each refinement as in Section~\ref{sec:dec17-profile} one
can choose $r_0>0$ and, at each symbol $j$, a past $p_j$ and
a future $q_j$ as follows. For any admissible word
$x_{-N}\ldots x_N$, $N\ge0$, put
\[
 \bar P=p_{x_{-N}},\qquad \bar Q=q_{x_N},\qquad
 r_N=r_0L_0^{-N}.
\]
Then
\[
 \begin{aligned}
 B^s_{r_N}(z_N(\bar P,Q))
   &\subseteq\{z_N(P',Q):P'\in\mathcal P_N\},\\
 B^u_{r_N}(z_N(P,\bar Q))
   &\subseteq\{z_N(P,Q'):Q'\in\mathcal Q_N\}
 \end{aligned}
\]
for all admissible $P,Q$. In particular, the cylinder realizes
every rectangle in the full product
$\mathcal R_{r_N}(z_N(\bar P,\bar Q))$.
\end{lemma}

\begin{proof}
\emph{Step 1. An interior cylinder.}
Let $K(j)$ be the compact image of the symbol $j$ in its
section. The final shift is mixing, since grouping $m$ returns
gives a presentation of the $m$th power of the mixing shift of
Section~\ref{sec:coding}, and the centered refinement is a
conjugacy. The suspension with the geometric roof still maps
onto $Y$: we can start a block at any given return, and the
new roof includes the whole first interval of that block.

Some $K(*)$ has nonempty interior in its section. Otherwise,
by flow-box coordinates, the saturation of each $K(j)$ over a
short closed time interval would be nowhere dense. Since the
roof is bounded, finitely many flow translates of these sets
would cover $Y$, contrary to the Baire category theorem.

Take a code of an interior point. By continuity, some finite
word $w_{-k}\ldots w_k$ about its central symbol $w_0=*$
defines a cylinder whose image at time zero is compactly
contained in the interior of $K(*)$. Thus at the center of
every occurrence of this word, both closed plaque balls of
some fixed radius $\rho>0$ lie in $K(*)$.

Moreover, every point of the stable ball admits the future of
its center. Indeed, write the center as $z_0(p,q)$ and a point
of the ball as $y=z_0(p',q')$. The unstable plaque of $p'$
and the stable plaque of $q$ meet at $y$, so splicing gives
$z_0(p',q)=y$. Similarly, the entire unstable ball admits the
past of its center.

\smallskip
\noindent\emph{Step 2. Transport of the balls.}
For the fixed $m$, choose $L_0>\lambda\ge1$ so that $\lambda$
bounds the derivatives along plaques of all continued one-block
hits and their inverses. The finite cover of hits in
Section~\ref{sec:dec17-profile} gives this bound before refinement.
After refinement, decrease $\rho$ so that the balls of radius
$\rho$ at both ends of every coded edge lie in the corresponding
branch and inverse domains, inside the local plaque charts.
This is possible by compactness for each of the finitely many
edges.

For such a hit $F$ at $y$ and $0<r\le\rho$,
\[
 B^s_{r/L_0}(Fy)\subseteq F(B^s_r(y)),\qquad
 B^u_{r/L_0}(y)\subseteq F^{-1}(B^u_r(Fy)).
\]
Indeed, a point of the first ball can be joined to $Fy$ in its
plaque by a path of length less than $r/\lambda$, since
$r/L_0<r/\lambda$. Its inverse image is a stable path from $y$
of length less than $r$. The second inclusion follows by
reversing time.

For each $j$, choose a past $p_j$ containing the word
$w_{-k}\ldots w_k$ followed by a path from $w_k$ to $j$.
Likewise choose a future $q_j$ starting with a path from $j$
to $w_{-k}$ followed by the word. Such paths exist by
transitivity. Let $H$ bound the distances in edges from $j$
to the centers of these chosen occurrences.

Complete $x_{-N}\ldots x_N$ by $\bar P$ and any future $Q$.
At the center of the chosen occurrence on the left the entire
stable ball admits the prescribed future. Thus all its points
follow the same branches to the central section, even if
their pasts differ within the chosen word. Iterating the first
inclusion for at most $N+H$ steps gives a stable ball of radius
$\rho L_0^{-(N+H)}$ about $z_N(\bar P,Q)$. This proves the
first inclusion with $r_0=\rho L_0^{-H}$. Starting on the right
and going backward proves the second.

Taking $Q=\bar Q$ and $P=\bar P$ gives both balls at the same
pivot. If $a=z_N(\bar P,Q')$ and $c=z_N(P',\bar Q)$ are points
of the unstable and stable balls, respectively, then
$[a,c]=z_N(P',Q')$ by splicing. Thus the whole product is
realized.
\end{proof}

\subsubsection{The lower bound at an arbitrary pivot}
Fix $b_*>\log L_0$. For all sufficiently large $N$,
\[
 e^{-b_*N}\le r_0L_0^{-N}.
\]
Under the hypotheses of Proposition~\ref{prop:local-lower},
fix a compact $K$-invariant family $\mathcal D$ of unit
vectors disjoint from $V^K$. Start with
$\eta\in\mathcal D$ at the prescribed pivot and transport it
to the pivot of Lemma~\ref{lem:plaque-balls}. The new vector
$\eta'$ still belongs to $\mathcal D$. By
\eqref{eq:shapes-pivot} and Proposition~\ref{prop:local-lower}
applied at radius $e^{-b_*N}$,
\[
 4d_N(\eta)\ge d'_N(\eta')\ge c_0e^{-Ab_*N}.
\]
This proves \eqref{eq:shapes-lower} with $c_*=c_0/4$ and
$D_*=Ab_*$, uniformly in the word and the pivot.

The exponent $A$ is uniform on the extended transversals.
Thus we fix $m,L_0,b_*$ and hence $D_*$ before choosing
$E,\vartheta$ and the orders in
Proposition~\ref{prop:shapes}. Only then do we refine the
coding. The radius $r_0$ may depend on this refinement, but
it affects only how large $N$ must be, not the exponent $D_*$.

\subsubsection{Good depths in a prescribed interval}
Fix $a>0$. Apply Proposition~\ref{prop:shapes} with
$\epsilon=1/8$ and terminal depth $N'=\lfloor2aN\rfloor$.
At most $N'/8\le aN/4$ depths are lost. Thus, for each code
and all large $N$, more than half the depths in
$[aN,2aN]\cap\mathbb Z$ satisfy
\[
 |F_i^\eta(P,Q)-F_i^\eta(\widehat P,\widehat Q)|
 \le Ce^{-\beta s}d_i(\eta)
\]
under the agreement condition of \eqref{eq:shapes-modulus},
simultaneously for all $\eta\in\mathcal D$ and every choice
of public pivot and gauge. Indeed, pulling a vector back to the
actual pivot by $(k')^{-1}k_i(b')$ as in \eqref{eq:shapes-new}
keeps it in $\mathcal D$, so the terminal lower bound removes
the floor.

The vector may therefore be chosen anew at each good depth,
even using the unrevealed rays. For instance, at a public pivot
$(p_0,q_0)$ we may use
\[
 D(p_0,q_0)^{-1}D(p_0,Q)v(Q),\qquad v(Q)\in\mathcal D.
\]
Once chosen, the vector is held fixed as the test rays vary.
The amplitude bounds
\[
 c_*e^{-D_*i}\le d_i(\eta)\le Ce^{-\beta i}
\]
hold at every sufficiently large depth, by the preceding
argument with $N=i$ and \eqref{eq:shapes-absolute}.

If $|\eta-\widetilde\eta|\le\xi$, orthogonality gives
\[
 |d_i(\eta)-d_i(\widetilde\eta)|
 \le\|F_i^\eta-F_i^{\widetilde\eta}\|_\infty\le2\xi.
\]
For $\eta\in\mathcal D$ and $\xi=o(e^{-D_*N})$ this error is
$o(d_i(\eta))$ uniformly for $i\le N$. Indeed, complete the word
with the given pivot rays and express the vector in the central
frame. It remains in $\mathcal D$, and \eqref{eq:shapes-pull}
bounds its amplitude below by the terminal one, which is at
least $c_*e^{-D_*N}$. Individual defects may vanish.

\begin{remark}\label{rem:shapes-additive}
For time alone, let $R_0$ be the stable time coordinate minus
the unstable one at the intersection. When $K=\SO(2)$, include
also the corresponding difference of angular coordinates.
Before the final refinement, take the graph disks small enough
that both normalized angles lie in $(-\pi/16,\pi/16)$, using
$b(0)=0$ and the first derivative bound. Take real differences
on these disks and put $R=R_i=R_0\circ(A_{[i]},C_{[i]})$.

In place of \eqref{eq:shapes-root} and the vector defect use
\begin{align*}
 B_{a,b}(P,Q)&=R(P,Q)-R(P,b)-R(a,Q)+R(a,b),\\
 F_i^\eta(P,Q)&=\langle\eta,B_{a_i,b_i}(P,Q)\rangle .
\end{align*}
Indeed, summing the coordinate increments along the four sides
gives this mixed difference. Its angular component has absolute
value less than $\pi/2$, so it is the small real angle of the
loop. Adding real functions of the separate rays cancels in
the difference; taking principal arguments separately after
a gauge change need not preserve it.

Use Remark~\ref{rem:dec17-intersection} and
Proposition~\ref{prop:profile-ly} with scalar output. The
volume argument takes place in the coefficient space
$\mathbb R$ or $\mathbb R^2$, with $p_0(\eta)=C|\eta|$ for
$C\ge\max\{1,4\sup|R_0|\}$. The pullback is exact. Changing
the pivot takes the same mixed difference of the old $B$;
interchanging the pivots recovers it. Thus
\eqref{eq:shapes-pivot} holds with $\eta'=\eta$.

Proposition~\ref{prop:local-lower} gives the lower bound for
the joint angle and time displacement uniformly in the unit
coefficients. For time alone, Lemma~\ref{lem:time-area} gives
$A=2$ for every transitive smooth contact Anosov flow, without
any assumption on an extension.
\end{remark}

\clearpage
\part{Noncommutative cancellation}\label{part:rotations}

Why can we obtain cancellation from the rotations without
knowing how they depend on the return time? Let $g$ be a random
rotation, $\rho$ a unitary representation and $v$ a unit vector.
For any random phase $\zeta$ with $|\zeta|=1$, put
$w=\mathbb E[\zeta\rho(g)v]$. Then
\[
 \mathbb E\|\zeta\rho(g)v-w\|^2=1-\|w\|^2.
\]
If $\|w\|$ is close to one, most of the vectors $\rho(g)v$
must lie close to the line $\mathbb C w$. The time factor can
change the phase of a vector, but it cannot change its line.

We fix the two ends of a return word and average over its
middle. For $n\ge4$, the stabilizer of a line in a nontrivial
irreducible representation of $\SO(n-1)$ is a proper subgroup.
Such a stabilizer has only finitely many components. We thus
seek a bound on the probability that the rotation lies near a
coset of a proper closed connected subgroup.
In Section~\ref{sec:escape} we reduce this question to one about
two vectors, one determined by each half of the word. We begin
in Section~\ref{sec:entropy} with the entropy argument that
prevents these vectors from agreeing too often after transport.

A fixed loss in norm would suffice for a fixed representation.
As the representation frequency $k$ grows, we need a contraction
by $k^{-\eta}$ in only $O(\log k)$ returns. Section~\ref{sec:flatten}
obtains this gain for a single conditional distribution of
rotations. Section~\ref{sec:powers} transfers it to the operator
when the time frequency is bounded by a fixed power of $k$,
up to a constant.

\section{Conditional entropy and the four corners of a rectangle}
\label{sec:entropy}

How often can two vectors, one determined by the past and the
other by the future, agree after transport? The obstruction comes
from comparing the four ways of pairing two pasts with two futures.

\subsection{The four corners}

Let $P,Q$ be independent one-sided infinite words over finite
alphabets, with law $\mu=\mu_P\otimes\mu_Q$. We work on the supports
of these laws. Write $P_i,Q_i$ for the first $i$ letters of the
respective words. An \emph{$m$-child} of a prefix cylinder is a
nonempty subcylinder obtained by specifying the next $m$ letters.
Assume that for every $m\ge1$ each such child has conditional probability at least
$\kappa_m>0$ given its parent, uniformly on both sides.

Let $K\le\mathrm O(V)$ be compact, where $V$ is a finite-dimensional
real inner product space, and let $\mathcal O$ be a $K$-orbit of
unit vectors. Consider measurable maps $u(P),v(Q)\in\mathcal O$
and a Borel comparison $D(P,Q)\in K$. In each product of cylinders
of depth $i$, choose a pivot $(p_0,q_0)$ using only the two prefixes.
For words $p,q$ in these cylinders put
\begin{align*}
 D_i(p,q)&=D(p,q_0)^{-1}D(p,q)D(p_0,q)^{-1}D(p_0,q_0),\\
 u_i(p)&=D(p,q_0)^{-1}u(p),\qquad
 v_i(q)=D(p_0,q_0)^{-1}D(p_0,q)v(q).
\end{align*}
This change of coordinates preserves the error:
\[
 \|u_i(p)-D_i(p,q)v_i(q)\|=\|u(p)-D(p,q)v(q)\|.
\]
Of the four corners
\[
 (p_0,q_0),\qquad (p,q_0),\qquad (p_0,q),\qquad (p,q),
\]
the first three have $D_i=I$. Thus exact agreement at these three
corners gives $u_i(p)=v_i(q_0)=u_i(p_0)=v_i(q)=:h$.
Agreement at the fourth forces $D_i(p,q)h=h$.

For $h\in V$ write
\[
 F_i^h(p,q)=(D_i(p,q)-I)h,\qquad
 d_i(h)=\sup_{p,q}\|F_i^h(p,q)\|.
\]
Let $\omega_i(s,h)$ be the supremum of the norm of the change in $F_i^h$
when one word is fixed and the other varies within an $s$-child.
We allow either word to vary, taking the supremum over all children
and all choices of the fixed word. Throughout, the prefix product,
the pivot at depth $i$ and the vector $h$ stay fixed.

Fix positive constants $a,\sigma,\Lambda,c,c_0,C,L,\beta$ with
$2a\Lambda<\sigma$, and put $J_N=[aN,2aN]\cap\mathbb Z$.

\begin{proposition}\label{prop:protocol}
Suppose that on every prefix product at each $i\in J_N$,
\begin{equation}\label{eq:protocol-basic}
 \sup_{p,q}\|D_i(p,q)-I\|\le r_i:=C e^{-ci},
 \qquad d_i(h)\ge c_0 e^{-\Lambda i}\quad(h\in\mathcal O).
\end{equation}
Let $E_N$ be a measurable event on which
\begin{equation}\label{eq:protocol-close}
 \|u(P)-D(P,Q)v(Q)\|\le\delta_N:=e^{-\sigma N}.
\end{equation}
Suppose that for each pair in $E_N$, at least half the depths
$i\in J_N$ satisfy
\begin{equation}\label{eq:protocol-shape}
 \omega_i(s,v_i(Q))\le L e^{-\beta s}d_i(v_i(Q))
 \qquad(s=1,2,\ldots).
\end{equation}
Then $\mu(E_N)\le e^{-\gamma N}$ for $N\ge N_0$, where
$\gamma>0$ and $N_0$ depend only on the stated constants,
$\dim V$ and the bounds $\kappa_m$. All other data may depend on $N$.
\end{proposition}

The four corners based at the prescribed pivot need not lie in
$E_N$, and we have no control on the oscillation of $u$ or $v$.
We seek one small cube of vectors per child so that every pairing
of the chosen cubes occurs on $E_N$. Even if different pairs have different
witnesses, the modulus from Section~\ref{sec:shapes} will allow us
to compare the four corners. Preventing such a choice at many
depths costs an amount of entropy proportional to $N$.

\subsection{The entropy estimate}

\begin{proof}[Proof of Proposition~\ref{prop:protocol}]
Suppose $\mu(E_N)>0$ and put $\nu=\mu(\,\cdot\,\mid E_N)$.
Write $\mathrm{KL}(\lambda\|\pi)=\int\log(d\lambda/d\pi)\,d\lambda$
for relative entropy, with value $+\infty$ if $\lambda\not\ll\pi$.
We use $H$ for Shannon entropy and $I$ for mutual information,
the relative entropy of a joint law with respect to the product
of its marginals. Conditional quantities are averages over the
conditioning variables. We use natural logarithms and work under
$\nu$, with independent random shifts added below. We take Borel
versions throughout, discarding null sets if necessary. Since
$\mu$ is a product, the chain rule gives
\begin{equation}\label{eq:protocol-budget}
 \mathcal B_N:=-\log\mu(E_N)=\mathrm{KL}(\nu\|\mu)
 =I(P;Q)+\mathrm{KL}(\nu_P\|\mu_P)+\mathrm{KL}(\nu_Q\|\mu_Q).
\end{equation}

Fix $\epsilon=10^{-3}$, choose $m$ with $2Le^{-\beta m}<\epsilon/2$
and set $\kappa=\min\{\kappa_m,1/2\}$. For an integer $S>m$
to be fixed later,
choose a residue class modulo $S$ in $J_N$ on which the expected
fraction of depths satisfying \eqref{eq:protocol-shape} is at least
$1/2$. Such a class exists by averaging. Its $n\sim aN/S$ depths,
called \emph{cuts}, are fixed before the words are sampled.

\medskip
\noindent\textit{What we reveal at a cut.}
Regard the two words as held by two observers. A message uses only
the sender's word, earlier messages and shared random shifts.
Messages sent simultaneously cannot use one another.
First reveal both prefixes up to the first cut.

At cut $i$ both prefixes are known. The $Q$-observer gives a coarse
approximation to $w=v_i(Q)$. In orthonormal coordinates on
$V=\mathbb R^b$, the label is the pair
\[
 \big(k,\lfloor w/\ell+z_i\rfloor\big),\quad
 k=\lfloor\log_2 d_i(w)+t_i\rfloor,\quad
 \ell=2^{k-t_i}/\sqrt{r_i}.
\]
Here and below the shifts are independent of the words and one
another, uniform on $[0,1)$ for scalars and $[0,1)^b$ for vectors.
Floors are taken coordinatewise. The mesh $\ell$ is much larger
than $d_i(w)$, so the other observer can usually predict the label.
Yet replacing $w$ by the cube center $h_i$ changes the defect
by very little.

Indeed, $d_i$ and $\omega_i(s,\cdot)$ are Lipschitz with constants
$r_i$ and $2r_i$ by \eqref{eq:protocol-basic}. Since
$\|w-h_i\|\le\sqrt b\,d_i(w)/\sqrt{r_i}$, we have
$d:=d_i(h_i)=(1+O(\sqrt{r_i}))d_i(w)>0$ for large $N$.
Put $F=F_i^{h_i}$. For $0<\lambda<\min\{ca/2,\sigma-2a\Lambda\}$
and $\eta_N=e^{-\lambda N}$, we obtain on $E_N$
\begin{equation}\label{eq:protocol-anchor}
 \|u_i(P)-v_i(Q)-F(P,Q)\|
 \le\delta_N+r_i\|w-h_i\|\le\eta_N d .
\end{equation}
Here $\delta_N/d_i(w)\le c_0^{-1}e^{-(\sigma-2a\Lambda)N}$.
Call the cut \emph{active} if
\begin{equation}\label{eq:protocol-test}
 \omega_i(s,h_i)\le(2Le^{-\beta s}+\eta_N)d
 \qquad(s=1,2,\ldots).
\end{equation}
This test depends only on the prefixes, label and shifts.
By the Lipschitz bounds it succeeds whenever
\eqref{eq:protocol-shape} holds, for large $N$. Thus at least
$n/2$ cuts are active in expectation, and at each of them
$\omega_i(m,h_i)\le\epsilon d$.

Write $T_i$ for all messages through this coarse label and $R$
for all shifts. Now send simultaneously the next $m$ letters
$A_i,B_i$ and, at active cuts, the fine cube indices of
$u_i(P),v_i(Q)$, respectively, using the common grid
\[
 x\longmapsto\lfloor x/\ell_i'+z_i'\rfloor,\qquad
 \ell_i'=\epsilon d/\sqrt b
\]
with a fresh shift $z_i'$. Denote the two messages by $X_i,Y_i$;
at inactive cuts these are just $A_i,B_i$.
If another cut follows, reveal the remaining $S-m$ letters on
each side to reach it.

\medskip
\noindent\textit{The cost of an active cut.}
Given $(T_i,R)$, let $\pi_i$ be the conditional law of $(X_i,Y_i)$.
Construct a comparison law $\pi_i^0$ by choosing the two children
independently with their original probabilities given $P_i,Q_i$.
On each side choose the fine label, if required, according to its
marginal under $\pi_i$ conditional on that child, independently of
the other side. Use any label for a child of zero $\pi_i$-mass.
Put $C_i=\mathrm{KL}(\pi_i\|\pi_i^0)$. We claim that almost surely
at every active cut,
\[
 C_i\ge\kappa^2 .
\]

Call a message pair supported if it has positive $\pi_i$-mass.
For each child on each side draw one label independently by the
rule above. Write $e_{AB}$ for the probability that the choices
for children $A,B$ form an unsupported pair, and $\alpha_A,\beta_B$
for the original child probabilities. If $U$ is the set of
unsupported pairs, then
\[
 \pi_i^0(U)=\sum_{A,B}\alpha_A\beta_B e_{AB}
 \ge\kappa^2\sum_{A,B}e_{AB}.
\]
If $\pi_i^0(U)<\kappa^2$, the expected number of unsupported
pairs would be less than one. Fix a choice with none.

Let $x_A,y_B$ be the chosen fine cube centers for children $A,B$.
For almost every $(T_i,R)$ the conditional law is concentrated on
pairs in $E_N$ producing this transcript with these shifts.
Thus each selected pair of messages has a witness in $E_N$.
At that witness,
\eqref{eq:protocol-anchor} holds and replacing the vectors by the
centers costs at most $\epsilon d$ in total. Varying the two words
within $A,B$ costs at most $2\omega_i(m,h_i)$ in $F$. Consequently
\[
 \|x_A-y_B-F(p,q)\|\le4\epsilon d
 \qquad(p\in A,\ q\in B).
\]
Take the alternating sum of the four error vectors at
$(p,q),(p,q_0),(p_0,q),(p_0,q_0)$ with signs $+,-,-,+$.
The centers cancel, and $F$ vanishes at
the last three corners. Thus $\|F(p,q)\|\le16\epsilon d$ everywhere,
contrary to $\sup\|F\|=d>0$. The supported set therefore has
$\pi_i^0$-mass at most $1-\kappa^2$. Restricting $\pi_i^0$ to
this set and normalizing gives $C_i\ge-\log(1-\kappa^2)\ge\kappa^2$.

\medskip
\noindent\textit{How much earlier messages reveal.}
The fine labels may disclose letters far beyond the current cut.
We control this effect by allowing the observer who predicts an
earlier label to know the entire opposite word. For large fixed $S$,
uniformly in $i$, we claim
\begin{equation}\label{eq:protocol-history}
 \max\{H(T_i\mid P_i,Q,R),H(T_i\mid Q_i,P,R)\}
 \le \xi(S)+o(1),\qquad
 \xi(S)=C_1\sum_{k\ge1}e^{-\beta kS},
\end{equation}
where $C_1$ is independent of $S,N$. All letters in $T_i$ are
known under either conditioning. By subadditivity and the
fact that conditioning reduces entropy, we may estimate the
coarse labels separately and retain only the coarse label at
$j$ when estimating the fine pair at $j$, in addition to the
stated conditioning. This order matters: later messages can
reveal information about the fine shift at $j$.

Given $P_i,Q,R$, the coarse label at $j\le i$ is known. Given
$Q_i,P,R$, predict it by applying the same rule to $u_j(P)$.
Writing $w=v_j(Q)$, we have
\[
 \|u_j(P)-w\|\le d_j(w)+\delta_N,\qquad
 d_j(u_j(P))/d_j(w)=1+O(r_j).
\]
For fixed words, averaging over $t_j$ gives probability
$O(r_j)$ that the two logarithms receive different scale labels.
When the labels agree, the mesh
is at least $d_j(w)/(2\sqrt{r_j})$. Averaging over $z_j$, the
probability of a grid boundary between the two values in each
coordinate is at most their distance divided by the mesh.
The total error probability is therefore
$p_j=O(\sqrt{r_j})$. The coarse alphabet has log cardinality
$O(N)$ by \eqref{eq:protocol-basic} and the unit norm bound:
there are $O(N)$ scales and the mesh is at least $e^{-O(N)}$.
Encoding the error indicator and, only on failure, the true label
costs at most $H_2(p_j)+O(N)p_j$ in mean entropy, where $H_2$ is
binary entropy. Summing gives $o(1)$ since $j\ge aN$.

At an earlier active cut $j<i$, put $F=F_j^{h_j}$ and $d=d_j(h_j)$.
Choose a completion $p'$ or $q'$ in the support by a fixed
rule depending only on the known prefix $P_i$ or $Q_i$.
By \eqref{eq:protocol-anchor} the respective
predictions for $u_j(P)$ and $v_j(Q)$ are
\[
 v_j(Q)+F(p',Q),\qquad u_j(P)-F(P,q').
\]
In either case the error is at most
\begin{equation}\label{eq:protocol-ball}
 \eta_N d+\omega_j(i-j,h_j)
 \le \rho:= (2Le^{-\beta(i-j)}+2\eta_N)d .
\end{equation}
This is why the test includes the gaps between cuts.

For large $S$ and then large $N$, $\rho<\ell_j'/4$.
To average the conditional entropy over $R$, first fix the known
word and prefix, the coarse label at $j$ and all shifts except
$z_j'$. These data determine the prediction ball and the mesh.
None uses $z_j'$, so we compute the entropy at fixed $z_j'$ and
then average over its uniform law.
The ball meets a grid boundary with probability at most
$2b\rho/\ell_j'$. Given the shift, the unknown fine index is
determined off this event and has at most $2^b$ possibilities
on it. The opposite index is known. Thus the mean entropy cost is
at most $(b\log 2)\,2b\rho/\ell_j'$, and is zero at inactive cuts.
Summing over $j<i$ proves \eqref{eq:protocol-history}, since
$n\eta_N=o(1)$.

\medskip
\noindent\textit{Summing the costs.}
Write $K_i^P$ for the relative entropy of the conditional law
of $A_i$ given $(T_i,R)$ with respect to $\mu_P(A_i\mid P_i)$,
and define $K_i^Q$ similarly. By construction of $\pi_i^0$,
\[
 \mathbb E C_i=\mathbb E(K_i^P+K_i^Q)+I(X_i;Y_i\mid T_i,R).
\]
Indeed the fine conditional laws cancel in the two marginal
relative entropies.

Adding $Q$ to the conditioning by convexity and then applying
the chain rule gives
\begin{align*}
 \mathbb E K_i^P
 &\le \mathbb E\,\mathrm{KL}\big(\nu(A_i\mid T_i,Q,R)
                                  \,\|\,\mu_P(A_i\mid P_i)\big)\\
 &=\mathbb E\,\mathrm{KL}\big(\nu(A_i\mid P_i,Q)
                                  \,\|\,\mu_P(A_i\mid P_i)\big)
      + I(A_i;T_i\mid P_i,Q,R).
\end{align*}
Here $T_i$ determines $P_i$ and the shifts are independent of
the words. The last term is bounded by \eqref{eq:protocol-history}.
The first terms sum to at most
$\mathbb E\,\mathrm{KL}(\nu(P\mid Q)\|\mu_P)\le\mathcal B_N$
by \eqref{eq:protocol-budget}: the chain rule along $P$ retains
disjoint blocks of $m$ letters and discards the intervening terms.
The same argument applies to $Q$.

Finally, for any simultaneous messages $X,Y$ let $T$ include all
preceding messages and $R$. Since $X$ is determined by $(P,T)$
and $Y$ by $(Q,T)$, the chain rule gives
\[
 I(P;Q\mid T)=I(X,P;Y,Q\mid T)
 \ge I(X;Y\mid T)+I(P;Q\mid T,X,Y).
\]
Treat a single message as paired with a constant. Summing over
all transmissions and retaining $(X_i,Y_i)$ at every cut gives
\[
 \sum_i I(X_i;Y_i\mid T_i,R)\le I(P;Q\mid R)=I(P;Q)\le\mathcal B_N.
\]
Since at least $n/2$ cuts are active in expectation,
\begin{equation}\label{eq:protocol-total}
 \frac{\kappa^2}{2}\le\frac1n\sum_i\mathbb E C_i
 \le\frac{3\mathcal B_N}{n}+2\xi(S)+o(1).
\end{equation}
Fix $S$ so large that $2\xi(S)<\kappa^2/8$. For large $N$ this
gives $\mathcal B_N\ge\kappa^2 n/12$. As $n\ge aN/(2S)$, we may
take $\gamma=a\kappa^2/(24S)$.
\end{proof}

\begin{remark}
The lower bound in \eqref{eq:protocol-basic} is needed only for
$h=v_i(Q)$ on $E_N$ at each depth. Indeed, in the coarse label
and its prediction replace $d_i(w)$ by
$\max\{d_i(w),c_0e^{-\Lambda i}/2\}$. Neither value is changed
on $E_N$ for large $N$, since $d_i(u_i(P))/d_i(v_i(Q))=1+O(r_i)$.
Declare a cut inactive if $d_i(h_i)=0$; by the same Lipschitz
estimate this never occurs on $E_N$ for large $N$.
\end{remark}

\begin{remark}
For a Gibbs law with cylinder constant $C_{\rm G}$, potential
$\varphi$ and pressure $\mathcal P$, applying the cylinder bounds
at the same extension of the child and parent gives
$\kappa_m=C_{\rm G}^{-2}e^{-m(\|\varphi\|_\infty+|\mathcal P|)}$.
A law with density bounded by $M$ relative to $\mu$ gives $E_N$
probability at most $Me^{-\gamma N}$.
\end{remark}

\section{Escape of a conditioned rotation from subgroups}
\label{sec:escape}

Fix both ends of a return word and vary the middle. How likely
is the resulting rotation to lie close to a prescribed coset?
The estimate below is the input for the Fourier analysis in
Section~\ref{sec:flatten}.

Use the common mixing one-step presentation of
Sections~\ref{sec:shapes} and~\ref{sec:combine}, with the
normalization of Section~\ref{sec:coding} performed after blocking
and refinement. All lengths count steps in this presentation.
In particular, $m$ below is variable.

Let $G=\SO(n-1)$. Fix a prefix $w$ of length $p\ge0$ and a terminal
future $y$. Consider all admissible preimages
\[
 z=wUVy,\qquad |U|=|V|=m\ge1,
\]
with normalizing sum $Z=\sum_{U,V}p_{p+2m}(wUVy)$.
Assume $Z>0$ and assign each pair the probability
\[
 b_{UV}=\frac{p_{p+2m}(wUVy)}{Z}.
\]
The \emph{bridge law}
$\lambda_{w,y,m}$ is the distribution of the entire rotation
$H_{p+2m}(z)$ under these probabilities.

\begin{proposition}\label{prop:escape}
Suppose $n\ge4$ and assume the ergodicity hypothesis of
Theorem~\ref{thm:main}. There are $C,c,\kappa>0$ such that
for every proper closed connected subgroup $J<G$, every $g\in G$
and $0<r\le1$,
\[
 \lambda_{w,y,m}\{a:d_G(a,gJ)<r\}
 \le C(r^\kappa+e^{-cm}).
\]
The constants are uniform in $p,w,y,m$ and over the potentials
of Section~\ref{sec:uniform-weights}.
\end{proposition}

The idea is to turn proximity to $gJ$ into approximate agreement
between two vectors, one determined by each half of the word.
To apply Proposition~\ref{prop:protocol} we must separate the two
halves both in the rotation and in the probability estimate.

\subsection{The comparison at the middle of the word}

Fix the first symbol $\alpha$ of $V$ and place it at index zero.
A past $P$ and a future $Q$ through $\alpha$ determine a two-sided
code $x=(P,Q)$. Write $[U]$ for the past cylinder fixing positions
$-m,\ldots,-1$ in chronological order and $[V]$ for the future
cylinder fixing positions $0,\ldots,m-1$. Thus $[V]$ includes
the common symbol $\alpha$.

\begin{lemma}\label{lem:bridge-splitting}
For each $\alpha$ there is a Lipschitz comparison $D(P,Q)$ of
the unstable and stable lifts, independent of $w,y,m$. For fixed
$w,y,m,\alpha$ there are factors $G_1(U),G_2(V)$ such that for
every admissible $wUVy$ and \emph{every} completion
$(P,Q)\in[U]\times[V]$,
\begin{equation}\label{eq:centralbridge}
 H_{p+2m}(wUVy)=G_2(V)D(P,Q)^{-1}G_1(U)+O(\theta^m).
\end{equation}
The error is uniform in group distance, with $0<\theta<1$. The formula
holds in every dimension, without ergodicity, and also with the
return time included.
\end{lemma}

\begin{proof}
We keep time and rotation together, as in
Section~\ref{sec:coding}. Write $K=(r^{\rm old},H^{\rm old})$,
$d=(u,a)$ and $\widetilde K_k=(r_k,H_k)$, so that
\[
 \widetilde K_k(x^+)=d(T^kx)K_k(x)d(x)^{-1}.
\]
Here $K_k$ is the ordered product of $K$, with
$K_{-k}(x)=K_k(T^{-k}x)^{-1}$ for $k>0$. We use $D,G_1,G_2$
also for the corresponding elements of $\mathbb R\times G$.

For codes sharing the future or the past through zero, respectively,
the transports from $x$ to $x'$ are
\[
 L^s_{x,x'}=\lim_{k\to+\infty}K_k(x')^{-1}K_k(x),\qquad
 L^u_{x,x'}=\lim_{k\to-\infty}K_k(x')^{-1}K_k(x).
\]
The first limit is the common-future comparison of
Section~\ref{sec:coding}; the second follows by reversing time.
Both have exponentially small tails. Indeed, by bi-invariance
and H\"older continuity the successive differences at step $j$
are $O(\theta_0^j)$ for some $\theta_0<1$. For two pairs agreeing
through radius $s$, truncation at $q=\lfloor s/2\rfloor$ gives
a difference of order
$\theta_0^q+\sum_{j=0}^q\theta_0^{s-j}$.
Thus both transports are Lipschitz for $d_\theta$ after increasing
$\theta<1$ if necessary.

To see the geometric meaning, write $L^\star_{x,x'}=(\Delta,A)$
and let $t_k(x)$ be the time coordinate of $K_k(x)$. In the
corresponding time direction,
$t_k(x')+\Delta=t_k(x)+o(1)$. Thus $\Delta$ is the signed shift
in the splicing argument of Section~\ref{sec:coding}: blocking
takes a subsequence of the signed hitting times, and centered
refinement leaves those times unchanged. The rotation
coordinates of $K_k(x)$ and $K_k(x')(0,A)$ approach one another,
as do the section frames at $T^kx,T^kx'$. Since the gaps between
hits are bounded, $\Phi_\Delta s(x)$ and $s(x')A$ are asymptotic
in that direction, where $s$ denotes the section frame.
This characterizes the lifted transport.

Choose reference halves $P_0,Q_0$ at $\alpha$ and put
$x_P=(P,Q_0)$ and $x_Q=(P_0,Q)$. With origins at $x_P,x_Q$,
the unstable and stable lifts at $x$ have coordinates
$L^u_{x_P,x}$ and $(L^s_{x,x_Q})^{-1}$. The right multiplier $D$
from the first lift to the second therefore satisfies
\[
 D(P,Q)^{-1}=L^s_{x,x_Q}L^u_{x_P,x}.
\]
In particular, the time coordinate of $D$ is minus the sum of
the two signed shifts. This explains the inverse in
\eqref{eq:centralbridge} and fixes the sign for
Section~\ref{sec:scalar-bridge}.

First take $Q=Vy$ and complete the past before $wU$ using only
$w,U$. Put $j=p+m$, so $(T^{-j}x)^+=wUVy$. Splitting at zero gives
\[
 \widetilde K_{j+m}(wUVy)
 =\widetilde K_m(Q)d(x)K_j(T^{-j}x)d(T^{-j}x)^{-1}.
\]
Since $x,x_Q$ share their future,
$d(x)=d(x_Q)L^s_{x,x_Q}$ exactly, even after the future-dependent
roof correction. The $j$th approximant to the unstable transport
gives
\[
 K_j(T^{-j}x)K_j(T^{-j}x_P)^{-1}
 =L^u_{x_P,x}+O(\theta^j).
\]
Also $d(T^{-j}x)$ and $d(T^{-j}x_P)$ are $O(\theta^j)$ apart
since the codes agree through radius $j$. Substitution gives
\eqref{eq:centralbridge} in the product group, with error
$O(\theta^j)$ by bi-invariance and with
\[
 G_2(V)=\widetilde K_m(Q)d(x_Q),\qquad
 G_1(U)=K_j(T^{-j}x_P)d(T^{-j}x_P)^{-1}.
\]

Keep these factors fixed and vary the completions only in $D$.
The new rays retain $m$ past and $m-1$ future letters beyond
$\alpha$, so the extra error is $O(\theta^{m-1})=O(\theta^m)$.
This proves the lemma since $j\ge m$.
\end{proof}

\subsection{From a coset to the four corners}

\begin{proof}[Proof of Proposition~\ref{prop:escape}]
We use only the rotation coordinate of Lemma~\ref{lem:bridge-splitting}.

\medskip
\noindent\textit{Comparison with independent rays.}
Let $\mu_\alpha^-,\mu_\alpha^+$ be the past and future marginals
of $\widehat\nu$ given $x_0=\alpha$. We claim that for every
admissible pair with $V$ starting at $\alpha$,
\[
 b_{UV}\le C\nu[\alpha]\mu_\alpha^-[U]\mu_\alpha^+[V].
\]
Indeed, the uniform Gibbs estimates of
Section~\ref{sec:uniform-weights} give
\[
 p_{p+2m}(wUVy)
 =p_w(UVy)p_U(Vy)p_V(y)\asymp\nu[w]\nu[U]\nu[V].
\]
Write $\mathcal P$ for the backward Markov operator of
Section~\ref{sec:coding}. Since $p_w\asymp\nu[w]$ on its domain
$D_w$, we have
\[
 Z=(\mathcal P^{2m}p_w)(y)
 \ge c\nu[w](\mathcal P^{2m}\one_{D_w})(y)
 \ge c'\nu[w].
\]
For the last inequality, $D_w$ contains a one-symbol cylinder,
so primitivity gives a fixed $l$ with
$\mathcal P^l\one_{D_w}\ge(\inf p)^l$ everywhere. Applying
$\mathcal P^{2m-l}$ preserves this bound for $2m\ge l$.
For $2m<l$ one admissible path suffices since $Z>0$.
For the empty prefix take $p_w=\nu[w]=1$. Finally,
\[
 \nu[\alpha]\mu_\alpha^-[U]\mu_\alpha^+[V]
 =\frac{\nu[U\alpha]\nu[V]}{\nu[\alpha]}
 \asymp\nu[U]\nu[V],
\]
proving the claim.

\medskip
\noindent\textit{The vector test.}
By Lemma~\ref{lem:flat-detectors}, the fixed orthogonal
representation $\rho_0$ has a unit vector $v_J$ fixed by $J$,
with $\rho_0(G)v_J\subset\mathcal D$ independently of $J$.
If $d_G(H_{p+2m}(z),gJ)<r$, then \eqref{eq:subgroup-test} gives
\[
 \|\rho_0(H_{p+2m}(z))v_J-\rho_0(g)v_J\|\le Cr.
\]
Use \eqref{eq:centralbridge}, the Lipschitz continuity of $\rho_0$
and the isometry
$\rho_0(D(P,Q)G_2(V)^{-1})$. With
\[
 u(P)=\rho_0(G_1(U))v_J,\qquad
 v(Q)=\rho_0(G_2(V)^{-1}g)v_J,
\]
we obtain, for some uniform $C_0\ge1$,
\[
 \|u(P)-\rho_0(D(P,Q))v(Q)\|\le C_0(r+\theta^m).
\]
Here $G_1,G_2$ may be set equal to the identity when $wU$ or
$Vy$, respectively, is inadmissible: these are separate
restrictions by the one-step rule.

Denote this event on the completed rays by $E_\alpha$.
Every bridge word in the tube contributes its \emph{entire}
product cylinder $[U]\times[V]$ to $E_\alpha$. These cylinders
are disjoint for fixed $\alpha$, so the preceding comparison gives
\[
 \lambda_{w,y,m}\{a:d_G(a,gJ)<r\}
 \le C\sum_\alpha\nu[\alpha]\,
       (\mu_\alpha^-\otimes\mu_\alpha^+)(E_\alpha).
\]
Only the auxiliary laws on the right require independence.

\medskip
\noindent\textit{Application of Proposition~\ref{prop:protocol}.}
Put $N=\lfloor-\log(C_0(r+\theta^m))\rfloor$ and suppose $N$
is large. Use the comparison $\rho_0\circ D$, the orbit
$\rho_0(G)v_J$, $\sigma=1$, $\Lambda=D_*$ and $0<2aD_*<1$.
Then \eqref{eq:protocol-close} holds by the choice of $N$.

Count prefixes outwards from $\alpha$, excluding $\alpha$ itself.
The child bounds follow from Section~\ref{sec:uniform-weights}.
By splicing and full Gibbs support, a prefix product at depth $i$
realizes all continuations of the centered word $x_{-i}\ldots x_i$.
Choose the pivot $(p_0,q_0)$ of Lemma~\ref{lem:plaque-balls}
using only this word. In endpoint coordinates
$D=h_i(P)^{-1}R_i(P,Q)k_i(Q)$
by \eqref{eq:shapes-central}--\eqref{eq:shapes-composition}.
Thus, writing $B_{p_0,q_0}$ for \eqref{eq:shapes-root} computed
with $R_i$, the rooted operator of Section~\ref{sec:entropy} is
\[
 \rho_0\big(k_i(q_0)^{-1}B_{p_0,q_0}(P,Q)k_i(q_0)\big).
\]
The conjugating element is constant on this product and preserves
$\mathcal D$ under $\rho_0$. Hence \eqref{eq:shapes-absolute}
and the lower bound \eqref{eq:shapes-lower} obtained from
Proposition~\ref{prop:local-lower} in Section~\ref{sec:shapes}
give \eqref{eq:protocol-basic}.

For each sampled pair, the good-depth estimate at the end of
Section~\ref{sec:shapes} holds at more than half the depths in
$[aN,2aN]$, simultaneously for all vectors in $\mathcal D$.
In particular, at each such depth we may choose
\[
 v_i(Q)=\rho_0\big(D(p_0,q_0)^{-1}D(p_0,Q)\big)v(Q)
 \in\mathcal D
\]
and hold it fixed as the test rays vary. Since an $s$-child fixes
$s$ further endpoint symbols, this gives \eqref{eq:protocol-shape}.

Proposition~\ref{prop:protocol} now bounds each product probability
by $e^{-\gamma N}$, uniformly in $\alpha,J,g$ and the outer factors.
Summing and using $e^{-N}\le eC_0(r+\theta^m)$ gives
\[
 \lambda_{w,y,m}\{a:d_G(a,gJ)<r\}
 \le C'e^{-\gamma N}\le C''(r^\gamma+\theta^{\gamma m}).
\]
This proves the assertion with $\kappa=\gamma$ and
$c=\gamma|\log\theta|$, increasing the constant for $N$ below
the threshold.
\end{proof}

\section{A Fourier estimate for a conditional rotation law}
\label{sec:flatten}

The rotation and the return time of a bridge may be correlated.
We therefore need cancellation even when each rotation is given
an arbitrary complex weight of modulus at most one.

Let $G$ be a compact connected semisimple Lie group with a
bi-invariant Riemannian metric and Haar probability $dg$. Write
$D=\dim G$, $A^{(r)}$ for the open $r$-neighborhood of $A$ and
$N_r(A)$ for the least number of open $r$-balls covering $A$,
with centers anywhere in the ambient space. For a complex
measure $\xi$ put
\[
 \widehat\xi(\rho)=\int_G\rho(g)\,d\xi(g).
\]
For an irreducible unitary representation $\rho$, set
$k=2+|\lambda_\rho|$, where $\lambda_\rho$ is the highest weight
on the simply connected cover, with the norm induced by the metric.

\begin{lemma}\label{lem:one-law}
Fix $C,\kappa>0$ and put $\delta=c_0/k$, with $c_0>0$ sufficiently
small depending only on $G$ and its metric. Suppose a probability
$\mu$ satisfies
\begin{equation}\label{eq:allscales}
 \mu((xJ)^{(r)})\le Cr^\kappa\qquad(\delta\le r\le1)
\end{equation}
for every $x\in G$ and every proper closed connected subgroup $J$.
Then for every complex measure $\xi$ with $|\xi|\le\mu$,
\[
 \|\widehat\xi(\rho)\|_{\rm op}\le C'k^{-\eta},
\]
where $C',\eta>0$ are independent of $\rho,\mu,\xi$.
\end{lemma}

To see the strength of this estimate, note that
\[
 \sup_{|\xi|\le\mu}\|\widehat\xi(\rho)\|_{\rm op}
 =
 \sup_{\|v\|=\|w\|=1}\int_G|\langle\rho(g)v,w\rangle|\,d\mu(g),
\]
since a measurable phase can align any one matrix coefficient.
For a circle character this supremum is one. In the semisimple
case, product growth makes a bounded convolution power less
concentrated. Plancherel's identity then turns the growth of
$\dim\rho$ into Fourier decay.

\subsection{From nonconcentration to product growth}

We may take $C\ge1$, so \eqref{eq:allscales} holds also for $r>1$.
Let $\omega$ be any probability satisfying \eqref{eq:allscales}
at scale $\delta$. We first show that a small set carrying
appreciable mass at this scale must grow under multiplication.

\begin{lemma}\label{lem:bridge-growth}
There are an identity neighborhood $U$ and $\tau>0$ such that,
for all small $\delta$, if $W\subset U$ satisfies
\[
 N_\delta(W)\le\delta^{-D+1/4},\qquad
 \omega((tW)^{(\delta)})\ge\delta^\tau
 \quad\text{for some }t\in G,
\]
then $N_\delta(W^3)\ge\delta^{-\tau}N_\delta(W)$.
\end{lemma}

\begin{proof}
Since the Lie algebra of $G$ is perfect, apply the product theorem
of He and de Saxc\'e~\cite[Theorem~1.2]{HdS} with
$\kappa_0=\min\{\kappa,1/4\}$. Let $U$ and $0<\sigma<1$ be its
neighborhood and exponent, decreasing the exponent if necessary.
Choose $0<\tau<\min\{\sigma,\kappa\sigma\}$.

The size hypothesis holds by assumption. For every proper closed
connected normal subgroup $L$, an $r$-ball in $G/L$ lifts to an
$r$-tube about a coset of $L$. Thus an $r$-cover of the projection
of $W$ gives a cover of $(tW)^{(\delta)}$ by the same number of
$2r$-tubes when $r\ge\delta$. For $\delta\le r\le1$ this gives
\[
 N_r(\pi_{G/L}W)\ge\frac{\delta^\tau}{C(2r)^\kappa}
 \ge\delta^\sigma r^{-\kappa_0}.
\]
For $r>1$ the last bound is automatic. Finally, fix any proper
closed connected subgroup $J$. If $d_G(w,J)\le\delta^\sigma$
for every $w\in W$, then
\[
 \delta^\tau\le\omega((tJ)^{(2\delta^\sigma)})
 \le C(2\delta^\sigma)^\kappa<\delta^\tau
\]
for small $\delta$. This verifies the escape hypothesis even for
nonnormal $J$. The theorem gives the conclusion with $\sigma$
in place of $\tau$, hence also with $\tau$.
\end{proof}

\subsection{Flattening by convolution}

Let $B_\delta(g)$ be the open ball about $g$ and put
$P_\delta=\one_{B_\delta(1)}/|B_\delta(1)|$, where $|\cdot|$
denotes Haar volume. The density
$h=\omega*P_\delta$ measures concentration at scale $\delta$:
$h(g)=\omega(B_\delta(g))/|B_\delta(1)|$.

\begin{lemma}\label{lem:bridge-flattening}
For some $\epsilon>0$ and all sufficiently small $\delta$, every
probability $\omega$ satisfying \eqref{eq:allscales} obeys
\begin{equation}\label{eq:lyflat}
 \|h\|_2\ge\delta^{-1/4}
 \quad\Longrightarrow\quad
 \|h*h\|_2\le\delta^\epsilon\|h\|_2.
\end{equation}
\end{lemma}

\begin{proof}
We adapt the flattening argument of Benoist and de
Saxc\'e~\cite[Lemma~2.5]{BdS}. If convolution barely reduces
the norm, many pairs have nearly the same product. This produces
an approximate subgroup, contradicting Lemma~\ref{lem:bridge-growth}.

Put $H=\|h\|_2\ge\delta^{-1/4}$ and suppose
$\|h*h\|_2\ge H/K$, where $K=\delta^{-\epsilon}\ge2$.
We choose $\epsilon$ at the end; the exponents in $K^{O(1)}$
are independent of $\epsilon,\delta,\omega$.

\smallskip
\noindent\textit{One range of densities.}
Set $L=64K^2$, $A=\{h>H^2/L\}$ and
$f=h\one_{\{H^2/L<h\le LH^2\}}$. The discarded lower part
has $L^2$ norm at most $H/\sqrt L$, since $\int h=1$, and the
upper part has $L^1$ norm at most $1/L$, since $\int h^2=H^2$.
Young's inequality gives
\[
 \|h*h-f*f\|_2\le2H(L^{-1/2}+L^{-1})\le H/(2K).
\]
As $\|f*f\|_2\le\|f\|_1H$ and $f\le LH^2\one_A$, it follows that
\[
 |A|^{1/2}H\ge\|f\|_1\ge(2K)^{-1},\qquad
 \|\one_A*\one_A\|_2\ge(2KL^2H^3)^{-1}.
\]

Put $M=\delta^{-D}H^{-2}$, the number of $\delta$-balls suggested
by a density of height $H^2$ on a set of volume $H^{-2}$.
For any $T\subset A$,
\[
 \omega(T^{(\delta)})\gg \frac{N_\delta(T)}{LM}.
\]
Indeed, the $\delta$-balls about a maximal $\delta$-separated
subset of $T$ cover $T$, have bounded overlap by volume comparison,
and each has mass $\gg\delta^D H^2/L$. Applying this to $A$ and
using $N_\delta(A)\gg\delta^{-D}|A|$ gives
\[
 K^{-O(1)}M\le N_\delta(A)\le K^{O(1)}M .
\]

\smallskip
\noindent\textit{From many coincidences to small tripling.}
Let $E_\delta(A)$ be the $\delta$-covering number, in the sum
metric, of quadruples in $A^{\times4}$ with $d_G(ab,a'b')\le\delta$.
Projecting the exact solutions onto $(a,b,a')$ gives a set of
volume
\[
 \int_{A^{\times3}}\one_A((a')^{-1}ab)\,da\,db\,da'
 =\|\one_A*\one_A\|_2^2 .
\]
Each covering ball projects to volume $O(\delta^{3D})$, so
\[
 E_\delta(A)\gg\delta^{-3D}\|\one_A*\one_A\|_2^2
 \ge K^{-O(1)}M^3\ge K^{-O(1)}N_\delta(A)^3 .
\]
Tao's metric Balog--Szemer\'edi--Gowers theorem
\cite[Theorem~6.10]{Tao}, in the form
\cite[Theorem~2.7]{BdS}, gives a symmetric approximate subgroup
$S$, a finite set $X$ and $x\in G$ with
\[
 \begin{aligned}
 &S^2\subset XS,\qquad \#X\le K^{O(1)},\\
 &N_\delta(S)\le K^{O(1)}M,\qquad
 N_\delta(A\cap xS)\ge K^{-O(1)}M .
 \end{aligned}
\]

Let $U,\tau$ be as in Lemma~\ref{lem:bridge-growth}.
Cover $G$ by finitely many balls $B$ so small that $B^{-1}B\subset U$.
For one of them $T=A\cap xS\cap B$ has
$N_\delta(T)\ge K^{-O(1)}M$. Fix $t\in T$ and put
$W=t^{-1}T\subset S^2\cap U$. The mass bound above gives
$\omega((tW)^{(\delta)})\ge K^{-O(1)}$. Moreover,
$W^3\subset S^6\subset X^5S$, so
\[
 N_\delta(W^3)\le K^{O(1)}M
 \le K^{O(1)}N_\delta(W).
\]
Also $N_\delta(W)=N_\delta(T)\le N_\delta(S)$ since $T\subset xS$,
and $M\le\delta^{-D+1/2}$. Choose $\epsilon$ so small that each
loss $K^{O(1)}$ above is less than $\delta^{-\min\{1/4,\tau\}}$
for small $\delta$. Then $W$ satisfies both hypotheses of
Lemma~\ref{lem:bridge-growth}, but
$N_\delta(W^3)<\delta^{-\tau}N_\delta(W)$, a contradiction.
\end{proof}

\subsection{The Fourier estimate}

\begin{proof}[Proof of Lemma~\ref{lem:one-law}]
It suffices to consider large $k$. Inversion and translation on
either side preserve \eqref{eq:allscales}, since they carry cosets
to cosets in the same family. Averaging translates shows that
convolution on either side by any probability also preserves it.

Let $\check\mu$ be the image of $\mu$ under inversion and set
\[
 \lambda=\mu*\check\mu,\qquad h=\lambda*P_\delta .
\]
The powers below use just this one law; we assume no independence
of successive rotations along a trajectory. Since $P_\delta$ is
central, each $h^{*m}$ is of the form $\omega*P_\delta$ with
$\omega=\lambda^{*m}*P_\delta^{*(m-1)}$ satisfying
\eqref{eq:allscales}. Here the zeroth power is the point mass at
the identity. Thus $M_j=\|h^{*2^j}\|_2$ is nonincreasing by
Young's inequality, and \eqref{eq:lyflat} gives
\[
 M_j\ge\delta^{-1/4}\quad\Longrightarrow\quad
 M_{j+1}\le\delta^\epsilon M_j .
\]
Since $\|h\|_2\ll\delta^{-D/2}$, taking $\ell=2^j$ with fixed
$j>D/(2\epsilon)$ gives
\[
 \|h^{*\ell}\|_2\le\delta^{-1/4}.
\]

Write $\xi^*$ for inversion followed by complex conjugation.
The key point is that for
\[
 F=((\xi*\xi^*)*P_\delta)^{*\ell}
 \quad\text{we have}\quad |F|\le h^{*\ell},
\]
since total variation of a convolution is bounded by the convolution
of the total variations. On the other hand, putting
$A=\widehat\xi(\rho)$ and $\widehat P_\delta(\rho)=s_\rho I$
by Schur's lemma, we have
\[
 \widehat F(\rho)=s_\rho^\ell(AA^*)^\ell.
\]
Positivity gives $\|(AA^*)^\ell\|_{\rm op}=\|A\|_{\rm op}^{2\ell}$.

We use two elementary representation estimates. The Casimir formula
gives $\operatorname{Cas}(\rho)\ll k^2$, hence
$\|d\rho(X)\|_{\rm op}\ll k|X|$ by summing the squared derivatives
over an orthonormal basis. Integration along geodesics gives
$|1-s_\rho|\ll k\delta$, so $|s_\rho|\ge1/2$ for our choice of
$c_0$. Also $\dim\rho\gg k$: some simple coroot pairs with
$\lambda_\rho$ to order $k$, since the simple coroots form a basis.
The corresponding factor in the Weyl dimension formula grows
at least linearly in $k$, and all other factors are at least one.

Keeping the $\rho$-term in Plancherel's identity gives
\[
 2^{-\ell}\sqrt{\dim\rho}\,\|A\|_{\rm op}^{2\ell}
 \le\sqrt{\dim\rho}\,\|\widehat F(\rho)\|_{\rm HS}
 \le\|F\|_2\le\delta^{-1/4}.
\]
Since $\delta=c_0/k$, this gives $\|A\|_{\rm op}\ll k^{-1/(8\ell)}$.
For bounded $k$ use $\|A\|_{\rm op}\le1$.
\end{proof}

\section{Transfer estimates in the polynomial frequency range}
\label{sec:powers}

At representation frequency $k$, we gain a factor $k^{-\eta}$
in $O(\log k)$ returns. Fixing a prefix makes the input nearly constant.
Averaging over the remaining free symbols then gives cancellation
in the supremum norm. A final stretch of returns transfers this
gain to the Lipschitz seminorm.

Let $G=\SO(n-1)$ and let $\rho$ be an irreducible unitary
representation of $G$. For $z=\sigma+ib$ put
\[
 k=2+\sqrt{\operatorname{Cas}(\rho)},\qquad Q=1+k+|b|,
 \qquad r_-=\inf r,\quad r_+=\sup r.
\]
On Lipschitz functions of the future with values in the
representation space, set
\[
 T_{z,\rho}f(x)=\sum_{Ty=x}p(y)e^{-zr(y)}\rho(H(y))f(y),
 \qquad \|f\|_Q=\|f\|_\infty+Q^{-1}[f]_\theta,
\]
where $[\,\cdot\,]_\theta$ is the Lipschitz seminorm for $d_\theta$.

\begin{proposition}\label{prop:powers}
Suppose $n\ge4$ and assume the ergodicity hypothesis of
Theorem~\ref{thm:main}. In the presentation of
Section~\ref{sec:escape}, for every $A_0,P_0>0$ there are
$c,C,B>0$ such that for every nontrivial $\rho$,
\[
 \|T_{z,\rho}^q\|_{Q\to Q}\le Ck^B e^{-cq}
 \qquad(q\ge0,\ |\sigma|\le c,\ |b|\le A_0 k^{P_0}).
\]
The constants are uniform over the potentials of
Section~\ref{sec:uniform-weights} and for finite direct sums
of copies of $\rho$.
\end{proposition}

\subsection{The Lasota--Yorke inequality}

The following estimate requires no ergodicity assumption.
It holds in every dimension, also for circle characters and
the trivial representation, on any one-step presentation
satisfying \eqref{eq:distortion}.
For $|\sigma|\le1$, all $b\in\mathbb R$ and $j\ge0$,
\begin{equation}\label{eq:comb-LY}
 \begin{aligned}
 \|T_{z,\rho}^j f\|_\infty
 &\le e^{|\sigma|r_+j}\|f\|_\infty,\\
 Q^{-1}[T_{z,\rho}^j f]_\theta
 &\le e^{|\sigma|r_+j}
 \big(C_1\|f\|_\infty+\theta^j Q^{-1}[f]_\theta\big).
 \end{aligned}
\end{equation}

Put $a=|\sigma|r_+$ and $L=e^{-a}T_{z,\rho}$. For $j\ge1$,
iteration with the last return acting on the left gives
\[
 L^j f(x)=\sum_{|w|=j}p_w(x)A_w(x)f(wx),\qquad
 A_w(x)=e^{-zr_j(wx)-aj}\rho(H_j(wx)),
\]
where we sum over admissible words. Since
$|e^{-zt-aj}|\le1$ on $[jr_-,jr_+]$, the matrices have norm
at most one. The supremum bound follows from $\sum_w p_w(x)=1$.

For an orthonormal basis $(X_i)$ of the Lie algebra,
\[
 \|d\rho(X)v\|^2\le |X|^2\sum_i\|d\rho(X_i)v\|^2
 =|X|^2\operatorname{Cas}(\rho)\|v\|^2.
\]
Thus $\|\rho(g)-\rho(g')\|_{\rm op}\le k d_G(g,g')$ by
integration along a minimizing geodesic. If $x_0=x'_0$, the
same words are admissible at $x$ and $x'$. Write $d=d_\theta(x,x')$.
By \eqref{eq:distortion} and the derivative bound $|z|$ for
$t\mapsto e^{-zt-aj}$ on the above interval,
\[
 |p_w(x)-p_w(x')|\le Cp_w(x)d,\qquad
 \|A_w(x)-A_w(x')\|_{\rm op}\le C Qd.
\]
Since $d_\theta(wx,wx')=\theta^j d$, replacing $f(wx)$ by
$f(wx')$ costs at most $\theta^j[f]_\theta d$ after summation.
Changing the matrices
and probabilities costs at most $C_1Q\|f\|_\infty d$.
If $x_0\ne x'_0$, then $d=1$ and the supremum bound suffices.
This proves \eqref{eq:comb-LY}.

\subsection{Cancellation on a bridge}

For large $k$ we use Lemma~\ref{lem:one-law}. For bounded $k$
we use Proposition~\ref{prop:escape} directly: equality in the
matrix coefficient bound forces the rotation to send one
prescribed line to another.

\begin{lemma}\label{lem:bridge-decay}
Suppose $n\ge4$ and assume the ergodicity hypothesis of
Theorem~\ref{thm:main}. There are $D_1,\eta>0$ such that for
every nontrivial irreducible $\rho$, every bridge law of
Section~\ref{sec:escape} and every complex measure $\xi$ on $G$,
\[
 m\ge D_1\log k,\quad |\xi|\le\lambda_{w,y,m}
 \quad\Longrightarrow\quad
 \|\widehat\xi(\rho)\|_{\rm op}\le k^{-2\eta}.
\]
\end{lemma}

\begin{proof}
Write $k_\lambda=2+|\lambda_\rho|$ for the parameter in
Section~\ref{sec:flatten}. The Casimir formula
\[
 \operatorname{Cas}(\rho)
 =|\lambda_\rho|^2+2\langle\lambda_\rho,\varpi\rangle,
\]
where $\varpi$ is the half-sum of the positive roots, gives
$k_\lambda\asymp k$: the second term is nonnegative and
$O_G(|\lambda_\rho|)$.

Let $c_e,\kappa$ be the exponents in Proposition~\ref{prop:escape}.
Choose $D_1>\kappa/c_e$. For large $k$ and $m\ge D_1\log k$,
\[
 e^{-c_e m}\le k^{-c_eD_1}\le\delta^\kappa,
 \qquad \delta=c_0/k_\lambda.
\]
Thus \eqref{eq:allscales} holds for $\lambda_{w,y,m}$ at every
scale $r\in[\delta,1]$, uniformly in $w,y$ and the potential.
Lemma~\ref{lem:one-law} gives a bound $Ck^{-\eta_0}$, hence
$k^{-\eta_0/2}$ for $k$ above a fixed threshold.

Fix one of the finitely many remaining nontrivial types.
For unit vectors $v,u$ put $F_{v,u}(g)=|\langle\rho(g)v,u\rangle|$.
Equality $F_{v,u}(g)=1$ means that $\rho(g)\mathbb C v=\mathbb C u$.
The equality set is therefore empty or a left coset of
$J_v=\operatorname{Stab}_G(\mathbb C v)$. This subgroup is
proper: an invariant line would make $\rho$ a character by
irreducibility, and a connected semisimple group has no
nontrivial characters.

Since $J_v$ is a compact Lie group, the equality set is a
finite union of cosets of $J_v^\circ$. For this pair $(v,u)$,
take the union $O$ of open $r$-neighborhoods of these cosets.
By Proposition~\ref{prop:escape}, first choosing $r$ small
and then $m_0$ large gives $\lambda_{w,y,m}(O)\le1/2$ for
all $m\ge m_0$. If the equality set is empty take $O=\varnothing$.
On the compact set $G\setminus O$, continuity gives
$F_{v',u'}\le1-2\gamma$ for some $\gamma>0$ and all unit pairs
near $(v,u)$. Hence
\[
 |\langle\widehat\xi(\rho)v',u'\rangle|
 \le\int_G F_{v',u'}\,d\lambda_{w,y,m}\le1-\gamma.
\]
A finite cover of the product of unit spheres gives
$\|\widehat\xi(\rho)\|_{\rm op}\le1-\gamma$ for all $m\ge m_0$,
after decreasing $\gamma$ and increasing $m_0$. We may take
these constants common to the remaining types, since bounded
highest weights form a finite set.
Increase $D_1$ so that $D_1\log k\ge m_0$ for these types and
choose $0<2\eta\le\eta_0/2$ small enough that
$1-\gamma\le k^{-2\eta}$ for each of them.
\end{proof}

\subsection{Contraction in logarithmically many returns}

\begin{proof}[Proof of Proposition~\ref{prop:powers}]
Continue to write $L=e^{-a}T_{z,\rho}$, with $a=|\sigma|r_+$
and $|\sigma|\le1$. Fix $M\ge\max\{4,2C_1\}$ and put
\[
 \|f\|_*=\max\{\|f\|_\infty,(MQ)^{-1}[f]_\theta\}.
\]
Then $\|f\|_*\le\|f\|_Q\le(1+M)\|f\|_*$, and
\eqref{eq:comb-LY} gives $\|L^s\|_{*\to *}\le2$ for every $s\ge0$.

Take $m=\lceil D_1\log k\rceil$ as in Lemma~\ref{lem:bridge-decay}
and let $p$ be the least nonnegative integer such that
\[
 M Q\theta^p\le (1-2^{-\eta})k^{-\eta}.
\]
In particular $\theta^p\le k^{-\eta}/4$. Since
$Q\le (2+A_0)k^{\max\{1,P_0\}}$, we have $p=O(\log k)$.
This is the only use of the restriction on $b$.

Set $j=p+2m$ and fix a terminal future $y$. Give the preimages
$x=wUVy$, with $|w|=p$ and $|U|=|V|=m$, probabilities $p_j(x)$.
Write $Z_w$ for the probability of the prefix $w$ and $\pi_w$
for the conditional law of $x$ given $w$, omitting zero weights.
Define
\[
 \xi_w=(H_j)_*\big(e^{-zr_j-aj}\pi_w\big).
\]
Since the weight has modulus at most one,
$|\xi_w|\le(H_j)_*\pi_w=\lambda_{w,y,m}$, regardless of the
dependence between the return time and the rotation.

Choose $x_w\in[w]$. Replacing $f(x)$ by $f(x_w)$ gives
\[
 \left\|L^j f(y)-\sum_w Z_w\widehat{\xi_w}(\rho)f(x_w)\right\|
 \le\theta^p[f]_\theta.
\]
For $\|f\|_*\le1$, Lemma~\ref{lem:bridge-decay} and
$\sum_w Z_w=1$ now give
\[
 \|L^j f\|_\infty\le k^{-2\eta}+MQ\theta^p\le k^{-\eta},
\]
where the last inequality uses $k\ge2$.

The supremum norm cannot increase under $L$. Apply
\eqref{eq:comb-LY} for a further $p$ returns. Since
$\|L^j f\|_*\le2$, for $J=j+p$ we obtain
\[
 (MQ)^{-1}[L^J f]_\theta
 \le (C_1/M)\|L^j f\|_\infty+2\theta^p\le k^{-\eta}.
\]
Thus $\|L^J\|_{*\to *}\le k^{-\eta}$ with $J\le D\log k$
for a uniform $D$. Since $\lfloor q/J\rfloor\ge q/(D\log k)-1$,
bounding the incomplete block by $2$ gives
\[
 \|L^q\|_{*\to *}
 \le 2k^{-\eta\lfloor q/J\rfloor}
 \le 2k^\eta e^{-\eta q/D}.
\]
Returning to $T_{z,\rho}$ and $\|\cdot\|_Q$ gives
\[
 \|T_{z,\rho}^q\|_{Q\to Q}
 \le 2(1+M)k^\eta e^{-(\eta/D-|\sigma|r_+)q}.
\]
Take $B=\eta$ and $c=\min\{1,\eta/(D(1+r_+))\}$.
For several copies of $\rho$ the Fourier matrices are tensored
with the identity, and all function estimates use the Hilbert
norm of the full vector. The constants are therefore unchanged.
\end{proof}

\clearpage
\part{Cancellation for real phases}\label{part:phases}

For a circle character the representation space is itself a
complex line. An arbitrary phase could cancel the character
exactly, so the argument of Part~\ref{part:rotations} stops here.
In dimension three we use the fact that the two factors combine
to give a single exponential whose phase is a linear combination
of time and angle. For observations on the base, time alone
suffices. Time also supplies the cancellation in
higher dimensions when its frequency is large compared with
the representation frequency.

Recall the example $K(x,y)=xy$ in the introduction. At a given
frequency we could halve the width of a rectangle and double
its height without changing the maximum of $|\Delta K|$.
For the actual phase we have no such rule. We seek, along a
typical pair of histories and at frequency $\lambda$, at least
$c\log\lambda$ rectangles of different shapes on which
\[
 c_*\le \lambda\sup|\Delta K|\le \tfrac12.
\]
The lower bound gives a definite separation of the phases at
some four corners. The upper bound makes sure that this
separation survives reduction modulo $2\pi$.

There are two steps. In Sections~\ref{sec:scalar-setup}--\ref{sec:scales}
we find the rectangles by comparing two descriptions of the
same phase, one at the middle of an orbit segment and one at
its ends. In Section~\ref{sec:adaptive-fup} we combine the
cancellations they give. As we read more of the past we group
futures together, allowing the grouping to depend on the past
already read. This proves Proposition~\ref{prop:scalar-op} for
independent past and future rays. Section~\ref{sec:scalar-bridge}
restores the conditional probabilities of the return words and
completes the transfer estimates.

\section{Real phases and oscillation on rectangles}
\label{sec:scalar-setup}

Fix a middle symbol $a$. A past $P=(\ldots,p_{-1},a)$ determines
an unstable plaque and a future $Q=(a,q_1,\ldots)$ a stable
plaque. At their intersection write $\mathcal U$ and $\mathcal S$
for the respective normalized lift values. As in
Remark~\ref{rem:shapes-additive}, put
\[
 K(P,Q)=\langle\xi,\mathcal S-\mathcal U\rangle,\qquad
 \mathcal S-\mathcal U=
 \begin{cases}
   \tau & \text{for time alone},\\
   (\tau,\psi) & \text{for time and angle in dimension three},
 \end{cases}
\]
where $\xi$ is a unit vector in $\mathbb R$ or $\mathbb R^2$.
We lift the angles to small real values on the graph disks
\emph{before} restricting to symbolic cylinders. For instance,
the factor $e^{\mathrm i(\omega\tau-\ell\psi)}$ in
Section~\ref{sec:scalar-bridge} corresponds to
$\lambda\xi=(\omega,-\ell)$, where $\omega$ denotes the
temporal frequency.

Let $\mu_-,\mu_+$ be the marginal laws of $P,Q$ under the Gibbs
measure conditioned on $x_0=a$. We first work with their product.
The rays need not be conditionally independent; we restore the
return weights in Section~\ref{sec:scalar-bridge}.

\begin{proposition}\label{prop:scalar-op}
After a fixed finite refinement, the operator
\[
 T_{\lambda,\xi}f(P)=\int e^{\mathrm i\lambda K(P,Q)}f(Q)\,d\mu_+(Q)
\]
from $L^2(\mu_+)$ to $L^2(\mu_-)$ has norm at most
$C\lambda^{-\eta}$ for $\lambda\ge2$, where $C,\eta>0$ are
uniform in $a$, $\xi$ and $V\in\mathcal V_{\beta,A}$.
\end{proposition}

\begin{remark}\label{rem:scalar-arbitrary-input}
Proposition~\ref{prop:scalar-op} allows any $f\in L^2(\mu_+)$,
even one depending on $\lambda$. To see why averaging over the
past matters, fix $P_0$ and take
$f(Q)=e^{-\mathrm i\lambda K(P_0,Q)}$. Then $\|f\|_2=1$ and
$T_{\lambda,\xi}f(P_0)=1$. The same choice of $f$, however,
must serve for every past $P$.

Consider the simplest example,
\[
 B=\frac12\begin{pmatrix}1&1\\1&-1\end{pmatrix}.
\]
For every $v=(v_1,v_2)\in\mathbb C^2$ we have
\[
 \|Bv\|_2^2
 =\frac14\bigl(|v_1+v_2|^2+|v_1-v_2|^2\bigr)
 =\frac12\|v\|_2^2.
\]
The two entries add in the first row and subtract in the second.
Thus the same contraction holds whether or not $v_1$ and $v_2$
are close.

In Section~\ref{sec:adaptive-fup} we use the four corners of a
rectangle to bound the largest singular value of a local matrix.
This gives a contraction for every input vector. The resulting
operator norm estimate is uniform in the depth of the finite
cylinders used to approximate the kernel. At each depth the
approximating operator acts on $f$ through its cylinder averages,
and taking these averages can only decrease the $L^2$ norm.
For fixed $\lambda$ the kernels converge uniformly, so the estimate
passes to the limit without any assumption of local constancy on $f$.
\end{remark}

\begin{remark}\label{rem:scalar-disconnected}
The proof of Proposition~\ref{prop:scalar-op} allows both the
Markov rectangles and the images of cylinders to be disconnected.
After refinement, each edge specifies a local hit between smooth
transverse disks. By transversality this hit extends smoothly to
a neighborhood of the coded set
(Section~\ref{sec:dec17-profile}). Points in this neighborhood
need not follow the prescribed itinerary. We never differentiate
the first-return map across a Markov boundary.

In Section~\ref{sec:real-strips} we use these continuations to
construct the two lifts on full plaque disks. Thus, after the
initial choice of gauge in Lemma~\ref{lem:strip-quotient}, the
functions $F(p,q)=U_p(q)$ and $G(p,q)=T_q(p)$ are defined on
the whole product $B_1^2$. Convolving $F$ with a smooth kernel
and cutting off the result gives a common smooth gauge that
approximates both functions on $B_{3/4}^2$. At each intersection
we subtract the same value from both lifts, preserving their
difference. The ensuing interpolation takes place along full
plaques. No extension or smoothing of the input $f$ is needed.

Working on full disks introduces the geometric oscillation $d^+$
of \eqref{eq:strip-action} into Lemma~\ref{lem:strip-quotient}.
How can we control it in terms of the symbolic oscillation
$d(i,j)$ defined below? The key is \eqref{eq:decomp-dominate}
in the proof of Proposition~\ref{prop:decompose}. Under the
hypotheses of that proposition,
\[
 d^+(i_0-h,j_0-h)
 \le d(i_0-u,j_0-v)\le A e^{8Dn}d(i,j)
 \qquad (0\le h\le n).
\]
For the first inequality we shorten the word at both ends.
As in Lemma~\ref{lem:plaque-balls}, each marker provides a
pair of plaque balls in the interior of a rectangle. We carry
the stable label disk forward to the left marker and the unstable
label disk backward to the right marker. Contraction puts each
disk inside the corresponding ball, so splicing realizes all four
corners in the shorter cylinder. The record condition
\eqref{eq:decomp-record} gives the second inequality. We can
therefore iterate Lemma~\ref{lem:strip-quotient} and use the
contraction along the remaining outer symbols to make the
Taylor remainder small relative to $d(i,j)$.
\end{remark}

Adding a real function of the form $u(P)+v(Q)$ to $K$
does not change the operator norm, since the resulting
factors have modulus one and can be absorbed into the
input and output. We therefore consider the mixed difference
\[
 \Delta K(p,p';q,q')
 =K(p,q)-K(p',q)-K(p,q')+K(p',q'),
\]
which is the component in direction $\xi$ of the displacement
around the corresponding rectangle. The ratio of the products
of the kernel values along the two diagonals is
$e^{\mathrm i\lambda\Delta K}$. Thus, to obtain cancellation,
we seek rectangles on which $\lambda\Delta K$ stays uniformly
away from $2\pi\mathbb Z$.

Write $[P]_i,[Q]_j$ for the cylinders obtained by fixing $i$ left
and $j$ right edges from $a$, each edge representing $m$ returns.
Along $(P,Q)$ put
\[
 d(i,j)=\max_{\substack{p,p'\in[P]_i\\q,q'\in[Q]_j}}
                 |\Delta K(p,p';q,q')|.
\]
The maximum exists by continuity and compactness. It depends
only on the two prefixes and is nonincreasing in each depth.

Set $N=\lfloor\log\lambda\rfloor$. For a typical pair of rays
we seek at least $\alpha N$ distinct left depths $i$ at which
some $j$ gives $c_*\le\lambda d(i,j)\le1/2$. A single step may
skip this range, and the maximizing rays may have zero mass.
We introduce a majorant that cannot drop abruptly and controls
variation near the four corners. We then compare it with $d$
at the relevant scales outside a short list of rows and columns.
Section~\ref{sec:scales} finds the required depths.
Section~\ref{sec:adaptive-fup} combines the local contractions
to give exponential decay in $N$, hence the power saving in
Proposition~\ref{prop:scalar-op}.

\subsection{The oscillation and its envelope}

For a geometric constant $A\ge1$, independent of the final
refinement, we have
\begin{equation}\label{eq:sfloor}
 A^{-1}e^{-A(i+j)}\le d(i,j)\le A
\end{equation}
for all sufficiently large $i,j$. Here $A$ is unrelated to the
bound on the potential. Indeed, extend both prefixes to depth
$k=\max(i,j)$. By Lemma~\ref{lem:plaque-balls}, the resulting
cylinders realize a full product of radius $e^{-b_*k}$
for any fixed $b_*>\log L_0$ and all large $k$. Its pivot need
not be the original pair of rays. Since $d$ allows all four
corners to vary, Lemma~\ref{lem:time-area} for time alone and
Proposition~\ref{prop:local-lower} for time and angle give
$d(i,j)\ge c_0e^{-D_*k}$. Take $A>D_*$ large enough also to
bound $4\|K\|_\infty$ on the central charts. The upper bound
holds at every depth, and restriction to a deeper product gives
$d(i,j)>0$ everywhere.

Fix $0<b<1/(16A)$ and set $m_N=\lceil bN\rceil$. For $D>0$ put
\begin{equation}\label{eq:senvelope}
 d^*(i,j)=\max_{0\le u\le i,\ 0\le v\le j}
              e^{-D(u+v)}d(i-u,j-v).
\end{equation}
The envelope uses only the given prefixes, including all their
predecessors back to depth zero. It satisfies
\[
 d\le d^*\le A,\qquad
 e^{-D}d^*(i,j)\le d^*(i+1,j)\le d^*(i,j),
\]
and likewise on the right. Increasing the lag of a maximizer
by one gives the lower bound. For the upper bound use monotonicity
when $u=0$ and remove one step of lag when $u>0$.

\paragraph{Decay over longer intervals.}
Let $\kappa=3/4$ be the graph contraction in
\eqref{eq:dec17-DA}. It is independent of the graph orders.
Set $c=\min\{1,-\log\kappa\}$ and fix $B_0>1+b+8/c+8$.
For each sufficiently large $D$, we can choose the graph orders
and a single refinement so that, for all large $N$,
\begin{equation}\label{eq:senvelope-decay}
 d^*(i+t,j+s)\le C_D e^{-c(t+s)}d^*(i,j)
 \qquad(t,s\ge0)
\end{equation}
whenever both pairs of depths lie in $[m_N,B_0N]^2$.

Fix $0\le v\le j$ and $q,q'\in[Q]_{j-v}$. By
Remark~\ref{rem:dec17-intersection}, the function
$p\mapsto\Delta K(p,P;q,q')$ has uniformly bounded trace norm
at the middle symbol. Restrict it along the left prefix of $P$,
keeping the other three rays fixed. At depth $i-r$ its supremum
in absolute value is at most $d(i-r,j-v)$. Hence the trace norm
$S_i$ at depth $i$ satisfies, by \eqref{eq:dec17-iterate},
\[
 S_i\le C\vartheta^i+
          C\sum_{r=1}^i\vartheta^{r-1}d(i-r,j-v).
\]
Choose $\vartheta<e^{-2D}$ with $\vartheta^b<e^{-3AB_0}$
in Proposition~\ref{prop:profile-ly}. On our square,
$\vartheta^i\le e^{-3AB_0N}\le d(i,j)$ for large $N$ by
\eqref{eq:sfloor}. Using
$d(i-r,j-v)\le e^{D(r+v)}d^*(i,j)$ and summing gives
\[
 e^{-Dv}S_i\le C\left(1+\frac{e^D}{1-\vartheta e^D}\right)d^*(i,j).
\]
Two pasts in $[P]_{i+h}$ agree for $h$ more edges at depth $i$.
Subtracting their trace values cancels the fixed past $P$.
The modulus in Proposition~\ref{prop:profile-ly}, followed by
the supremum over $q,q'$, gives
\[
 e^{-Dv}d(i+h,j-v)\le C_D e^{-ch}d^*(i,j)\qquad(h\ge0).
\]
In \eqref{eq:senvelope} at $(i+t,j)$ use this with $h=t-u$
when $u<t$. Since $D>c$, the factor $e^{-Du}e^{-c(t-u)}$
is at most $e^{-ct}$. For $u\ge t$ the term is bounded directly
by $e^{-Dt}d^*(i,j)$. This proves the estimate on the left.
Repeating it on the right from $(i+t,j)$ proves
\eqref{eq:senvelope-decay}.

In particular, suppose $c_*\le\lambda d(i,j)\le
\lambda d^*(i,j)\le1/2$. Fix $h$ further edges on each of the
four maximizing rays. Varying one ray at a time changes
$\lambda\Delta K$ by at most $C_D e^{-ch}/2$ per ray, since
the change is itself a mixed difference on a smaller product.
Indeed, every extension starts with the same two prefixes, so
\eqref{eq:senvelope-decay} applies with the same initial envelope
provided the enlarged depths stay in the square. Choose $h$
with $2C_D e^{-ch}\le c_*/2$. Then $|\lambda\Delta K|\ge c_*/2$
on the product of the four subcylinders, each of uniformly
positive relative mass by Section~\ref{sec:uniform-weights}.

\subsection{An approximation of fixed rank}

We now compare $d^*$ with $d$ by approximating all slices
$K(\cdot,Q)$ on a small product by a single finite-dimensional
space, and likewise for $K(P,\cdot)$.

Put $m'_N=\lfloor bN/2\rfloor$. On each product of cylinders
of depth $m'_N$ we have, in the central normalizations,
\begin{equation}\label{eq:central-rank}
 K(P,Q)=\mathcal B(F(P),G_1(Q))+O(e^{-10N}).
\end{equation}
The vectors and the bilinear form are uniformly bounded.
Each list has at most $R$ coordinates, including the constant
one. The lists are fixed by the two initial prefixes; only
$\mathcal B$ depends on $\xi$. Crucially, $R$ is fixed
\emph{before} $D$ and the final refinement.

\paragraph{Expansion at the middle of the segment.}
Choose an integer $J_0\ge1$ with
$(J_0+1)b(-\log\kappa)/2>10$ and require $k_0>J_0+1$ in
Section~\ref{sec:dec17-profile}. Fix reference completions of
the two initial prefixes and denote the corresponding lifted
graphs by $h_0,g_0$. For any other completions write the graphs
as $h_0+H$ and $g_0+G$. Integrating \eqref{eq:dec17-DA} along
segments and iterating over the common prefixes gives
\[
 \|H\|_{C^{J_0+1}}+\|G\|_{C^{J_0+1}}
       \le C_{J_0}\kappa^{m'_N}=:\varepsilon_N.
\]
The graphs $h_0+tH,g_0+tG$ remain in the convex graph disks for
$0\le t\le1$. Let $z(t)$ be their base intersection and
$\mathcal R(t)$ the additive comparison there, before projection.
As in Remark~\ref{rem:dec17-intersection},
\[
 |z^{(r)}(t)|+|\mathcal R^{(r)}(t)|\le C_r\varepsilon_N^r
 \qquad(1\le r\le J_0+1).
\]
Indeed, write the intersection equations as
$z=L(z)+tM(z)$, where $L(u,s)=(\widetilde a_0(s),a_0(u))$
for the reference base graphs $s=a_0(u)$, $u=\widetilde a_0(s)$,
and $M$ consists of their increments. After $r$ differentiations
the coefficient of $z^{(r)}$ is $I-D(L+tM)$, uniformly invertible
by the slope bounds. The remaining products involve lower derivatives of
$z$ of total order $r$, or of order $r-1$ with one factor
from $M$. This proves the estimate by induction, also for
the lift evaluations.

At $t=0$ the inverse matrix depends only on the reference jets.
The same induction expresses $\mathcal R^{(r)}(0)$ as a
homogeneous polynomial of degree $r$ in the spatial jets of
$H,G$ at the two coordinates of $z(0)$. Taylor expansion through
order $J_0$ at zero thus gives $\mathcal R(1)$ with error
$O(\varepsilon_N^{J_0+1})=O(e^{-10N})$. Separate the two
factors of each monomial and project onto $\xi$ to obtain
\eqref{eq:central-rank}. If $d_\pm$ count the scalar jet
entries on the two sides, each list has length at most
$\max_{\pm}\binom{d_\pm+J_0}{J_0}$, including the constant.
Thus its length does not depend on $D$ or the final refinement.
Evaluation of a jet at a fixed point is bounded linear on the
graph test spaces. Hence the monomials
have bounded trace norms on the full central disks by the product
rule, and after restriction to depth $m'_N$ by
\eqref{eq:dec17-iterate}.

\paragraph{Comparison with larger cylinders.}
For $m'_N\le i\le B_0N$ put
\[
 p_i(w)=\max\left\{
 \sup_{p,p'\in[P]_i}|\langle w,F(p)-F(p')\rangle|,
 e^{-8N}|w|\right\}.
\]
The second term makes $p_i$ a norm even when some combinations
are constant. The unit balls increase with $i$, contain a fixed
ball and lie in the ball of radius $e^{8N}$. Thus their log
volumes $v_i$ increase by at most $8RN+O(1)$ in total.

Fix $E>0$. Retain $i$ if $v_i-v_{i-u}\le Eu$ for every
$0\le u\le i-m'_N$. These are the running maxima of $Ei-v_i$.
Since the running maximum increases by at most $E$ at a retained
index and is constant otherwise, at most $(8RN+O(1))/E$ indices
are discarded. By \eqref{eq:shapes-volume}, at every retained $i$,
\[
 p_{i-u}(w)\le 2^R e^{Eu}p_i(w)\qquad\text{for all }w.
\]
Make the same selection on the right using $G_1$. Once the two
initial prefixes are fixed, each test uses only the prefix on
its own side up to the depth being tested.

For $j\ge m'_N$ and $q,q'\in[Q]_j$, let $w$ represent the
functional $\mathcal B(\,\cdot\,,G_1(q)-G_1(q'))$. Then $|w|\le C$
and, for all $p,p'\in[P]_{m'_N}$, \eqref{eq:central-rank} gives
\[
 \Delta K(p,p';q,q')=\langle w,F(p)-F(p')\rangle+O(e^{-10N}).
\]
Thus $p_i(w)\le d(i,j)+Ce^{-8N}$. At a retained $i$, applying
the norm comparison and taking suprema gives
$d(i-u,j)\le C_R e^{Eu}(d(i,j)+e^{-8N})$.
Holding the enlarged left cylinder fixed and repeating on the
right gives, whenever both indices are retained,
\begin{equation}\label{eq:two-records}
 d(i-u,j-v)\le C_R e^{E(u+v)}(d(i,j)+e^{-8N})
 \qquad(i-u,j-v\ge m'_N).
\end{equation}

Take $D>E+1$ with $Db/3>4$. At a retained pair $i,j\ge m_N$
with $d^*(i,j)\ge e^{-2N}$, any term reaching below $m'_N$
on either side is at most $Ae^{-DbN/3}<e^{-2N}$ for large $N$.
Applying \eqref{eq:two-records} to a maximizing term gives
$d^*(i,j)\le C_R(d(i,j)+e^{-8N})$. Absorbing the error using
$d^*(i,j)\ge e^{-2N}$, we obtain
\[
 d(i-u,j-v)\le e^{D(u+v)}d^*(i,j)
       \le C e^{D(u+v)}d(i,j)
 \qquad(0\le u\le i,\ 0\le v\le j).
\]

This bound lets us shorten the segment in
Section~\ref{sec:decompose}. The approximation at its ends
will be smooth in one variable at a time, but its degree may
depend on $D$. In Section~\ref{sec:combine} we use the fixed
rank $R$ to bound the rate of loss in one direction before
choosing how many indices to discard. The direction may depend
on $(i,j)$ but must work for every tested distance.

\section{Smooth coordinates at the ends of a segment}
\label{sec:real-strips}

In \eqref{eq:central-rank} we approximated the phase by a sum
of fixed rank whose factors are only continuous in the rays.
We now view the displacement from the two ends of an orbit
segment. It is the difference of two lifts, each smooth along
its own plaque. This difference can be much smaller than either
lift. To obtain useful Taylor estimates we must first remove
a smooth term common to both lifts. This is the purpose of
Lemma~\ref{lem:strip-quotient}.

\subsection{Coordinates with separated boundary data}

Fix a coded reference orbit and a segment $[-i,j]$ of length
$L=i+j$, counting blocks of $m$ returns. We specify a nearby
segment by its stable coordinate at the beginning and its
unstable coordinate at the end:
\[
 s=s_{-i},\qquad u=u_j.
\]
Thus each boundary datum propagates into the segment in its
contracting direction.

Use the adapted charts of Section~\ref{sec:dec17-profile}
centered along the reference orbit. If the reference plaques
are $u=a(s)$ and $s=b(u)$, the change
$(s,u)\mapsto(s-b(u),u-a(s))$ straightens both and is tangent
to the identity at the origin. The charts and their inverses
have uniform bounds at every fixed order, by smoothness along
individual plaques.

Solving the unstable component of each hit for $u_t$ gives
\begin{equation}\label{eq:strip-maps}
 u_t=f_t(s_t,u_{t+1}),\qquad
 s_{t+1}=g_t(s_t,u_{t+1}).
\end{equation}
At the origin the nonzero derivative blocks are the inverse
unstable block and the stable block of the hit. By the choice
of $m$ and invariance of the axes, on a small product we have
\[
 \|Df_t\|,\ \|Dg_t\|\le\kappa_1<1/10,\qquad
 f_t(s,0)=g_t(0,u)=0.
\]
Here we use the maximum norm. The local contraction
$\kappa_1$ is fixed before the final refinement. The choice of
$J_0$ above uses the graph contraction $\kappa$ instead.

Use smooth continuations of the hits with uniform bounds at
each fixed order. After rescaling by a common physical radius
$\varepsilon$, write $B_r$ for the closed disk of radius $r$
in either axis and $B_r^2$ for their product. Take $\varepsilon$
small enough that \eqref{eq:strip-maps} holds near $B_{10}^2$
in the independent variables, $B_4^2$ lies in a foliation box,
and plaques through $B_2^2$ extend as graphs over $B_3$.
Points on these extended disks need not have the prescribed
itinerary.

For $(s,u)\in B_3^2$ the right sides of \eqref{eq:strip-maps}
define a contraction on the remaining coordinates in the supremum
norm. Its fixed point $z_t(s,u)=(s_t,u_t)$ depends smoothly
on the boundary data by the implicit function theorem, also
on a slightly larger product. Fix $\kappa_1<\lambda_0<1$.
For $k+\ell=r\ge1$,
\[
 \begin{aligned}
 \|D_s^kD_u^\ell z_t\|&\le C_r\lambda_0^{j-t}
                       &&(\ell\ge1),\\
 \|D_s^kD_u^\ell z_t\|&\le C_r\lambda_0^{t+i}
                       &&(k\ge1).
 \end{aligned}
\]
Both estimates hold for mixed derivatives. Indeed, in the norm
$\max_t\lambda_0^{-(j-t)}|w_t|$ the linearized contraction has
norm at most $\kappa_1/\lambda_0$, since only neighboring times
are coupled. The boundary variation in $u$ has weight one,
so the first derivative bound follows by inverting the linearized
fixed point equation. At higher orders the same inverse occurs.
Each inhomogeneous term with a $u$ differentiation contains a
lower derivative carrying such a differentiation. Estimate this
factor in the weighted norm and the others in the unweighted
norm. Induction gives the first bound; reversing the weights
gives the second.

\subsubsection{The plaques in boundary coordinates}
Label an incoming unstable plaque by its intersection $(p,0)$
with the stable axis at $-i$, and an outgoing stable plaque by
its intersection $(0,q)$ with the unstable axis at $j$.
In the variables $(s,u)$ they have equations
\[
 s=P_p(u),\qquad u=Q_q(s).
\]
For large $L$ and each fixed $r$, uniformly for labels and
arguments in $B_2$,
\begin{equation}\label{eq:strip-flat-graphs}
 \|P_p-p\|_{C^r}+\|Q_q-q\|_{C^r}\le C_r\lambda_0^L .
\end{equation}
Indeed, if the incoming plaque at $-i$ is $s=\psi_p(u_{-i})$,
then $\psi_p(0)=p$ and its equation becomes
\[
 s=\psi_p\big(u_{-i}(s,u)\big).
\]
Since $u_{-i}(s,0)=0$, integration in $u$ of the preceding
estimates through order $r+1$ gives
$\|u_{-i}\|_{C^r}\le C_r\lambda_0^L$, including pure $s$
derivatives. Thus the right side differs from $p$ by
$O_r(\lambda_0^L)$ in $C^r$. For fixed $u\in B_2$ it maps $B_3$
into $B(p,1/2)\subset B_3$ with Lipschitz constant at most
$1/2$ for large $L$. Implicit differentiation gives the estimate for
$P_p$, and time reversal gives that for $Q_q$. In particular,
$P_p(0)=p$ and $Q_q(0)=q$. We differentiate only in the graph
arguments $u,s$, never in the labels $p,q$.

\subsubsection{The two lifts}
Fix a lift of the reference orbit. At $-i$ transport it along
the stable axis to $(p,0)$, then along the incoming unstable
plaque, and carry the result forward to $j$. At $j$ transport
the reference lift along the unstable axis to $(0,q)$, then
along the outgoing stable plaque. Denote the resulting additive
coordinates relative to the terminal reference lift by
$U_p(u)$ and $T_q(s)$, respectively. For the angle, sum the
smooth real increments at the hits relative to the reference
hits, choosing each increment to vanish on the reference orbit.
We write $U_p,T_q$ for time alone or for the scalar projection
of time and angle onto a unit vector $\xi$. All bounds are
uniform in $\xi$. We check transport identities componentwise
before projecting.

Both families have uniformly bounded $C^r$ norms in their
graph arguments. Indeed, integration from $(0,0)$ gives
\[
 |z_t(s,u)|\le C(\lambda_0^{t+i}+\lambda_0^{j-t}).
\]
Every positive-order derivative in $u$ of $z_t(P_p(u),u)$
is $O_r(\lambda_0^{j-t})$: each term either differentiates
$z_t$ directly in $u$ or contains a derivative of $P_p$.
Thus the changes in the hit increments and their derivatives
are summable uniformly in $L$. The endpoint lifts are uniformly
smooth along their plaques; the outgoing lift is evaluated at
$s_j(s,Q_q(s))$, whose derivatives are uniformly bounded as well.
Continuity in the labels in $C^0$ follows from continuity of
the plaques and their lifts. The uniform $C^{r+1}$ bounds then
give continuity in $C^r$ by compactness.

For $p,q\in B_1$, the two graph maps send $B_2$ into itself
and contract by \eqref{eq:strip-flat-graphs}. Denote their
unique intersection by $(s_{pq},u_{pq})$ and put
\begin{equation}\label{eq:strip-action}
 H_{ij}(p,q)=U_p(u_{pq})-T_q(s_{pq}),\qquad
 d^+(i,j)=\sup_{p,q\in B_1}|H_{ij}(p,q)|.
\end{equation}
Unlike $d(i,j)$, the supremum here uses the entire geometric
disks and a fixed reference pair.

At every intermediate section the two paths run from
$z_t(0,0)$ to $z_t(s_{pq},u_{pq})$ through $z_t(p,0)$ and
$z_t(0,q)$, respectively. Indeed, varying $v$ from $0$ to
$u_{pq}$ in $z_t(P_p(v),v)$ traces a single unstable plaque:
this holds at $-i$, and the continued hits keep the path in
the local foliation boxes. The stable assertion follows by
reversing time. By \eqref{eq:dec17-transition} a hit adds to
both displacements the same difference of increments at the
final and initial points of the paths. Their difference is
therefore unchanged. If $p=0$ or $q=0$, the two paths reduce
to the same plaque path, so $H_{ij}(0,q)=H_{ij}(p,0)=0$.

For coded labels let $P,Q$ be the corresponding rays and
$P^\circ,Q^\circ$ the reference rays. In terms of the normalized
unstable and stable lifts $\mathcal U,\mathcal S$ at the middle
section, the two paths have respective increments
\begin{align*}
 &\mathcal S(P,Q^\circ)-\mathcal S(P^\circ,Q^\circ)
       +\mathcal U(P,Q)-\mathcal U(P,Q^\circ),\\
 &\mathcal U(P^\circ,Q)-\mathcal U(P^\circ,Q^\circ)
       +\mathcal S(P,Q)-\mathcal S(P^\circ,Q).
\end{align*}
Subtracting gives the mixed difference of
$\mathcal U-\mathcal S$, initially modulo $2\pi$ in the angular
coordinate. On the geometric disks the transport identities
lift by continuity and agreement at the origin. For the coded
comparison we cannot appeal to connectedness. Instead, the
endpoint displacements are $O(\varepsilon)$ and the changes
of the hit increments are
$O(\varepsilon(\lambda_0^{t+i}+\lambda_0^{j-t}))$.
Their sum is $O(\varepsilon)$ uniformly in $L$. The central
mixed angle has absolute value less than $\pi/2$ by
Remark~\ref{rem:shapes-additive}. Thus for small boxes the two
angles agree in $(-\pi,\pi)$. Projecting onto $\xi$ now gives
\[
 H_{ij}(p,q)=-\Delta K(P,P^\circ;Q,Q^\circ),
 \qquad K=\langle\xi,\mathcal S-\mathcal U\rangle .
\]

\subsubsection{Common gauges and restriction}
For any smooth function $\phi$ near the two graph families,
the change
\begin{equation}\label{eq:strip-gauge}
 \begin{aligned}
 U_p^\phi(u)&=U_p(u)-\phi(P_p(u),u),\\
 T_q^\phi(s)&=T_q(s)-\phi(s,Q_q(s))
 \end{aligned}
\end{equation}
leaves $H_{ij}$ unchanged: at the intersection we subtract the
same value from both lifts.

Extend the reference segment by one block at each end. Use
primes for the new data and let
$R(s',u')=(s_{-i},u_j)=(s,u)$ be restriction to the old segment.
The old labels depend separately on the new ones:
\[
 p=g_{-i-1}(p',0),\qquad q=f_j(0,q').
\]
Indeed the first hit carries the new stable anchor to the old
one, and the inverse last hit does the same for the unstable
anchor. Following the plaque paths from these anchors as above
shows that $R$ maps each new graph into the corresponding old
one. In particular it maps intersections to intersections.

If only one end is extended, the other label is unchanged and
at intersections with $p',q'\in B_1$ the unchanged argument
still lies in $B_2$. In all three cases the path comparison
gives $H_{i',j'}(p',q')=H_{ij}(p,q)$ for the extended depths
$i',j'$. In particular $d^+$ is nonincreasing in each depth.

At each end that we extend, the label map fixes zero
and has Lipschitz constant at most $\kappa_1$. Choose $b'>0$
so that the inverse derivatives have norm at most $e^{b'}$.
After $h$ extensions at that end, the image of $B_1$ lies in
$B_{\kappa_1^h}$ and contains $B_{\exp(-b'h)}$. For the inner
inclusion, lift radial segments from zero by the inverse map.
A segment of length less than $e^{-b'h}$ lifts to a path of
length less than one, so the lift cannot reach the boundary
of $B_1$. Compactness gives the closed ball. At an unchanged
end $h=0$ and the label map is the identity.

For extension at both ends we need more. On the incoming graph
at fixed $p'$ write $u=\alpha_{p'}(u')$, and on the outgoing graph
at fixed $q'$ write $s=\beta_{q'}(s')$. For labels and arguments
in $B_2$ the old labels and arguments lie in $B_{1/2}$.
Indeed, the new boundary data have norm at most $3$ by
\eqref{eq:strip-flat-graphs}. If $X$ is the largest norm of
the remaining coordinates, \eqref{eq:strip-maps} gives
$X\le\kappa_1\max\{3,X\}$, hence $X\le3\kappa_1$. A unit variation
of $u'$ at fixed $p'$ changes $s'$ at rate at most one, and
conversely at fixed $q'$. Applying the same argument to the
linearized equations with $1$ in place of $3$ gives
\[
 \|D\alpha_{p'}\|,\ \|D\beta_{q'}\|\le\kappa_1.
\]
Higher derivatives of each fixed order are uniformly bounded.

Let $c(s',u')$ be the increment of the last hit along the
new segment minus its value on the reference orbit. This is
a smooth function of the boundary data. On the respective
graphs, invariance of the lifts gives
\[
 U'_{p'}(u')=U_p(u)+c(s',u'),\qquad
 T'_{q'}(s')=T_q(s)+c(s',u').
\]
The first hit matches the stable anchors, so it contributes
no further term. The last hit takes the old unstable anchor
to the new one. For angles use continuity on the connected
label and argument disks and equality at zero. Thus the
\emph{single} gauge $\phi'=\phi\circ R+c$ gives
\[
 (U'_{p'})^{\phi'}=U_p^\phi\circ \alpha_{p'},\qquad
 (T'_{q'})^{\phi'}=T_q^\phi\circ \beta_{q'}.
\]
The gauge is defined near both families since $R$ carries
their compact union into the domain of $\phi$. The old label
is fixed in each composition, so no transverse derivative
is needed.

\subsection{A quotient by common gauges}

To see why the gauge matters, consider the coordinate plaques
$s=p$ and $u=q$ with $p,q$ real. If
\[
 U_p(q)=\phi(p,q)+\epsilon pq,\qquad T_q(p)=\phi(p,q),
\]
then the displacement is $\epsilon pq$, however large the
derivatives of the smooth function $\phi$ may be. Subtracting
$\phi$ makes the size of the individual lifts reflect the size
of their difference.

For an integer $r\ge2$ set
\[
 M_r(i,j)=\inf_\phi\max\left\{
 \sup_{p\in B_2}\|U_p^\phi\|_{C^r(B_2)},
 \sup_{q\in B_2}\|T_q^\phi\|_{C^r(B_2)}\right\},
\]
with $\phi$ as in \eqref{eq:strip-gauge}. The $C^r$ norm is the
maximum of the supremum norms of the derivatives through order
$r$, including order zero, using operator norms. The original
lifts give $M_r(i,j)\le C_r$. We take the norms on $B_2$
to leave room for interpolation.

\begin{lemma}\label{lem:strip-quotient}
For every $\tau>0$ and all sufficiently large integers $r$
there are constants $C_{r,\tau}$ and $L_{r,\tau}$ such that
\[
 M_r(i+1,j+1)\le\tau M_r(i,j)+C_{r,\tau}d^+(i,j)
 \qquad(i+j\ge L_{r,\tau}).
\]
\end{lemma}

\begin{proof}
Restriction contracts the highest derivative by a factor
$\kappa_1^r$, but gives no such gain for the lower derivatives.
We first choose a common gauge to make these lower derivatives
small, up to an error controlled by $d^+=d^+(i,j)$.

\smallskip
\noindent\emph{Step 1. Finding the common term.}
Given $M'>M_r(i,j)$, choose a gauge in which both norms are
at most $M'$ and suppress it in the notation. Put
\[
 F(p,q)=U_p(q),\qquad G(p,q)=T_q(p)
 \qquad ((p,q)\in B_1^2).
\]
We control derivatives of $F$ in $q$ and of $G$ in $p$.
Since $s_{pq}=P_p(u_{pq})$ and $u_{pq}=Q_q(s_{pq})$,
\eqref{eq:strip-flat-graphs} gives
\[
 \begin{aligned}
 |F(p,q)-G(p,q)|
 &\le |H_{ij}(p,q)|+M'(|u_{pq}-q|+|s_{pq}-p|)\\
 &\le C E,\qquad E:=d^++\lambda_0^L M'.
 \end{aligned}
\]
Thus we can also estimate the variation of $F$ in $p$:
passing to $G$ and back costs at most $2CE$, so
\[
 |F(p,q)-F(p',q)|\le M'|p-p'|+2CE .
\]

Fix $0<h<1/8$. We smooth at radius $\delta=h^r$ so that
interpolation at radius $h$ will give a gain even at order
$r-1$. Let $\phi_h=F*\rho_\delta$, where $\rho_\delta$ is a
fixed nonnegative smooth kernel of mass one rescaled to radius
$\delta$. We use the convolution on $B_{3/4}^2$ and extend it
by a smooth cutoff from a slightly larger product. The preceding
bound and the bound on $D_qF$ give
\[
 \|F-\phi_h\|_\infty+\|G-\phi_h\|_\infty
 \le C(h^rM'+E)
 \quad\text{on } B_{3/4}^2 .
\]
For $0\le k\le r$ we have there
\[
 \begin{aligned}
 D_q^k\phi_h&=(D_q^kF)*\rho_\delta,\\
 D_p^k\phi_h&=(D_p^kG)*\rho_\delta
                   +(F-G)*D_p^k\rho_\delta .
 \end{aligned}
\]
Consequently the pure derivatives in either variable are
bounded by $M'+C_r\delta^{-k}E$. The coefficient of $M'$ is
one because the kernel is nonnegative and has mass one.
Differentiating the kernel alone also gives the full bound
$\|\phi_h\|_{C^{r+1}}\le C_{r,h}M'$.

\smallskip
\noindent\emph{Step 2. Subtracting on the actual plaques.}
For $p\in B_{1/2}$ and $u\in B_{2/3}$, put $a_p(u)=P_p(u)-p$.
For large $L$ the segment in the following integral lies in
$B_{3/4}^2$:
\[
 \phi_h(P_p(u),u)-\phi_h(p,u)
 =\int_0^1 D_1\phi_h(p+t a_p(u),u)[a_p(u)]\,dt .
\]
After at most $r$ differentiations in $u$, every term still
contains $a_p$ or one of its derivatives. By
\eqref{eq:strip-flat-graphs} the $C^r$ norm of this difference
is at most $C_{r,h}\lambda_0^L M'\le C_{r,h}E$. The same holds
for $\phi_h(s,Q_q(s))-\phi_h(s,q)$ in the variable $s$.

Thus each lift $w$ after the additional gauge change
\eqref{eq:strip-gauge} with $\phi_h$ satisfies, for labels in
$B_{1/2}$ and with norms on $B_{2/3}$,
\[
 \|w\|_\infty\le Ch^r M'+C_{r,h}E,\qquad
 \|w\|_{C^r}\le 2M'+C_{r,h}E.
\]
Here the two copies of $M'$ come from the lift before
subtraction and the pure derivative bound for $\phi_h$.
In particular the coefficient $2$ is independent of $r$.

For $x\in B_{1/2}$ expand $w(x+hy)$ through order $r-1$
on $|y|\le1$. The remainder is bounded by
$C_r h^r\|w\|_{C^r}$. Since the coefficients of a polynomial
of degree less than $r$ are bounded by a constant times its
supremum on the unit ball, for $0\le k<r$ we obtain
\[
 h^k\|D^kw(x)\|
 \le C_r\big(\|w\|_\infty+h^r\|w\|_{C^r}\big).
\]
In particular,
\[
 \|w\|_{C^{r-1}(B_{1/2})}\le C_r hM'+C_{r,h}E .
\]

\smallskip
\noindent\emph{Step 3. Restriction to the longer segment.}
Transport the combined gauge by the rule above. Each new lift
is $w\circ A$, where $A=\alpha_{p'}$ or $\beta_{q'}$ maps
$B_2$ into $B_{1/2}$ and the old label is fixed in $B_{1/2}$.
The only term involving $D^rw$ in the chain rule is
$D^rw(A)[DA,\ldots,DA]$. Hence
\[
 \|w\circ A\|_{C^r(B_2)}
 \le \kappa_1^r\|D^rw\|_{C^0(B_{1/2})}
      +C_r\|w\|_{C^{r-1}(B_{1/2})}.
\]
Substituting the two bounds and recalling the definition of $E$
gives
\[
 M_r(i+1,j+1)
 \le \big(2\kappa_1^r+C_r h+C_{r,h}\lambda_0^L\big)M'
      +C_{r,h}d^+ .
\]
Choose $r$ large, then $h$ small, and finally $L$ large,
so that the three terms in parentheses are each at most
$\tau/3$. These choices are independent of the initial gauge.
Letting $M'\downarrow M_r(i,j)$ proves the lemma.
\end{proof}

\section{Polynomial approximation on a range of scales}
\label{sec:decompose}

Fix a word $x_{-i}\ldots x_j$ and a pair of rays $(P_*,Q_*)$
extending it, which we call the \emph{root}. For any extension
$(P,Q)$ put
\[
 H^{P_*,Q_*}(P,Q)=\Delta K(P,P_*;Q,Q_*).
\]
Recall that $d(i,j)$ is the supremum of $|H^{P_*,Q_*}(P,Q)|$
over both the root and the opposite corner.

The approximation in \eqref{eq:central-rank} has fixed rank,
but its factors are only continuous in the rays. Here we use
the two ends of the segment to obtain a second approximation.
Each term will be polynomial in one endpoint coordinate and
continuous in the opposite ray. We expand each lift only along
its own plaque.

The main issue is to make the error small \emph{relative to}
$d(i,j)$, which may itself be exponentially small. For this
we need Lemma~\ref{lem:strip-quotient}. Its error term, however,
involves the oscillation $d^+$ on entire geometric disks.
We will fit these disks inside a larger symbolic product by
shortening the segment at both ends.

\subsection{Choice of axes before revealing the outer rays}

First fix the interior word $x_{-i_0}\ldots x_{j_0}$. For each
symbol $k$ use the past and future $p_k,q_k$ supplied by
Lemma~\ref{lem:plaque-balls}. Complete the interior word with
these tails at its two ends. Denote the resulting reference
rays by $P^\circ,Q^\circ$ and center all the charts of
Section~\ref{sec:real-strips} on this one orbit throughout
$[-i_0,j_0]$.

Once the left prefix is known through $-i$, $i\ge i_0$, fix
the future at $-i$ given by the word through $j_0$ followed
by $q_{x_{j_0}}$. Adjoining $p_{x_{-i}}$ gives the center of
a stable plaque chart. For any continuing past $P$, let
$\chi_i^-(P)$ be the stable coordinate of the point obtained
by adjoining $P$ instead. Define $\chi_j^+(Q)$ on the unstable
axis at $j\ge j_0$ by reversing time, keeping the chosen past
at $-i_0$ fixed. Thus revealing more symbols on the right
does not change $\chi_i^-$, and conversely.

Write $\Gamma_i^-,\Gamma_j^+$ for the compact spaces of
admissible continuing rays, including their endpoint symbols.
We identify these rays with their extensions to the middle
by the known prefixes. The charts take values in $B_1$ and
need not be injective. A child of depth $s$ is a cylinder
obtained by specifying $s$ further edges.

\begin{lemma}\label{lem:decomp-coords}
If $c_i^-:\Gamma_{i+1}^-\to\Gamma_i^-$ prepends the next
left edge, that edge and the previously revealed data determine
a smooth embedding $A_i^-:B_1\to B_1$ such that
\begin{equation}\label{eq:decomp-prepend}
 \chi_i^-\circ c_i^-=A_i^-\circ\chi_{i+1}^- .
\end{equation}
The same holds on the right with maps $A_j^+$. The embeddings
are precompact in every smooth norm and satisfy
\[
 e^{-b_1}|x-y|\le |A(x)-A(y)|\le e^{-a}|x-y|
 \qquad(x,y\in B_1),
\]
where $0<a<b_1$ can be fixed before the final refinement.

For the fixed presentation there is $r_*>0$ such that every
chart image contains $B_{r_*}$. The image of every child of
depth $s$ has diameter at most $2e^{-as}$ and contains a ball
of radius $r_*e^{-b_1s}$. For each endpoint symbol the charts
are precompact in the uniform topology.
\end{lemma}

\begin{proof}
The prescribed future at $-i-1$ shifts to the prescribed
future at $-i$. The forward hit along the stable plaque,
written in these two charts, therefore gives
\eqref{eq:decomp-prepend}. We use the smooth continuation
specified by the edge, also at coded boundaries. On the
right we use the inverse hit along the unstable plaque.

The image of the new center and the old center have the same
prescribed future on the left, but their pasts may differ.
Thus $A_i^-(0)$ need not be zero. We explain why the estimates
hold on the whole disk despite this change of center.

With the target chart centered at the image of the source
center, the derivative of the plaque map at zero contracts
uniformly and has least singular value at least $\sigma_*>0$,
by the choice of $m$ and compactness in
Section~\ref{sec:dec17-profile}. When the target center moves
a small distance along the same plaque, the derivative of the
change of charts at the image point is close to an isometry.
To see the uniformity, choose continuous orthonormal frames
locally on a finite cover. In each such choice the plaque
charts vary continuously in $C^1$, so the singular values of
the transition differential tend uniformly to one as the centers
coalesce. Changing either orthonormal basis leaves these
singular values unchanged.

First take the common physical radius small, using the uniform
bounds on the continued hits and plaque charts. In particular,
the whole source disk maps into the target foliation box and,
by local invariance, into the plaque through the image center.
Then refine so that each symbol has diameter small
compared with this radius. The two target centers lie in the
same symbol, so for either family we can arrange
\[
 \begin{gathered}
 |A(0)|<1-e^{-a},\qquad
 \sup_{B_1}\|DA\|\le e^{-a}<1,\\
 \inf_{|v|=1}|DA(0)v|\ge \sigma_*/2,\qquad
 \sup_{B_1}\|DA-DA(0)\|\le \sigma_*/4 .
 \end{gathered}
\]
Take $a$ small enough to cover also the centered axis maps
of Section~\ref{sec:real-strips}. The first line gives
$A(B_1)\subset B_1$. Integrating $DA-DA(0)$ on $[x,y]$ gives
\[
 |A(y)-A(x)|\ge |DA(0)(y-x)|-\tfrac{\sigma_*}{4}|y-x|
 \ge \tfrac{\sigma_*}{4}|y-x|.
\]
This proves the assertion for any $b_1>a$ with
$e^{-b_1}\le\sigma_*/4$. Uniform bounds at every finite order
give smooth precompactness.

By Lemma~\ref{lem:plaque-balls} at depth zero, the choice of
tails puts a plaque ball about each chart center in the
corresponding slice for every prescribed opposite ray.
Uniform comparison with the chart metric gives $B_{r_*}$
in each image. For any left child $C_s$, iteration gives
\[
 \chi_i^-(C_s)=
 (A_i^-\circ\cdots\circ A_{i+s-1}^-)
 \big(\chi_{i+s}^-(\Gamma_{i+s}^-)\big).
\]
The upper bound gives the diameter estimate. Each embedding
also satisfies
\[
 A(\overline B(x,r))\supset
 \overline B(A(x),e^{-b_1}r)
 \qquad\text{if }\overline B(x,r)\subset B_1 .
\]
Indeed, the image of the closed ball is compact, and its
boundary lies in the image of the sphere by the inverse
function theorem. The lower bound puts this boundary at
distance at least $e^{-b_1}r$ from $A(x)$.
Thus no shorter segment from $A(x)$ can leave the image,
and compactness includes the limiting sphere.
Iterate to obtain the asserted ball, which need not be centered
at the sampled ray. The same proof applies on the right.
The diameter estimates at all depths give equicontinuity on
each ray space, hence uniform precompactness.
\end{proof}

Put
\[
 \Psi_i^-=A_{i_0}^-\circ\cdots\circ A_{i-1}^-,
 \qquad
 \Psi_j^+=A_{j_0}^+\circ\cdots\circ A_{j-1}^+,
\]
with empty compositions equal to the identity. By
\eqref{eq:decomp-prepend}, the labels on the fixed axes at
$-i_0,j_0$ are
\[
 p(P)=\Psi_i^-\chi_i^-(P),\qquad
 q(Q)=\Psi_j^+\chi_j^+(Q).
\]
Although we used different completions to find these labels,
the incoming unstable plaque depends only on the past and
the outgoing stable plaque only on the future. The spliced
code follows the prescribed branches throughout the interior
word and lies on the indicated plaques at its ends. Uniqueness
of the boundary solution and of the graph intersection in
Section~\ref{sec:real-strips} therefore gives
\[
 H_{i_0j_0}(p(P),q(Q))
 =-\Delta K(P,P^\circ;Q,Q^\circ).
\]
The reference rays need not extend the longer word
$x_{-i}\ldots x_j$.

For an integer $J\ge0$ define
\begin{equation}\label{eq:decomp-W}
 W_i^-=\{p_0\circ\Psi_i^-:\deg p_0\le J\},\qquad
 W_j^+=\{q_0\circ\Psi_j^+:\deg q_0\le J\},
\end{equation}
where the polynomials have total degree at most $J$ on the
fixed axes. The supremum of a trace on the rays is a norm
on the corresponding space, since each label image contains
a ball. The reason for using the fixed axes is the identity
\[
 (p_0\circ\Psi_i^-\circ\chi_i^-)\circ c_i^-
   =p_0\circ\Psi_{i+1}^-\circ\chi_{i+1}^- .
\]
Restriction uses the \emph{same polynomial}, even though
the coordinate changes need not be polynomial. Moreover,
$W_i^-$ and $\chi_i^-$ are known before the next left edge
is revealed, and similarly on the right. This order of choices
will be used in Section~\ref{sec:empirical-jets}.

\subsection{From symbolic oscillation to polynomial approximation}

Fix $0<b<B$, $C_0>0$ and $D,A\ge1$. Here $D$ is the record
exponent and $A$ is a prefactor that may depend on $D$ and
the presentation. With $N=\lfloor\log\lambda\rfloor$ consider
a range of depths
\[
 n=\lfloor\delta N/D\rfloor,\qquad
 bN\le i,j\le BN,\qquad i-i_0,\ j-j_0\in[n,2n].
\]

As in the proof of Lemma~\ref{lem:plaque-balls}, fix a finite
word whose cylinder projects at its center to a compact
subset of the interior of a symbol rectangle. Call this word
a \emph{marker}. At each occurrence every point of a stable
ball of fixed radius $\rho>0$ about the center admits its
future, and every point of the corresponding unstable ball
admits its past. We ask for two occurrences inside
$[-i_0,j_0]$, centered at $-i_0+u$ and $j_0-v$, where
\begin{equation}\label{eq:decomp-marker}
 \lceil3n/2\rceil\le u,v\le2n .
\end{equation}
For $\delta<b/16$ and large $N$ the two windows, including
the fixed margins of the marker, lie on opposite sides of
the middle inside the interior word.

Under $\mu_-\otimes\mu_+$ the probability that either window
lacks a marker is $O(e^{-cn})$. Indeed, in either reading
direction every symbol admits an extension of some common
length $\ell$ containing the whole marker among the new
symbols, read in the corresponding direction. This follows
from transitivity and finiteness.
By Section~\ref{sec:uniform-weights} the conditional probability
of such an extension is at least $\pi_0>0$ after any prefix,
uniformly in the potential. Reading outwards in disjoint
blocks of length $\ell$ inside a window, successive conditioning
bounds the failure probability by $(1-\pi_0)^{\lfloor c_1n\rfloor}$
for some $c_1>0$. The estimate holds before revealing the
interior word. For fixed $D$ it remains exponential in $n$
after a union bound over polynomially many deterministic windows.

\begin{proposition}\label{prop:decompose}
There are $\delta,\gamma>0$ independent of $D,A$ and the final
refinement, and a degree $J=J(D)$, with the following property
for all sufficiently large $N$. Suppose the two markers occur
as in \eqref{eq:decomp-marker} and
\begin{equation}\label{eq:decomp-record}
 d:=d(i,j)\ge e^{-C_0N},\qquad
 d(i-s,j-t)\le A e^{D(s+t)}d
 \quad(0\le s,t\le4n).
\end{equation}
For every root $(P_*,Q_*)$ in the given product,
$H^{P_*,Q_*}$ is within $e^{-\gamma N}d$ in the uniform norm
of a function in
\begin{equation}\label{eq:decomp-space}
 (W_i^-\circ\chi_i^-)\otimes C(\Gamma_j^+)
 +C(\Gamma_i^-)\otimes(W_j^+\circ\chi_j^+).
\end{equation}
The spaces are fixed before choosing the continuing rays,
the root or the scalar direction. The same approximant
restricts to every pair of children with the same absolute
error bound, measured at the parent.
\end{proposition}

Here tensor products denote finite sums of products. The
record condition limits how much the oscillation can grow
when we remove symbols. We use it only to compare the given
product with the one between the marker centers. The threshold
on $N$ may depend on $D,A$ and the presentation.

\begin{proof}
Write $\lambda_0=e^{-a_0}$ in \eqref{eq:strip-flat-graphs}.
Choose
\[
 0<\delta<\min\{1,b/16,a_0b/20\},\qquad
 \gamma=\delta,\qquad a(J+1)>14D .
\]
For large $N$ we have $\delta N/2\le Dn\le\delta N$.
Even the segment between the marker centers has length at
least $2bN-8n\ge bN$. Throughout the proof we retain the
same reference orbit on every shortened segment.

\smallskip
\noindent\emph{Step 1. Fitting the geometric disks into a symbolic product.}
We claim that for every integer $0\le h\le n$,
\begin{equation}\label{eq:decomp-dominate}
 d^+(i_0-h,j_0-h)
 \le d(i_0-u,j_0-v)\le A e^{8Dn}d .
\end{equation}
Fix $h$ and write
\[
 I_h=[-i_0+h,j_0-h],\qquad
 \ell_-=-i_0+u,\quad \ell_+=j_0-v,\qquad
 I_*=[\ell_-,\ell_+].
\]
We keep the same reference code $x^\circ$ and the same charts
at all common times. Let $p,q\in B_1$ be arbitrary labels for
$I_h$. They need not be realized by codes on $I_h$.

Transport the stable anchor $(p,0)$ forward to $\ell_-$ and
the unstable anchor $(0,q)$ backward to $\ell_+$ along the
continued hits. Denote the resulting anchors by $(\widehat p,0)$
and $(0,\widehat q)$. The axis maps $g_t(\cdot,0)$ and
$f_t(0,\cdot)$ of \eqref{eq:strip-maps} fix zero since the
charts follow one orbit. The respective plaque distances to
the reference points are at most
\[
 C e^{-a(u-h)},\qquad C e^{-a(v-h)}.
\]
Both bounds are at most $C e^{-an/2}<\rho$ for large $N$.
Restricting to $I_*$ one end at a time as in
Section~\ref{sec:real-strips} gives
\[
 H_{i_0-h,j_0-h}(p,q)
   =H_{i_0-u,j_0-v}(\widehat p,\widehat q).
\]
Indeed, the two plaque paths restrict to paths through the
transported anchors. Their common endpoint is the unique
intersection for the shorter segment, and a change of section
adds the same increment to both displacements.

We now realize the shorter segment symbolically. By the
interior cylinder construction in the proof of
Lemma~\ref{lem:plaque-balls}, the left anchor at time $\ell_-$
admits a code $y$ with $y_t=x^\circ_t$ for $t\ge\ell_-$.
The right anchor at time $\ell_+$ admits a code $z$ with
$z_t=x^\circ_t$ for $t\le\ell_+$. Put $y^0=z^0=x^\circ$,
$y^1=y$, and $z^1=z$. For $\alpha,\beta\in\{0,1\}$ set
\[
 x^{\alpha\beta}_t=
 \begin{cases}
 y^\alpha_t,&t<\ell_-,\\
 x^\circ_t,&\ell_-\le t\le\ell_+,\\
 z^\beta_t,&t>\ell_+ .
 \end{cases}
\]
All four codes are admissible. In the final one-step presentation
the two joining edges already occur in $y^\alpha$ and $z^\beta$,
respectively. Only the word between the marker centers, including
its endpoints, is retained. The outer halves of the markers may
change.

At $\ell_-$ the codes $x^{\alpha\beta}$ and $x^{\alpha 0}$
have the same past through that symbol. Thus the point coded
by $x^{\alpha\beta}$ lies on the unstable plaque labeled by
$\alpha\widehat p$. At $\ell_+$ the common future with
$x^{0\beta}$ puts it on the stable plaque labeled by
$\beta\widehat q$. All four segments stay in the reference
charts by the diameter bound on the refined symbols, and each
retained edge specifies the same smooth branch for all four.
Uniqueness of the boundary solution and of the graph intersection
therefore identifies the coded segments with the geometric
segments for these labels.

Write $P^\alpha,Q^\beta$ for the past and future at time zero
of $x^{\alpha\beta}$. The comparison following
\eqref{eq:strip-action}, including the small-angle estimate,
now gives
\[
 H_{i_0-h,j_0-h}(p,q)
   =-\Delta K(P^1,P^0;Q^1,Q^0).
\]
These rays belong to the respective cylinders defining
$d(i_0-u,j_0-v)$. Taking the supremum over $p,q$ proves the
first inequality in \eqref{eq:decomp-dominate}. For the second,
apply \eqref{eq:decomp-record} with $s=i-i_0+u$ and $t=j-j_0+v$,
both at most $4n$.

\smallskip
\noindent\emph{Step 2. Controlling the two lifts.}
Take $\tau=\exp(-2(C_0+2)D/\delta)$ and then $r\ge J+1$
large enough for Lemma~\ref{lem:strip-quotient}. Put
$m_h=M_r(i_0-h,j_0-h)$. For $1\le h\le n$ the lemma and
\eqref{eq:decomp-dominate} give
\[
 m_{h-1}\le \tau m_h+C_{r,\tau}A e^{8Dn}d .
\]
Since $m_n\le C_r$ and $\tau^n\le e^{-(C_0+2)N}\le e^{-2N}d$,
iteration yields
\[
 m_0\le C_r\tau^n+
 C_{r,\tau}A e^{8Dn}d\sum_{k=0}^{n-1}\tau^k
 \le C e^{8Dn}d .
\]
Choosing a common gauge within $e^{8Dn}d$ of the infimum,
we may thus assume that both families of lifts have $C^r$
norms at most $C e^{8Dn}d$ in their graph arguments.
The factor $d$ in this estimate is what makes the Taylor
error relative to the oscillation.

\smallskip
\noindent\emph{Step 3. Expanding along the plaques.}
Write $p=p(P)$ and $q=q(Q)$. By \eqref{eq:strip-flat-graphs}
the intersection satisfies
$|u_{pq}-q|+|s_{pq}-p|\le C e^{-a_0bN}$.
The first derivative bounds just obtained give
\begin{equation}\label{eq:decomp-separated}
 H_{i_0j_0}(p,q)=U_p(q)-T_q(p)
                 +O\big(d\,e^{8Dn-a_0bN}\big).
\end{equation}
Put $p_*=p(P_*)$ and $q_*=q(Q_*)$. Since at least $n$ edges
have been specified beyond each end of the interior word,
Lemma~\ref{lem:decomp-coords} gives
\[
 |p-p_*|,\ |q-q_*|\le 2e^{-an}.
\]
Expand $U_p$ at $q_*$ and $T_q$ at $p_*$ through degree $J$.
Since $r\ge J+1$, at each of the four corners the sum of
the absolute remainders is at most
\[
 C e^{8Dn}d\big(|p-p_*|^{J+1}+|q-q_*|^{J+1}\big)
 \le C d\,e^{8Dn-a(J+1)n}.
\]

Now take the \emph{negative} mixed difference of
\eqref{eq:decomp-separated} at $(P_*,Q_*)$. On the left the
terms involving $P^\circ,Q^\circ$ cancel, leaving
$H^{P_*,Q_*}$. On the right the constant Taylor terms cancel,
giving
\begin{align*}
 H^{P_*,Q_*}(P,Q)
 &=\sum_{1\le|\alpha|\le J}
   \frac{\partial^\alpha T_q(p_*)-\partial^\alpha T_{q_*}(p_*)}
        {\alpha!}(p-p_*)^\alpha\\
 &\quad-\sum_{1\le|\alpha|\le J}
   \frac{\partial^\alpha U_p(q_*)-\partial^\alpha U_{p_*}(q_*)}
        {\alpha!}(q-q_*)^\alpha
   +\mathcal E(P,Q).
\end{align*}
The coefficients are continuous in the opposite label by
continuity of the lifts in the plaque $C^r$ norms. Thus the
two sums belong respectively to the two summands in
\eqref{eq:decomp-space}. No derivative in a plaque label
has been taken.

The mixed difference costs at most a factor of four in the
error. Absorbing this factor into $C$, we obtain
\[
 \frac{\|\mathcal E\|_\infty}{d}
 \le C e^{8Dn}\big(e^{-a_0bN}+e^{-a(J+1)n}\big)
 \le C\big(e^{-12\delta N}+e^{-3\delta N}\big)
 \le e^{-\gamma N}
\]
for sufficiently large $N$. Restriction to children does not
increase the error.
\end{proof}

To see why it suffices to have a polynomial in just one
variable in each term, apply a linear functional of norm one
on $C(\Gamma_j^+)$ that vanishes on $W_j^+\circ\chi_j^+$.
It kills the second sum and sends the first into
$W_i^-\circ\chi_i^-$. The same test on the mixed difference
of the approximant in \eqref{eq:central-rank} gives a function
in a space of dimension at most $R$. We next study functions
close to both spaces.

\section{Common smooth directions on typical rays}

We compare the two approximations of the mixed difference,
one ray at a time. In each variable the factors in
\eqref{eq:central-rank} span a space of dimension at most $R$,
but are only continuous in the ray. The functions in
\eqref{eq:decomp-W} are smooth in plaque coordinates, but
the polynomial degree $J$ can be large.
At all but a small fraction of positions along a typical ray,
derivatives through order $R-1$ detect every normalized smooth
function in the second family whose trace is sufficiently close
to the first. The degree $J$ may affect the constants and the
required accuracy, but not the order of differentiation.

Dimension alone cannot give such a bound at every point:
in $\operatorname{span}\{1,x^J\}$ the first jet at zero
misses $x^J$ when $J>1$. Two facts will be decisive.
Restriction to smaller cylinders rules out infinite order
vanishing at a typical point. At almost every such point the
rank of the successive jets must then increase at each order
until it reaches the dimension of the common space.

\subsection{Empirical jets of a common family}
\label{sec:empirical-jets}

Read the two-sided shift of Section~\ref{sec:coding} in either
direction, with a Gibbs probability $\mathbb P$ as in
Section~\ref{sec:uniform-weights}. At position $i$ write
$\pi_i$ for the past, $\mathcal F_i$ for the information it
generates, and $\omega_i$ for the continuing ray. Both rays
include the current symbol. Write $\Gamma_i$ for the compact
space of all continuations from that symbol and $c_i$ for
the map prepending the next edge. Thus
\[
 \omega_i=c_i\omega_{i+1},\qquad
 \Gamma_{i,s}=c_i\cdots c_{i+s-1}\Gamma_{i+s},
\]
where $\Gamma_{i,s}$ is the depth-$s$ cylinder containing
$\omega_i$. We call it the depth-$s$ child. All function
spaces below are real.

Consider a deterministic interval $I$ of $n$ consecutive
positions. The law and the data may vary with $n$ and with
external parameters held fixed, such as an independent
opposite ray. All assumptions and conclusions are uniform
in these choices.

By Section~\ref{sec:uniform-weights}, the conditional law
$\mathcal K(\pi_i,\cdot)$ of $\omega_i$ given $\mathcal F_i$
depends continuously on the complete past $\pi_i$. From
any sequence of these kernels we can extract a subsequence
along which the probability of each fixed cylinder converges
uniformly in the past.

\smallskip
\noindent\emph{Data known at position $i$.}
Before the next edge is read we are given a continuous chart
$\chi_i:\Gamma_i\to B_i$, a subspace $V_i\subset C(\Gamma_i)$,
and a subspace $W_i\subset C^\infty(B_i)$. Assume that
$\dim V_i\le R$ and $\dim W_i\le R'$ for fixed positive
integers $R,R'$.
The disks $B_i$, denoted locally by $B$, are drawn from a
finite list of closed Euclidean disks. Put
\[
 z_i=\chi_i(\omega_i),\qquad
 |w|_i=\|w\circ\chi_i\|_{C(\Gamma_i)} .
\]
Assume the trace is injective on $W_i$. Denote the closed
unit balls of $V_i,W_i$ in the supremum and trace norms by
$\mathcal V_i,\mathcal W_i$, respectively. We require
$\chi_i,\mathcal V_i,\mathcal W_i$ to be $\mathcal F_i$-measurable,
using the Hausdorff topology on compact sets of functions.
The point $z_i$ need not be known at this time.

We impose the following conditions.
\begin{enumerate}
\item The charts range over a compact family in the uniform
topology. For every joint limit $(\pi,\chi,\mathcal K_\infty)$
of pasts, charts and kernels, the measure
$\chi_*\mathcal K_\infty(\pi,\cdot)$ gives zero mass to every
smooth hypersurface, including the boundary of the disk.
\item Given $\eta>0$, for all large $n$ and along every path,
outside at most $\eta n$ positions the two unit balls lie in
fixed compact subsets of $C(\Gamma_i)$ and $C^\infty(B_i)$,
respectively, one pair per symbol and disk type. For the smooth
balls it also suffices to have a uniform $C^r$ bound for each
$r$ outside $\eta n$ positions. The exceptions and the threshold
on $n$ may then depend on $r$, but the spaces must be the same
at every order.
\end{enumerate}

\smallskip
\noindent\emph{Restriction.}
For successive positions in $I$ suppose that smooth maps
$A_i:B_{i+1}\to B_i$ in a compact $C^\infty$ family satisfy
\begin{equation}\label{eq:empirical-disk}
 \chi_i c_i=A_i\chi_{i+1},\qquad
 \Lip(A_i\circ\cdots\circ A_{i+s-1})\le Ce^{-as}
\end{equation}
whenever $i,i+s\in I$, with $a>0$. Restriction carries
$W_i$ into $W_{i+1}$ with a controlled total loss:
\begin{equation}\label{eq:empirical-loss}
 \begin{gathered}
 w\circ A_i\in W_{i+1},\qquad
 |w\circ A_i|_{i+1}\ge e^{-\ell_i}|w|_i
 \quad(w\in W_i),\\
 \ell_i\ge0,\qquad \sum_{i,i+1\in I}\ell_i\le Cn .
 \end{gathered}
\end{equation}
The maps and losses are measurable but may use the next edge.
We require no relation between $V_i$ and $V_{i+1}$.

For the estimate on children we test depths $1\le s\le s_{\max}$,
where the measurable upper limit tends uniformly to infinity
with $n$. At every tested depth, even beyond the end of $I$,
assume that $\chi_i(\Gamma_{i,s})$ has diameter at most $Ce^{-as}$
and contains a ball of radius $c_1e^{-bs}$, with $c_1,b>0$.
The ball need not be centered at $z_i$.

\begin{proposition}\label{prop:empirical-jets}
For every $\xi>0$ there are $\tau,c_2,c_3>0$ and $C_2<\infty$
such that for all sufficiently large $n$, outside a set of
probability at most $C_2e^{-c_3n}$, the following holds at
all but $\xi n$ positions in $I$. Every $w\in W_i$ satisfying
\[
 |w|_i=1,\qquad
 \operatorname{dist}_{C(\Gamma_i)}(w\circ\chi_i,V_i)\le\tau
\]
satisfies
\begin{equation}\label{eq:empirical-jet}
 \max_{|\alpha|\le R-1}|\partial^\alpha w(z_i)|\ge c_2,
 \qquad
 \|w\circ\chi_i\|_{C(\Gamma_{i,s})}
       \ge c_2 e^{-b(R-1)s}
\end{equation}
simultaneously at all tested depths $s$. The first conclusion
does not require the additional hypotheses on children.
\end{proposition}

\begin{proof}
Write $J_z^j w=(\partial^\alpha w(z))_{|\alpha|\le j}$
for the jet of order $j$, including the function value.
We first prove the jet estimate. If it fails too often, we
condition on the event of many failures and sample a position
uniformly. In the limit the two spaces have an exact common
direction with vanishing jet. We will show that the continuing
ray still has its prescribed conditional law and that this law
rules out such a direction.

\smallskip
\noindent\emph{Step 1. Passing to an exact common direction.}
Record the data at position $i$ as
\[
 D_i=(\pi_i,\chi_i,\mathcal V_i,\mathcal W_i),\qquad
 X_i=(D_i,\omega_i).
\]
Use the finite disjoint union over symbols and disk types.
Allow the two ball coordinates to be arbitrary nonempty compact
subsets of $C(\Gamma)$ and $C^\infty(B)$, with uniform convergence
of all derivatives up to the boundary in the latter space.
This gives a Polish space of records, using Hausdorff distances
from bounded complete metrics. Write $X=(D,\omega)$,
$D=(\pi,\chi,\mathcal V,\mathcal W)$ and $z=\chi(\omega)$.

For $0\le t\le1$ let $\mathcal E_t$ consist of records
admitting $w\in\mathcal W$ and $v\in 2\mathcal V$ with
\[
 \|w\circ\chi\|_\infty=1,\qquad
 \|w\circ\chi-v\|_\infty\le t,\qquad
 \max_{|\alpha|\le R-1}|\partial^\alpha w(z)|\le t.
\]
A nearest point in $V_i$ exists and has norm at most $1+t$
when the distance test holds. These tests are closed:
along convergent records the witnesses have convergent
subsequences, and both traces and jets converge. This also
holds for separate thresholds and for a supremum on a child
of fixed depth in place of the jet, since a finite prefix
determines the child. Taking countable unions for strict
inequalities and for the tested depths gives measurability.

If the jet assertion fails for some $0<\xi<1$, take both
thresholds equal to $1/k$ and the exceptional probability
equal to $e^{-n/k}$. We can find $n=n_k\ge k$, intervals
$I=I_k$ and laws $\mathbb P_k$ with
\[
 E_k=\{\#\{i\in I:X_i\in\mathcal E_{1/k}\}\ge\xi n\},
 \qquad \mathbb P_k(E_k)>e^{-n/k}.
\]
Put
\[
 \nu_k=\mathbb P_k(\,\cdot\mid E_k),\qquad
 \rho_k=\frac1n\sum_{i\in I}(X_i)_*\nu_k .
\]
We sample among \emph{all} positions, not just the failing
ones. We still have $\rho_k(\mathcal E_{1/k})\ge\xi$.

To prove tightness of $\rho_k$, observe that the exceptional
proportions in~(ii) are bounded on every path, hence also after
conditioning on $E_k$ and sampling a position uniformly. Under
the compactness assumption in~(ii) this suffices: the nonempty
compact subsets of a compact metric space form a compact space
in the Hausdorff metric. The charts and rays already range over
compact sets.

Suppose instead that the bounds on $\mathcal W$ are given
separately at each derivative order. Fix $0<\eta<1$ and, for
$r\ge0$, put
\[
 \varepsilon_r=\eta 2^{-r-1},\qquad
 Z_r(D)=\max_{w\in\mathcal W}\|w\|_{C^{r+1}(B)}.
\]
This maximum is finite and depends continuously on $\mathcal W$
for each disk type. By~(ii), some $L_r$ satisfies
$\rho_k\{Z_r>L_r\}\le\varepsilon_r$ for all sufficiently large
$k$. For each of the finitely many earlier laws, take a
$(1-\varepsilon_r)$-quantile of $Z_r$ and increase $L_r$ to
cover all these quantiles. Then
\[
 \sup_k\rho_k\left(\bigcup_{r\ge0}\{Z_r>L_r\}\right)
 \le\sum_{r\ge0}\varepsilon_r=\eta.
\]

The quantiles allow us to sum over $r$ even though the
threshold on $n$ in~(ii) may depend on $r$. Outside the
union above, the $C^{r+1}$ bound gives equicontinuity
through order $r$ for every $r$. By a diagonal application
of Arzel\`a--Ascoli, all members of $\mathcal W$ then lie in
a common compact subset of $C^\infty(B)$ for each disk type.
This gives tightness of the smooth balls in the Hausdorff metric
and hence, with the other coordinates, tightness of $\rho_k$.

Pass to a subsequence with $\rho_k\Rightarrow\rho$ and
$\mathcal K_k\to\mathcal K_\infty$ on each cylinder uniformly
in the past. The limiting cylinder probabilities are continuous
and consistent. Fix $0<t\le1$. Since $\mathcal E_{1/k}\subset
\mathcal E_t$ for all large $k$ and $\mathcal E_t$ is closed,
\[
 \rho(\mathcal E_t)\ge\limsup_{k\to\infty}
        \rho_k(\mathcal E_t)\ge\xi .
\]
At a fixed record the witness sets are nested and compact, so
$\bigcap_{j\ge1}\mathcal E_{1/j}=\mathcal E_0$.
Letting $t\downarrow0$ gives $\rho(\mathcal E_0)\ge\xi$.

We record what the limiting balls represent. Every point of
$\operatorname{supp}\rho$ is a limit of original records along
a subsequence, by the open-set inequality for weak convergence.
For either limiting ball let $p$ denote its supremum or trace
seminorm. Its members satisfy $p\le1$. For a finite linear
combination $u$ of members, take the same combination $u_j$
of approximating members, with corresponding norms $p_j$.
Then
\[
 \frac{u_j}{\max\{1,p_j(u_j)\}}\longrightarrow
 \frac{u}{\max\{1,p(u)\}} .
\]
The limit belongs to the limiting ball. If $p(u)=0$, the
same holds for every multiple of $u$, so compactness forces
$u=0$. Thus both balls are the unit balls of their spans
$V,W$, and the limiting trace is injective. The dimension
bounds persist, since linear independence of finitely many
functions is witnessed by a nonzero determinant of evaluations.
In particular, on $\mathcal E_0$ almost surely some $w\in W$
has trace of norm one in $V$ and $J_z^{R-1}w=0$.

\smallskip
\noindent\emph{Step 2. The law of the continuing ray.}
Conditioning on $E_k$ costs sublinear relative entropy,
as in Section~\ref{sec:entropy}:
\[
 \mathcal B_k=\mathrm{KL}(\nu_k\|\mathbb P_k)
             =-\log\mathbb P_k(E_k)=o(n).
\]
Let $h_i$ be the relative entropy of the restrictions of
$\nu_k,\mathbb P_k$ to $\mathcal F_i$. For fixed $m\ge1$ let
$Y_{i,m}$ be the next $m$ symbols and $\mathcal K_k^{(m)}$
their conditional kernel under $\mathbb P_k$. Since these
symbols together with $\mathcal F_i$ generate $\mathcal F_{i+m}$,
the chain rule gives
\[
 h_{i+m}-h_i
 =\mathbb E_{\nu_k}\mathrm{KL}\big(
 \nu_k(Y_{i,m}\in\cdot\mid\mathcal F_i)
 \,\big\|\,\mathcal K_k^{(m)}(\pi_i,\cdot)\big).
\]
This identity holds for the full past: the density on
$\mathcal F_{i+m}$ is the density on $\mathcal F_i$ times the
ratio of the two conditional probabilities of the observed
block, $\nu_k$-almost surely. Since $0\le h_i\le\mathcal B_k$,
telescoping in each residue class modulo $m$ gives
\[
 \sum_{i\in I}(h_{i+m}-h_i)\le m\mathcal B_k,
\]
including blocks extending beyond $I$.

Let $f$ be a cylinder indicator in these $m$ symbols and $H$
a bounded Borel function of $D$. Since $H(D_i)$ is
$\mathcal F_i$-measurable, Pinsker's inequality followed by
Cauchy--Schwarz gives
\begin{equation}\label{eq:sample-entropy}
 \left|\int H(D)\big(f(\omega)-\mathcal K_k(\pi,f)\big)
                      \,d\rho_k\right|
 \le \|H\|_\infty\left(\frac{m\mathcal B_k}{2n}\right)^{1/2}.
\end{equation}
This is an average over positions. Selecting only failures
could bias the next $m$ symbols.

Keep $m$ fixed. The right side of \eqref{eq:sample-entropy}
tends to zero. For bounded continuous $H$ the integrands
on the left converge uniformly to a bounded continuous
function, since $\mathcal K_k(\pi,f)$ converges uniformly
in the complete past $\pi$. Weak convergence of $\rho_k$
therefore gives
\[
 \int H(D)f(\omega)\,d\rho
 =\int H(D)\mathcal K_\infty(\pi,f)\,d\rho .
\]
Such tests $H$ determine finite measures on the space of
$D$. Since there are only countably many cylinders, we obtain
on a single set of full measure
\[
 \mathcal L_\rho(\omega\mid D)=\mathcal K_\infty(\pi,\cdot).
\]
We have conditioned only on $D$, not on witnesses, later
spaces or restriction losses. Since every record in the support
of $\rho$ is a limit of original records, (i) implies that for
almost every $D$ the conditional law of $z=\chi(\omega)$
gives zero mass to every smooth hypersurface.

\smallskip
\noindent\emph{Step 3. Excluding flat functions.}
A function flat at $z$ vanishes there to every order. On
exponentially shrinking children its supremum therefore
decays faster than every exponential. We show that the total
loss bound precludes this for every nonzero $w\in W$ at
almost every record.

For integers $M,s\ge1$ let $\mathcal G_{M,s}$ consist of
records for which the depth-$s$ child $\Gamma_s(\omega)$
satisfies
\[
 \begin{aligned}
 \operatorname{diam}\chi(\Gamma_s(\omega))&\le C'e^{-as},\\
 \|w\circ\chi\|_{C(\Gamma_s(\omega))}
 &\ge e^{-Ms}\|w\circ\chi\|_\infty
                   \quad(w\in\mathcal W),
 \end{aligned}
\]
where $C'$ is the constant in \eqref{eq:empirical-disk} times
the largest disk diameter. This is a closed set: the child
is locally constant and every member of a limiting ball is
a limit of members of the approximating balls.

For $i,i+s\in I$ the diameter bound follows from
\eqref{eq:empirical-disk}. Put $L_{i,s}=\sum_{j=i}^{i+s-1}\ell_j$.
By \eqref{eq:empirical-loss},
\[
 \|w\circ\chi_i\|_{C(\Gamma_{i,s})}
 =|w\circ A_i\circ\cdots\circ A_{i+s-1}|_{i+s}
 \ge e^{-L_{i,s}}|w|_i .
\]
Each loss occurs at most $s$ times, so
$\sum_{i,i+s\in I}L_{i,s}\le Csn$ on every path. At most
$Cn/M$ of these sums exceed $Ms$. Allowing also for the last
$s$ positions gives
\[
 \rho_k(\mathcal G_{M,s})\ge1-C/M-s/n,\qquad
 \rho(\mathcal G_{M,s})\ge1-C/M .
\]
The second inequality follows by closedness for fixed $M,s$.
It persists for $\limsup_{s\to\infty}\mathcal G_{M,s}$, since
every union over $s\ge q$ has at least this mass. Thus
\[
 \mathcal G=\bigcup_{M\ge1}\limsup_{s\to\infty}\mathcal G_{M,s}
 \quad\text{has full $\rho$-measure}.
\]
On $\mathcal G$ some finite $M$ works at arbitrarily large
depths for the whole unit ball. If a nonzero member of $W$
were flat at $z$, normalize its trace to have norm one and
choose $m$ with $am>M$. Taylor's theorem at $z$ would give
\[
 e^{-Ms}\le\|w\circ\chi\|_{C(\Gamma_s(\omega))}
          \le C_{m,w}e^{-ams}
\]
along those depths, a contradiction.

\smallskip
\noindent\emph{Step 4. Why order $R-1$ suffices.}
Fix $D$ for which the conditional law just identified gives
full mass to the section of $\mathcal G$ and the law of $z$
annihilates smooth hypersurfaces. This holds for almost every
$D$. The common space
\[
 S=\{w\in W:w\circ\chi\in V\}
\]
is now fixed. Injectivity of the trace gives $r=\dim S\le R$.
If $r=0$ there is no witness to $\mathcal E_0$. Otherwise
choose a basis $f_1,\ldots,f_r$ of $S$ and write
$f=(f_1,\ldots,f_r)$.

Consider the matrix whose rows are $\partial^\alpha f$ for
all multi-indices $\alpha$. It has only countably many square
minors. For each minor $g$ the set
$\{g=0,\ dg\ne0\}$ is covered in the interior by countably
many smooth hypersurface patches. The boundary also has zero
mass. Thus at almost every $z$ we have, simultaneously for
all the minors,
\[
                         g(z)=0\ \Longrightarrow\ dg(z)=0.
\]

At such a point let $E_j$ be the span of the rows of order at
most $j$ evaluated at $z$, with $E_{-1}=0$. If $E_{r-1}$ has
dimension less than $r$, one of the $r$ inclusions from
$E_{-1}$ to $E_{r-1}$ is an equality:
\[
 E_j=E_{j+1},\qquad k:=\dim E_j<r.
\]
We claim that all higher rows then belong to $E_j$.

Choose rows $b_1,\ldots,b_k$ of order at most $j$ forming
a basis at $z$. If a derivative row $u$ satisfies $u(z)\in E_j$,
every determinant of these $k+1$ rows $b_1,\ldots,b_k,u$
on $k+1$ columns vanishes at $z$, and so does its derivative
in any coordinate direction. In the differentiated determinant,
each term differentiating a $b_\ell$ vanishes: all its rows
at $z$ lie in $E_j$, since $\partial b_\ell(z)\in E_{j+1}=E_j$.
Thus the determinants with last row $\partial u$ also vanish.
This gives $\partial u(z)\in E_j$. For $k=0$ the same argument
uses the individual entries. Induction proves the claim.

A nonzero vector perpendicular to $E_j$ now gives a nonzero
linear combination of the $f_\ell$ flat at $z$. This is
impossible on $\mathcal G$. Hence the jet of order $r-1$ is
injective on $S$ almost surely under the conditional law.

Since $r\le R$, this rules out every witness to
$\mathcal E_0$ for almost every continuing ray. The basis
of $S$ was chosen after fixing $D$; no measurable choice
of bases is needed, since $\mathcal E_0$ itself is Borel.
Integrating $\rho(\mathcal E_0\mid D)=0$ contradicts
$\rho(\mathcal E_0)\ge\xi$ and proves the uniform jet estimate.

\smallskip
\noindent\emph{Step 5. From jets to children.}
Use the jet estimate with exceptional fraction $\xi/2$ and
write $\delta>0$ for its lower bound. Outside another $\xi n/2$
positions impose a uniform $C^R$ bound on $\mathcal W_i$.
Suppose $|\partial^\alpha w(z_i)|\ge\delta$, $j=|\alpha|\le R-1$.
For a tested depth $s$ let $y$ be the center of the ball of
radius $r_s=c_1e^{-bs}$ in the child image. Since
$|y-z_i|\le Ce^{-as}$, the same derivative has absolute value
at least $\delta/2$ at $y$ for all sufficiently large $s$.

The Taylor polynomial of order $R-1$ at $y$ has supremum at
least $c\delta r_s^j$ on this ball: dilate to the unit ball
and bound the indicated coefficient by the polynomial norm.
The remainder is $O(r_s^R)$. Thus for $s\ge s_0$, with $s_0$
uniform, the child supremum is at least $c'\delta r_s^{R-1}$.
For smaller depths use nesting and the estimate at $s_0$,
which is tested for all large $n$. Decreasing $c_2$ proves
\eqref{eq:empirical-jet}.
\end{proof}

\begin{remark}\label{rem:empirical-transfer}
At a good position suppose $v\in V_i$, $\|v\|_\infty=1$, and
$\|v-w\circ\chi_i\|_\infty\le e^{-\beta n}$ for $w\in W_i$.
Since $|w|_i\ge1-e^{-\beta n}$, the normalized trace passes
the distance test for large $n$. Hence
\[
 \|v\|_{C(\Gamma_{i,s})}
 \ge (1-e^{-\beta n})c_2e^{-b(R-1)s}-e^{-\beta n}
 \ge c e^{-b(R-1)s}
\]
for tested $s\le\varepsilon n$ if $b(R-1)\varepsilon<\beta$.
If both spaces contain the constants, counted in their
dimensions, the same holds for oscillation when $v$ has
parent oscillation one. Subtract from both functions the value
of $v$ at a point of the child. The new parent norm of $v$
lies in $[1/2,1]$ and its child norm is at most the child
oscillation. Normalization at most doubles the error.
\end{remark}

\subsection{Compactness of the two endpoint families}
\label{sec:empirical-ly}

We verify the deterministic hypotheses of
Proposition~\ref{prop:empirical-jets}. For the continuous family
we can discard directions with exponentially small traces.
For the smooth family we must retain every direction throughout
the restriction history. In both cases a volume comparison
controls all linear combinations at once.

\subsubsection{A norm comparison}
Let $p_i$ be nonincreasing norms on an $l$-dimensional
coefficient space. Then $K_i=\{p_i\le1\}$ are nested increasing
sets, and $v_i=\log\operatorname{vol}K_i$ satisfies
\begin{equation}\label{eq:emp-ly-comparison}
 p_j(t)\le 2^l e^{v_i-v_j}p_i(t)\qquad(j\le i).
\end{equation}
Indeed, for $0\ne x\in K_i$ the translates
$\lambda x+\tfrac12K_j$ lie in $K_i$ for $|\lambda|\le1/2$.
Take $\lambda=-1/2+k/p_j(x)$ for integers
$0\le k\le\lfloor p_j(x)\rfloor$. The interiors are disjoint
since the centers have pairwise $p_j$-distance at least one.
Comparison of volumes gives \eqref{eq:emp-ly-comparison}.

For $D>0$ call $i$ a record if $v_i-v_j\le D(i-j)$ for all
$j\le i$. The number of nonrecords is at most the total
increase of $v$ divided by $D$. Indeed,
$u_i=\max_{j\le i}(v_i-v_j-D(i-j))$ starts at zero and
satisfies $u_i=\max\{0,u_{i-1}+v_i-v_{i-1}-D\}$. Sum
\[
 u_i-u_{i-1}\le v_i-v_{i-1}-D\one_{\{u_i>0\}} .
\]
The test uses only the norms through position $i$.

\subsubsection{The continuous family}
Start at a common ancestor numbered $0$ and read outwards.
Let $E$ be a Euclidean coefficient space of dimension at most
$R$. Let $T_0:E\to C(\Gamma_0)$ be a linear family of traces
on the physical graphs of Section~\ref{sec:dec17-profile},
known at the ancestor. Set $T_{i+1}t=(T_it)\circ c_i$ and
write $S_i(t)$ for the corresponding quotient trace norm.
We allow $T_0$ to depend on $N$ and assume
$S_0(t)\le C_0|t|$ uniformly in $N$ and the initial data
for the orders and presentation chosen below.

\begin{lemma}\label{lem:empirical-V}
Given $A,\epsilon_0>0$, one can choose the profile orders and
final refinement so that for all sufficiently large $N$ there
are past-measurable spaces $V_i\subset C(\Gamma_i)$ of
dimension at most $R$ with the following properties.
Their unit balls lie in fixed compact sets, one per symbol,
and have modulus $C\beta^s$ on rays agreeing through $s$ edges,
for some $\beta<1$. Outside at most $\epsilon_0N$ positions,
simultaneously for all $t\in E$, there is a linear choice
$v_i(t)\in V_i$ with
\begin{equation}\label{eq:emp-V-approx}
 \|T_i t-v_i(t)\|_\infty\le e^{-AN}|t|.
\end{equation}
At these positions, for rays $P,\widehat P$ agreeing through
$s$ edges,
\begin{equation}\label{eq:emp-V-mod}
 |T_i t(P)-T_i t(\widehat P)|
 \le C\beta^s\max\{\|T_i t\|_\infty,e^{-AN}|t|\}.
\end{equation}
\end{lemma}

\begin{proof}
Assume $1\le l=\dim E\le R$. Take $D_V>2R(A+1)/\epsilon_0$
and choose $\vartheta$ with $\vartheta e^{D_V}<1/2$.
Use Proposition~\ref{prop:profile-ly} for this $\vartheta$
with scalar output, taking $k_0$ above the required spatial
orders. It gives
\begin{equation}\label{eq:emp-V-ly}
 S_{i+1}(t)\le\vartheta S_i(t)+C\|T_i t\|_\infty .
\end{equation}
Indeed, prepending the edge applies its normalized graph
transform. The supremum over the physical family is the
supremum over the continuing rays, even if several rays
represent the same graph.

For \eqref{eq:central-rank} the ancestor is at depth $m'_N$.
Fix the two initial prefixes and the reference completions
used there. The jet monomials at the resulting fixed evaluation
points are defined on the full central graph disks. Evaluation
of these spatial derivatives is bounded linear in the chosen
graph norms, and finite products satisfy the required bounds
by the product rule. Restrict along each initial prefix with
these parameters fixed. The suprema cannot increase, so
iteration of \eqref{eq:emp-V-ly} gives $S_0(t)\le C_0|t|$
at the ancestor by a geometric sum. We begin the record tests
only there, when all evaluation parameters are known.

To include directions with small or zero trace put
\[
 \delta=2^{-R-1}e^{-AN},\qquad
 p_i(t)=\max\{\|T_i t\|_\infty,\delta|t|\},\qquad
 p_{-1}(t)=\max\{1,C_0\}|t|.
\]
These norms decrease, and the total log volume increase is
at most $R(AN+O(1))$ by comparison with Euclidean balls.
Thus at most $\epsilon_0N$ positions fail the record test
with $D_V$ for large $N$. At a record $i$,
\eqref{eq:emp-ly-comparison} gives
$p_j(t)\le 2^R e^{D_V(i-j)}p_i(t)$ for $-1\le j\le i$.
Iterating \eqref{eq:emp-V-ly}, we obtain
\[
 \begin{aligned}
 S_i(t)&\le \vartheta^i p_{-1}(t)
       +C\sum_{j=0}^{i-1}\vartheta^{i-1-j}p_j(t)\\
 &\le C' e^{D_V}p_i(t)
       \sum_{h=0}^i(\vartheta e^{D_V})^h
 \le C''p_i(t).
 \end{aligned}
\]
The modulus in Proposition~\ref{prop:profile-ly} gives
\eqref{eq:emp-V-mod}.

It remains to select a subspace where $p_i$ is the actual
supremum norm, with small error on the discarded directions.
Let $H_i$ be the second moment matrix of normalized volume on
$K_i=\{p_i\le1\}$ and let $B_E$ be the Euclidean unit ball.
With $d_l=2^{l+1}$,
\[
 H_i^{1/2}B_E\subset K_i\subset d_l H_i^{1/2}B_E .
\]
Indeed, the support function of the ellipsoid in direction
$u$ is the root mean square of $\langle u,t\rangle$ on $K_i$.
It is at most the maximum $M$ by symmetry. If $t_*$ attains
$M$, the set $\tfrac34t_*+\tfrac14K_i$ has relative volume
$4^{-l}$ and $\langle u,t\rangle\ge M/2$ there, giving the
reverse comparison.

Equivalently,
\[
 d_l^{-1}|H_i^{-1/2}t|\le p_i(t)\le |H_i^{-1/2}t|.
\]
At a record let $\Pi_i$ be the spectral projection of
$H_i^{-1/2}$ onto eigenvalues strictly larger than $d_l\delta$.
On its range $p_i(t)=\|T_i t\|_\infty$, since for $t\ne0$
the lower bound exceeds $\delta|t|$. On its kernel
$p_i(t)\le d_l\delta|t|$. Thus $V_i=T_i\Pi_i E$ and
$v_i(t)=T_i\Pi_i t$ satisfy \eqref{eq:emp-V-approx}.
The estimate for $S_i$ gives the claimed modulus on the
unit ball of $V_i$. Set $V_i=\{0\}$ at nonrecords and apply
Arzel\`a--Ascoli.

All choices use only the traces known at $i$. Integration
in coefficient space gives measurable volumes and matrices,
and the spectral projection is Borel. At a record the unit
ball is the closure of
\[
 \left\{\frac{T_i\Pi_i t}{\max\{1,p_i(\Pi_i t)\}}:
                         t\in\mathbb Q^l\right\}
\]
in fixed coordinates. Distances to this ball from a countable
dense set are therefore measurable, which gives measurability
in the Hausdorff topology.
\end{proof}

\begin{remark}\label{rem:empirical-rows}
For a row of the rooted central comparison, hold the opposite
profile and both reference profiles fixed. The initial trace
norm is uniformly bounded by
Remark~\ref{rem:dec17-intersection}. If $d_j$ is the row
supremum after $j$ restrictions, \eqref{eq:emp-V-ly} bounds
the variation at position $i$ on $s$ agreeing edges by
\[
 C\beta^s\left(\vartheta^i+
       \sum_{j=0}^{i-1}\vartheta^{i-1-j}d_j\right).
\]
This holds for every frozen choice. For a common selection
of positions use Lemma~\ref{lem:empirical-V}: if
$\|h-T_i t\|_\infty\le\zeta$, then at the retained positions
$\operatorname{dist}(h,V_i)\le\zeta+e^{-AN}|t|$ and the
variation is at most
\[
 C\beta^s(\|h\|_\infty+\zeta+e^{-AN}|t|)+2\zeta .
\]
The coefficient $t$ may depend on the opposite ray or the
root. The original $R$ coordinates include the constant;
the projection need not preserve it. The same holds for columns.
\end{remark}

\subsubsection{The smooth family}
Here restriction preserves the polynomial in the original
coordinates. We estimate its pullbacks on the whole disk
using only their suprema on the actual chart images.

\begin{lemma}\label{lem:empirical-W}
Consider an interval of $n$ positions with a history of
length at most $C_*'n$ from an ancestor $i_0$ to the last
position. Identify the disks with a closed unit disk $B$.
Suppose throughout the history that the smooth embeddings
$A_i:B\to B$ have uniform bounds at every finite order and
singular values in $[e^{-b},e^{-a}]$, $0<a<b$. Suppose the
continuous charts satisfy $\chi_i c_i=A_i\chi_{i+1}$ and
each $Z_i=\chi_i(\Gamma_i)$ contains a ball of radius $r_*>0$.
Put
\[
 \Psi_i=A_{i_0}\circ\cdots\circ A_{i-1},\qquad
 W_i=\{p\circ\Psi_i:p\in\mathcal P_J\},\qquad
 |w|_i=\sup_{Z_i}|w|,
\]
where $\Psi_{i_0}=\mathrm{id}$ and $\mathcal P_J$ consists of
polynomials of degree at most $J$. Then $|\cdot|_i$ is a norm
on $W_i$ and \eqref{eq:empirical-loss} holds. For every $\xi>0$,
outside at most $\xi n$ positions the unit balls lie in a fixed
compact subset of $C^\infty(B)$. They are past-measurable if
the maps through $A_{i-1}$ and the chart $\chi_i$ are known at $i$.
\end{lemma}

\begin{proof}
On the polynomial coefficient space, with Euclidean norm
$|p|$, use the two norms
\[
 d_i(p)=\sup_{Z_i}|p\circ\Psi_i|,\qquad
 q_i(p)=\sup_B|p\circ\Psi_i|.
\]
Both decrease since $A_i Z_{i+1}\subset Z_i$ and $A_i B\subset B$.
The image of a closed ball of radius $r$ under one embedding
contains a ball of radius $e^{-b}r$ about the image of its
center. Indeed, a shorter radial segment lifts from the center
to a path of length less than $r$, by the inverse derivative
bound. The lift remains in a compact subset of the open ball
and so continues to the end. Use compactness for the closed ball.

Thus $\Psi_i Z_i$ contains a ball of radius $r_*e^{-b(i-i_0)}$.
Taking $r_*\le1$, we obtain
\begin{equation}\label{eq:emp-W-inradius}
 c_J r_*^J e^{-bJ(i-i_0)}|p|
 \le d_i(p)\le q_i(p)\le C_J|p|.
\end{equation}
Indeed, dilation to the unit ball bounds every Taylor
coefficient at the center by the supremum on the ball times
$C_J$ times its radius to the power $-J$. Translation back to
the origin costs a bounded factor. This proves definiteness
and bounds the total log volume increase for either norm
by $O_J(n)$, with constants depending on the fixed geometry
and history bound.

For $v_i$ the log volumes for $d_i$, put
$\ell_i=(\dim\mathcal P_J)\log2+v_{i+1}-v_i$.
Since $(p\circ\Psi_i)\circ A_i=p\circ\Psi_{i+1}$,
\eqref{eq:emp-ly-comparison} gives \eqref{eq:empirical-loss}.
No position is removed from this history. The unit ball is
the image of $\{|p|=1\}\times[0,1]$ under
\[
 (p,t)\longmapsto t(p\circ\Psi_i)/d_i(p).
\]
For each fixed history length this map depends continuously
on the preceding embeddings and the chart, since the denominator
is bounded away from zero on the sphere. Its image varies
continuously in Hausdorff distance. This proves the measurability
assertion; $\ell_i$ itself may use the next edge.

\subsubsection{Derivatives on the full disk}
Use records for the log volumes of $q_i$, with threshold $D_W$
large enough that at most $\xi n$ positions fail, counting
the whole history. At a record $i$, with $l'=\dim\mathcal P_J$,
\begin{equation}\label{eq:emp-W-record}
 q_j(p)\le 2^{l'}e^{D_W(i-j)}q_i(p)
 \qquad(i_0\le j\le i).
\end{equation}
Fix a derivative order $r\ge1$. For $w_j=p\circ\Psi_j$ and
a sufficiently large integer $l\ge r$,
\begin{equation}\label{eq:emp-W-ly}
 \|w_{j+1}\|_{C^l(B)}
 \le\lambda_l\|w_j\|_{C^l(B)}+C_lq_j(p),
 \qquad \lambda_l e^{D_W}<1/2 .
\end{equation}
Indeed, using operator norms for derivative tensors, the
top derivative in the chain rule has coefficient at most
$e^{-al}$. The other terms cost $C'_l\|w_j\|_{C^{l-1}}$.
Choose $l$ with $e^{-al+D_W}<1/4$, then use
\[
 \|w\|_{C^{l-1}}\le\eta\|w\|_{C^l}+C_{\eta,l}\|w\|_\infty
\]
with $\eta$ small. This interpolation inequality follows
by compactness of $C^l\hookrightarrow C^{l-1}$ and contradiction.

Since $\|p\|_{C^l(B)}\le C_{J,l}q_{i_0}(p)$, iterating and
comparing every ancestor to the single record $i$ gives,
for $0\le s\le i-i_0$ and $h=i-s-i_0$,
\begin{equation}\label{eq:emp-W-ancestor}
 \begin{aligned}
 \|w_{i-s}\|_{C^l(B)}
 &\le C_{J,l} e^{D_Ws} q_i(p)
 \left((\lambda_l e^{D_W})^h+
 e^{D_W}\sum_{t=0}^{h-1}(\lambda_l e^{D_W})^t\right)\\
 &\le C_{J,l,D_W}e^{D_Ws}q_i(p).
 \end{aligned}
\end{equation}
The ancestor $i-s$ need not be a record.

\subsubsection{Recovering the norm on the actual slice}
We show that $q_i(p)\le C d_i(p)$ at the same records.
For $s\le i-i_0$ put $G_s=A_{i-s}\circ\cdots\circ A_{i-1}$.
Since $w_i=w_{i-s}\circ G_s$,
\[
 q_i(p)=\sup_{G_s(B)}|w_{i-s}|,\qquad
 d_i(p)=\sup_{G_s(Z_i)}|w_{i-s}|.
\]
The first set has diameter at most $2e^{-as}$ and the second
contains a ball of radius $r_*e^{-bs}$ about some $y$.
Taylor-expand $w_{i-s}$ at $y$ through degree $l-1$.
By \eqref{eq:emp-W-ancestor} the remainder on $G_s(B)$ is
at most $C e^{-(al-D_W)s}q_i(p)$.

On the smaller ball about $y$ of radius
$\rho_s=r_*e^{-(b+D_W)s}$ the Taylor polynomial is bounded
by $d_i(p)+C\rho_s^l e^{D_Ws}q_i(p)$. Dilation bounds its
supremum on $B$ by $C_l\rho_s^{1-l}$ times this bound.
The choice of $\rho_s$ leaves one power of the radius after
this extrapolation. Thus
\[
 q_i(p)\le C\rho_s^{1-l}d_i(p)
 +C\big(e^{-(al-D_W)s}+r_*e^{-bs}\big)q_i(p).
\]
Fix $s$ large enough to absorb the last term. For shorter
histories the comparison follows from \eqref{eq:emp-W-inradius}.

Taking $s=0$ in \eqref{eq:emp-W-ancestor} now controls the
$C^r$ norm by $C_r d_i(p)$. The records were chosen independently
of $r$, so diagonal Arzel\`a--Ascoli gives the required compact
closure in $C^\infty(B)$.
\end{proof}

\begin{remark}\label{rem:emp-W-geometry}
Lemma~\ref{lem:decomp-coords} supplies these hypotheses in both
directions, with $b=b_1$. Keeping the opposite tail fixed lets
us continue the charts beyond the interval. Thus the diameter
and ball estimates apply to every child, including those
extending beyond the interval. We never differentiate $\chi_i$
in the ray parameter.
\end{remark}

\subsection{Gibbs conditionals and smooth zero sets}
\label{sec:gibbs-null}

We verify the measure hypothesis of
Proposition~\ref{prop:empirical-jets}. The point is to find,
inside arbitrarily deep cylinders along a ray on a hypersurface,
a subcylinder of definite relative mass missing the hypersurface.
We do this directly for limiting charts as well, since nullity
of a hypersurface need not persist under weak convergence.

\begin{lemma}\label{lem:null-hypersurface}
Let $\chi:\Gamma_\sigma\to B$ be a chart from
Lemma~\ref{lem:decomp-coords} in either direction, or a uniform
limit of such charts. Suppose a probability $\kappa$ on
$\Gamma_\sigma$ satisfies
\[
 \kappa([ue])\ge p_*\kappa([u])
\]
for some $p_*>0$ and every admissible one-edge extension,
including at the initial symbol. Then $\chi_*\kappa$ gives
zero mass to every smooth hypersurface in $B$.
In particular this holds for all conditional Gibbs laws and
their limits, independently of the past used to choose the chart.
\end{lemma}

\begin{proof}
Section~\ref{sec:uniform-weights} gives the displayed bound
for the Gibbs laws, and it passes to weak limits since cylinders
are clopen. It suffices to consider a regular zero set
$\{F=0,\ dF\ne0\}$ with $F$ smooth near $B$: use countably
many local defining functions with cutoffs equal to one on
smaller neighborhoods. This includes the boundary sphere.

If the inverse image $E$ of this set has positive measure,
martingale convergence for the prefix partitions gives
$\omega\in E$ with
\[
 \frac{\kappa(E\cap[\omega]_i)}{\kappa([\omega]_i)}
 \longrightarrow1 .
\]
Write $z=\chi(\omega)$. Continue the charts along $\omega$
as in Lemma~\ref{lem:decomp-coords}, starting with $\chi_0=\chi$.
If $\chi$ is a limit, continue each approximating chart along
this same ray. A diagonal subsequence gives uniform convergence
of the charts and smooth convergence of the embeddings at
every fixed depth. The two-point estimates of that lemma
persist, so the limiting maps are still embeddings. The
identities $\chi_i c_i=A_i\chi_{i+1}$ hold on the full ray
spaces. The images $Z_i=\chi_i(\Gamma_i)$ still contain
$B_{r_*}$ by Hausdorff convergence, and the diameter estimate
passes to every child, including those off the sampled ray.

Thus with $\Psi_i=A_0\circ\cdots\circ A_{i-1}$ we have
\[
 \chi([\omega]_i)=\Psi_i Z_i,\qquad
 \operatorname{diam}(\Psi_i Z_i)\le 2e^{-ai},\qquad
 \overline B(y_i,r_*e^{-b_1i})\subset\Psi_i Z_i
\]
for some $y_i$. Choose an auxiliary degree $L\ge1$ with
$(L+1)a>b_1$ and let $p$ be the Taylor polynomial of $F$
at $z$ of degree $L$. On $\Psi_i Z_i$ the remainder is
$O_F(e^{-(L+1)ai})$. Since $dp(z)=dF(z)\ne0$, a directional
derivative of $p$ is bounded below by a positive constant
near $z$. For large $i$ the inscribed ball lies there.
Comparing the endpoints of a diameter in this direction gives
\[
 d_i(p):=\sup_{Z_i}|p\circ\Psi_i|\ge c_F e^{-b_1i}.
\]
In particular the remainder is $o(d_i(p))$.

Apply Lemma~\ref{lem:empirical-W} with degree $L$ and
exceptional fraction $1/2$ on successive initial intervals
$[0,n-1]$ of this one history. On at least half of each
sufficiently long interval, and hence at arbitrarily large
$i$, we have
\[
 \|p\circ\Psi_i\|_{C^1(B)}\le C_L d_i(p)
\]
with the same constant. This step is deterministic and uses
no assertion about the conditional measure.

At any such $i$ take $\eta_i\in\Gamma_i$ where
$|p\circ\Psi_i\circ\chi_i|$ attains $d_i(p)$. Choose $s$
independently of $i$ so that $2C_L e^{-as}<1/2$.
On the depth-$s$ cylinder of $\eta_i$ the variation is at
most $2C_L e^{-as}d_i(p)$. Thus on the corresponding
subcylinder of $[\omega]_i$ we have $|p\circ\chi|\ge d_i(p)/2$.
For large selected $i$ the Taylor remainder is smaller, so
this subcylinder misses $E$. Its relative mass is at least
$p_*^s$, contradicting the density limit.
\end{proof}

\section{Selecting the oscillation scales}\label{sec:scales}

Recall that $N=\lfloor\log\lambda\rfloor$ and that $d(i,j)$ is
the supremum of $|\Delta K|$ over rectangles with left rays
in $[P]_i$ and right rays in $[Q]_j$. We seek many rectangles on which
$\lambda d$ is bounded away from zero and less than one.
If $d(i,j)=e^{-(i+j)}$, we could follow a diagonal
$i+j=N+O(1)$. In general, extending a prefix by one symbol
may take $d$ past the desired scale.

We therefore stop the right ray the first time the envelope
$d^*$ is at most $\tau e^{-N}$. This rule uses only the two
prefixes. We show that for a positive proportion of left depths
the \emph{actual} oscillation at this first crossing is still
comparable to $e^{-N}$. We first give a deterministic criterion,
then verify it using Proposition~\ref{prop:empirical-jets}.

\subsection{From one good direction to many crossings}
\label{sec:cleanfinal}

Fix $A,L\ge1$, $0<c,h\le1$ and $0<b<1/(16A)$. Write
\[
 m=\lceil bN\rceil,\qquad M=8/c+8,\qquad
 \mathcal B_N=\{m,\ldots,m+\lfloor MN\rfloor\}^2.
\]
For $m_0=0$ or $m$, let $d>0$ be nonincreasing in each index
on $\{m_0,\ldots,m+\lfloor MN\rfloor\}^2$. For $D>0$ set
\[
 d^*(i,j)=\max_{0\le u\le i-m_0,\ 0\le v\le j-m_0}
               e^{-D(u+v)}d(i-u,j-v).
\]
We allow a few exceptional rows and columns. A small set of
exceptional \emph{pairs} could cover the entire boundary of a
level set.

\begin{proposition}\label{prop:cleanfinal}
There is $\epsilon_0>0$ depending only on $A,L,c,h,b$ with
the following property. Fix $D,\tau>0$ and $C_0,C_1,C_2,t_0\ge1$.
Suppose on $\mathcal B_N$ that
\begin{equation}\label{eq:clean-size}
 A^{-1}e^{-A(i+j)}\le d(i,j)\le d^*(i,j)\le A,\qquad
 d^*(i+u,j+v)\le C_0e^{-c(u+v)}d^*(i,j)
\end{equation}
for nonnegative increments within the square. Outside at most
$\epsilon_0N$ rows and $\epsilon_0N$ columns, suppose that at
each $p\in\mathcal B_N$ with $d^*(p)\ge e^{-2N}$ one has
\begin{equation}\label{eq:clean-allowed}
 d^*(p)\le C_1d(p),\qquad
 d(p+t e_\nu)\ge C_2^{-1}e^{-Lt}d(p)
\end{equation}
for one coordinate direction $e_\nu=e_\nu(p)$ and \emph{all}
integers $t_0\le t\le hN$ with $p+t e_\nu\in\mathcal B_N$.

Then for all large $N$, at least $\alpha N$ indices
$m\le i\le m+\lfloor MN\rfloor$ have a first crossing
\[
 j(i)=\min\{m\le j\le m+\lfloor MN\rfloor:
                         d^*(i,j)\le\tau e^{-N}\}
\]
satisfying
\begin{equation}\label{eq:clean-output}
 c_*e^{-N}\le d(i,j(i))\le d^*(i,j(i))\le\tau e^{-N}.
\end{equation}
Here $\alpha,c_*>0$ and the threshold on $N$ may depend on
all the fixed data. The conclusion also holds if the search
starts at $m_0$ instead of $m$.
\end{proposition}

\begin{proof}
We count the outer corners of a staircase. At each turn,
control in one direction bounds the number of steps in the
other. The point is to obtain a count that allows us to
choose $\epsilon_0$ before $D$.

\smallskip
\noindent\emph{The staircase.}
Choose a fixed integer
$k\ge\max\{t_0,2c^{-1}\log C_0,\log(C_1C_2)\}$ and put $n=N/k$.
On each axis choose a residue modulo $k$ containing at most
$\epsilon_0 n$ exceptional indices, by averaging. Let $z$ be
the pair of first indices in these residues at or above $m$.
For $p\in\mathbb Z_{\ge0}^2$ with $z+kp\in\mathcal B_N$, put
\[
 F(p)=-k^{-1}\log d^*(z+kp),\qquad
 T=(N-\log\tau)/k+D,\qquad \mathcal U=\{F\le T\}.
\]
By \eqref{eq:clean-size} and by keeping an old maximizer
in the envelope at an additional cost $e^{-Dk}$,
\begin{equation}\label{eq:clean-step}
 c/2\le F(p+e_\nu)-F(p)\le D\qquad(\nu=1,2).
\end{equation}
Call a grid coordinate exceptional if its original index is
exceptional. At $p\in\mathcal U$ the envelope is at least
$\tau e^{-N-Dk}\ge e^{-2N}$ for large $N$. If neither
coordinate is exceptional, \eqref{eq:clean-allowed} at $z+kp$
with $t=ks$ gives, for one direction,
\[
 d^*(z+kp+ks e_\nu)\ge (C_1C_2)^{-1}e^{-Lks}d^*(z+kp).
\]
Since $\log(C_1C_2)\le k$, it follows that
\begin{equation}\label{eq:clean-slow}
 F(p+se_\nu)\le F(p)+(L+1)s
 \qquad(1\le s\le hn)
\end{equation}
for every integral shift in the grid. We call this direction
slow at $p$.

The lower set $\mathcal U$ contains the lattice square
$[0,n/(8A)]^2$ and lies in $x+y\le3n/c$ for large $N$.
Indeed, on that square \eqref{eq:clean-size} gives
$F\le(2Ab+1/4)n+O(1)$, whereas everywhere
$F\ge-k^{-1}\log A+(c/2)(x+y)$. Each grid axis extends
to at least $Mn-2$.

Take the union of the unit squares with lower left corners in
$\mathcal U$. Read its upper and right boundary from the vertical
axis to the horizontal axis as a word of right steps $H$ and
down steps $V$. Its length is at most $6n/c+2\le Mn$.
At any cut the boundary vertex is $(X,Y)$, where $X$ counts
the $H$'s before the cut and $Y$ the $V$'s after it.
This vertex is not the lower left corner of any of the squares, so
\[
 \max\{X,Y\}>n/(8A).
\]

\smallskip
\noindent\emph{The two estimates at a turn.}
For each letter $r$ let $x_r$ count the $H$'s strictly before
it and $y_r$ the $V$'s strictly after it. Thus $(x_r,y_r)$
is the initial vertex of an $H$ and the terminal vertex of a $V$.
Delete an $H$ if $x_r$ is exceptional and a $V$ if $y_r$ is
exceptional. These coordinates are distinct for each type of
letter, so the number of deletions is $q\le2\epsilon_0 n$.

Consider consecutive letters $H_uV_v$ in the remaining word,
where the subscripts denote their original positions $u,v$. The point
$p=(x_u,y_v)$ has both coordinates allowed and belongs to
$\mathcal U$, since $(x_u,y_u-1)\in\mathcal U$ and $y_v<y_u$.
Write $H[a,b],V[a,b]$ for the counts in the original word
on the inclusive interval $[a,b]$. With
$K_0=1+\max\{2(L+1)/c,M/h\}$ we claim
\begin{equation}\label{eq:clean-forced}
 \begin{aligned}
 H[a,u]&\le K_0 V[a,v]
 &&\text{for every $H_a$, $a\le u$, if $e_2$ is slow at $p$},\\
 V[v,b]&\le K_0 H[u,b]
 &&\text{for every $V_b$, $b\ge v$, if $e_1$ is slow at $p$}.
 \end{aligned}
\end{equation}
Thus if the vertical direction is slow, a long horizontal run
must be accompanied by sufficiently many vertical steps.
For the first bound move up by $s=y_a-y_v=V[a,v]$.
At height $y_a$ the point $(x_a,y_a)$ is already outside
$\mathcal U$. If $s\le hn$, then
\[
 T+(L+1)s\ge F(p+se_2)
 \ge F(x_a,y_a)+\tfrac c2(x_u-x_a)
 >T+\tfrac c2(H[a,u]-1).
\]
For the second bound move right by $s=x_b-x_u=H[u,b]$
and compare with $(x_b,y_b)$, using $y_v-y_b=V[v,b]-1$.
All these points are in the grid. If $s>hn$, either bound
follows from the length bound $Mn$. The two shifts can differ;
this is why the slow direction must work at every distance.

\smallskip
\noindent\emph{Counting turns.}
Write the remaining word as
\[
 V^{b_0}(H^{a_1}V^{b_1})\cdots(H^{a_r}V^{b_r})H^{a_{r+1}},
\]
where only the end runs may be empty. Mark each of the $r$
blocks by a slow direction $e_{\nu_\ell}$ at its turn. For a block marked
$e_1$, use the second bound in \eqref{eq:clean-forced} with
$V_b$ its last $V$. The interval from $u$ to $b$ contains
only one surviving $H$. These intervals are disjoint and
together contain at most $q$ deleted horizontal steps. Thus
\[
 \sum_{\ell:\,\nu_\ell=1} b_\ell\le K_0(r+q).
\]

For each block marked $e_2$, go back to the first surviving $H$ after
the preceding $e_2$ block, or to the first surviving $H$ if
there is no such block. Use this $H_a$ in the first bound of
\eqref{eq:clean-forced}. The intervals $[a,v]$ are disjoint.
Each contains, among surviving $V$'s, just the runs from
intervening $e_1$ blocks and the first $V$ of the current block. Hence the
number of surviving $H$'s through the last $e_2$ block is at most
\[
 K_0\Big(r+q+\sum_{\ell:\,\nu_\ell=1} b_\ell\Big)
 \le K_0(K_0+1)(r+q).
\]
Cut just after that block, or after the initial $V$ run if
none is marked $e_2$. All surviving $V$'s after the cut
belong to $e_1$ blocks. Restoring the deleted letters adds
at most $q$ to either count at a corresponding original cut.
Thus, with $C=1+K_0(K_0+1)$,
\[
 n/(8A)<\max\{X,Y\}\le C(r+q).
\]
At most $q$ of the $r$ turns have a deleted letter between
their two steps. Taking $\epsilon_0=1/(64AC)$ leaves at least
$r-q\ge n/(16AC)$ genuine outer corners with both coordinates
allowed.

\smallskip
\noindent\emph{First crossings.}
At each such corner $p$ both $p+e_1$ and $p+e_2$ are outside
$\mathcal U$. Hence $T-D<F(p)\le T$ by \eqref{eq:clean-step}.
The shift by $D$ in $T$ and \eqref{eq:clean-allowed} give, at
$(i,j)=z+kp$,
\[
 C_1^{-1}\tau e^{-Dk}e^{-N}\le d(i,j)\le d^*(i,j)\le\tau e^{-N}.
\]
The $i$'s are distinct. Since $j(i)\le j$, monotonicity gives
$d(i,j(i))\ge d(i,j)$, even if the first crossing is exceptional
or the search starts earlier. This proves \eqref{eq:clean-output}
with $\alpha=1/(16ACk)$ and $c_*=C_1^{-1}\tau e^{-Dk}$.
\end{proof}

\subsection{One direction persists at every tested distance}
\label{sec:combine}

We apply Proposition~\ref{prop:cleanfinal} to the oscillations
of Section~\ref{sec:scalar-setup}, with $m=m_N$ and $m_0=0$.
The bounds \eqref{eq:clean-size} follow from \eqref{eq:sfloor}
and \eqref{eq:senvelope-decay}. The main issue is the second
inequality in \eqref{eq:clean-allowed}. We will show that if
the oscillation drops too rapidly on the left, every right
slice of the rooted phase is close to the smooth family on
the right. Proposition~\ref{prop:empirical-jets} then prevents
a rapid drop on the right.

\subsubsection{Choice of constants}
Fix the return block, $A,c,b$ and $B_0>1+b+M$ as in
Section~\ref{sec:scalar-setup}. Take $b_1$ from
Lemma~\ref{lem:decomp-coords} and $R$ from \eqref{eq:central-rank}.
Use Proposition~\ref{prop:decompose} with $B=B_0$, $C_0=3$
and $\delta,\gamma$ as in its proof. Set
\[
 \Lambda=1+b_1R,\qquad L=2\Lambda,\qquad
 0<h<\min\{1,\gamma/(2\Lambda)\}.
\]
Thus Proposition~\ref{prop:cleanfinal} fixes $\epsilon_0$
before we choose $D$. This is where it matters that the
exponent in \eqref{eq:empirical-jet} depends on $R$, whereas
the polynomial degree $J=J(D)$ may be large.

Take $E=D_V>100R/\epsilon_0$ in \eqref{eq:two-records} and
Lemma~\ref{lem:empirical-V}, using accuracy $e^{-8N}$ and
at most $\epsilon_0N/3$ exceptional indices in that lemma. Choose
$D>E+1$ with $Db/3>4$, large enough for \eqref{eq:senvelope-decay}.
Take $\vartheta<e^{-2D}$ with $\vartheta^b<e^{-3AB_0}$;
then $\vartheta e^{D_V}<1/2$. For frame flows in dimension
at least four impose also the requirements of
Section~\ref{sec:shapes}. Choose the graph orders for this
contraction, taking $k_0$ above the spatial orders in
\eqref{eq:central-rank}, and then fix the common refinement
of Section~\ref{sec:dec17-profile}.

\subsubsection{The two families}
Fix reference completions for each pair of prefixes of depth
$m'_N$. On each axis discard the nonrecords for
\eqref{eq:two-records}, at most $(8RN+O(1))/E$ indices.
Starting at $m'_N$, apply Lemma~\ref{lem:empirical-V} to the
coordinates of $F$ on the left and $G_1$ on the right in
\eqref{eq:central-rank}. This gives spaces $V_i^-,V_j^+$ of
dimension at most $R$ and costs at most $\epsilon_0N/3$
further indices on each axis.

For the sampled rays $P,Q$ put $H(p,q)=\Delta K(p,P;q,Q)$.
On the product at $(i,j)$ we have
\[
 H(p,q)=\mathcal B\big(F(p)-F(P),G_1(q)-G_1(Q)\big)+O(e^{-10N}).
\]
Applying any real linear functional $\ell$ of norm at most one
in the right variable gives, up to the same error, a linear
combination of the left coordinates with bounded coefficients:
the constant coordinate accounts for $F(P)$. At retained
indices \eqref{eq:emp-V-approx} therefore gives
\[
 \operatorname{dist}\big(p\mapsto\ell(H(p,\cdot)),V_i^-\big)
 \le Ce^{-8N}.
\]
The analogous estimate on the right holds in particular for
each slice $H(p,\cdot)$.

Put $n=\lfloor\delta N/D\rfloor$. Cover each axis of
$\mathcal B_N$ by consecutive intervals of $n$ indices,
moving the last one back to fit. There are at most
$P_0=\lceil 2+2MD/\delta\rceil^2$ pairs of intervals for large
$N$. Write each pair as
\[
 [i_0+n,i_0+2n)\times[j_0+n,j_0+2n)
\]
and use the smooth families \eqref{eq:decomp-W} with these
anchors. Since $\delta<b/16$, we have $m_N-4n\ge m'_N$.
In particular both initial prefixes are known at the anchors.

\subsubsection{Exceptional rows and columns}
We apply Proposition~\ref{prop:empirical-jets} on each of these
intervals, testing all depths $1\le u\le hN$. We spell out the
conditioning since the two rays have the product law.

For the left interval fix an auxiliary right ray $Q_a$
for each possible middle symbol $a$. Read the stationary
two-sided Gibbs process $(x_t)_{t\in\mathbb Z}$ to the left.
At depth $i$ its history is
\[
 \mathcal F_i=\sigma(x_t:t\ge-i).
\]
The segment $x_{-i},\ldots,x_0$ and the fixed ray $Q_{x_0}$
determine the geometric data. In particular, the interior
word is known at $i_0$, and at $i$ we know $\chi_i^-$ and
the maps through $A_{i-1}^-$ by \eqref{eq:decomp-prepend}.
Thus $W_i^-$ and $V_i^-$ are determined before the next edge
is read, without any marker test. The auxiliary ray enters
only in these choices: the conditional probabilities in
\eqref{eq:sample-entropy} are computed using the actual history
$(x_t)_{t\ge-i}$.

The unit balls of the $V$ spaces lie in fixed compact sets by
Lemma~\ref{lem:empirical-V}. The history from either anchor has
length less than $2n$, so Lemma~\ref{lem:empirical-W} gives
the restriction and compactness estimates for the smooth
family without deleting any part of its history.
Lemma~\ref{lem:decomp-coords} supplies the chart and child
bounds even when a child extends beyond the interval, and
Lemma~\ref{lem:null-hypersurface} applies to every limiting
chart and conditional law.

First apply Proposition~\ref{prop:empirical-jets} with
exceptional fraction $\epsilon_0/(3P_0)$ to this stationary
process. Then condition on $x_0=a$. This multiplies the
exceptional probability by at most $1/\nu[a]$, uniformly
bounded by Section~\ref{sec:uniform-weights}, and the left
ray now has law $\mu_-$. The estimate holds for every fixed
choice of $Q_a$. Integrating in $Q_a$ against $\mu_+$ gives
the estimate for $\mu_-\otimes\mu_+$. Reverse the roles of
the two rays for the right interval.

On each axis take the union of the failing indices over
all interval pairs. Except on a set of probability
$O(P_0e^{-c'n})=O(e^{-c''N})$, this adds at most
$\epsilon_0n/3$ indices per axis. Including the two earlier
lists, we exclude at most $\epsilon_0N$ whole rows and
$\epsilon_0N$ whole columns.
By Section~\ref{sec:decompose}, the probability that
\eqref{eq:decomp-marker} fails for any interval pair is also
$O(P_0e^{-c'n})$. We use this separate union bound to avoid
conditioning the jet estimate on marker occurrences.

\subsubsection{Persistence in one direction}
Fix a remaining pair $(i,j)$ with $d^*(i,j)\ge e^{-2N}$ and
choose an interval pair containing it. Write $d=d(i,j)$.
The comparison following \eqref{eq:two-records} gives
\[
 d^*(i,j)\le C_1d,\qquad d\ge e^{-3N},\qquad
 d(i-u,j-v)\le C_1e^{D(u+v)}d
\]
for large $N$ and all available lags. Thus
\eqref{eq:decomp-record} holds. Since $\Delta H=\Delta K$,
\[
 d/4\le\|H\|_\infty\le d.
\]
On restricting the left ray to its depth-$t$ child, the norm
of $H$ is at most $d(i+t,j)$, and on restricting the right ray
to its depth-$s$ child it is at most $d(i,j+s)$. This is why
we rooted $H$ at the sampled rays: the roots remain in every
one of these children.

Write $W_-=W_i^-\circ\chi_i^-$, $W_+=W_j^+\circ\chi_j^+$,
$V_-=V_i^-$ and $V_+=V_j^+$. On either ray space denote the
supremum norm by $\|\cdot\|$ and its restriction to the sampled
depth-$u$ child by $\|\cdot\|_u$. For every continuous real
function $g$ on that space, \eqref{eq:empirical-jet} gives
\[
 \|g\|\le C e^{\Lambda u}
 \big(\|g\|_u+\operatorname{dist}(g,W_\pm)
                +\operatorname{dist}(g,V_\pm)\big)
 \qquad(1\le u\le hN).
\]
Indeed, take a nearest $w\in W_\pm$ and let $\sigma>0$ be the
tolerance in Proposition~\ref{prop:empirical-jets}.
If $\operatorname{dist}(w,V_\pm)>\sigma\|w\|$, the sum of the
two distances bounds $\sigma\|w\|$ from above. Otherwise
$\|w\|_u\ge c_2 e^{-\Lambda u}\|w\|$, since $b_1(R-1)\le\Lambda$.
The triangle inequality gives the claim in either case.

Choose integers $1\le t,s\le hN$ independently. Even children
beyond the square may be tested, since all estimates are
imposed at the parent. Suppose $t\ge s$.
For every real linear functional $\ell$ of norm at most one on
$C(\Gamma_j^+)$ annihilating $W_+$, put
$f(p)=\ell(H(p,\cdot))$. Applying $\ell$ to the approximant
in \eqref{eq:decomp-space} kills the second summand and sends
the first into $W_-$. Hence
\[
 \operatorname{dist}(f,W_-)\le e^{-\gamma N}d,\qquad
 \operatorname{dist}(f,V_-)\le Ce^{-8N}\le Ce^{-5N}d.
\]
Apply the estimate for continuous functions to $f$ at depth
$t$, using $\|f\|_t\le d(i+t,j)$. By Hahn--Banach,
$\operatorname{dist}(H(p,\cdot),W_+)=\sup_\ell|\ell(H(p,\cdot))|$
over precisely these tests. Thus
\[
 \sup_p\operatorname{dist}(H(p,\cdot),W_+)
 \le C e^{\Lambda t}\big(d(i+t,j)+e^{-\gamma N}d\big).
\]
Here we used $\gamma=\delta<1$. Now apply the child estimate
to each right slice at depth $s$. Its distance to
$V_+$ is at most $Ce^{-8N}$. Taking the supremum over $p$ and
using $\|H\|_\infty\ge d/4$ gives
\[
 d\le C\Big(e^{\Lambda s}d(i,j+s)
       +e^{\Lambda(t+s)}\big(d(i+t,j)+e^{-\gamma N}d\big)\Big).
\]
The last error is at most $Ce^{-(\gamma-2\Lambda h)N}d$
and can be absorbed for large $N$.
Testing the larger depth first ensures that the double loss
is at most $e^{2\Lambda t}$. Interchanging the variables when
$s>t$, we obtain for every pair of tested depths
\begin{equation}\label{eq:both-bad}
 d\le C_*\big(e^{Lt}d(i+t,j)+e^{Ls}d(i,j+s)\big).
\end{equation}
Minimize the two terms independently. At least one minimum
is at least $d/(2C_*)$. This proves \eqref{eq:clean-allowed}
with $t_0=1$ and $C_2=2C_*$: a single direction works at
\emph{every} tested depth.

Proposition~\ref{prop:cleanfinal} now gives \eqref{eq:clean-output}
outside a set of product probability $O(e^{-c'N})$.
The exceptional event can be chosen common to all unit scalar
directions, since the coordinate lists, smooth families and
marker tests are independent of that choice. The crossings
themselves may depend on the direction. For $\tau=1/(2e)$
we obtain $c_*\le\lambda d(i,j(i))\le1/2$ at each of the
selected depths, as required in Section~\ref{sec:adaptive-fup}.

\section{An adaptive Fourier estimate for real phases}
\label{sec:adaptive-fup}

Section~\ref{sec:scales} gives many good crossings along a typical
pair of rays. We will associate to each such crossing a local
matrix of norm at most $1-\kappa$. The crossings occur at different
steps for different pairs. At every step some block
may have norm one, so multiplying the norms of the successive
operators need not give any decay.

We mark the contracting blocks supplied by the crossings and
multiply each of them by a complex number $z$. A path with $q$
marks then contributes to the coefficient of $z^q$, regardless
of where the marks occur.
On a circle of radius $r>1$ close to one, the marked blocks
are still contractions. This gives a gain of $r^{-q}$ by
Cauchy's estimate. We will see how much of this gain survives
the errors introduced by replacing rays with representatives
at successive scales.

\subsection{Partitions and the crossing condition}

Let $(X,\mu)$ and $(Y,\nu)$ be finite probability spaces with
positive atom masses. For a real phase $\Phi$ put
\[
 (\mathcal T f)(x)=\int_Y e^{\mathrm i\Phi(x,y)}f(y)\,d\nu(y),
 \qquad \mathcal T:L^2(\nu)\longrightarrow L^2(\mu).
\]
The frequency is included in $\Phi$. Write the points of $X$
as distinct words $x=x_1\cdots x_\ell$. For each prefix $u$,
including the empty prefix, choose $x^u$ in its cylinder $X_u$.
The next letter $a$ has conditional probability
$p(a\mid u)=\mu(X_{ua})/\mu(X_u)$. No independence is assumed.
For nonempty $A\subseteq Y$ write
\[
 \begin{aligned}
 \Delta\Phi(x,x';y,y')
 &=\Phi(x,y)-\Phi(x',y)-\Phi(x,y')+\Phi(x',y'),\\
 d_\Phi(u,A)&=\max_{\substack{x,x'\in X_u\\ y,y'\in A}}
                  |\Delta\Phi(x,x';y,y')|.
 \end{aligned}
\]

As we read the left word, we coarsen a partition of the right
space. Given $u=x_{<i}=x_1\cdots x_{i-1}$, choose a fine partition
$\mathcal Y_i(u)$ and a coarse partition $\mathcal A_i(u)$ of $Y$
\emph{before} reading $x_i$. Write $\mathcal U\preceq\mathcal V$
if every cell of $\mathcal U$ lies in a cell of $\mathcal V$.
We require
\begin{equation}\label{eq:fup-nesting}
 \begin{gathered}
 \mathcal Y_i(u)\preceq\mathcal A_i(u)
       \preceq\mathcal Y_{i+1}(ua)
 \qquad(1\le i\le\ell,\ \text{every allowed }a),\\
 \mathcal Y_1=\{\{y\}:y\in Y\},\qquad
 \mathcal Y_{\ell+1}(x)=\{Y\}.
 \end{gathered}
\end{equation}
Denote the cells containing $y$ by $Y_i(x,y)$ and $A_i(x,y)$.
For each $J\in\mathcal Y_i(u)$ choose $y_J\in J$, allowing
dependence on $i,u$ but not on the next letter. Write
$y_i=y_{Y_i(x,y)}$ along a path; in particular $y_1=y$.
Thus $Y_i(x,y)\subseteq A_i(x,y)\subseteq Y_{i+1}(x,y)$.

The phase increment on reading $a$ is
\[
 \phi_i(ua,y)=\Phi(x^{ua},y)-\Phi(x^u,y).
\]
For $A\in\mathcal A_i(u)$ form the matrix with rows indexed by
the allowed letters $a$ and columns by the fine cells $J\subseteq A$:
\begin{equation}\label{eq:fup-matrix}
 B_{i,u,A}(a,J)=
 \sqrt{p(a\mid u)\frac{\nu(J)}{\nu(A)}}\,
 e^{\mathrm i\phi_i(ua,y_J)}.
\end{equation}
The squared moduli sum to one, so each block has operator norm
at most one. We may mark any blocks satisfying
\begin{equation}\label{eq:fup-local}
 \|B_{i,u,A}\|_{\rm op}\le 1-\kappa
 \qquad\text{for a fixed }0<\kappa<1.
\end{equation}
A mark applies to the entire block, independently of $a,J$.
Let $k(x,y)$ count the marked blocks
$(i,x_{<i},A_i(x,y))$ along the path $(x,y)$.

\begin{proposition}\label{prop:adaptive-fup}
Assume \eqref{eq:fup-nesting}--\eqref{eq:fup-local}. Write
$\mathbb P=\mu\otimes\nu$ and suppose that for some
$\alpha,c_0,C_0>0$,
\begin{equation}\label{eq:fup-count}
 \mathbb P\{k<\alpha\ell\}\le C_0e^{-c_0\ell}.
\end{equation}
Suppose there are $b_h\ge0$, $1<r\le(1-\kappa)^{-1}$ and a
set $\mathcal E$ with $\mathbb P(\mathcal E)\le C_0e^{-c_0\ell}$
such that
\begin{equation}\label{eq:fup-tails}
 \begin{gathered}
 d_\Phi(x_{<i},Y_{j+1}(x,y))\le b_{i-j}
       \quad ((x,y)\notin\mathcal E,\ 1\le j<i\le\ell),\\
 S:=\sum_{h\ge1}r^{h+1}b_h<r^\alpha-1.
 \end{gathered}
\end{equation}
Then, with $\delta=\alpha\log r-\log(1+S)>0$,
\[
 \|\mathcal T\|_{\rm op}
 \le e^{-\delta\ell}+\sqrt{5C_0}\,e^{-c_0\ell/2}.
\]
It suffices in \eqref{eq:fup-tails} to bound the single
difference
$|\phi_i(x_{\le i},y_j)-\phi_i(x_{\le i},y_{j+1})|$
in place of $d_\Phi(x_{<i},Y_{j+1}(x,y))$.
\end{proposition}

\begin{proof}
Use the orthonormal bases of normalized atom indicators and remove
the unit factor $e^{\mathrm i\Phi(x^\varnothing,y)}$ from each
column. The resulting matrix
\[
 T(x,y)=\sqrt{\mu(x)\nu(y)}\,
 e^{\mathrm i(\Phi(x,y)-\Phi(x^\varnothing,y))}
\]
has the same norm as $\mathcal T$.

\smallskip
\noindent\emph{Step 1. The phase and its errors.}
At step $i$ the local matrix uses $y_i$ instead of $y$. To keep
track of the resulting error, change representatives one step
at a time:
\begin{equation}\label{eq:fup-telescope}
 \begin{aligned}
 \Phi(x,y)-\Phi(x^\varnothing,y)
  &=\sum_{i=1}^\ell\phi_i(x_{\le i},y_i)
    +\sum_{1\le j<i\le\ell}E_{ji},\\
 E_{ji}&=\phi_i(x_{\le i},y_j)-\phi_i(x_{\le i},y_{j+1}).
 \end{aligned}
\end{equation}
Indeed, summing over $j<i$ restores $y_1=y$, and the sum over
$i$ then telescopes since each full word represents itself.
Both $y_j,y_{j+1}$ lie in $Y_{j+1}(x,y)$ and both left
representatives lie in $X_{x_{<i}}$.
Thus either hypothesis gives $|E_{ji}|\le b_{i-j}$ off $\mathcal E$.

The entering cell $Y_j(x,y)$ and the prefix $x_{\le i}$
determine $E_{ji}$: by nesting we can follow that cell forward
without knowing $y$. To preserve this property, truncate each
error separately, putting
\[
 \widetilde E_{ji}=E_{ji}\one_{\{|E_{ji}|\le b_{i-j}\}}.
\]
Cutting off on $\mathcal E$ itself could require the entire path.
Let $M(z)$ be the matrix obtained from $T$ by using these
truncated errors in \eqref{eq:fup-telescope} and multiplying
entry $(x,y)$ by $z^{k(x,y)}$. Thus $M(1)=T$ off $\mathcal E$.
We claim that
\[
 \sup_{|z|=r}\|M(z)\|_{\rm op}\le(1+S)^\ell.
\]

\smallskip
\noindent\emph{Step 2. Factorization without the errors.}
At step $i$ use the ordinary $\ell^2$ space of states
$(u,J)$, where $|u|=i-1$ and $J\in\mathcal Y_i(u)$.
The step operator $M_i(z)$ acts in two stages:
\[
 (u,J)\longrightarrow(ua,A)\longrightarrow(ua,L),
 \qquad J\subseteq A\subseteq L.
\]
First take the direct sum of the blocks \eqref{eq:fup-matrix},
multiplying each marked block by $z$. Then, for fixed $ua$,
average from $A\in\mathcal A_i(u)$ to $L\in\mathcal Y_{i+1}(ua)$
with coefficients $\one_{\{A\subseteq L\}}\sqrt{\nu(A)/\nu(L)}$.
The rows of this averaging matrix have disjoint supports and
squared norms $\sum_{A\subseteq L}\nu(A)/\nu(L)=1$.
On $|z|=r$ the marked blocks have norm at most
$r(1-\kappa)\le1$, so $\|M_i(z)\|_{\rm op}\le1$.

For fixed $y$ and $x$ there is exactly one path from
$(\varnothing,\{y\})$ to $(x,Y)$. Indeed $x$ prescribes the
letters, and at each step $J$ determines $A$, which determines
$L$ once $a$ is known. The weights telescope:
\[
 \prod_{i=1}^{\ell}
 \sqrt{p(x_i\mid x_{<i})
       \frac{\nu(Y_i(x,y))}{\nu(Y_{i+1}(x,y))}}
 =\sqrt{\mu(x)\nu(y)}.
\]
Thus $M_\ell(z)\cdots M_1(z)$ is exactly $M(z)$ with all
$\widetilde E_{ji}$ omitted. We will also use the nonnegative
step matrix $P_i$ obtained by setting each phase factor and
each mark factor equal to one. It too is a contraction by the
same argument.

\smallskip
\noindent\emph{Step 3. Restoring the errors.}
For each fixed $i$ telescope the product of its error factors:
\[
 \prod_{j<i}e^{\mathrm i\widetilde E_{ji}}
 =1+\sum_{j<i}F_{ji},\qquad
 F_{ji}=(e^{\mathrm i\widetilde E_{ji}}-1)
          \prod_{j<k<i}e^{\mathrm i\widetilde E_{ki}}.
\]
Then $|F_{ji}|\le b_{i-j}$. All factors in $F_{ji}$ are
determined by the state entering step $j$ and the letters
read through step $i$. This allows us to give up cancellation
only on $[j,i]$.

Indeed, expand over $i$, choosing either $1$ or one $F_{ji}$
at each step. For a fixed term let $\mathcal S$ denote the
chosen pairs $(j,i)$. Split the union of their integer intervals
$[j,i]$ into maximal runs of consecutive steps. This decomposition
is independent of the path. Outside the union keep the
contractions $M_i(z)$. On each run $[s,t]$ combine the steps
into a single matrix $C_{s,t}(z)$, inserting all selected
factors on that run. This is well defined: the entering state
and the letters $x_s,\ldots,x_t$ determine the intermediate
states and hence all the inserted factors. The final prefix
records the letters just read, so between fixed entering and
leaving states there is at most one such path. Multiplying
these matrices and the untouched steps therefore gives
exactly the term under consideration.

On $[s,t]$ we bound each mark by $r$ and take absolute values.
Comparing path weights gives the coordinatewise inequality
\[
 |C_{s,t}(z)f|
 \le r^{t-s+1}
 \left(\prod_{\substack{(j,i)\in\mathcal S\\s\le j<i\le t}}
 b_{i-j}\right)P_t\cdots P_s|f|.
\]
Since the $P_i$ are contractions, the scalar factor bounds the
norm of $C_{s,t}(z)$. The length of the union is at most
$\sum_{(j,i)\in\mathcal S}(i-j+1)$. Summing over the choices,
with at most one interaction ending at each $i$, proves
\[
 \sup_{|z|=r}\|M(z)\|_{\rm op}
 \le\prod_{i=1}^\ell
 \left(1+\sum_{j<i}r^{i-j+1}b_{i-j}\right)
 \le(1+S)^\ell.
\]

\smallskip
\noindent\emph{Step 4. Counting marks.}
Write $M(z)=\sum_q M_qz^q$. Cauchy's estimate gives
$\|M_q\|_{\rm op}\le r^{-q}(1+S)^\ell$. Each entry is a
single monomial, so $M_q$ collects all paths with $q$ marks.
We can estimate all degrees $q\ge m:=\lceil\alpha\ell\rceil$
at once, avoiding a geometric series factor.

For $0<\rho<1$ let
$\mathcal P_\rho(\theta)=(1-\rho^2)/|1-\rho e^{\mathrm i\theta}|^2$
be the Poisson kernel. Its Fourier coefficients are
$\rho^{|n|}$, as follows by expanding the two geometric series.
Since $\mathcal P_{1/r}$ is nonnegative with mean one, the matrix
\[
 U=r^{-m}\int_0^{2\pi}
 e^{-\mathrm i m\theta}M(re^{\mathrm i\theta})
 \mathcal P_{1/r}(\theta)\,\frac{d\theta}{2\pi}
\]
has norm at most $r^{-m}(1+S)^\ell\le e^{-\delta\ell}$.
The multiplier on $M_q$ is $r^{q-m-|q-m|}$, so
\[
 U=\sum_{q\ge m}M_q+\sum_{q<m}r^{-2(m-q)}M_q.
\]
Thus $U$ agrees with $T$ outside $\mathcal E$ on paths with
at least $m$ marks. On the other paths outside $\mathcal E$,
the difference has modulus at most $\sqrt{\mu(x)\nu(y)}$.
On $\mathcal E$ it is at most twice this, since the truncated
phase is real. Consequently,
\[
 \|T-U\|_{\rm HS}^2
 \le\mathbb P\{k<\alpha\ell\}+4\mathbb P(\mathcal E)
 \le5C_0e^{-c_0\ell}.
\]
The triangle inequality proves the proposition.
\end{proof}

\subsection{Checking a crossing}

We explain how a mixed difference yields the contraction
\eqref{eq:fup-local}. Since $\|B_{i,u,A}\|_{\rm HS}=1$,
its operator norm is one precisely when it has rank one.
The fourth moment detects quantitatively when the phases on
two rows and two columns prevent this.

Fix $B=B_{i,u,A}$. Sample $a,a'$ with law $p(\cdot\mid u)$
and $y,y'$ with law $\nu(\cdot\mid A)$, all four choices
independently. Let $J,J'$ be the fine cells containing
$y,y'$ and put
\[
 \Delta=\Delta\Phi(x^{ua},x^{ua'};y_J,y_{J'}).
\]
The sampled column $J$ has probability $\nu(J)/\nu(A)$.
Expanding the trace gives
\[
 \begin{aligned}
 \|B\|_{\rm op}^4
 &\le\operatorname{tr}((BB^*)^2)\\
 &=\sum_{a,a',J,J'}B(a,J)\overline{B(a',J)}
                    B(a',J')\overline{B(a,J')}
 =\mathbb E\cos\Delta .
 \end{aligned}
\]
Indeed the phases at $x^u$ cancel, and interchanging $a,a'$
reverses the sign of $\Delta$.

Suppose $d_\Phi(u,A)\le1$ and $d_\Phi(u,J)\le c_1/8$ on
every fine cell in $A$, where $0<c_1<1$. Suppose also that
there are two classes of letters and two subsets of $A$, each
of conditional mass at least $a_0>0$, such that
\[
 |\Delta\Phi(x^{ua},x^{ua'};y,y')|\ge c_1/2
\]
whenever the four choices lie in the respective sets.
Replacing $y$ by $y_J$ costs at most $d_\Phi(u,J)$, since
the change is itself a mixed difference, and similarly for
$y'$. The two subsets need not be unions of fine cells.
Thus $c_1/4\le|\Delta|\le1$ with probability at least $a_0^4$,
and
\[
 \|B\|_{\rm op}^4\le1-a_0^4(1-\cos(c_1/4))<1.
\]
This gives \eqref{eq:fup-local} with $\kappa$ depending only
on $a_0,c_1$.

\subsection{Application to the lifted plaques}

\begin{proof}[Proof of Proposition~\ref{prop:scalar-op}]
Fix the middle symbol, put $N=\lfloor\log\lambda\rfloor$ and
take $\Phi=\lambda K$. As in Section~\ref{sec:scalar-setup},
$d(i,j)$ and $d^*(i,j)$ refer to the \emph{unscaled} phase $K$.
We may take $N$ large since the operator norm is at most one.

\smallskip
\noindent\emph{Step 1. Two stopping rules.}
The coarse partition detects cancellation; the fine partition
controls the error in replacing a ray by a representative.
Put $\tau_0=1/(2e)$ and take $0<\tau_1<\tau_0$. For each left
prefix of depth
\[
 i\in I_N=\{m_N,\ldots,m_N+\lfloor MN\rfloor\},
 \qquad M=8/c+8,
\]
stop the right ray at the first $j\ge m_N$ with
$d^*(i,j)\le\tau_0e^{-N}$ for the coarse partition, and with
$d^*(i,j)\le\tau_1e^{-N}$ for the fine one. Both rules stop
in $I_N$ for large $N$ by \eqref{eq:senvelope-decay} and $cM>1$.
Each test uses only the prefixes already specified. Thus the
first passing cylinders form partitions, and the second
partition refines the first.

Mark a coarse cell with stopping depth $j$ at this left prefix
if $d(i,j)\ge c_*e^{-N}$, with $c_*$ from
Proposition~\ref{prop:cleanfinal} for $\tau=\tau_0$.
Section~\ref{sec:combine} gives $\alpha_*,c'>0$ such that
\[
 (\mu_-\otimes\mu_+)
 \{\text{fewer than $\alpha_*N$ marked depths in $I_N$}\}
 \le Ce^{-c'N}.
\]
We use only \eqref{eq:clean-output}. Testing whether the
indices themselves were exceptional in its proof could
require unread symbols.

\smallskip
\noindent\emph{Step 2. From one quadruple to sets of positive mass.}
On each marked product, $c_*\le\lambda d(i,j)\le1/2$ since
$1\le\lambda e^{-N}<e$. Choose four rays attaining the
supremum, by compactness and continuity. Vary one left ray
within its subcylinder of $m_1$ further edges. The change in
$\Delta\Phi$ is a mixed difference involving the old and new
rays, so its absolute value is at most
\[
 \lambda d(i+m_1,j)
 \le e C_D\tau_0 e^{-cm_1}
\]
by \eqref{eq:senvelope-decay}, evaluated along that extension.
The same estimate holds for either right ray. We can vary
the four rays successively since the parent prefixes stay
fixed. Choose $m_1$ so that all four changes together cost
at most $c_*/4$; the extended depths are below $B_0N$ for
large $N$.

Thus $|\Delta\Phi|\ge3c_*/4$ throughout the four subcylinders.
The two on each side are disjoint, since otherwise one could
choose the same ray twice. Each has relative mass at least
$a_0>0$ by Section~\ref{sec:uniform-weights}. On every fine
cell the scaled oscillation is at most $e\tau_1$. Hence if
$e\tau_1\le c_*/8$ and the next left letter contains at least
$m_1$ edges, the preceding test applies with $c_1=c_*$:
use the two classes of letters extending the left subcylinders.
The resulting $\kappa$ is independent of further decreases in
$\tau_1$ or increases in the letter length.

\smallskip
\noindent\emph{Step 3. A common sequence of depths.}
We need well-separated steps, but their choice must be common
to all paths. Fix an integer $L_0\ge m_1$ and choose an integer
$B>L_0$ with $(M+1)L_0/B\le\alpha_*/4$. Divide $I_N$ into
consecutive blocks of $B$ depths, discarding the incomplete
last block. In each full block independently choose one depth
uniformly among the first $B-L_0$. The choices are at least
$L_0$ apart. At most
\[
 B+|I_N|L_0/B\le\alpha_*N/2
\]
depths are ineligible for large $N$.

Fix a path with at least $\alpha_*N$ marks. The number $Z$
of marked choices is a sum of independent indicators with
mean $s\ge\alpha_*N/(2B)$. Independence here concerns only
the auxiliary choices. If $p_j$ are the success probabilities,
then $s=\sum_jp_j$ and
\[
 \begin{aligned}
 \mathbb E e^{-Z}
 &=\prod_j(1-(1-e^{-1})p_j)\le e^{-(1-e^{-1})s},\\
 \mathbb P\{Z<\alpha_*N/(4B)\}
 &\le e^{s/2}\mathbb E e^{-Z}\le e^{-(1/2-e^{-1})s}.
 \end{aligned}
\]
Integrating over paths and adding the exceptional probability
$Ce^{-c'N}$, we find that the expected product measure of
paths with fewer than $\alpha_*N/(4B)$ marked choices is
$O(e^{-c_BN})$ for some $c_B>0$. Hence one deterministic
selection achieves this bound. It is common to all paths
and may depend on $(\lambda,\xi,a,V)$, but the constants
are uniform in these parameters.

Write the selected depths as $i_2<\cdots<i_\ell$ and put
$i_1=0$. Then $\ell=1+\lfloor |I_N|/B\rfloor\asymp_B N$
and $\ell\le2(M+1)N/B$ for large $N$. Counting the first
step as unmarked, we obtain \eqref{eq:fup-count} with
$\alpha=\alpha_*/(8(M+1))$, independently of $L_0,B,\tau_1$.

\smallskip
\noindent\emph{Step 4. The finite operators.}
For $T\ge\max I_N+L_0$ put $i_{\ell+1}=T$. Take $X,Y$ to be
the left and right prefixes of depth $T$ with their marginal
laws. Choose one completion of each prefix independently of
the opposite prefix, and restrict $\Phi$ to these completions.
Letter $s$ on the left consists of edges $i_s+1,\ldots,i_{s+1}$
in outward order. Every letter has length at least $L_0$ for
large $N$, since $i_2\ge m_N$ and $T-i_\ell\ge L_0$.

At step $1$ both partitions are into singletons and there are
no marks. At steps $2\le s\le\ell$ the prefix already read
has depth $i_s$; use its fine and coarse partitions for
$\mathcal Y_s$ and $\mathcal A_s$. End with
$\mathcal Y_{\ell+1}=\{Y\}$. We keep the stopping rules and
marks defined by suprema on the full infinite cylinders.
They use only prefixes of depth at most $T$, so their joint
law is unchanged. The four subcylinders used above also have
depth at most $T$ and retain their relative masses. Their
lower bound holds for all completions, while upper bounds on
oscillation pass to subsets. Thus \eqref{eq:fup-local} holds
for every choice of representatives.

If $C_De^{-cL_0}\tau_0\le\tau_1$, a coarse right prefix at step
$2\le s<\ell$ passes the next fine test for every extension
of the left prefix to depth $i_{s+1}$, by \eqref{eq:senvelope-decay}.
The next fine stopping depth is therefore no larger than the
old coarse depth. This gives \eqref{eq:fup-nesting}, with the
end inclusions automatic.

For $1\le s<t\le\ell$ let $j$ be the fine stopping depth at
step $s+1$ along the given path. Keep this right prefix fixed
and extend the left prefix from $i_{s+1}$ to $i_t$. With
$C_D'=\max\{1,C_D\}$ we obtain
\[
 \begin{aligned}
 d_\Phi(x_{<t},Y_{s+1}(x,y))
 &\le\lambda d(i_t,j)\\
 &\le\lambda C_D'e^{-c(i_t-i_{s+1})}d^*(i_{s+1},j)\\
 &\le e C_D'\tau_1 e^{-cL_0(t-s-1)}=:b_{t-s}.
 \end{aligned}
\]
Only depths in $I_N$ enter this estimate, even for $s=1$ or
$t=\ell$. It holds on every path, so $\mathcal E=\varnothing$.
For adjacent steps the fine threshold alone makes the error
small. The spacing gives additional decay for more distant steps.

\smallskip
\noindent\emph{Step 5. Choice of parameters and passage to the limit.}
The constants $\kappa,\alpha$ are independent of
$\tau_1,L_0,B$. Fix $1<r<(1-\kappa)^{-1}$. Choose $\tau_1$
so small that $e\tau_1\le c_*/8$ and
$2eC_D'\tau_1r^2<r^\alpha-1$. Then choose $L_0\ge m_1$ large
enough for nesting and $re^{-cL_0}<1/2$, and finally choose
$B$ as above. Thus
\[
 S=\sum_{h\ge1}r^{h+1}b_h
   =\frac{eC_D'\tau_1r^2}{1-re^{-cL_0}}<r^\alpha-1.
\]
Proposition~\ref{prop:adaptive-fup} gives a bound
$Ce^{-c''\ell}\le C'\lambda^{-\eta}$ for some $\eta>0$,
independently of $T$, since $\ell\asymp_B N$.

Extend the finite kernel to be constant on each product of
depth-$T$ cylinders. The resulting operator has the same norm:
it factors through conditional expectation on the right and
isometric inclusion on the left, with equality obtained by
testing on cylinder functions. For fixed $\lambda$ these kernels
converge uniformly to $e^{\mathrm i\lambda K}$ as $T\to\infty$,
by continuity on the compact product of ray spaces. Hence
they converge in Hilbert--Schmidt norm, and the bound passes
to the limit. The constants are uniform in the middle symbol,
the unit direction and $V\in\mathcal V_{\beta,A}$ by the
uniform crossing count and Gibbs bounds.
\end{proof}

\section{From real phases to transfer estimates}
\label{sec:scalar-bridge}

Proposition~\ref{prop:scalar-op} gives cancellation when the
past and future are sampled independently at a common symbol.
In a return word with both ends fixed, the two halves of the
intervening word need not be independent. A bounded change of
density can destroy cancellation by giving more weight to some
phases than to others. We use bounded distortion to approximate
the density by a short sum of products, keeping the oscillatory
phase intact.

Write $z=\sigma+ib$ and use the operator of
Section~\ref{sec:powers}. We denote its norm parameter by
$\mathcal Q$, reserving $\lambda$ for the frequency in
Proposition~\ref{prop:scalar-op}:
\[
 k=2+\sqrt{\operatorname{Cas}(\rho)},\qquad
 \mathcal Q=1+k+|b|,\qquad
 \|f\|_{\mathcal Q}=\|f\|_\infty+\mathcal Q^{-1}[f]_\theta .
\]

\begin{proposition}\label{prop:scalar-powers}
There are constants $c,C,B>0$ such that
\[
 \|T_{\sigma+ib,\rho}^{\,j}\|_{\mathcal Q\to\mathcal Q}
 \le C\mathcal Q^B e^{-cj}
 \qquad (j\ge0,\ |\sigma|\le c)
\]
in the following ranges:
\begin{enumerate}
\item for $n=3$, every nontrivial circle character and every $b$;
\item for $n\ge4$, every nontrivial irreducible unitary $\rho$
and $|b|\ge A_0k^{P_0}$, for some fixed $A_0,P_0>0$;
\item for $n\ge2$, the trivial representation and $|b|\ge b_0$,
for each fixed $b_0>0$. This includes the time cocycle of
Theorem~\ref{thm:contact}.
\end{enumerate}
The constants are uniform over $V\in\mathcal V_{\beta,A}$ and
finite direct sums of copies of a single type. In \textup{(iii)}
they may depend on $b_0$.
\end{proposition}

Under the ergodicity hypothesis of Theorem~\ref{thm:main},
Proposition~\ref{prop:powers} covers the complementary range
in \textup{(ii)}.

\begin{proof}
Use the common mixing one-step presentation fixed in
Section~\ref{sec:combine}, with the gauge and weights of
Section~\ref{sec:coding} constructed on this presentation.
Lengths count letters in this alphabet. Choose $\theta<1$
close enough to one for the distortion and holonomy estimates
of Sections~\ref{sec:uniform-weights} and~\ref{sec:escape}.

For $\rho_\ell(e^{i\psi})=e^{i\ell\psi}$ we have $k=2+|\ell|$;
for the trivial type $k=2$. Put
\[
 \lambda=
 \begin{cases}
  \sqrt{b^2+\ell^2},& n=3,\ \rho=\rho_\ell,\ \ell\ne0,\\
  |b|,&\text{otherwise},
 \end{cases}
 \qquad
 k'=
 \begin{cases}
  k,& n\ge4,\ \rho\ne1,\\
  0,&\text{otherwise}.
 \end{cases}
\]
We first take $|\sigma|\le1$, $\lambda$ large and
$k'\le\lambda^\epsilon$, with $0<\epsilon<1$ to be chosen.
Thus $\mathcal Q\asymp\lambda$. Only in \textup{(ii)} do we
need to restrict the size of the rotation frequency relative
to $|b|$: in \textup{(i)} the angle is part of the scalar phase.

\smallskip
\noindent\emph{Step 1. The conditional weights.}
Fix a prefix $w$ of length $p\ge0$ and a terminal future $y$.
Vary the two middle words in
\[
 x=wUVy,\qquad |U|=|V|=m,\qquad j=p+2m .
\]
Here $V$ denotes a word. Give the admissible pairs probabilities
$p_j(x)/Z$, where
\[
 Z=\sum_{U,V}p_j(wUVy)=P^{2m}p_w(y)
\]
and $P$ is the untwisted operator. For all sufficiently large $m$,
$Z\asymp\nu[w]$ uniformly in $p,w,y$. Indeed,
$p_w\asymp\nu[w]$ on $D_w$ and vanishes elsewhere. The set
$D_w$ contains a one-symbol cylinder, so primitivity and the
uniform lower bound on the transition probabilities give
$P^t\one_{D_w}\ge c>0$ for a fixed $t$. Now use $P\one=\one$
and $2m\ge t$. For the empty prefix $Z=1$.

Put $\alpha=|\sigma|r_+$ and
$E_q(x)=e^{-\sigma r_q(x)-\alpha q}\le1$.
Our aim is to estimate the conditional expectation of
\[
 X(x)=E_j(x)e^{-ib r_j(x)}\rho(H_j(x)).
\]
Place the first symbol $a$ of $V$ at position zero. Let
$\mu_a^-,\mu_a^+$ be the past and future marginals at $a$.
The past word $U$ occupies positions $-m,\ldots,-1$; the future
word $V$ includes $a$. By the Gibbs bounds,
\[
 \mu_a^-[U]=\frac{\nu[Ua]}{\nu[a]}\asymp\nu[U],
 \qquad
 \mu_a^+[V]=\frac{\nu[V]}{\nu[a]}\asymp\nu[V]
\]
on their supports. Restrict the weighted law $E_j(x)p_j(x)/Z$
to this symbol without renormalizing. Its density relative to
the product of the two word marginals is
\begin{equation}\label{eq:scalar-density}
 W_a(U,V)=
 \frac{p_{p+m}(wUVy)E_{p+m}(wUVy)}{Z\,\mu_a^-[U]}
 \frac{p_m(Vy)E_m(Vy)}{\mu_a^+[V]}
\end{equation}
on legal pairs and zero elsewhere. The same $Z$ occurs for
every $a$. Both factors are uniformly bounded by the estimates
$p_{p+m}(wUVy)\le C\nu[w]\nu[U]$ and $p_m(Vy)\le C\nu[V]$.

Only the first factor couples the two words. Fix $1\le d\le m$.
For each length-$d$ prefix $\gamma$ of $V$, choose a future
$S_\gamma$ beginning with $\gamma$. In the first factor alone
replace $Vy$ by $S_\gamma$. This preserves admissibility at
the middle since $\gamma$ begins with $a$. By
\eqref{eq:distortion} applied to $wU$, the logarithm of this
factor changes by $O(\theta^d)$, independently of $p+m$. Thus
\[
 W_a(U,V)=
 \sum_\gamma F_\gamma(U)
 \one_{\{V\text{ begins with }\gamma\}}G_a(V)
 +O(\theta^d),
\]
where $F_\gamma$ is the modified first factor and $G_a$ the
original second factor. They are set to zero if $wU$ or $Vy$,
respectively, is illegal. These are the only joins left to
check. The error is pointwise: each $V$ has just one prefix
of length $d$.

\smallskip
\noindent\emph{Step 2. The phase at the middle.}
Let $P,S$ now denote past and future rays at $a$. By
Lemma~\ref{lem:bridge-splitting}, for every completion
$(P,S)\in[U]\times[V]$ the pair $(r_j,H_j)(x)$ is within
$C\theta^m$ of
\[
 B_2(V)\mathcal C_{\rm ref}(P,S)^{-1}B_1(U)
 \qquad\text{in }\mathbb R\times G.
\]
Use the central normalization of Section~\ref{sec:scalar-setup}
for time and, in \textup{(i)}, for the angle. In \textup{(ii)}
keep the reference normalization for the rotation; in
\textup{(iii)} omit the rotation altogether. Write
$\mathcal C=(\tau,D)$ for the resulting comparison. Changing
the origins on the two lifts gives, as in \eqref{eq:shapes-central},
\[
 \mathcal C_{\rm ref}(P,S)
 =\chi_-(P)^{-1}\mathcal C(P,S)\chi_+(S).
\]
The factors can be taken continuous: in the coordinates being
changed the group is abelian, so the two factors of
$\mathcal C_{\rm ref}\mathcal C^{-1}$ can be recovered by
fixing one reference ray on each side.

The map $\mathcal U(t,g)=e^{-ibt}\rho(g)$ has Lipschitz
constant $O(\mathcal Q)$ by Section~\ref{sec:powers}. Put
\[
 R_2(S)=\mathcal U(B_2(V)\chi_+(S)^{-1}),\qquad
 R_1(P)=\mathcal U(\chi_-(P)B_1(U)).
\]
Each multiplier is unitary and depends on just one ray. Thus
\[
 e^{-ib r_j(x)}\rho(H_j(x))
 =e^{ib\tau(P,S)}R_2(S)\rho(D(P,S)^{-1})R_1(P)
   +O_{\rm op}(\mathcal Q\theta^m).
\]
The inverse comparison accounts for both signs in the
following scalar kernel:
\[
 \Psi(P,S)=
 \begin{cases}
 e^{ib\tau(P,S)-i\ell\psi(P,S)},&\text{in \textup{(i)}},\\
 e^{ib\tau(P,S)},&\text{otherwise},
 \end{cases}
\]
where $\psi$ is the real lift of the angle in
Remark~\ref{rem:shapes-additive}. The unit direction is
$(b,-\ell)/\lambda$ in \textup{(i)} and the signed time
direction otherwise. Thus Proposition~\ref{prop:scalar-op}
bounds the operator with kernel $\Psi$ by $C\lambda^{-\eta}$
from $L^2(\mu_a^+)$ to $L^2(\mu_a^-)$.

In \textup{(ii)} we still have a matrix depending on both rays.
For $S\in[\gamma]$ put $A_\gamma(P)=\rho(D(P,S_\gamma)^{-1})$.
By the Lipschitz bound of Lemma~\ref{lem:bridge-splitting},
\[
 \|\rho(D(P,S)^{-1})-A_\gamma(P)\|_{\rm op}
 \le Ck\theta^{d-1}\le C'k\theta^d.
\]
We have fixed only the right argument of the rotation, leaving
the time phase unchanged. In the scalar cases put $A_\gamma=1$.

\smallskip
\noindent\emph{Step 3.  Cancellation with the conditional weights.}
Write $U=U(P)$ and $V=V(S)$ and put
\[
 M_{1,\gamma}(P)=F_\gamma(U)A_\gamma(P)R_1(P),\qquad
 M_{2,\gamma}(S)=\one_{[\gamma]}(S)G_a(V)R_2(S).
\]
Extend the endpoint multipliers by the identity at failed joins.
Integrating over the completions of each pair of words and
using \eqref{eq:scalar-density}, we obtain for the contribution
of $a$ to $\mathbb E X$
\[
 \iint \Psi(P,S)\sum_\gamma M_{2,\gamma}(S)M_{1,\gamma}(P)
 \,d\mu_a^+(S)\,d\mu_a^-(P)
 +O_{\rm op}\big((1+k')\theta^d+\mathcal Q\theta^m\big).
\]
Each error is incurred on just one right cylinder at each pair
of rays. The order of the matrices has been preserved.

To estimate the integral, take unit vectors $v,v'$ and form
the two vectors in the Hilbert direct sum over $\gamma$:
\[
 u(P)=(M_{1,\gamma}(P)v)_\gamma,\qquad
 h(S)=(M_{2,\gamma}(S)^*v')_\gamma .
\]
With inner products linear in the first variable, the matrix
coefficient of the sum is $\langle u(P),h(S)\rangle$.
Let $T_\Psi$ be the operator with kernel $\Psi$ from
Proposition~\ref{prop:scalar-op}. In orthonormal coordinates
the integral of this coefficient against $\Psi$ is
\[
 \sum_\nu\int u_\nu(P)\,
       (T_\Psi\overline{h_\nu})(P)\,d\mu_a^-(P).
\]
Applying the scalar bound in each coordinate and then
Cauchy--Schwarz in $\nu$ gives
\[
 \left|\iint \Psi(P,S)\langle u(P),h(S)\rangle
 \,d\mu_a^+(S)\,d\mu_a^-(P)\right|
 \le C\lambda^{-\eta}\|u\|_2\|h\|_2 .
\]
There is no factor depending on the representation dimension.
At most one summand of $h(S)$ is nonzero, so $\|h(S)\|\le C$.
On the other hand, $\|u(P)\|\le C\sqrt{\#\{\gamma\}}\le Ce^{C_1d}$
since the alphabet is fixed. Summing over $a$ gives
\[
 \|\mathbb E X\|_{\rm op}
 \le C\big(e^{C_1d}\lambda^{-\eta}
       +(1+k')\theta^d+\mathcal Q\theta^m\big).
\]

The prefix $\gamma$ must be short enough to retain the Fourier gain,
while the two free words must be long enough to control the
phase error. Put $\omega=|\log\theta|$ and choose
\[
 0<C_1c_1<\eta/2,\qquad
 0<\epsilon<\min\{1,c_1\omega/2\},\qquad
 B_1>\max\{c_1,2/\omega\}.
\]
For $d=\lfloor c_1\log\lambda\rfloor$ and
$m\ge B_1\log\lambda$ we have, for large $\lambda$,
\begin{align*}
 e^{C_1d}\lambda^{-\eta}&\le\lambda^{-\eta/2},\\
 (1+k')\theta^d&\le 2\theta^{-1}\lambda^{\epsilon-c_1\omega}
                   \le C\lambda^{-c_1\omega/2},\\
 \mathcal Q\theta^m&\le C\lambda^{1-B_1\omega}\le C\lambda^{-1}.
\end{align*}
Fix $\eta'=\min\{\eta/2,c_1\omega/2,1\}$ and take $\lambda_0\ge2$
sufficiently large. Restoring $e^{\alpha j}$, whenever
$\lambda\ge\lambda_0$, $|\sigma|\le1$, $k'\le\lambda^\epsilon$
and $m\ge B_1\log\lambda$, we obtain
\begin{equation}\label{eq:scalar-conditional}
 \left\|\frac1Z\sum_{U,V}p_j(wUVy)e^{-zr_j(wUVy)}
                \rho(H_j(wUVy))\right\|_{\rm op}
 \le C e^{|\sigma|r_+j}\lambda^{-\eta'} .
\end{equation}
Here $j=p+2m$ and the estimate is uniform in $p,w,y$ with
$Z>0$.

\smallskip
\noindent\emph{Step 4.  Bounded scalar frequencies.}
If the summands nearly agree, their powers of any fixed order
also nearly agree. We use this observation to bring the remaining
frequencies into the range of \eqref{eq:scalar-conditional}.

Increase $\lambda_0$ if necessary so that the large frequency
estimate gives $\|\mathbb E X\|_{\rm op}\le\mathcal Q^{-\eta'/2}$.
In \textup{(ii)} take $P_0>1/\epsilon$ and $A_0$ large enough
that $|b|\ge A_0k^{P_0}$ implies $\lambda\ge\lambda_0$ and
$k\le\lambda^\epsilon$.

In \textup{(i)} put $\lambda_*=1$ and in \textup{(iii)} put
$\lambda_*=b_0$. We may assume $b_0\le\lambda_0$ by decreasing
$b_0$ if necessary. The remaining frequencies lie in the
compact interval $[\lambda_*,\lambda_0]$ away from zero.
We can therefore choose a single positive integer $N$ with
\[
 N\lambda_*\ge\lambda_0,\qquad
 C(N\lambda_*)^{-\eta'}\le1/2 .
\]
For $|\sigma|\le1/N$ and $m\ge B_1\log(N\lambda_0)$, apply
\eqref{eq:scalar-conditional} to $Nz$ and the character $\rho^N$.
The frequency is $N\lambda$ and the probabilities $p_j(x)/Z$
are unchanged. Since $|N\sigma|=N|\sigma|$, we have
\[
 X(x)^N=e^{-Nz r_j(x)-N\alpha j}\rho^N(H_j(x)),
 \qquad |\mathbb E(X^N)|\le C(N\lambda)^{-\eta'}\le1/2 .
\]

Choose $|u|=1$ with $\mathbb E X=u|\mathbb E X|$. Since
$|X|\le1$, we have $\mathbb E|u-X|^2\le2(1-|\mathbb E X|)$.
Consequently
\[
 \tfrac12\le |u^N-\mathbb E(X^N)|
 \le N\mathbb E|u-X|
 \le N\sqrt{2(1-|\mathbb E X|)} .
\]
Thus $|\mathbb E X|\le1-1/(8N^2)$ uniformly on this interval.

\smallskip
\noindent\emph{Step 5. From one block to all powers.}
Since $\mathcal Q\ge3$ and is bounded on the remaining compact
range, the two estimates give $D,\delta,\sigma_0>0$ such that
throughout the stated ranges
\[
 |\sigma|\le\sigma_0,\quad m\ge D\log\mathcal Q
 \quad\Longrightarrow\quad
 \|\mathbb E X\|_{\rm op}\le\mathcal Q^{-2\delta}.
\]
Indeed, take $\sigma_0\le1/N$ and choose $D$ large enough
to meet both length requirements. Then choose $0<2\delta\le\eta'/2$
so small that $\mathcal Q^{-2\delta}\ge1-1/(8N^2)$ on the
compact range. For several copies of a type the conditional
average is tensored with the identity.

We finish as in Section~\ref{sec:powers}. Put
$L=e^{-\alpha}T_{z,\rho}$ and take
\[
 \|f\|_*=\max\{\|f\|_\infty,(M\mathcal Q)^{-1}[f]_\theta\},
\]
where $M\ge4$ is at least twice the constant in
\eqref{eq:comb-LY}. Then $\|L^s\|_{*\to *}\le2$ for all $s\ge0$.
Take $m=\lceil D\log\mathcal Q\rceil$ and let $p$ be the least
nonnegative integer with
\[
 M\mathcal Q\theta^p\le(1-3^{-\delta})\mathcal Q^{-\delta}.
\]
Fix $\|f\|_*\le1$. For $j=p+2m$, replace $f(wUVy)$ by one
value on $[w]$. The error is at most $\theta^p[f]_\theta$.
Since the probabilities $Z$ sum to one over $w$ for each $y$,
the conditional estimate gives
\[
 \|L^j f\|_\infty
 \le\mathcal Q^{-2\delta}+M\mathcal Q\theta^p
 \le\mathcal Q^{-\delta}.
\]
The supremum norm cannot increase. Applying \eqref{eq:comb-LY}
for another $p$ steps gives, with $J=j+p$,
\[
 (M\mathcal Q)^{-1}[L^J f]_\theta
 \le\tfrac12\|L^j f\|_\infty+2\theta^p
 \le\mathcal Q^{-\delta}.
\]
Thus $\|L^J\|_{*\to *}\le\mathcal Q^{-\delta}$ with
$J\le C_2\log\mathcal Q$. Bounding the incomplete block by $2$
and restoring the normalization, we obtain
\[
 \|T_{z,\rho}^q\|_{*\to *}
 \le 2e^{\alpha q}\mathcal Q^{-\delta\lfloor q/J\rfloor}
 \le 2\mathcal Q^\delta e^{-(\delta/C_2-|\sigma|r_+)q}.
\]
The norms are uniformly equivalent. Taking
$c=\min\{\sigma_0,\delta/(C_2(1+r_+))\}$ proves the proposition.
\end{proof}

\clearpage
\part{Exponential mixing and closed geodesics}\label{part:applications}

So far we have measured time by the number of returns to a
section. We now ask what happens after a prescribed amount
of time and what happens when a geodesic closes. In both cases
we use the same estimates for powers of the transfer operators
to extend the relevant Laplace transform to a strip about the
imaginary axis. The only possible singularity is a simple pole
at zero, and only the trivial representation contributes to its
residue. In each case the residue gives the main term, and
shifting the contour of inversion gives an exponential error.

For correlations, the challenge is to make the error depend on
the gap between two groups of observations, however long either
group lasts. In Section~\ref{sec:flow} we measure the regularity
of the two groups in different directions. This gives
Theorems~\ref{thm:main} and~\ref{thm:contact}; we also prove
the orbit criterion in Corollary~\ref{cor:liouville}.

Changing the starting frame on a closed geodesic conjugates
the return rotation. If we kept only its conjugacy class, we
could no longer ask which rotations are seen from frames in a
given region of the frame bundle. By marking a starting point
in the periodic sum, we can test the frame and the rotation
together. In Section~\ref{sec:orbits} we obtain the product
measure $\mu_V\otimes dg$ of Theorem~\ref{thm:orbits}. The
same argument with time alone gives
Corollary~\ref{cor:contact-orbits} for contact flows.

\section{Exponential mixing of all orders in physical time}
\label{sec:flow}

We now pass from the number of returns to elapsed time. Consider
four observations at times $0,s,s+t,s+t+u$. To separate the two
pairs we need an error exponentially small in $t$, however large
$s$ and $u$ may be. Translating all four times by $-s$ gives
$-s,0,t,t+u$. Thus we need a two-point estimate at time $t$
for the products
\[
 (f_1\circ\Phi_{-s})f_2
 \quad\text{and}\quad f_3(f_4\circ\Phi_u).
\]
Their ordinary H\"older norms can grow exponentially in $s$
and $u$. We will measure the variation of each product only
in the direction contracted by its translates.

We first prove Theorem~\ref{thm:main} under its stated hypotheses.
Use the common presentation of Sections~\ref{sec:powers}
and~\ref{sec:scalar-bridge}. As in Section~\ref{sec:uniform-weights},
choose $\theta_1<1$ so that the coding data are Lipschitz for
$d_{\theta_1}$. Apply both power estimates with the same
$\theta<1$, sufficiently close to one that
$\theta_1^\alpha<\theta$. This choice will allow us to work
directly with $C^\alpha$ observations.

\subsection{A common resolvent estimate}

Let $\varrho$ be the trivial representation or a finite sum of
copies of one nontrivial irreducible unitary representation of $G$.
Write $\bar r=\nu(r)$ and $r_-=\inf r$, $r_+=\sup r$. Put
\[
 k=2+\sqrt{\operatorname{Cas}(\varrho)},\qquad
 \mathcal Q=1+k+|\Im z|,\qquad
 \mathcal R_\varrho(z)=(I-T_{z,\varrho})^{-1}.
\]
On the space of Lipschitz functions of the future there is a
common strip $|\Re z|\le2\eta$ in which the resolvent is
holomorphic except for a simple pole at zero for the trivial
type. Away from a fixed disk about this pole, and everywhere
in the strip for nontrivial types, we have
\begin{equation}\label{eq:res-norm}
 \|\mathcal R_\varrho(z)\|_{\mathcal Q\to\mathcal Q}
 \le C\mathcal Q^{B_*} .
\end{equation}
For nontrivial types, sum the power estimates of
Propositions~\ref{prop:powers} and~\ref{prop:scalar-powers}.
For the trivial type the same argument applies on
$|\Im z|\ge b_0$ for any fixed $b_0>0$, after narrowing the
strip. The series converge locally uniformly in the ordinary
Lipschitz norm, since for each fixed type the two norms are
locally equivalent.

At $z=0$ we have $T_{0,1}=P$. By the finite-rank
approximation and the argument for the peripheral spectrum in
Section~\ref{sec:uniform-weights}, $1$ is a simple isolated
eigenvalue on $\Lip_\theta$ for the parameter chosen above.
Since $P\one=\one$ and $P^*\nu=\nu$, the spectral projection
is $\Pi f=\nu(f)\one$. The family
$T_{z,1}$ is holomorphic in operator norm. Write $\lambda(z)$
and $\Pi(z)$ for the nearby eigenvalue and its spectral
projection. Differentiating the eigenvalue equation gives
\[
 \lambda'(0)=\nu(T'_{0,1}\one)=-\nu(r)=-\bar r .
\]
The only singular term is $\Pi(z)/(1-\lambda(z))$, so
\[
 \mathcal R_1(z)=\frac{\Pi}{z\bar r}+\mathcal H(z)
\]
with $\mathcal H$ holomorphic near zero.

The disk and the bound on $\mathcal H$ can be chosen uniformly
in $V$. Indeed, a contour isolating $1$ works locally in the
normalized weight and in $z$. The complementary inverse varies
continuously, and $(1-\lambda(z))/z$ extends continuously with
value $\bar r\ge r_->0$ at zero. Compactness of the weights
gives a common disk, and the maximum principle bounds the
remainder on a smaller disk. Take $b_0$ less than half its radius
and then choose $2\eta<\min\{b_0,1\}$ within the strips of the
power estimates.

\subsection{Directional norms and a height partition}

Write $\Xi(x,g,u)$ for the physical point in
\eqref{eq:coding-pullback} and $v^\sharp(x,g,u)=v(\Xi(x,g,u))$,
allowing all real heights $u$. Put $R=r_++1$. For a continuous
test $v$ define
\[
 D_-(v)=\|v\|_\infty+
 \sup_{\substack{x\ne x',\ x_i=x'_i\ (i\le0)\\
                 g\in G,\ 0\le u\le R}}
 \frac{|v^\sharp(x,g,u)-v^\sharp(x',g,u)|}{d_\theta(x,x')}.
\]
Define $D_+(v)$ by requiring $x_i=x'_i$ for $i\ge0$ instead.
Thus we fix the past on the earlier side of the gap and the
future on the later side. Write $L$ for the generator of
$v\mapsto v\circ\Phi_{-t}$. We use continuous tests $f,h$ with
$D_-(f),D_+(h)<\infty$. Whenever derivatives of $f$ occur we
require only the indicated flow and fiber derivatives to be
continuous with finite $D_-$.

For $j>0$ put $r_{-j}=-r_j\circ T^{-j}$ and
$H_{-j}=(H_j\circ T^{-j})^{-1}$. The suspension identification
gives, for every $j\in\mathbb Z$,
\[
 \Phi_t \Xi(x,g,u)=\Xi(T^jx,H_j(x)g,u+t-r_j(x)).
\]
To avoid moving endpoints in the height integrals, take a
smooth nondecreasing function $W$ equal to zero on $(-\infty,0]$
and one on $[1,\infty)$. Set $w(x,u)=W(u)-W(u-r(x))$.
It is supported in $0\le u\le R$ and
\[
 \sum_{j\in\mathbb Z}w(T^jx,u-r_j(x))
 =\sum_{j\in\mathbb Z}\big(W(u-r_j(x))-W(u-r_{j+1}(x))\big)=1.
\]
Consequently
\[
 \mathbb E v=\frac1{\bar r}\int w(x,u)v^\sharp(x,g,u)
                  \,d\widehat\nu(x)\,dg\,du .
\]
Indeed, split the height line at the signed roof sums and
translate each interval to the fundamental domain. The skew
return preserves $\widehat\nu\otimes dg$, and the translated
weights sum to one.

First suppose $f,h$ have the same right type $\rho$. The
corresponding space of matrix coefficients in $L^2(G)$ carries
the left action $\varrho(a)v(g)=v(a^{-1}g)$, a sum of copies of
the dual type with the same Casimir. Regard $F=w f^\sharp$ and
$B=w h^\sharp$ as functions with values in this space. Inner
products are linear in the first variable. Inserting the height
partition also at the terminal point gives
\begin{equation}\label{eq:renew-time}
 \mathbb E[f\,\overline{h\circ\Phi_t}]
 =\frac1{\bar r}\sum_{j\in\mathbb Z}\int\!\!\int
 \langle\varrho(H_j(x))F(x,u),B(T^jx,u+t-r_j(x))\rangle
 \,du\,d\widehat\nu(x).
\end{equation}
Here the change of Haar variable $g'=H_j(x)g$ moves the
translation to the first slot.

For all $t\in\mathbb R$ let $C_+(t)$ be the sum on the right
with only $j\ge0$, including the factor $1/\bar r$. A term
requires $|t-r_j(x)|\le R$. Thus $C_+$ vanishes for $t<-R$
and agrees with the full expectation in \eqref{eq:renew-time}
for $t>R$. It is continuous by local finiteness and bounded
since at most $1+2R/r_-$ indices contribute at each $(x,t)$.

We take the Laplace transform on the whole line,
\[
 R_{f,h}(z)=\int_{\mathbb R}e^{-zt}C_+(t)\,dt,\qquad \Re z>0 .
\]
If $v=u+t-r_j(x)$, then $e^{-zt}=e^{zu}e^{-zr_j(x)}e^{-zv}$.
Putting
\[
 F_z=\int e^{zu}F(\cdot,u)\,du,\qquad
 B_{\bar z}=\int e^{-\bar z v}B(\cdot,v)\,dv,\qquad
 M_j(x)=e^{-zr_j(x)}\varrho(H_j(x)),
\]
we obtain the absolutely convergent series
\begin{equation}\label{eq:term-physical}
 R_{f,h}(z)=\frac1{\bar r}\sum_{j\ge0}\int_{\widehat\Sigma}
 \langle M_j(x)F_z(x),B_{\bar z}(T^jx)\rangle\,d\widehat\nu(x).
\end{equation}
The conjugate parameter in the second slot gives the required
factor $e^{-zv}$.

\subsection{Separating the free returns from the terminal past}

The operators $T_{z,\varrho}$ act on functions of the future.
We cannot simply replace $F_z$ in \eqref{eq:term-physical} by its
conditional expectation $F_z^+$ given the future: the terminal
test may still depend on the initial past. We first determine
how many returns are needed to account for this dependence.

For $m\ge0$ define $B_{\bar z}^{[m]}(x)$ by evaluating
$B_{\bar z}$ on the code that agrees with $x$ from $-m$ onwards
and has a fixed admissible past chosen at the symbol $x_{-m}$.
Set $B_{\bar z}^{[-1]}=0$ and
$\Delta_{m,\bar z}=B_{\bar z}^{[m]}-B_{\bar z}^{[m-1]}$.
Successive completions agree from $-m+1$ onwards for $m\ge1$.
Since $w$ depends only on the future, on $|\Re z|\le 2\eta$
we have
\[
 B_{\bar z}=\sum_{m\ge0}\Delta_{m,\bar z},\qquad
 \|\Delta_{m,\bar z}\|_\infty\le C\theta^m D_+(h).
\]
The series converges uniformly. For $0<\Re z<2\eta$ the double
sum in \eqref{eq:term-physical} is absolutely convergent by
comparison with $\sum_{j,m\ge0}e^{-jr_-\Re z}\theta^m$.

Reduce $\eta$ so that $\kappa=\theta e^{2\eta r_+}<1$.
Denote the sum of the terms with $j<m$ by $E_{f,h}(z)$.
Since $\|M_j\|_\infty\le e^{2\eta m r_+}$ for these terms,
this sum converges normally in the strip and satisfies
\[
 |E_{f,h}(z)|\le C\|F_z\|_\infty D_+(h)
                       \sum_{m\ge1}m\kappa^m .
\]
For $j=n+m$, $n\ge0$, reserve the last $m$ returns for the
terminal increment. Since $M_{n+m}(x)=M_m(T^nx)M_n(x)$, moving
the last $m$ returns to the second slot gives the test
\[
 C_{m,\bar z}(y)=M_m(y)^*\Delta_{m,\bar z}(T^my).
\]
This is a function of the future of $y$: the earliest coordinate
used by the increment is now $m-m=0$. Moreover,
$\|C_{m,\bar z}\|_\infty\le C\kappa^m D_+(h)$.

We will not need a Lipschitz bound on the terminal test.

In the resulting pairing, both $M_n(x)$ and
$C_{m,\bar z}(T^nx)$ depend only on the future of $x$.
We may therefore replace $F_z$ by $F_z^+$. Conditioning next
on the future at time $n$ gives
\begin{align*}
 &\int_{\widehat\Sigma}
 \langle M_n(x)F_z(x),C_{m,\bar z}(T^nx)\rangle\,d\widehat\nu(x)\\
 &\qquad=\int_\Sigma
 \langle T_{z,\varrho}^n F_z^+(y),C_{m,\bar z}(y)\rangle\,d\nu(y).
\end{align*}
Indeed the conditional weights of the $n$ predecessors are
exactly the weights $p_n$ in the transfer operator.

To sum the free returns $n$ we need a Lipschitz bound on
$F_z^+$. Write $[F_z]_{-,\theta}$ for the seminorm at fixed
past, using the fiber Hilbert norm. By the proof of
Lemma~\ref{lem:past},
\[
 \|F_z^+\|_{\rm Lip}\le C(\|F_z\|_\infty+[F_z]_{-,\theta})
 \le C D_-(f).
\]
In fact, for futures with the same first symbol, compare the
integrands with the past fixed and then use the total variation
bound on the two past laws. For different first symbols the
supremum bound suffices. No estimate at fixed future is needed
for $F_z$.

Put $C_{\bar z}=\sum_{m\ge0}C_{m,\bar z}$. Summing first over
$n$ now gives the renewal formula
\begin{equation}\label{eq:renew-resolvent}
 R_{f,h}(z)=E_{f,h}(z)+\frac1{\bar r}
 \int_\Sigma\langle\mathcal R_\varrho(z)F_z^+(y),
                         C_{\bar z}(y)\rangle\,d\nu(y).
\end{equation}
Initially $0<\Re z<2\eta$: the series in $n$ converges in
supremum norm since $\|T_{z,\varrho}\|_{\infty\to\infty}
\le e^{-r_-\Re z}$, and its sum agrees with the Lipschitz
resolvent by uniqueness of the bounded solution. The right side
continues meromorphically to $|\Re z|<2\eta$. Indeed, $F_z^+$
is holomorphic in the Lipschitz norm, since differentiating
inserts bounded powers of height in the same estimates.
The series for $C_{\bar z}$ converges in supremum norm and is
antiholomorphic in $z$, as required by conjugate linearity in
the second slot.

For the trivial type, stationarity and telescoping give
\[
 \nu(C_0)=\sum_m\int\Delta_{m,0}\,d\widehat\nu
         =\int B_0\,d\widehat\nu .
\]
The residue in \eqref{eq:renew-resolvent} is therefore
\[
 \frac{\nu(F_0^+)\overline{\nu(C_0)}}{\bar r^2}
 =\mathbb E f\,\overline{\mathbb E h},
\]
by the height partition. For every other type both means
vanish and the transform is holomorphic.

\subsection{Inversion and the sum over representations}

The smooth height partition lets us compensate for the polynomial
growth in \eqref{eq:res-norm} before inverting the transform.
Put $\mathcal D_q(f)=\sum_{j=0}^q D_-(L^j f)$. Since
$\partial_u f^\sharp=-(Lf)^\sharp$, integration by parts gives
\[
 z^q F_z=(-1)^q\int e^{zu}\partial_u^q(w f^\sharp)\,du .
\]
There are no boundary terms. All height derivatives of $w$ are
supported in $[0,R]$ and uniformly Lipschitz in $x$ for each
fixed order. Combining this identity with the direct bound for
$|\Im z|\le1$ gives
\[
 \|F_z\|_\infty+[F_z]_{-,\theta}+\|F_z^+\|_{\rm Lip}
 \le C_q(1+|\Im z|)^{-q}\mathcal D_q(f).
\]
In particular, the same decay applies to $E_{f,h}$. By
\eqref{eq:renew-resolvent} and \eqref{eq:res-norm}, on
$|\Re z|\le\eta$ outside $|z|<\eta/2$ we have
\begin{equation}\label{eq:dir-res}
 |R_{f,h}(z)|\le C_q k^{B_*}(1+|\Im z|)^{B_*-q}
                         \mathcal D_q(f)D_+(h).
\end{equation}
Here we used the Laurent expansion on the part of the scalar
disk where $|z|\ge\eta/2$.

Choose an integer $q_0>B_*+1$. Both $e^{-\eta t}C_+(t)$ and
its Fourier transform $R_{f,h}(\eta+ib)$ are integrable.
By continuity we may invert at every $t$. Moving the inversion
line to $\Re z=-\eta$ gives
\[
 C_+(t)=\mathbb E f\,\overline{\mathbb E h}
 +\frac{e^{-\eta t}}{2\pi}\int_{\mathbb R}
 e^{ibt}R_{f,h}(-\eta+ib)\,db .
\]
Indeed, \eqref{eq:dir-res} makes the horizontal integrals tend
to zero, and the only possible residue was computed above.
For $t>R$ this proves
\begin{equation}\label{eq:type-dir}
 \left|\mathbb E[f\,\overline{h\circ\Phi_t}]
       -\mathbb E f\,\overline{\mathbb E h}\right|
 \le C k^{B_*}e^{-\eta t}\mathcal D_{q_0}(f)D_+(h)
\end{equation}
for a single type. Increasing $C$ covers $0\le t\le R$ by the
supremum bound.

We sum over the right types using the nonnegative vertical
Casimir $\Delta_{\rm vert}$. Write $d_\rho=\dim\rho$,
$c_\rho=\operatorname{Cas}(\rho)$ and $\chi_\rho=\operatorname{tr}\rho$.
The isotypic projection is
\[
 P_\rho v(\xi)=d_\rho\int_G\overline{\chi_\rho(g)}v(\xi g)\,dg .
\]
Right translations preserve both directional norms and commute
with the flow. Character orthogonality gives
$\|\chi_\rho\|_1\le\|\chi_\rho\|_2=1$, so
$D_\pm(P_\rho v)\le d_\rho D_\pm(v)$. Since
$P_\rho\Delta_{\rm vert}=c_\rho P_\rho$, we obtain
\[
 D_-(L^jP_\rho f)\le d_\rho(1+c_\rho)^{-a}
 D_-\big((1+\Delta_{\rm vert})^a L^j f\big).
\]
By Peter--Weyl and the eigenvalue counting bound on $G$,
$\sum_{2+\sqrt{c_\rho}\le K}d_\rho^2=O(K^{\dim G})$.
Thus for $k_\rho=2+\sqrt{c_\rho}$,
\[
 \sum_{K\le k_\rho<2K}d_\rho^2 k_\rho^{B_*}(1+c_\rho)^{-a}
 \le C K^{B_*+\dim G-2a}.
\]
Choose an integer $a$ with $2a>B_*+\dim G$ and sum over
dyadic $K$; for the trivial group take $a=0$. Distinct types
are orthogonal in $L^2(\mu_V)$ and are preserved by the flow.
Summing \eqref{eq:type-dir} therefore gives
\begin{equation}\label{eq:anisotropic-final}
 \begin{aligned}
 &\left|\mathbb E[f\,\overline{h\circ\Phi_t}]
           -\mathbb E f\,\overline{\mathbb E h}\right|\\
 &\qquad\le C e^{-\eta t}
 \left(\sum_{j=0}^{q_0} D_-\big((1+\Delta_{\rm vert})^a L^j f\big)
 \right)D_+(h).
 \end{aligned}
\end{equation}
Only the earlier test has been differentiated, and only along
the flow and the fibers. Neither test needs transverse derivatives.

\subsection{Uniformity in the internal times}

The choice of opposite directions in \eqref{eq:anisotropic-final}
is explained by the following estimate. For $v\in C^\alpha(P)$,
\begin{equation}\label{eq:time-unif}
 \sup_{s\ge0}\big(D_-(v\circ\Phi_{-s})+
                  D_+(v\circ\Phi_s)\big)\le C\|v\|_{C^\alpha}.
\end{equation}
In fact the two difference quotients are bounded by $C[v]_\alpha$.

Suppose $x,x'$ agree for $i\le0$ and $0\le u\le R$. If $u\ge s$
take $j=0$; otherwise choose $j=-q<0$ with
$r_j(x)\le u-s<r_{j+1}(x)$. In both cases
\[
 \Phi_{-s}\Xi(x,g,u)=\Xi(T^jx,H_j(x)g,u-s-r_j(x)),
 \qquad 0\le u-s-r_j(x)\le R .
\]
Use the \emph{same} $j$ for $x'$, even if the two points lie
on opposite sides of a return. This is why we allowed unrestricted
heights. For $j=-q\le0$ the symbolic distance decreases by the
factor $\theta_1^q$. Applying \eqref{eq:distortion} with parameter
$\theta_1$ to the common word $x_{-q}\ldots x_{-1}$ gives
\[
 |r_j(x)-r_j(x')|+d_G(H_j(x),H_j(x'))
       \le C d_{\theta_1}(x,x'),
\]
since inversion preserves the group distance. Both heights lie
in a fixed bounded interval. On this interval $\Xi$ is Lipschitz
in all three variables by \eqref{eq:coding-pullback}. Thus the
two translated points are at distance at most $C d_{\theta_1}(x,x')$,
independently of $s$.

If $x,x'$ agree for $i\ge0$, choose $j\ge0$ with
$r_j(x)\le u+s<r_{j+1}(x)$. Now $r_j,H_j$ agree exactly and
the symbolic distance decreases by the factor $\theta_1^j$.
In either direction the difference of the values of $v$ is at most
\[
 C[v]_\alpha d_{\theta_1}(x,x')^\alpha
 \le C[v]_\alpha d_\theta(x,x').
\]
This proves \eqref{eq:time-unif}.

\smallskip
\noindent\emph{Two blocks.}
Put $t=t_{p+1}-t_p$, $I=\{1,\ldots,p\}$ and
$I'=\{p+1,\ldots,r\}$. Take
\[
 f=\prod_{i\in I} f_i\circ\Phi_{t_i-t_p},\qquad
 h=\overline{\prod_{i\in I'} f_i\circ\Phi_{t_i-t_{p+1}}}.
\]
By invariance the left side of \eqref{eq:block-main} is the
covariance on the left of \eqref{eq:anisotropic-final}.
All translates in $f$ are nonpositive and all those in $h$
are nonnegative.

Write $a_i=\|f_i\|_\infty$, $b_i=[f_i]_\alpha$ and
$A_J=\prod_{i\in J}(a_i+b_i)$. In a difference of products we
change one factor at a time, keeping the exact supremum bound on
every other factor. Since
\[
 \sum_{i\in J} b_i\prod_{l\in J\setminus\{i\}}a_l\le A_J,
\]
\eqref{eq:time-unif} gives $D_-(f)\le CA_I$ and
$D_+(h)\le CA_{I'}$ independently of the number of factors.

\smallskip
\noindent\emph{Smoothing the earlier block.}
We smooth the whole product $f$ only in the directions
differentiated in \eqref{eq:anisotropic-final}. Put
$f_{s,g}(\xi)=f(\Phi_{-s}(\xi)g)$. For $s\ge0$ we have
\[
 D_-(f_{s,g})\le CA_I,\qquad
 \|f_{s,g}-f\|_\infty
 \le C(s+d_G(g,e))^\alpha A_I .
\]
Indeed, the additional backward shift preserves the signs of
all the translates. For the second bound, commute the shift and
the right translation past each internal time. At each observation
the point moves by at most $C(s+d_G(g,e))$, so the same
telescoping estimate applies.

Let $K_\varepsilon$ be a smooth probability density supported
in $(0,\varepsilon)\times B_G(e,\varepsilon)$, with derivatives
of order $l$ bounded in $L^1$ by $C_l\varepsilon^{-l}$, for
$0<\varepsilon\le1$. Such densities are obtained by rescaling a
fixed nonnegative bump in local coordinates. Set
\[
 f_\varepsilon=\int K_\varepsilon(s,g)f_{s,g}\,ds\,dg .
\]
All flow and fiber derivatives fall on the kernel. Indeed
\[
 f_\varepsilon(\Phi_{-v}(\xi)b)
 =\int K_\varepsilon(s-v,b^{-1}g) f_{s,g}(\xi)\,ds\,dg .
\]
At $(v,b)=(0,e)$ the differentiated kernels are still supported
where $s\ge0$. Taking their $L^1$ norms gives
\[
 \|f_\varepsilon-f\|_\infty\le C\varepsilon^\alpha A_I,\qquad
 D_-\big((1+\Delta_{\rm vert})^a L^j f_\varepsilon\big)
 \le C\varepsilon^{-2a-j} A_I
 \quad(0\le j\le q_0).
\]
Applying \eqref{eq:anisotropic-final} to $f_\varepsilon,h$ and
estimating the approximation error in both expectations bounds
the original covariance by
\[
 C\big(e^{-\eta t}\varepsilon^{-2a-q_0}+
                 \varepsilon^\alpha\big) A_I D_+(h).
\]
Taking $\varepsilon=\exp(-\eta t/(2a+q_0+\alpha))$ gives
$Ce^{-ct}A_I D_+(h)$ with $c=\eta\alpha/(2a+q_0+\alpha)$.
This holds for every continuous $h$ with $D_+(h)<\infty$.
For the later block, $D_+(h)\le CA_{I'}$ proves
\eqref{eq:block-main}.

\smallskip
\noindent\emph{Any number of blocks.}
Using \eqref{eq:block-main} once at each cut would cost a factor
$s-1$. Instead we keep track of the variation of the block just
to the right of each cut. Normalize $a_i+b_i=1$, omitting the
trivial case of a zero factor. For the consecutive blocks of
\eqref{eq:cluster-main} put
\[
 G_j=\prod_{i\in I_j}F_i,\qquad A_j^*=\prod_{i\in I_j}a_i .
\]
The difference to be estimated telescopes as
\[
 \sum_{j=2}^s
 \left(\mathbb E\prod_{\ell\le j}G_\ell
 -\left(\mathbb E\prod_{\ell<j}G_\ell\right)\mathbb E G_j\right)
 \prod_{\ell>j}\mathbb E G_\ell .
\]
For the $j$th cut take all preceding blocks as the earlier
block. Fix $\xi_*\in P$ and put
\[
 h_j=\overline{G_j\circ\Phi_{-t_{\min I_j}}},\qquad
 c_j=\overline{\prod_{i\in I_j} f_i(\xi_*)}.
\]
Subtracting $c_j$ from the terminal test does not change the
covariance. Since $|f_i(\xi)-f_i(\xi_*)|\le
\operatorname{diam}(P)^\alpha b_i$, telescoping the product and
using \eqref{eq:time-unif} for the difference quotient gives
\[
 D_+(h_j-c_j)\le
 C\sum_{i\in I_j} b_i\prod_{k\in I_j\setminus\{i\}}a_k
 \le C(1-A_j^*).
\]
The last sum consists of the terms with exactly one $b_i$ in
$\prod_{i\in I_j}(a_i+b_i)=1$. Thus the preceding estimate
with terminal test $h_j-c_j$ bounds the parenthesis by
$Ce^{-c\Delta_{\mathcal I}}(1-A_j^*)$. Now
$|\mathbb E G_\ell|\le A_\ell^*$ and a second telescoping gives
\[
 \sum_{j=2}^s(1-A_j^*)\prod_{\ell>j}A_\ell^*
 =1-\prod_{j=2}^s A_j^*\le1 .
\]
Restoring the norms proves \eqref{eq:cluster-main}. Singleton
blocks give \eqref{eq:multi-main}. All choices were uniform in
$V\in\mathcal V_{\beta,A}$, completing the proof of
Theorem~\ref{thm:main}.

\subsection{The proof for contact flows}\label{sec:contactcase}

\begin{proof}[Proof of Theorem~\ref{thm:contact}]
Take $P=Y$, $G=\{1\}$ and $\Phi_t=\varphi_t$. The coding in
Section~\ref{sec:coding} uses only transitivity and hyperbolicity.
In particular, passing to a mixing symbolic presentation does
not assume mixing of the flow.

The only phase is now the temporal comparison $\tau(P_-,P_+)$
of the two lifts. Its mixed difference is the signed time
around a stable--unstable rectangle, up to overall sign.
Changing either origin adds a function of one ray and hence
does not change this difference. Lemma~\ref{lem:time-area}
gives the lower bound $c_*r^2$ on full products of radius $r$.
The graph estimates use smooth local hitting maps and smoothness
of the individual plaques, and the plaque balls in
Section~\ref{sec:shapes} use the fact that the coding covers
the manifold. Thus the additive argument of
Remark~\ref{rem:shapes-additive} applies. In
Proposition~\ref{prop:scalar-op} take
$K=\operatorname{sgn}(b)\tau$ and $\lambda=|b|$.

The additive form of Lemma~\ref{lem:bridge-splitting} and
\eqref{eq:scalar-density} then give \eqref{eq:scalar-conditional}
for time alone. The integer-power argument for bounded frequencies
and \eqref{eq:comb-LY} give Proposition~\ref{prop:scalar-powers}
\textup{(iii)} for
\[
 T_z f(x)=\sum_{Ty=x}p(y)e^{-zr(y)}f(y).
\]
No estimate on rotations occurs in this deduction.

There is only the trivial type in \eqref{eq:renew-resolvent},
with the same residue at zero. Formula \eqref{eq:anisotropic-final}
therefore holds with $a=0$. Applying \eqref{eq:time-unif} and
smoothing the earlier block in time alone proves
\eqref{eq:block-contact}. The telescoping argument gives
the remaining assertions with the same uniformity.
\end{proof}

For a geodesic flow the form
$\alpha_v(w)=\langle v,Dq_v w\rangle$, where $q:SM\to M$,
is the restriction of the tautological form under the metric
identification with the unit cotangent bundle. Its Reeb flow
is the geodesic flow. Negative curvature gives the Anosov
property and Liouville ergodicity \cite{Anosov}, hence
transitivity. No assumption on the frame flow is needed.

\subsection{A dense orbit and uniqueness of equilibrium states}
\label{sec:orbit-criterion}

\begin{proof}[Proof of Corollary~\ref{cor:liouville}]
We prove \textup{(i)}$\Rightarrow$\textup{(ii)} without assuming
ergodicity; compare Brin~\cite{Brin}. For a smooth function $f$
on $P$, the forward and backward Birkhoff averages exist and
agree $m_L^H$-almost everywhere. On each fiber the finite-time
averages have a common Lipschitz bound since the flow acts by
fiber isometries. By Fubini, over a full $m_L$-measure set
$Y_0$ the two limits agree on a dense subset of each fiber,
hence exist and agree on the entire fiber by equicontinuity.
Write $f^*$ for this common limit.

Forward averaging identifies the values of $f^*$ on frames
related by stable holonomy whenever both base points lie in
$Y_0$. Backward averaging gives the same assertion for unstable
holonomy. A bounded time shift does not change the limit, so
we may also transport along weak unstable plaques.

For almost every nearby pair $y,y'$ of base points, the point
\[
 z=W^s_{\rm loc}(y)\cap W^{wu}_{\rm loc}(y')
\]
also belongs to $Y_0$. Indeed, in a small product box, absolute
continuity of the strong stable foliation implies that for
almost every $y$ the complement of $Y_0$ in its stable plaque
has zero plaque volume. Fix such a $y$ and flow this null set
for a short interval of positive and negative times. In the smooth
weak stable plaque, which is transverse to the strong unstable
foliation, the resulting set has zero volume by the flow box
coordinates. Its saturation by local strong unstable plaques has
zero ambient volume by absolute continuity \cite{Anosov}. After
shrinking the box, this saturation contains every $y'$ for which
$z\notin Y_0$. Fubini's theorem gives the assertion.

Transport $\xi\in P_y$ through $z$ to $\widetilde\xi\in P_{y'}$.
Then $f^*(\xi)=f^*(\widetilde\xi)$. Uniform transversality
bounds the total length of the two plaque segments by
$C d_Y(y,y')$. The same bound holds for their lifts by
Section~\ref{sec:local-nonflat}. Comparing $\widetilde\xi$ with
$\xi'\in P_{y'}$ in the fiber therefore gives
\[
 |f^*(\xi)-f^*(\xi')|\le C_f d_P(\xi,\xi')
\]
for almost every nearby pair of frames.

By Fubini there is a full measure set $E$ on which each frame
satisfies this inequality with almost every nearby frame.
For any sufficiently close $\xi,\xi'\in E$, choose
$\xi_j\to\xi'$ satisfying the inequality with both $\xi$ and
$\xi'$. This is possible by full support. The triangle inequality
gives the same bound for $\xi,\xi'$. Thus $f^*|_E$ extends
continuously to $P$. For each fixed time this extension and
its translate agree almost everywhere, hence everywhere.
A dense positive orbit makes the extension constant. Density
of smooth functions in $L^2(m_L^H)$ now gives ergodicity.

Clearly \textup{(ii)} implies \textup{(iii)}. At any fixed
scale the number of points in a fiber separated up to time
$N$ is bounded independently of $N$, since the fiber maps
are isometries. The relative variational principle for the
time-one maps \cite[Theorem~2.1]{LW} therefore gives
\[
 h_\lambda(\Phi_1)=h_{\pi_*\lambda}(\varphi_1)
\]
for every flow-invariant probability $\lambda$. Thus the
equilibrium states of $V\circ\pi$ are precisely the invariant
lifts of $m_V$.

Under \textup{(iii)}, Theorem~\ref{thm:main} makes $\mu_V$
mixing and hence ergodic. For any invariant lift $\lambda$ of
$m_V$, averaging the right translates gives
\[
 \mu_V=\int_G (R_g)_*\lambda\,dg,\qquad R_g(\xi)=\xi g .
\]
Every translate is flow-invariant. Extremality of $\mu_V$ gives
$(R_g)_*\lambda=\mu_V$ for Haar-almost every $g$, hence for
every $g$ by weak continuity. Taking $g=e$ gives uniqueness
and proves \textup{(v)}.

Finally \textup{(v)} implies \textup{(iv)}. Under \textup{(iv)}
the unique lift $\mu_V$ is ergodic: otherwise the normalized
restrictions to an invariant set of intermediate measure and
its complement would both project to $m_V$ by ergodicity of
$m_V$. Since $\mu_V$ has full support, almost every positive
semi-orbit is dense by Birkhoff's theorem applied to a countable
basis. This proves \textup{(i)}. The last assertion follows since
two-point mixing for H\"older tests implies ergodicity by density.
\end{proof}

\section{Closed orbits and their return rotations}\label{sec:orbits}

We prove Theorem~\ref{thm:orbits} and
Corollary~\ref{cor:contact-orbits}. In a correlation we can
fix the endpoint and sum over its predecessors. In a periodic
sum the endpoint must be the starting point. We impose this
condition by prescribing the first half of a word and use
the remaining half for cancellation. Two further issues arise:
changing the starting frame conjugates the return rotation,
and a closed orbit may have several symbolic names.

Write $W=V-P_{\rm flow}(V)$ and $W_\gamma=\int_\gamma W$.
For an irreducible unitary representation $\rho$ of $G$ put
\[
 d_\rho=\dim\rho,\qquad k=2+\sqrt{\operatorname{Cas}(\rho)},
 \qquad z=\sigma+ib,\qquad \mathcal Q=1+k+|b|.
\]
Only the nontrivial representations require the frame flow
hypothesis of Theorem~\ref{thm:main}. All estimates are uniform
in $V\in\mathcal V_{\beta,A}$.

If $F(p,h)=F_0(p)$, put $f(v)=\int_{P_v}F_0\,dH_v$.
Then $\ell_\gamma\mathcal A_\gamma(F)=\int_\gamma f$ and
$\overline F_V=m_V(f)$. Smooth local trivializations give
$\|f\|_{C^\alpha}\le C\|F_0\|_{C^\alpha}$. This reduces the
claim to the contact case, for which we take $P=Y$, $G=\{1\}$
and $F=f$ throughout.

\subsection{Counting returns before grouping}

Keep the induction on a cyclic class in
Section~\ref{sec:coding}, which preserves the suspension.
We must undo the subsequent grouping of $m$ returns into one
step. For example, if a primitive word has length relatively
prime to $m$, the grouped orbit traverses the original circuit
$m$ times.

Suppose the refinement of Section~\ref{sec:combine} records
blocks $-R,\ldots,R$ at each grouped step. Record the window
$[-Rm,(R+1)m-1]$ in the original symbols at \emph{every}
return, with the usual overlap and transition rules. This
recoding is a conjugacy. Write $T$ for the resulting mixing
shift and $S$ for sampling its windows at multiples of $m$.
Then $ST^m=T_B S$, where $T_B$ is the grouped shift.

Sampling is bijective also on futures: consecutive samples
determine every intervening window, and the sampled overlap
and transition rules ensure admissibility. Thus a cylinder of
$j$ samples pulls back to a cylinder of $(j-1)m+1$ consecutive
windows. In particular, if two futures agree for exactly $l$
symbols, their images agree for $\lceil l/m\rceil$ symbols.
Hence $d_{\theta^m}(Sx,Sy)\asymp d_\theta(x,y)$.

Use the same geometric sections at sampled returns.
The pushforward under $S$ of the original two-sided Gibbs
law and the grouped Gibbs law give uniformly comparable masses
to cylinders. Indeed, in the Gibbs estimates of
Section~\ref{sec:coding}, the discrepancy of $m-1$ symbols
costs only a bounded factor. By the monotone class theorem
the comparison extends to all Borel sets. Both probabilities
are $T_B$-invariant, and the grouped Gibbs law is ergodic,
so the two laws coincide.
One grouped inverse branch corresponds to a single inverse
branch of $T^m$.
The conditional probabilities therefore satisfy
$p_B(Sy)=p_m(y)$, first almost everywhere and then everywhere
by continuity and full support.

Let $d_1,d_B$ be the two changes of coordinates of
Section~\ref{sec:coding}, including the roof corrections, and put
$A=(d_B\circ S)d_1^{-1}=(v,a)$. For the resulting future
cocycles $K_1=(r,H)$ and $K_B$ we have
\[
 K_B(Sx)=A(T^mx)(r_m(x),H_m(x))A(x)^{-1}.
\]
If $x,y$ have the same future, iteration and bi-invariance give
\[
 d(A(x),A(y))=d(A(T^{jm}x),A(T^{jm}y))\longrightarrow0 .
\]
Thus $A$ depends only on the future and is H\"older there,
as one sees by taking a common past. Under the identification
by $S$, the grouped operator is consequently
\[
 M T_{z,\rho}^m M^{-1},\qquad
 Mf(x)=e^{-zv(x)}\rho(a(x))f(x).
\]
Choose $\theta$ close enough to one for the data above and
for the grouped estimates with parameter $\theta^m$.
The multipliers $M^{\pm1}$ have bounded supremum norm and
Lipschitz seminorm $O(\mathcal Q)$ on $|\sigma|\le1$, hence
are bounded in the scaled norm. Writing $n=jm+s$, $0\le s<m$,
we apply Propositions~\ref{prop:powers} and
\ref{prop:scalar-powers} to the $j$ grouped steps and
\eqref{eq:comb-LY} to the remainder. This gives the same power
estimates, with adjusted constants, for the ungrouped shift.
All return data below refer to this shift;
in particular $r_-=\inf r>0$ and $r_+=\sup r$.

\subsection{Marking a return}

Write $\Xi(x,g,u)$ for the point in \eqref{eq:coding-pullback}.
A future fixed by $T^n$ has a unique $n$-periodic two-sided
extension $x$. Since
\[
 \Phi_{r_n(x)}\Xi(x,g,u)=\Xi(x,H_n(x)g,u)
       =\Xi(x,g,u)\,g^{-1}H_n(x)g ,
\]
the rotation in the coordinates of the observed frame is
$g^{-1}H_n(x)g$. Averaging this rotation over conjugates
separately would lose its dependence on the frame.

First suppose $F$ is smooth in the rotation variable $h$,
with derivatives uniformly $C^\alpha$ in $p$. Write
\[
 \mathcal F_\rho F(p)=\int_G F(p,h)\rho(h)^{-1}\,dh,\qquad
 F(p,h)=\sum_\rho d_\rho
    \operatorname{tr}\big(\rho(h)\mathcal F_\rho F(p)\big).
\]
Put $C_j(x)=\rho(H_j(x))$, $C_0=I$. By cyclicity of the trace,
the contribution of $\rho$ over the first flight, integrated
over initial frames, is $\operatorname{tr}(C_n(x)B_\rho(x))$,
where
\begin{equation}\label{eq:mark-matrix}
 B_\rho(x)=d_\rho\int_0^{r(x)}\int_G
   \rho(g)\mathcal F_\rho F(\Xi(x,g,u))\rho(g)^{-1}\,dg\,du .
\end{equation}
Thus $C_n$ records the whole circuit, while $B_\rho$ records
the observation on one flight. Summing over cyclic starting
points will recover the integral over one period.

Choose $\theta_0<1$ close enough to one that $\iota$ and
both the original and the new return data are Lipschitz for
$d_{\theta_0}$ and, on bounded height intervals,
\[
 d_P(\Xi(x,g,u),\Xi(y,g,u))^\alpha\le C d_{\theta_0}(x,y).
\]
For the nonnegative Laplacian $\Delta_G$ in $h$ set
\[
 N_a(F)=\max_{0\le i\le a}\sup_h
             \|(1+\Delta_G)^i F(\cdot,h)\|_{C^\alpha(P)} .
\]
For every integer $a\ge0$, using the matrix operator norm,
\begin{equation}\label{eq:mark-decay}
 \|B_\rho\|_{\Lip,\theta_0}\le C_a d_\rho k^{-2a} N_a(F).
\end{equation}
Indeed, applying $(1+\Delta_G)^a$ multiplies the Fourier
coefficient by $(1+\operatorname{Cas}(\rho))^a$. Unitarity
then bounds both the coefficient and its $C^\alpha$ variation
in $p$. In \eqref{eq:mark-matrix} use the preceding distance
estimate on the common height interval and the supremum bound
on the excess interval. The eigenvalue count in
Section~\ref{sec:flow} also gives absolute uniform Fourier
inversion for $2a>\dim G$. For the trivial type the suspension
formula gives
\begin{equation}\label{eq:mark-mean}
 \widehat\nu(B_1)=\bar r\,\overline F_V,\qquad \bar r=\nu(r).
\end{equation}

The insertion may depend on the past. To remove it we must
account for the fact that moving the starting point conjugates
the return matrix.

\begin{lemma}\label{lem:mark-future}
Let $B$ be a Lipschitz matrix function on the two-sided shift
for $d_{\theta_0}$. For $\sqrt{\theta_0}<\theta<1$ there is a
future matrix $B^+$ with
\[
 \|B^+\|_{\Lip,\theta}\le Ck\|B\|_{\Lip,\theta_0}.
\]
For every $n\ge1$ and every scalar weight $a_n$ constant
on each orbit in $\operatorname{Fix}T^n$,
\[
 \sum_{T^nx=x}a_n(x)\operatorname{tr}(C_n(x)B(x))
 =\sum_{T^nx=x}a_n(x)\operatorname{tr}(C_n(x)B^+(x)).
\]
For the trivial type $\nu(B^+)=\widehat\nu(B)$.
\end{lemma}

\begin{proof}
Let $x^*$ have the future of $x$ and the fixed past chosen at
$x_0$. In the usual coboundary construction, transport each
difference back to the initial frame:
\begin{align*}
 D(x)&=\sum_{j\ge0} C_j(x)^{-1}
       \big(B(T^jx)-B(T^jx^*)\big) C_j(x),\\
 B^+(x)&=B(x)-D(x)+C_1(x)^{-1}D(Tx)C_1(x).
\end{align*}
The $j$th term has norm at most $\theta_0^j\|B\|_{\Lip,\theta_0}$.
If $x,y$ have the same future, their completions and all their
$C_j$ agree. Separating $j=0$ in the difference of the series gives
\[
 D(x)-D(y)=B(x)-B(y)+C_1(x)^{-1}(D(Tx)-D(Ty))C_1(x).
\]
Thus $B^+(x)=B^+(y)$.

If $x,y$ agree on $|i|<l$, then for $j\le l/2$ the two
$B$-values at time $j$ change by at most
$C\theta_0^{l-j}\|B\|_{\Lip,\theta_0}$ each. Telescoping the
unitary products gives $\|C_j(x)-C_j(y)\|\le Ck\theta_0^{l-j}$
by the Casimir bound of Section~\ref{sec:powers}. Summing and
using the geometric tail for $j>l/2$ bounds the variation of
$D$ by $Ck\theta_0^{l/2}\|B\|_{\Lip,\theta_0}$. The formula
for $B^+$ gives the same bound, using $\|D\|_\infty\le
C\|B\|_{\Lip,\theta_0}$ for the variation of $C_1$. Taking
common pasts proves the future norm estimate.

Finally, on $\operatorname{Fix}T^n$ we have
$C_n(Tx)=C_1(x)C_n(x)C_1(x)^{-1}$. Hence
\[
 \operatorname{tr}\big(C_n(x)(B^+(x)-B(x))\big)
 =\operatorname{tr}(C_n(Tx)D(Tx))-\operatorname{tr}(C_n(x)D(x)).
\]
This telescopes on each orbit. In the trivial type $B^+-B$
is an ordinary coboundary and has integral zero.
\end{proof}

\subsection{A periodic sum with a matrix insertion}

Fix $\theta$ as in Lemma~\ref{lem:mark-future}, close enough to
one for the power estimates. For a future matrix $B$ put
$\mathcal N=\|B\|_{\Lip,\theta}<\infty$ and
\[
 Z_n(z,\rho;B)=\sum_{T^nx=x}p_n(x)e^{-zr_n(x)}
                       \operatorname{tr}(C_n(x)B(x)).
\]
On a periodic word the scalar coboundaries telescope: $r_n$
is the circuit length and $\log p_n$ is the integral of $W$.
Thus $p_ne^{-zr_n}$ is an allowed weight in
Lemma~\ref{lem:mark-future}.

\begin{proposition}\label{prop:mark-strip}
For some $\eta>0$ the function
\begin{equation}\label{eq:orbD}
 D_\rho(z;B)=\sum_{n\ge1}Z_n(z,\rho;B),\qquad \Re z>0,
\end{equation}
continues meromorphically to $|\Re z|<2\eta$. For some $B_0\ge1$
and $|\Re z|\le\eta$,
\begin{equation}\label{eq:orbstrip}
 \left|D_\rho(z;B)-\frac{m_\rho(B)}z\right|
 \le C d_\rho\mathcal Q^{B_0}\mathcal N,\qquad
 m_\rho(B)=
 \begin{cases}
  \nu(B)/\bar r,&\rho=1,\\
  0,&\rho\ne1.
 \end{cases}
\end{equation}
The regular part is evaluated by continuity at zero.
\end{proposition}

\begin{proof}
There is at most one point fixed by $T^n$ in each $n$-cylinder,
and at that point $p_n(x)\asymp\nu[x_0\ldots x_{n-1}]$.
Thus $\sum_{T^nx=x}p_n(x)\le C$, giving absolute convergence
in \eqref{eq:orbD} for $\sigma>0$.

\smallskip
\noindent\emph{Closing the word.}
Write $\mathcal T=T_{z,\rho}$, acting on matrix columns.
For $1\le j\le n$ choose $x_w\in[w]$ for every word $w$ of
length $j$ and set
\[
 A_{n,j}=\sum_{|w|=j}\operatorname{tr}
           \big[\mathcal T^n(\one_{[w]}B)(x_w)\big].
\]
A predecessor $ux_w$ in this sum begins with $w$, and the last
symbol of the $n$-word $u$ can precede its first. This is exactly
the closing condition. Conversely every closing word occurs
once, with $w$ its initial $j$ symbols. The sequences $ux_w$
and $uuu\ldots$ agree for at least $n+j$ symbols. Hence, for
$|\sigma|\le1$,
\begin{equation}\label{eq:orbcyl}
 |A_{n,j}-Z_n(z,\rho;B)|
 \le C d_\rho\mathcal Q e^{|\sigma|r_+n}\theta^j\mathcal N .
\end{equation}
Indeed, by \eqref{eq:distortion} the relative change of $p_n$
and the changes of $r_n,H_n$ are $O(\theta^j)$. The change of
$e^{-zr_n}C_n$ is at most $C\mathcal Q e^{|\sigma|r_+n}\theta^j$,
and $B$ changes by at most $\theta^{n+j}\mathcal N$.
Use $|\operatorname{tr}D|\le d_\rho\|D\|$ and sum against the
periodic weights $p_n$; compare \cite{PP}.

\smallskip
\noindent\emph{The cost of prescribing a prefix.}
Estimating each summand directly would introduce the number of
cylinders and the Lipschitz norms of their indicators. Instead apply
the first $j$ iterates before estimating. For a matrix $D$ put
$U_w(D)=\mathcal T^j(\one_{[w]}D)$. On $D_w$ this is a single term,
\[
 U_w(D)(y)=p_w(y)e^{-zr_j(wy)}C_j(wy)D(wy),
\]
and it vanishes elsewhere. For $|\sigma|\le1$ we claim that
\[
 \sup_{\|v\|=1}\|U_w(D)v\|_{\mathcal Q}
 \le C\nu[w]e^{|\sigma|r_+j}
 \big(\|D\|_{\infty,[w]}+\theta^j\mathcal Q^{-1}
                                [D]_{\theta,[w]}\big),
\]
where the norms on the right are restricted to $[w]$.
Indeed $p_w\asymp\nu[w]$ on $D_w$, and the first three factors
together have Lipschitz seminorm at most
$C\nu[w]\mathcal Q e^{|\sigma|r_+j}$ by \eqref{eq:distortion}.
The last factor gains $\theta^j$ since
$d_\theta(wy,wy')=\theta^jd_\theta(y,y')$. Across $D_w$ and
its complement the distance is one. The key point is that
$\sum_{|w|=j}\nu[w]=1$.

\smallskip
\noindent\emph{Cancellation and the pole.}
Near zero for the trivial type, write
\[
 \mathcal T^l=\lambda(z)^l h_z\otimes\ell_z+R_l(z),
 \qquad \ell_z(h_z)=1 .
\]
On a fixed small disk $|z|<r_0$ the eigenvectors and
eigenfunctionals are analytic and uniformly bounded in
$\Lip_\theta$ and its dual, and $\|R_l(z)\|\le Ce^{-cl}$.
Indeed, the spectral gap argument of
Section~\ref{sec:uniform-weights} applies on $\Lip_\theta$
for the ungrouped shift as well. At $z=0$ the eigenvalue $1$
is simple and the rest of the spectrum lies strictly inside
the unit disk. Compactness of the normalized weights in
$\Lip_\theta$ gives common separating contours, which persist
for small $z$.
The contour formula gives the remainder estimate. For the
leading projection $\Pi_z$ take $h_z=\Pi_z\one$ and
$\ell_z(f)=(\Pi_z f)(x_*)/h_z(x_*)$ at a fixed future $x_*$.
Then $h_0=\one$, $\ell_0=\nu$ and, as in Section~\ref{sec:flow},
$\lambda'(0)=-\bar r$.

For all nontrivial types, and for the trivial type with
$|b|\ge r_0/2$, we can instead take $R_l=\mathcal T^l$ with
no leading term.
By the power estimates, in both cases on a sufficiently narrow
strip in the indicated regions,
\[
 \|R_l\|_{\mathcal Q\to\mathcal Q}
 \le C\mathcal Q^{B_0}e^{-cl}.
\]
In the disk $\mathcal Q$ is bounded. Now
$A_{n,j}=\sum_w\operatorname{tr}[(\mathcal T^{n-j}U_w(B))(x_w)]$,
so the total contribution of $R_{n-j}$ is bounded by
\[
 C d_\rho\mathcal Q^{B_0}
 e^{-c(n-j)+|\sigma|r_+j}\mathcal N .
\]

In the scalar disk the leading term is
$\lambda^{n-j}\sum_w h_z(x_w)\ell_z(U_w(B))$.
We must justify replacing $h_z(x_w)$ by $h_z$ inside $U_w$:
$\ell_z$ need not be a measure. On $[w]$ the function
$D=B(h_z(x_w)-h_z)$ has supremum at most $C\theta^j\mathcal N$
and Lipschitz seminorm at most $C\mathcal N$. The branch
estimate above therefore gives
\[
 \sum_w h_z(x_w)\ell_z(U_w(B))
 =\ell_z(\mathcal T^j(Bh_z))
     +O(e^{|\sigma|r_+j}\theta^j\mathcal N).
\]
The first term is $\lambda^j a_B(z)$, where $a_B(z)=\ell_z(Bh_z)$.
Since $|\lambda(z)|\le e^{|\sigma|r_+}$ by the supremum bound,
the resulting error in $A_{n,j}$ is of the order in
\eqref{eq:orbcyl}.

Take $j=\lceil n/2\rceil$ and narrow the strip so that
$|\sigma|r_+<\frac14\min(c,|\log\theta|)$. Both errors decay
exponentially. Thus for some $c'>0$,
\[
 Z_n(z,\rho;B)=
 \begin{cases}
  \lambda(z)^n a_B(z)+O(e^{-c'n}\mathcal N),
       &\rho=1,\quad |z|<r_0,\\
  O(d_\rho\mathcal Q^{B_0}e^{-c'n}\mathcal N),
       &\rho\ne1\ \text{or}\ |b|\ge r_0/2 .
 \end{cases}
\]
The two estimates hold simultaneously on their overlap.
For $\sigma>0$ we have $|\lambda(z)|\le e^{-\sigma r_-}$,
so the leading series sums to $a_B(z)\lambda(z)/(1-\lambda(z))$.
Since $a_B(0)=\nu(B)$ and $\bar r\ge r_->0$, its residue is
$\nu(B)/\bar r$. By uniform analyticity we may choose $r_0$
at the outset so that $(1-\lambda(z))/z$ stays bounded away
from zero and the regular part is bounded by $C\mathcal N$.
The continuations agree on each overlap by uniqueness. Choosing
$2\eta<r_0/2$ inside the resulting strip proves the proposition.
\end{proof}

\subsection{Returning to the manifold}\label{sec:single-name}

Apply Proposition~\ref{prop:mark-strip} with $B=B_\rho^+$ from
Lemma~\ref{lem:mark-future}. By \eqref{eq:mark-decay} and the
eigenvalue count in Section~\ref{sec:flow}, the regular parts
are summable over $\rho$ since
\[
 \sum_\rho d_\rho^2 k^{B_0+1-2a}<\infty
 \qquad\text{for }2a>B_0+1+\dim G .
\]
Fix such an integer $a$, taking $a=0$ for the trivial group.
Only the trivial representation contributes a residue, equal
to $\overline F_V$ by \eqref{eq:mark-mean} and
Lemma~\ref{lem:mark-future}. Thus for
$\mathcal D_F(z)=\sum_\rho D_\rho(z;B_\rho^+)$ we have,
after decreasing $\eta$,
\begin{equation}\label{eq:marked-strip}
 \left|\mathcal D_F(z)-\frac{\overline F_V}{z}\right|
 \le C(1+|b|)^{B_0}N_a(F),\qquad |\sigma|\le\eta .
\end{equation}

\smallskip
\noindent\emph{What the symbolic sum counts.}
Let $\omega$ be a primitive symbolic orbit of $q$ returns,
length $L_\omega$ and weight integral $W_\omega$. Its image
traverses some primitive physical orbit $\gamma$ a number
$d\ge1$ of times. Put
\[
 \mathcal A_{\omega,j}(F)
 =\mathcal A_\gamma\big((p,h)\mapsto F(p,h^{dj})\big).
\]
We claim that for $\sigma>0$,
\begin{equation}\label{eq:marked-symbolic}
 \mathcal D_F(z)=
 \sum_{\omega\ {\rm primitive}}\sum_{j\ge1}
 L_\omega e^{j(W_\omega-zL_\omega)}\mathcal A_{\omega,j}(F).
\end{equation}
All rearrangements are absolutely convergent by
$\sum_{T^nx=x}p_n(x)\le C$, $r_n\ge nr_-$ and
\eqref{eq:mark-decay} with Lemma~\ref{lem:mark-future}.

Indeed, at $n=jq$ there are exactly $q$ starting points on
$\omega$. In their sum we may restore $B_\rho$ in place of
$B_\rho^+$. Fix $x\in\omega$ and write $g_i=H_i(x)g$. Then
\[
 \Xi(T^ix,g_i,u)=\Phi_{r_i(x)+u}\Xi(x,g,0),\qquad
 g_i^{-1}H_n(T^ix)g_i=g^{-1}H_q(x)^j g .
\]
Haar measure is unchanged by $g\mapsto g_i$. Fourier inversion
in \eqref{eq:mark-matrix} therefore integrates the test with
the rotation of $j$ circuits over the intervals
$[r_i(x),r_{i+1}(x))$, $0\le i<q$. These partition one period,
which explains the factor $L_\omega$ rather than $jL_\omega$.

We compare \eqref{eq:marked-symbolic} with the Laplace transform
of the measure
\begin{equation}\label{eq:orbmu}
 M_F=\sum_{\gamma\ {\rm primitive}}
 \ell_\gamma e^{W_\gamma}\mathcal A_\gamma(F)\,\delta_{\ell_\gamma}.
\end{equation}
We will show that the discrepancy has a finite exponential
moment. For this comparison use the original geometric roof
$R=r^{\rm old}$, with $0<R_-\le R\le R_+$. The change of roof
preserves the projected orbits and their periods.

\smallskip
\noindent\emph{Where the coding is one-to-one on periodic orbits.}
Write $\Pi$ for the original suspension map to $Y$. Recall
from Section~\ref{sec:coding} and
\cite[proof of Theorem~3.3, p.~188]{BowenRuelle} that $\Pi$
is injective outside the flow translates of two proper compact
sets $A_s,A_u$, saturated by fibers of $\Pi$ and respectively
forward and backward invariant. These properties persist under
the suspension conjugacies used above. Put
\[
 U=Y\setminus\Pi(A_s\cup A_u).
\]
This set is open and nonempty. Indeed, a suspension point with
both orbit tails dense misses both sets, and so does its whole
fiber by saturation.

If a point has two names, its orbit meets $\Pi(A_s)$ or
$\Pi(A_u)$. A periodic orbit meeting either set lies entirely
in that set by the corresponding one-sided invariance.
Consequently every periodic orbit meeting $U$ has a unique
lift over each point. The least period is preserved: the
physical period fixes the unique lift, and every period of
the lift is a physical period. Hence the primitive terms over
orbits meeting $U$ agree exactly.

\smallskip
\noindent\emph{Two estimates for words.}
Since $\Pi^{-1}U$ contains a cylinder times an open height
interval inside the roof, every name of an orbit missing $U$
avoids some fixed admissible word $w_*$. For some $\delta>0$,
\[
 \sum_{\substack{|w|=n\\w\ {\rm avoids}\ w_*}}\nu[w]
       \le Ce^{-\delta n},
 \qquad \max_{|w|=n}\nu[w]\le Ce^{-\delta n}.
\]
Indeed, from each symbol one can append a block of fixed length
containing $w_*$. Its conditional probability given any prefix
ending in that symbol is uniformly positive by the Gibbs bounds
of Section~\ref{sec:uniform-weights}. Iterate over disjoint
blocks. For the second estimate use two distinct continuations
of a common length from every symbol. They exist by mixing,
since the suspension of a single orbit cannot cover $Y$.
At each step at least one continuation differs from the
prescribed one.

\smallskip
\noindent\emph{Exceptional symbolic orbits and repetitions.}
Let $\Omega_q$ denote the primitive symbolic orbits with $q$
returns. Each supplies $q$ distinct points of $\operatorname{Fix}T^q$,
in distinct $q$-cylinders. Comparing weights with cylinder masses gives
\[
 \sum_{\omega\in\Omega_q}q e^{W_\omega}\le C,\qquad
 \sum_{\substack{\omega\in\Omega_q\\\Pi\omega\cap U=\varnothing}}
 q e^{W_\omega}\le Ce^{-\delta q},
\]
where $\Pi\omega$ denotes the projected circuit. Moreover,
if $w$ is a period word of $\omega$, then for every $l\ge1$,
\[
 e^{lW_\omega}\le C\nu[w^l]\le C'e^{-\delta lq}.
\]
Letting $l\to\infty$ gives $W_\omega\le-\delta q\le-d_0L_\omega$
with $d_0=\delta/R_+$. In particular, taking $V=0$ gives
$h=h_{\rm top}(\varphi_1)>0$.

Since $qR_-\le L_\omega\le qR_+$, the exceptional primitive
terms are absolutely summable even after multiplication by
$e^{\tau L_\omega}$ for small $\tau>0$. For the repetitions, take $2\tau<d_0$.
Since $|\mathcal A_{\omega,j}(F)|\le\|F\|_\infty$, it suffices
to sum the positive majorants $L_\omega e^{j(W_\omega+\tau L_\omega)}$.
For fixed $\omega$ the ratio of successive majorants is
$e^{W_\omega+\tau L_\omega}\le e^{-(d_0-\tau)R_-}<1$. Hence
\[
 \sum_{j\ge2}L_\omega e^{j(W_\omega+\tau L_\omega)}
 \le C L_\omega e^{W_\omega}e^{-(d_0-2\tau)L_\omega}.
\]
The right side is summable over $\omega$ by the first bound
on $\Omega_q$.

\smallskip
\noindent\emph{Exceptional physical orbits.}
A lift of an orbit missing $U$ may have a longer period.
We therefore record just one \emph{physical} circuit. For
each such orbit of length $L$, choose a lift and move along it
to $[x,0]$. Put $R_i(x)=\sum_{l=0}^{i-1}R(T^lx)$ and choose
$n$ by $R_n(x)\le L<R_{n+1}(x)$. Record
\[
 n,\qquad x_{-b_*}\ldots x_{n+b_*},\qquad
 \text{the interval containing }L-R_n(x)
\]
using a fixed partition of $[0,R_+]$ into intervals of length
at most $\epsilon$.

For large $b_*$ and small $\epsilon$ this record determines the
orbit. Indeed, for two equal records the section points at
each hit $0\le i\le n$ are $O(\theta^{b_*})$ apart and
\[
 |R_i(x)-R_i(x')|
 \le C\sum_{l=0}^{n-1}\theta^{b_*+\min(l,n-l)}
 \le C'\theta^{b_*}.
\]
Thus $|L-L'|\le\epsilon+C'\theta^{b_*}$. For $0\le t\le L$
choose $i$ with $R_i(x)\le t<R_{i+1}(x)$. Using the same hit
for both orbits, the offsets $t-R_i(x)$ and $tL'/L-R_i(x')$
differ by at most $\epsilon+C''\theta^{b_*}$. Both are bounded,
even if the second crosses a return. Smoothness of the flow
on bounded time intervals gives
\[
 d_Y(\varphi_t\iota(x),\varphi_{tL'/L}\iota(x'))
 \le C(\epsilon+\theta^{b_*}).
\]
By periodicity this holds for all real $t$. Expansivity
\cite{Bowen} identifies the orbits.

The recorded word $w$ covers $[0,L]$ with at most
$(2b_*+1)R_+$ extra time. Since $\|W\|_\infty$ is uniformly
bounded, the two-sided Gibbs estimate gives
\[
 e^{W_\gamma}
 \le C\exp\left(\sum_{i=-b_*}^{n+b_*}\widehat\varphi(T^ix)\right)
 \le C'\nu[w].
\]
Each word occurs at most once per remainder interval and avoids
$w_*$. Summing at fixed $n$ thus costs at most $Ce^{-\delta n}$.
Since $L\le(n+1)R_+$, decreasing $\tau>0$ gives
\[
 \sum_{\gamma\cap U=\varnothing}
 \ell_\gamma e^{W_\gamma+\tau\ell_\gamma}<\infty
\]
with a uniform bound.

All orbit averages have modulus at most $\|F\|_\infty$.
The preceding estimates show that $\mathcal L M_F(z)$ converges
absolutely for $\sigma>0$ and that its difference from
\eqref{eq:marked-symbolic} extends holomorphically to
$\sigma>-\tau$, bounded by $C\|F\|_\infty$. Thus
\eqref{eq:marked-strip} holds for $\mathcal L M_F$ in a
possibly narrower strip.

\subsection{From smooth tests to intervals}

Fix an integer $s>B_0+1$. For $F$ as in
\eqref{eq:mark-decay} and $\psi\in C^\infty_c((-2,2))$ we have
\begin{equation}\label{eq:orbtesten}
 \left|\int\psi(t-T)\,dM_F(t)-\overline F_V\int\psi(t)\,dt\right|
 \le Ce^{-\eta T}N_a(F)\|\psi\|_{C^s}.
\end{equation}
Indeed, $e^{-\sigma t}M_F$ has finite total variation for
$\sigma>0$. For $0<\sigma<\eta$, Fourier inversion gives
\[
 \int\psi(t-T)\,dM_F(t)=
 \frac1{2\pi i}\int_{\Re z=\sigma}
 e^{zT}\mathcal L M_F(z)\left(\int e^{zu}\psi(u)\,du\right)dz .
\]
The inner integral is $O(\|\psi\|_{C^s}(1+|b|)^{-s})$ throughout
the strip by integration by parts. Thus \eqref{eq:marked-strip}
allows us to move the contour to $\Re z=-\eta$. The residue
at zero gives the main term in \eqref{eq:orbtesten}.

For an interval $I\subset[0,1]$, convolve $\one_I$ with a
smooth probability kernel of width $\epsilon<1/8$. The result
$\psi$ has integral $|I|$ and $C^s$ norm $O(\epsilon^{-s})$.
It differs from $\one_I$ only within $\epsilon$ of the endpoints.
At each endpoint take a rescaled smooth bump equal to one on
the $\epsilon$-neighborhood, supported on the doubled neighborhood
and taking values in $[0,1]$. Its integral is $O(\epsilon)$ and its
$C^s$ norm is $O(\epsilon^{-s})$. By \eqref{eq:orbtesten} with
$F=1$, the two $\epsilon$-neighborhoods translated by $T$ have
total $M_1$-mass at most
\[
 C(\epsilon+e^{-\eta T}\epsilon^{-s}).
\]
This includes any atoms at the endpoints. A fixed majorant
also gives $M_1([T-1/8,T+9/8])\le C$ for $T\ge1$.

For $F\in C^\alpha(P\times G)$ it suffices to smooth in the
rotation variable. Take a smooth probability kernel $K_\epsilon$
supported in $B_G(e,\epsilon)$ and put
\[
 F_\epsilon(p,h)=\int_G K_\epsilon(g)F(p,hg)\,dg .
\]
Haar invariance gives $\overline{(F_\epsilon)}_V=\overline F_V$.
Rescaling a bump in local coordinates gives kernels with
derivatives of order $l$ bounded in $L^1$ by $C_l\epsilon^{-l}$.
Changing variables to $hg$ puts derivatives on the kernel, so
\[
 \|F_\epsilon-F\|_\infty\le C\epsilon^\alpha\|F\|_{C^\alpha},
 \qquad N_a(F_\epsilon)\le C\epsilon^{-2a}\|F\|_{C^\alpha}.
\]
For the trivial group take $F_\epsilon=F$. Since
$|M_F|\le\|F\|_\infty M_1$, the two approximations and
\eqref{eq:orbtesten} give
\[
 \big|M_F(T+I)-|I|\overline F_V\big|
 \le C\|F\|_{C^\alpha}
       \big(\epsilon^\alpha+e^{-\eta T}\epsilon^{-2a-s}\big).
\]
Taking $\epsilon=\tfrac1{16}e^{-\eta T/(2a+s+\alpha)}$
proves \eqref{eq:orbit-main}.

Finally take $V=0$, so $W=-h$. To undo the weight, integrate
$q(t)=e^{ht}/t$ against $M_F$ on $(1,T]$; the finitely many
shorter orbits cost $O(\|F\|_\infty)$. For each integer $j\ge1$
and $j\le u\le j+1$, put
\[
 E_j(u)=M_F((j,u])-(u-j)\overline F_0 .
\]
By \eqref{eq:orbit-main}, $|E_j(u)|\le Ce^{-cj}\|F\|_{C^\alpha}$.
Integration by parts gives the error on $(j,u]$ as
\[
 q(u)E_j(u)-\int_j^u q'(t)E_j(t)\,dt
 =O(e^{(h-c)j}\|F\|_{C^\alpha}).
\]
Decrease $c$ so that $0<c<h$ and sum with $u=\min(j+1,T)$.
Each endpoint is counted once. Since
$\frac{d}{dt}\operatorname{li}(e^{ht})=q(t)$, this proves
\eqref{eq:orbit-prime} and completes the proof of
Theorem~\ref{thm:orbits}. For $P=Y$ and $G=\{1\}$ we have
$\ell_\gamma\mathcal A_\gamma(f)=\int_\gamma f$ and
$\overline f_V=m_V(f)$, giving both assertions of
Corollary~\ref{cor:contact-orbits}.

\bookmarksetup{startatroot}
\addtocontents{toc}{\protect\addvspace{5pt}}

\section*{Acknowledgments and declarations}

\subsection*{Funding}
Weisheng Wu is supported by the National Key Research and Development Program of China
(No.~\mbox{2022YFA1007800}) and the National Natural Science Foundation of China
(No.~12071474).

\subsection*{AI use declaration}
In preparing this paper, the author used OpenAI's ChatGPT
to explore mathematical arguments, assist in
developing and checking proofs, and improve the exposition.

This assistance covered aspects of the curvature
obstruction and the small-rectangle estimate
(Section~\ref{sec:local-nonflat}), the Fourier and transfer
estimates (Sections~\ref{sec:flatten}--\ref{sec:scalar-bridge}),
in particular the comparison of jets on typical rays and
the selection of oscillation scales, and the contact area
estimate and its application to Theorem~\ref{thm:contact}
(Sections~\ref{sec:time-area} and~\ref{sec:contactcase}).
ChatGPT also assisted in the proof of the orbit criterion
in Corollary~\ref{cor:liouville}, the passage from transfer
estimates to multiple mixing in Section~\ref{sec:flow},
and the periodic trace and counting arguments in
Section~\ref{sec:orbits}, including the cylinder approximation
in Proposition~\ref{prop:mark-strip}.

The author takes full responsibility for the contents of
this paper, including the correctness of the proofs and
the accuracy and integrity of the references.

\subsection*{Competing interests}
The author has no competing interests to declare.

\subsection*{Data availability}
No datasets were generated or analyzed in this study.

\bookmarksetup{startatroot}
\renewcommand{\bibliofont}{\small\setlength{\baselineskip}{11.35pt}}

\end{document}